\documentclass[12pt,a4paper,reqno]{amsart}
\usepackage{amsmath,amssymb,amsthm,mathtools}
\usepackage[headings]{fullpage}
\usepackage{mathptmx}
\ifdefined\pdfpagewidth
  \pdfpagewidth=\paperwidth
  \pdfpageheight=\paperheight
\fi
\makeatletter
\renewcommand{\subsection}{\@startsection{subsection}{2}%
 \z@{.65\linespacing\@plus.7\linespacing}{.22\linespacing}%
 {\normalfont\large\itshape}}
\renewcommand{\subsubsection}{\@startsection{subsubsection}{3}%
 \z@{.54\linespacing\@plus.5\linespacing}{-.5em}%
 {\normalfont\itshape}}
\makeatother
\usepackage{xcolor}
\definecolor{ink}{rgb}{0.05,0.24,0.43}
\usepackage[colorlinks,allcolors=ink,bookmarksnumbered]{hyperref}
\usepackage{microtype}
\newtheorem{theorem}{Theorem}[section]
\newtheorem{lemma}[theorem]{Lemma}
\newtheorem{proposition}[theorem]{Proposition}
\newtheorem{corollary}[theorem]{Corollary}
\theoremstyle{remark}
\newtheorem{remark}[theorem]{Remark}
\numberwithin{equation}{section}
\hypersetup{bookmarksdepth=2,pdftitle={Nonuniqueness for the barotropic Navier-Stokes and Navier-Stokes-Fourier systems},
 pdfauthor={Thai Duong Do and Dao Quang Khai},
 pdfsubject={Finite-energy solutions for viscous compressible gases with and without heat conduction}}
\allowdisplaybreaks[2]
\title[Nonuniqueness for viscous compressible gases]{Nonuniqueness for the barotropic Navier--Stokes and Navier--Stokes--Fourier systems}
\author[T.~D.~Do]{Thai Duong Do}
\author[D.~Q.~Khai]{Dao Quang Khai}
\dedicatory{\normalfont\footnotesize
\textsc{Thai Duong Do}, Institute for Artificial Intelligence,\\
VNU University of Engineering and Technology, 144~Xuan Thuy Street, Hanoi, Vietnam\\
Department of Mathematics, National University of Singapore,\\
10~Lower Kent Ridge Road, Singapore 119076, Singapore\\
\emph{Email addresses}\quad \href{mailto:dtduong@vnu.edu.vn}{\texttt{dtduong@vnu.edu.vn}},\quad \href{mailto:dtduong@nus.edu.sg}{\texttt{dtduong@nus.edu.sg}}\\[5pt]
\textsc{Dao Quang Khai}, Institute of Mathematics,\\
Vietnam Academy of Science and Technology, 18~Hoang Quoc Viet, 10072 Hanoi, Vietnam\\
\emph{Email addresses}\quad \href{mailto:dqkhai@math.ac.vn}{\texttt{dqkhai@math.ac.vn}},\quad \href{mailto:khaitoantin@gmail.com}{\texttt{khaitoantin@gmail.com}}}
\date{2 January 2027}

\begin{document}

\begin{abstract}
For the unforced barotropic Navier--Stokes equations with pressure
$a\rho^\gamma$, $\gamma>9/8$, we construct global finite-energy
weak solutions in $\mathbb R^3$ and on the three-dimensional torus
that have common initial data, while their densities and momenta
differ at every sufficiently small positive time.
A local version of the construction applies to pressure laws given by
finite sums of powers and to the Navier--Stokes--Fourier system, on
flat tori and in $\mathbb R^3$. For nonnegative bulk viscosity, the thermal
solutions satisfy the energy and entropy identities under a condition on the
coefficients that holds, in particular, for sufficiently large heat conductivity. In $\mathbb R^3$, we treat both data of
finite mass and data with a prescribed positive state at infinity.
\end{abstract}
\maketitle
\vspace{-7pt}
\begingroup
\small
\tableofcontents
\endgroup
\medskip
\begingroup\small
\centerline{\scshape Main results}
\smallskip
\noindent
\hyperref[gen:theorem]{Theorem~\ref*{gen:theorem}} and \hyperref[gen:dense]{Corollary~\ref*{gen:dense}}. Local solutions and approximation\dotfill\pageref{gen:theorem}--\pageref{gen:dense}\par
\noindent
\hyperref[main]{Theorem~\ref*{main}} and \hyperref[dense]{Corollary~\ref*{dense}}. Global barotropic solutions\dotfill\pageref{main}\par
\noindent
\hyperref[thm:main]{Theorem~\ref*{thm:main}} and \hyperref[thm:dense]{Corollary~\ref*{thm:dense}}. The straight periodic case\dotfill\pageref{thm:main}\par
\noindent
\hyperref[gen:positive]{Proposition~\ref*{gen:positive}. Prescribed positive state at infinity}\dotfill\pageref{gen:positive}\par
\endgroup
\clearpage

\section{Introduction}\label{sec:intro}

This paper is concerned with the uniqueness of finite-energy weak
solutions for viscous compressible gases with and without heat conduction.
We construct solutions without external force that have the same initial
density, momentum and, in the case with heat conduction (the thermal case),
temperature, while their
densities and momenta differ at every sufficiently small positive time.
In particular, the nonuniqueness does not depend on the choice of the
velocity on the vacuum set, that is, the set where the density vanishes.

\subsection{Equations and energy balances}\label{intro:laws}
Let $\Omega$ be the flat torus $\mathbb T_L^\ell=(\mathbb R/L\mathbb Z)^\ell$
of dimension $\ell=2,3$ and period $L>0$, or let $\Omega=\mathbb R^3$, in which
case we put $\ell=3$.
We write $\mathbb T^\ell=\mathbb T_1^\ell$.
We use $t$ for time and $x=(x_1,\ldots,x_\ell)$ for position. Unless
specified otherwise, $\partial_j=\partial/\partial x_j$ and the gradient
$\nabla$, divergence $\operatorname{div}$ and Laplacian
$\Delta=\sum_{j=1}^{\ell}\partial_j^2$ act in the spatial variables.
Spatial integration uses Lebesgue measure, over one cell on a torus.

\smallskip
\noindent\emph{Notation.}
Constants $C$ are positive and may change from line to line. We use the Landau symbols $O$ and $o$.
For $g>0$, $f=O(g)$ means that $|f|/g$ stays bounded in the indicated
limit, and $f=o(g)$ means that this ratio tends to zero. For estimates
in a normed space we use the stated norm in place of $|f|$. Subscripts on $C$ and $O$ indicate parameter
dependence. We write $f\asymp g$ for
$C^{-1}g\le f\le Cg$ and $f\gtrsim g$ for $f\ge C^{-1}g$. The notation
$f\sim g$ means that $f/g$ tends to one in the indicated limit, and
$f\sim\sum_jf_j$ means that the series is an asymptotic expansion of $f$.

We write $\mathbb N=\{1,2,\ldots\}$. In the mode equations $i^2=-1$,
$\bar z$ denotes complex conjugation and $\operatorname{Re}z$ and
$\operatorname{Im}z$ are the real and imaginary parts of $z$. For
$t>0$ and $\sigma\in\mathbb C$, $t^\sigma=\exp(\sigma\log t)$.

Unless indicated otherwise, $\|\cdot\|_q$ is the $L^q$ norm in the spatial
variables and $B_R$ is the open ball of radius $R$ centered at the origin.
We use $B_R(x)$ for the ball centered at $x$.
For a vector or matrix field the norm is taken on its pointwise
Euclidean length. For nonnegative functions we write $f\lesssim g$
when $f\le Cg$. Time
comes first in mixed norms such as $L^2H^1$ and $C_tL^2$. Thus $L^p_tL^q_x$
consists of the functions that are $L^p$ in time with values in $L^q$ in space,
and $L^q_{t,x}=L^q_tL^q_x$. A double integral $\iint$ in a
space-time estimate uses $dx\,dt$ unless other variables are indicated.
In particular, $L^2H^1=L^2_tH^1_x$,
and $C_tL^2$ denotes strong continuity in time with values in $L^2$ in space. We denote the Sobolev spaces by $H^s$ and $W^{s,q}$,
with $H^s=W^{s,2}$ for $s\ge0$, the dual of $H^s$ under the $L^2$ pairing by $H^{-s}$, the H\"older spaces by $C^{j,\alpha}$ and the
space of smooth functions with compact support by $C_c^\infty$. The subscript
${\rm loc}$ means that a property holds on every compact subset.
The space $C([0,T];L^q_{\rm weak})$ consists of the functions that are
continuous in time for the weak topology of $L^q$.
For $1<q<\infty$, convergence of $f_n$ to $f$ in this space means that
$\sup_{0\le t\le T}|\langle f_n(t)-f(t),g\rangle|\to0$ for each fixed
$g\in L^{q'}$, where $1/q+1/q'=1$.
We write $\rightharpoonup$ for weak convergence, $\overset{*}{\rightharpoonup}$
for weak-star convergence, $X\hookrightarrow Y$ for a continuous embedding and
$X\Subset Y$ for a compact embedding of function spaces. The bracket
$\langle f,g\rangle$ is the $L^2$ inner product or the corresponding duality
pairing, $f*g$ is the convolution, and $[S,T]=ST-TS$ is the commutator of two
operators.

For sets, $A\Subset B$ means that $\overline A$ is a compact subset of $B$.
We write $A^c$ for the complement and $\mathbf1_A$ for the indicator
function of $A$. For a measurable set $A$, $|A|$ denotes Lebesgue
measure unless a different measure is specified. For a function $f$,
$\operatorname{supp}f$ and $\operatorname*{ess\,inf}f$ denote its support
and essential infimum, respectively.
In the plane, we use
$y^\perp=(-y_2,y_1)$, $\nabla^\perp=(-\partial_2,\partial_1)$ and
$\operatorname{curl}v=\partial_1v_2-\partial_2v_1$, and $\vartheta$ is
the polar angle.

A cutoff is a smooth function with values in $[0,1]$ that equals one in one
region and zero in another. The jet of a smooth function at a point or on a set is the collection
of the values of the function and of all its derivatives there. The function is called flat
there if its jet is zero, and flat in $h$ means flat at $h=0$. Logarithmic
derivatives are those with respect to $s\partial_s$ or $t\partial_t$, and the
logarithmic density is the natural logarithm of the density. The periodic
lift of a function or a set on a torus is the corresponding periodic function
or set on Euclidean space.

\smallskip
\noindent\emph{Physical variables.}
Let $\rho=\rho(t,x)\ge0$ be the mass density, $u=u(t,x)\in\mathbb R^\ell$
the velocity, $m=\rho u$ the momentum density (also called momentum)
and, in the thermal case, $\theta$ the absolute temperature. We take
\begin{equation}\label{gen:law}
 p_c(\rho)=\sum_{j=1}^J a_j\rho^{\gamma_j},\qquad
 H_c(\rho)=\sum_{j=1}^J\frac{a_j}{\gamma_j-1}\rho^{\gamma_j},
 \qquad a_j>0,\quad \gamma_j>1 .
\end{equation}
Here $J$ is the number of terms, and the coefficients $a_j$ and the exponents
$\gamma_j$ are constants. We have $\rho H_c'(\rho)-H_c(\rho)=p_c(\rho)$. We call
$p_c$, which does not depend on the temperature, the cold pressure and $H_c$ the
cold energy density. In the barotropic case, $H_c$ is the internal energy density.
For $J=1$, we write $p_c(\rho)=a\rho^\gamma$. In the thermal problem, we also
allow $J=0$, with both sums equal to zero.

The sum in~\eqref{gen:law} covers pressures that are not a single power
of the density. For example, consider $J$ gases that move with a common
velocity and have constant mass fractions, so that the density of each
gas is a constant multiple of $\rho$. If the partial pressure of the
$j$th gas is proportional to the power $\gamma_j$ of its density, then
the total pressure has the form~\eqref{gen:law}. The local construction
is the same for every finite number of terms. In the scaled variables
of Section~\ref{gen:proof}, the $j$th term has the factor
$t^{1-\gamma_j\delta}$. Here $b>1/2$ is the exponent in the transverse
length scale $t^b$ and $\delta=2b-1$ is chosen so that
$\gamma_j\delta<1$ for every $j$. Each term is therefore a perturbation
that vanishes as $t\downarrow0$, and the terms are estimated separately.
In the global result, Theorem~\ref{main}, we take $J=1$.

Let $\mu>0$ be the shear viscosity and $\lambda_{\rm v}$ the second viscosity
coefficient, both constant. Set $\xi=\mu+\lambda_{\rm v}$ and $k=\mu/\nu$, where
$\nu=\mu+\xi=2\mu+\lambda_{\rm v}>0$ is the longitudinal viscosity.
The viscous stress $\mathbb S_{\rm ph}$ and the viscous heating $\Phi_{\rm ph}$ are
$$
 \mathbb S_{\rm ph}=2\mu D(u)+\lambda_{\rm v}\operatorname{div}u\,{\rm Id},\quad
 D(u)=\tfrac12(\nabla u+\nabla u^{\mathsf T}),\quad
 \Phi_{\rm ph}=\mathbb S_{\rm ph}:\nabla u .
$$
Here $D(u)$ is the symmetric gradient, with $(\nabla u)_{ij}=\partial_ju_i$,
${\rm Id}$ is the identity matrix, and the superscript $\mathsf T$ denotes the
transpose. For real matrices $M,N$ we write $M:N=\sum_{i,j}M_{ij}N_{ij}$ and
$|M|^2=M:M$. For complex modes the contraction is extended
bilinearly and $|M|^2=M:\overline M$. The subscript $\mathrm{ph}$
refers to the physical coefficients. The barotropic Navier--Stokes equations, in which the pressure
depends only on the density, are
\begin{equation}\label{ns}
 \partial_t\rho+\operatorname{div}m=0,\qquad
 \partial_t m+\operatorname{div}(m\otimes u)+\nabla p_c(\rho)
       =\mu\Delta u+\xi\nabla\operatorname{div}u .
\end{equation}
Here $(m\otimes u)_{ij}=m_iu_j$, and the divergence of a matrix field is taken
row by row, so that $\operatorname{div}\mathbb S_{\rm ph}=\mu\Delta
u+\xi\nabla\operatorname{div}u$.
Let $c_v>0$ be the specific heat at constant volume, $\kappa>0$ the heat
conductivity and $R_{\rm g}\ge0$ the specific gas constant. We write
$e=c_v\theta$ for the specific thermal energy and
$P=p_c(\rho)+R_{\rm g}\rho\theta$ for the total pressure. The Navier--Stokes--Fourier
system reads
\begin{equation}\label{eq:full}
\begin{aligned}
 \partial_t\rho+\operatorname{div}m&=0,\\
 \partial_t m+\operatorname{div}(m\otimes u)+\nabla P
        &=\mu\Delta u+\xi\nabla\operatorname{div}u,\\
 \partial_t(\rho e)+\operatorname{div}(\rho e u)-\kappa\Delta\theta+
          R_{\rm g}\rho\theta\operatorname{div}u&=\Phi_{\rm ph}.
\end{aligned}
\end{equation}
The work of the cold pressure is accounted for by $H_c$. For $R_{\rm g}=0$,
the first two equations reduce to system~\eqref{ns}. For $J=0$ and
$R_{\rm g}>0$, the gas is ideal, with adiabatic exponent
$1+R_{\rm g}/c_v$. In the case with heat conduction, we assume that the bulk
viscosity $\lambda_{\rm v}+2\mu/\ell$ is nonnegative, or equivalently
$0<k\le k_\ell:=\ell/(2(\ell-1))$, and set
\begin{equation}\label{eq:coeff}
 \varepsilon=R_{\rm g}/c_v,\qquad \chi=\kappa/(\nu c_v).
\end{equation}
Thus the thermal pressure is $R_{\rm g}\rho\theta=\varepsilon\rho e$, and $\chi$
is the normalized heat conductivity. The bulk viscosity is the coefficient
of the second square in the identity
$$
 \Phi_{\rm ph}
 =2\mu\left|D(u)-\frac{\operatorname{div}u}{\ell}\mathrm{Id}\right|^2
  +(\lambda_{\rm v}+2\mu/\ell)|\operatorname{div}u|^2 .
$$
Thus the thermal assumptions give pointwise nonnegative viscous heating.
In the barotropic problem we only require $\mu,\nu>0$, which suffice
for the nonnegativity of the integrated dissipation below.

We write $\mathcal E_B=\rho|u|^2/2+H_c(\rho)$ for the mechanical energy density and
$\mathcal E(\rho,m)=\int_\Omega\mathcal E_B\,dx$ for the mechanical energy. On the vacuum set,
the kinetic energy density $|m|^2/(2\rho)$ is understood to be zero if $m=0$ and
infinite otherwise. For $u\in H^1(\mathbb T_L^\ell)$ or
$u\in\mathcal D^{1,2}(\mathbb R^3)=\{u\in L^6:\nabla u\in L^2\}$,
we define the viscous dissipation by
$$
 \mathcal D(u)=\int_\Omega(\mu|\nabla u|^2+\xi|\operatorname{div}u|^2)\,dx
 =\mu\|\operatorname{curl}u\|_2^2+\nu\|\operatorname{div}u\|_2^2 .
$$
The last equality follows by partial integration for smooth functions and by density in
general. The mechanical energy equality is
\begin{equation}\label{eq:bequality}
 \mathcal E(\rho(t),m(t))+\int_0^t\mathcal D(u(s))\,ds
                 =\mathcal E(\rho_0,m_0).
\end{equation}
Here $\rho_0$ and $m_0$ are the initial density and the initial momentum. We say that
the data $(\rho_0,m_0)$ have finite energy if $\rho_0\ge0$ and
$\mathcal E(\rho_0,m_0)<\infty$.
For system~\eqref{eq:full}, the total energy and entropy densities are
$$
 \mathcal E_{\rm th}=\mathcal E_B+\rho e,\qquad
 \mathcal S=c_v\rho\log\theta-R_{\rm g}\rho\log\rho .
$$
We consider nonnegative densities of positive mass. For thermal data of finite
mass, we require $e>0$ on $\{\rho>0\}$ and
\begin{equation}\label{eq:admiss}
 \int_\Omega\big[\mathcal E_{\rm th}
              +\rho(1+|\log\rho|+|\log e|)\big]\,dx<\infty ,
\end{equation}
where the terms weighted by the density are set to zero on the vacuum set. The
local energy and entropy identities are
\begin{equation}\label{eq:thermid}
\begin{aligned}
 \partial_t\mathcal E_{\rm th}+
 \operatorname{div}\big((\mathcal E_{\rm th}+P)u
           -\mathbb S_{\rm ph}u-\kappa\nabla\theta\big)&=0,\\
 \partial_t\mathcal S+
 \operatorname{div}(\mathcal S u-\kappa\nabla\log\theta)
      &=\Phi_{\rm ph}/\theta+\kappa|\nabla\log\theta|^2 .
\end{aligned}
\end{equation}
The right-hand side of the second identity is the entropy production.
For both systems, by the renormalized continuity equation we mean
$$
 \partial_t B(\rho)+\operatorname{div}(B(\rho)u)
 +\big(\rho B'(\rho)-B(\rho)\big)\operatorname{div}u=0
$$
with initial value $B(\rho_0)$, for every $B\in C^1([0,\infty))$
whose derivative has compact support.

We spell out the convention for the initial terms. A scalar or vector
balance $\partial_t f+\operatorname{div}G=H$ with initial value $f_0$
means, component by component,
$$
 \int_0^T\!\!\int_\Omega
   \big(f\,\partial_t\varphi+G\cdot\nabla\varphi+H\varphi\big)\,dx\,dt
       +\int_\Omega f_0(x)\varphi(0,x)\,dx=0
$$
for every scalar $\varphi\in C_c^\infty([0,T)\times\Omega)$.
Such tests may be nonzero at $t=0$ and are periodic in space on a torus.
For a vector balance, $G$ in this formula denotes the row corresponding
to the chosen component of $f$. In the mass balance $(f,G,H)=(\rho,m,0)$.
In the renormalized equation these entries are
$$
 \big(B(\rho),\,B(\rho)u,\,(B(\rho)-\rho B'(\rho))\operatorname{div}u\big).
$$
The momentum flux is $m\otimes u+p_c(\rho){\rm Id}-\mathbb S_{\rm ph}$
in~\eqref{ns}, with $P$ in place of $p_c(\rho)$ in~\eqref{eq:full}.
For the thermal equation the initial density of thermal energy is
$\rho_0e_0$, where $e_0=c_v\theta_0$ and $\theta_0$ is the initial temperature.
In~\eqref{eq:thermid} the initial terms use $\mathcal E_{\rm th}$ and
$\mathcal S$ evaluated at the initial data, with the same vacuum convention.

\subsection{Local nonuniqueness and approximation}\label{intro:common}
We first localize the separation of solutions inside a prescribed
open set. Fix $\gamma_*>1$ with $\gamma_*\ge\gamma_j$ for every $j$.
For $J=0$ any $\gamma_*>1$ is allowed. In the theorem, $p$ prescribes
the integrability of the initial density and $r$ is an exponent in the
bound on the thermal coefficients. Fixing $\mu,\nu$ determines
$k=\mu/\nu$, $\xi=\nu-\mu$ and $\lambda_{\rm v}=\nu-2\mu$.

\begin{theorem}[A common local construction]\label{gen:theorem}
On each of the domains above, fix $\mu,\nu>0$, $\gamma_*\le p<\infty$,
a nonempty open set $O\subset\Omega$ and an integer $n_0\ge1$.
Consider the pressure law \eqref{gen:law} and either
\begin{itemize}
\item[(i)] the barotropic equations with $J\ge1$ and any $k>0$, or
\item[(ii)] the heat-conducting equations with $0<k\le k_\ell$,
$c_v,\kappa>0$ and, for some $0<r\le1/2$,
\begin{equation}\label{gen:coeff}
 0\le\varepsilon\le c_{k,\gamma_*,p,r}\max\{\chi^r,\sqrt{\chi}\}.
\end{equation}
\end{itemize}
The constant $c_{k,\gamma_*,p,r}>0$ is independent of $J$,
the $a_j$, the domain and $n_0$.

Then there exist finite-energy data of positive finite mass, with
$\rho_0\in L^p$, smooth away from $n_0$ disjoint circles in $O$ in
dimension three or $n_0$ distinct points in $O$ in dimension two.
They admit a family of distributional solutions on a common
interval $(0,T)$ indexed by $[0,1]^{n_0}$. Any two different
parameters give different densities and different momenta at
every sufficiently small positive time. The separation occurs
near each component (circle or point) where the parameters differ, with the
$L^q$ asymptotics~\eqref{gen:rates} for every $1\le q<\infty$, whose
exponents and constants are introduced in Section~\ref{gen:proof}.

Mass is conserved, the continuity equation holds in the renormalized sense, and
the mass, momentum and energy densities have strong $L^1$ initial
traces, that is, they converge in $L^1$ to their initial values as
$t\downarrow0$. In case (i), the mechanical energy equality
\eqref{eq:bequality} holds.
In case (ii), the data satisfy \eqref{eq:admiss}, the
entropy density has a strong $L^1$ trace, both identities
\eqref{eq:thermid} hold with their initial terms, and
\begin{equation}\label{gen:cons}
 \int_\Omega\mathcal E_{\rm th}(t)=\int_\Omega\mathcal E_{\rm th}(0),
 \qquad \theta\ge c>0,\qquad
 \nabla\theta\in L^1_t L^2_x,\quad \nabla\log\theta\in L^2_{t,x}.
\end{equation}

On the tori, $\operatorname*{ess\,inf}\rho_0>0$,
$\rho(t)>0$ almost everywhere and $u\in L^2_t H^1_x$.
In $\mathbb R^3$, the densities are supported in a fixed ball for
$0\le t<T$, and $u\in L^2_t\mathcal D^{1,2}_x$. In the thermal case on $\mathbb R^3$,
there is a positive $\theta_\infty\in C([0,T])$ with $\theta(t)-\theta_\infty(t)\in L^6(\mathbb R^3)$
for every $0<t<T$, and the integrated entropy equality
\eqref{vac:entropy} holds. If, in case (i), we have $J=1$, $\gamma_1>9/8$
and $\ell=3$, then the solutions have global finite-energy weak
continuations in the sense of Section~\ref{intro:global}.
\end{theorem}

When $r=1/2$, condition~\eqref{gen:coeff} reads
\begin{equation}\label{eq:physcoeff}
 R_{\rm g}^2(2\mu+\lambda_{\rm v})
 \le c_{k,\gamma_*,p,1/2}^2\kappa c_v .
\end{equation}
For fixed gas and viscosity coefficients, this holds for sufficiently
large $\kappa$. In the case of an ideal gas ($J=0$, $R_{\rm g}>0$), we can take $\gamma_*=p=2$
independently of the adiabatic exponent.
The case $J=R_{\rm g}=0$ describes the heat-conducting system with zero pressure.

For finite mass in $\mathbb R^3$, the initial temperature is constant
outside a ball, but $\theta_\infty(t)$ may depend on the parameter in
$[0,1]^{n_0}$.
For positive density at infinity, see Proposition~\ref{gen:positive}.

In the following approximation result, we prescribe the mass, momentum and energy
at the initial time (see Remark~\ref{gen:momentum}).
Write $(\rho,m)$ or $(\rho,m,e)$ for the given initial fields, without
a time subscript, and use a subscript $n$ for the approximating data.
The three prescribed integrals are
$$
 M=\int_\Omega\rho\,dx,\qquad P_0=\int_\Omega m\,dx,\qquad
 E_0=\begin{cases}
 \int_\Omega\mathcal E_B\,dx&\text{in case (i)},\\
 \int_\Omega\mathcal E_{\rm th}\,dx&\text{in case (ii)}.
 \end{cases}
$$
Thus $P_0$ is a vector, whereas $P$ in~\eqref{eq:full} is a scalar pressure.
In the convergence statement, $\sqrt\rho u$ means $m/\sqrt\rho$ on
$\{\rho>0\}$ and zero elsewhere, and $\mathcal S_n$ is the entropy
density evaluated at the $n$th datum.

\begin{corollary}[Approximation at fixed initial integrals]\label{gen:dense}
Under the assumptions of Theorem~\ref{gen:theorem}, consider
a datum of finite energy and mass $M\in(0,\infty)$, total
momentum $P_0$ and energy $E_0$. In case (ii), assume
\eqref{eq:admiss}. In case (i) on a torus, assume
\begin{equation}\label{eq:minimum}
 E_0>\frac{|P_0|^2}{2M}+|\Omega|H_c(M/|\Omega|).
\end{equation}
Then there is a sequence of data of Theorem~\ref{gen:theorem} with
exactly the same $M,P_0,E_0$ such that
$$
 \rho_n\to\rho\quad\text{in }L^1\text{ and in each }L^{\gamma_j},
 \qquad
 \sqrt{\rho_n}u_n\to\sqrt\rho u\quad\text{in }L^2 .
$$
If $\rho\in L^p$, the densities also converge in $L^p$.
In case (ii), $\rho_n e_n\to\rho e$ and
$\mathcal S_n\to\mathcal S$ in $L^1$.
\end{corollary}

At fixed $M,P_0$ on a torus the right-hand side of~\eqref{eq:minimum}
is the minimum mechanical energy. By strict convexity of $H_c$ in
case (i) and the Cauchy--Schwarz inequality, this minimum is attained
only for $\rho=M/|\Omega|$ and $u=P_0/M$. The strict inequality
excludes precisely this state.
The lifespan of the solutions may depend on $n$.

\subsection{Global barotropic solutions}\label{intro:global}
We now take $p_c(\rho)=a\rho^\gamma$ with $a>0$ and
$\gamma>9/8$, and we set $p_\gamma=2\gamma/(\gamma+1)$.
This momentum exponent satisfies $1/p_\gamma=1/(2\gamma)+1/2$,
corresponding to $m=\sqrt\rho\,(\sqrt\rho u)$.
By a global finite-energy weak solution on $\mathbb R^3$ we
mean a distributional solution of system~\eqref{ns} with the prescribed
initial data and the renormalized continuity equation, satisfying
$$
 \rho\ge0,\quad \rho\in L^\infty_t(L^1\cap L^\gamma),\quad
 \sqrt\rho u\in L^\infty_tL^2,\quad
 u\in L^2(0,\infty;\mathcal D^{1,2}).
$$
We use the weakly continuous representatives of $\rho$ in
$L^\gamma$ and $m$ in $L^{p_\gamma}$ and require
\begin{equation}\label{en}
 \begin{aligned}
 \mathcal E(\rho(t),m(t))+\int_0^t\mathcal D(u(s))\,ds
 &\le\mathcal E(\rho_0,m_0) &&(t\ge0),\\
 \partial_t\mathcal E+\mathcal D&\le0 &&\text{in }\mathcal D'(0,\infty).
 \end{aligned}
\end{equation}
Here $\mathcal D'(0,\infty)$ is the space of distributions on $(0,\infty)$.
The second inequality means that for every nonnegative
$\eta\in C_c^\infty(0,\infty)$,
$$
 \int_0^\infty\mathcal E(\rho(t),m(t))\,\eta'(t)\,dt
 \ \ge\ \int_0^\infty\mathcal D(u(t))\,\eta(t)\,dt .
$$
For a solution indexed by $\varphi$, $m_\varphi$ denotes the weakly
continuous representative of $\rho_\varphi u_\varphi$. Values of
$\rho_\varphi$ and $m_\varphi$ at individual times, including those
in~\eqref{separation}, always refer to these representatives.
On a three-dimensional torus, we replace the velocity condition by
$u\in L^2_{\rm loc}([0,\infty);H^1)$ and $\nabla u\in L^2_{t,x}$.

\begin{theorem}[Global barotropic nonuniqueness]\label{main}
Let $a>0$, $\gamma>9/8$, $\mu>0$ and $\nu>0$. For each finite
$p\ge\gamma$, there exist compactly supported data $(\rho_0,m_0)$
in $\mathbb R^3$ with $m_0=\rho_0u_0$ such that
$$
 0<\int_{\mathbb R^3}\rho_0\,dx<\infty,\qquad
 \mathcal E(\rho_0,m_0)<\infty,\qquad
 \rho_0\in L^p,\qquad u_0\in L^{2+\epsilon_1}
$$
for some $\epsilon_1>0$, where $u_0=0$ on the vacuum set. For these data there
exists a family $(\rho_\varphi,u_\varphi)_{\varphi\in\mathbb C}$
of global finite-energy weak solutions, each of which conserves mass.
Moreover, there exist $b>1/2$, $\delta=2b-1$ with $\gamma\delta<1$, and
$\lambda,c_\rho,c_m>0$ such that for each fixed pair of parameters
$\varphi,\widetilde\varphi\in\mathbb C$, as $t\downarrow0$,
\begin{equation}\label{separation}
\begin{aligned}
 \|\rho_\varphi(t)-\rho_{\widetilde\varphi}(t)\|_\gamma
 &=(c_\rho|\varphi-\widetilde\varphi|+o(1))t^{\lambda+2b/\gamma-\delta},\\
 \|m_\varphi(t)-m_{\widetilde\varphi}(t)\|_{p_\gamma}
 &=(c_m|\varphi-\widetilde\varphi|+o(1))t^{\lambda+b/\gamma}.
\end{aligned}
\end{equation}
\end{theorem}

The initial data depend on $p$ and are singular on a circle. The following
result shows that finitely many such circles can be placed in any prescribed
open set.

\begin{corollary}[Approximation at fixed mass, momentum and energy]\label{dense}
Let $\Omega=\mathbb R^3$ or $\mathbb T^3$. Under the hypotheses
of Theorem~\ref{main}, fix $\gamma\le p<\infty$, an integer
$N\ge1$ and a nonempty open set $O\subset\Omega$. For any finite-energy datum of positive finite
mass, with \eqref{eq:minimum} on $\mathbb T^3$, there is a sequence
of data preserving all three initial integrals and converging as
in case (i) of Corollary~\ref{gen:dense}.

Each approximating datum has the support and integrability properties stated
in Theorem~\ref{main} and is smooth outside $N$ disjoint circles in $O$.
It admits a family of mass-conserving global finite-energy weak
solutions indexed by $\varphi\in\mathbb C^N$. The estimates
\eqref{separation} hold with $|\varphi-\widetilde\varphi|$ replaced by
$(\sum_{i=1}^N|\varphi_i-\widetilde\varphi_i|^q)^{1/q}$ for $q=\gamma$
and $q={p_\gamma}$, respectively. On the torus, one may in addition take
$\operatorname*{ess\,inf}\rho_n>0$ for each $n$.
\end{corollary}

\subsection{A point or a straight periodic line}\label{intro:straight}
On $\mathbb T_2^\ell$, let $x'=(x_1,x_2)$. The set $x'=0$ is a
point for $\ell=2$ and a straight closed line for $\ell=3$.
In the following thermal statement $a=0$ means the empty sum $J=0$.
Then $\gamma$ is only the chosen upper bound $\gamma_*$ in the
hypotheses and does not specify an adiabatic exponent.

\begin{theorem}[Periodic nonuniqueness]\label{thm:main}
Let $\ell=2,3$, $\mu,\nu>0$ and $1<\gamma\le p<\infty$.
Consider case (i) of Theorem~\ref{gen:theorem} with
$p_c(\rho)=a\rho^\gamma$, $a>0$, or case (ii) with
$p_c(\rho)=a\rho^\gamma$, $a\ge0$, and $\gamma_*=\gamma$ in
\eqref{gen:coeff}. Then there are common data on $\mathbb T_2^\ell$,
smooth away from $x'=0$, with positive mass, finite energy,
$\rho_0\in L^p$ and $\operatorname*{ess\,inf}\rho_0>0$.
They admit a family of distributional solutions indexed by $[0,1]$
on a common interval $(0,T)$. Each distinct pair has different
densities and different momenta at every sufficiently small
positive time. The positivity, regularity, initial traces and
balances of Theorem~\ref{gen:theorem} on a torus hold.
\end{theorem}

\begin{corollary}[Periodic approximation]\label{thm:dense}
Under the assumptions of Theorem~\ref{thm:main}, the approximation
in Corollary~\ref{gen:dense} holds with data of
Theorem~\ref{thm:main} singular only along $x'=0$.
\end{corollary}

In case (i) with $\ell=3$ and $\gamma>9/8$, the periodic solutions
admit global continuations (Remark~\ref{rem:continuation}).
All assertions for the heat-conducting system are local in time.

\subsection*{Variables used at different scales}
In the physical equations $m=\rho u$ is a vector. In the planar
profile equations of Sections~\ref{sec:profiles} and~\ref{sec:heat},
$m$ is a scalar radial coordinate. If $s$ is distance from the
center in the rescaled plane and $R$ is the density profile, then
$m(s)=\int_0^s rR(r)\,dr$. In these equations $J$ denotes the
planar curl of the velocity profile, whereas $J$ in~\eqref{gen:law}
counts the pressure powers.

In the profile equations $D=m\partial_m$ and $D_s=s\partial_s$,
with $D=B D_s$ and $B=b-A$ for the radial velocity coefficient $A$.
Here the velocity profile has the form $V(y)=A(s)y+C(s)y^\perp$,
$s=|y|$, and the constant $b$ determines the scale $t^b$.
In the time-dependent equations, $D_v$ denotes differentiation
along the flow in the scaled variables, as in Section~\ref{sec:heat}.
For $\tau=\log t$, $y=t^{-b}x$ and rescaled velocity $v$ in the plane,
$D_v=\partial_\tau+(v-by)\cdot\nabla_y$.
In the correction estimates we write $D=D_v$. The matrix $D(u)$
in the stress tensor is the symmetric gradient defined in
Section~\ref{intro:laws}.

For the global construction, Section~\ref{sec:global} uses units
in which $a=\nu=1$ and restores the coefficients at the end of
the proof of Theorem~\ref{main}. For the local constructions,
Sections~\ref{sec:periodic} and~\ref{sec:localization} divide the
physical density by $\nu$ and leave the velocity and temperature
unchanged. The normalized cold pressure coefficients are
$A_j=a_j\nu^{\gamma_j-1}$. These two normalizations are used separately.

\subsection{Related work}

\noindent\emph{Viscous compressible flow.}
In a one-dimensional cavity problem, Hoff and Serre \cite{HS}
showed that solutions with positive initial density can converge
to a weak solution exhibiting an unphysical transfer of momentum
between two regions of gas separated by vacuum. Liu, Xin and Yang \cite{LXY} studied gas--vacuum
interfaces in one-dimensional isentropic flow, both for the Euler
equations and for the Navier--Stokes equations with density-dependent
viscosity. For viscous flows with this type of density dependence,
Constantin, Drivas, Nguyen and Pasqualotto \cite{CDNP} used an
active potential to study regularity away from vacuum. Our construction of compatible
data at the outer vacuum boundary uses constant viscosities
(Lemma~\ref{edge}). On $\mathbb T^d$, $d\ge2$, Li, Qu, Zeng and
Zhang \cite{LQZZ} proved nonuniqueness by convex integration for
fractional shear dissipation $(-\Delta)^\alpha$, $0<\alpha<1$.
Theorem~\ref{main} treats the classical second-order operator.

For isentropic flow in three dimensions, Lions \cite{Lions93,Lions98}
proved global existence of finite-energy weak solutions for
$\gamma\ge9/5$. On smooth bounded domains with the no-slip boundary
condition, Feireisl, Novotn\'y and Petzeltov\'a \cite{FNP} extended
the range to $\gamma>3/2$. Liu and Zhang \cite[Theorems~1.1 and~1.2]{LZ} gave a conditional
compactness criterion for $\gamma>1$ that assumes, in particular,
a local $L^2_t H^{-1+\sigma}_x$ bound on the momentum, where
$\sigma>0$ may depend on the localization. For $\gamma>9/8$ and nonnegative bulk
viscosity, they proved global existence in $\mathbb R^3$ for
data of finite mass and energy. They obtain the momentum bound
using a projected determinant and a covering of momentum levels.
We give the compactness argument for the present setting in
Lemmas~\ref{loc:compact} and~\ref{whole:compact}.
In Section~\ref{sec:wholecompact} we estimate a mixed moment of
density and kinetic energy for every $k>0$, uniformly on expanding
periodic cells.

For the incompressible Cauchy problem on $\mathbb R^3$, Seregin and
\v Sver\'ak \cite{SS} considered weak convergence of the initial data
in $L^3$, and Barker, Seregin and \v Sver\'ak \cite{BSS} considered
weak-star convergence in the weak Lebesgue space $L^{3,\infty}$.
In their respective classes of global weak solutions, both works
establish convergence along a subsequence to a weak solution with
the limiting initial data.

\smallskip
\noindent\emph{Weak--strong uniqueness.}
Brenier, De Lellis and Sz\'ekelyhidi \cite[Theorem~2 and errata]{BDS} proved
weak--strong uniqueness for admissible measure-valued solutions
of the incompressible Euler equations in $\mathbb R^n$ when the
comparison velocity belongs to $C_tL^2$ and its symmetric gradient
to $L^1_tL^\infty_x$.
For compressible viscous flows, see Germain \cite{Ger},
Feireisl, Jin and Novotn\'y \cite{FJN} and the results of Feireisl
and Novotn\'y on vacuum \cite{FN} and on heat conduction in
bounded Lipschitz domains under the constitutive hypotheses of
\cite[Theorem~2.1]{FNHeat}. In the present paper,
the gradient of the comparison velocity may grow
like $t^{-1}$ as $t\downarrow0$. In the periodic thermal
construction, the entropy production is integrable even though
$\nabla u\notin L^1_tL^\infty_x$ and $\nabla\theta\notin L^2_{t,x}$
(see Remark~\ref{rem:thermal-gradient}).

\smallskip
\noindent\emph{Admissibility and approximation.}
For isentropic Euler flows in dimensions $d\ge2$, De Lellis and Sz\'ekelyhidi
\cite[Theorem~2, Remark~1 and Section~6.2]{DS} constructed infinitely many
solutions satisfying the local energy equality for suitable
bounded data with positive lower density bound. Chiodaroli,
De Lellis and Kreml \cite{CDK} treated two-dimensional Riemann
data. Sz\'ekelyhidi and Wiedemann \cite{SW} proved nonuniqueness
of admissible incompressible Euler solutions for an $L^2$-dense
set of divergence-free initial velocities. Chen, Vasseur and Yu
\cite{CVY} obtained a density result for isentropic Euler flows
on $\mathbb T^d$ for $d=2,3$ and $1<\gamma\le1+2/d$. Our approximations
preserve the initial mass, momentum and energy.

For the incompressible Navier--Stokes equations, Buckmaster and
Vicol \cite{BV} constructed nonunique weak solutions in $C_tL^2$
on $\mathbb T^3$. Cheskidov and Luo obtained nonuniqueness in
$L^p_tL^\infty_x$ on $\mathbb T^d$ for $d\ge2$ \cite{CL1} and in
$C_tL^p_x$ on $\mathbb T^2$ \cite{CL2}, in both cases for $1\le p<2$.
Related results concern singular times \cite{BCV}, higher dimensions
\cite{Luo} and initial data in $\mathrm{BMO}^{-1}$ \cite{CP}, the space of sums
of first derivatives of functions of bounded mean oscillation.
For $\mathrm{BMO}^{-1}$ data on $\mathbb R^n$, Kukavica and
Vicol \cite[Theorem~2.2]{KV} give a local uniqueness criterion
in their class of weak solutions, assuming that the pressure satisfies
$p(x,t)=o(|x|)$ as $|x|\to\infty$ for almost every $t$. Other settings
include fractional dissipation \cite{CDD,DR,LQZZ2,LT}, power-law
fluids \cite{BMS}, magnetic systems \cite{Dai,LZZ}, stochastic
equations \cite{HZZ1,HZZ2}, a dyadic model \cite{Pal} and the
dissipative Aw--Rascle system \cite{CFZ}.

\smallskip
\noindent\emph{Self-similar profiles and angular instability.}
Jia and \v Sver\'ak constructed forward self-similar incompressible
flows for divergence-free data in $\mathbb R^3$ that are homogeneous
of degree $-1$ and locally H\"older continuous away from zero,
without a smallness assumption \cite[Theorem~1.1]{JS14}. They
related Leray--Hopf nonuniqueness to spectral instability
\cite{JS}. Guillod and \v Sver\'ak \cite{GuS} found numerical
evidence of symmetry breaking. Albritton, Bru\'e and Colombo
\cite{ABC} used an unstable vortex ring to produce distinct Leray
solutions with the same data and force. Albritton and Colombo
\cite{AC} treated the forced two-dimensional equations with
hypodissipation. For compressible flows, Germain and Iwabuchi
\cite{GI} constructed radial self-similar viscous solutions with
possible cavitation. Chen, Cialdea, Shkoller and Vicol \cite{CCSV}
proved vorticity blowup in a two-dimensional Euler implosion
with swirl.

For angular modes in two-dimensional Euler flows, see Bedrossian,
Coti Zelati and Vicol \cite{BCZV} on inviscid damping and the
account of Vishik's instability construction in \cite{ABCDGJK}.
In the spirit of Grenier \cite{Gre}, we use a growing mode and
solve successive linearized equations to construct higher-order
corrections. The geometry of circular filaments also occurs in
the work of Feng and \v Sver\'ak \cite{FS}. For axisymmetric
flows without swirl, Gallay and \v Sver\'ak treated integrable
vorticity and measures with sufficiently small atomic part
\cite[Theorems~1.1 and~1.3]{GS15}, uniqueness of mild vorticity
solutions for a single circular filament \cite[Theorem~1.1, (1.6)]{GS}
and the small-viscosity limit for a circular vortex ring \cite{GS24}.

\subsection{Method of proof}
We start from a planar self-similar solution, whose shape in the variable
$t^{-b}x$ is called its profile.
The trivial extension of a planar profile to $\mathbb R^3$ has
infinite mass. We therefore place the profile in the normal planes to a
circle. At transverse distances of order $t^b$, with $b$ slightly
larger than $1/2$ and $\delta=2b-1$, the barotropic profile
solves, to leading order, the system without the pressure term, which we call
the pressureless system. The cold pressure
and the curvature enter at orders $t^{1-\gamma\delta}$ and $t^b$,
respectively. The curvature produces a singular first harmonic, that is, a
singular term of frequency one in the polar angle $\vartheta$, which we
remove by a translation of the center (Lemma~\ref{odd:shift}).

For each $k>0$, we study perturbations of the profile proportional to
$t^\sigma e^{in\vartheta}$, where $n\in\mathbb Z$ and $\sigma\in\mathbb C$.
We call these perturbations modes of angular frequency $n$. A mode is called growing if $\operatorname{Re}\sigma>0$. We follow the modes through a transition
layer in the mass coordinate, the variable $m$ of Section~\ref{sec:profiles}, at
$b=1/2$. The exponents $\sigma$ are zeros of a determinant. With unit angular
velocity at the center, its limit contains the factor
$$
 w^3+\tfrac{11}{4}w-\tfrac52 in,\qquad w=1+\sigma+in .
$$
Among the positive even integers, exactly $n=4$ and $n=6$ give a root with
$0<\operatorname{Re}\sigma<1$. Both roots are simple and persist for
$b>1/2$ close to $1/2$ (Proposition~\ref{ev:mode}).

For Theorem~\ref{main}, we use the fourth mode ($n=4$), which decays rapidly at
infinity, to construct comparison fields, that is, approximate solutions that
have a common initial trace and satisfy the
equations up to errors smaller than every power of $t$. We then consider weak
solutions that start from these fields at time $\tau>0$ and control the
acceleration of the comparison flow, which is of order $t^{b-2}$, by means of two
renormalizations of the density and a weighted
Poincar\'e inequality on transverse sections. Here $\tau$ is an initial
time, distinct from the logarithmic time used for the profiles. The
relative energy is a nonnegative functional measuring the discrepancy
from the comparison fields. For each positive integer $N$ it is bounded by
$C_N t^N$ for small $t\ge\tau$, uniformly in $\tau$. This bound
passes to the limit as $\tau\downarrow0$ and gives decay to every
order as $t\downarrow0$.

The compactness needed in this limit is based on estimate~\eqref{new:mixed}
for a mixed moment of density and kinetic energy.
We average the space-time tensor of the balance laws, that is, the $4\times4$
matrix with the entries $\rho$, $m$ and $m\otimes u+p_c(\rho)\,{\rm Id}$, along a
parabola chosen to control the viscous stress. We transport an auxiliary
unit mass along the same path. After a divergence correction,
Serre's periodic inequality \cite{Serre18} bounds the determinant
from above. Its principal minors and the continuity equation
give a lower bound in terms of density and kinetic energy.
The mixed moment controls the singular integrals that arise in the identity
for the effective viscous flux $p_c(\rho)-\nu\operatorname{div}u$ and gives strong
convergence of the localized momenta
in $L^2(I;H^{-1})$ on each interior time interval $I$.

For the thermal problem, the sixth mode ($n=6$) satisfies
$\operatorname{Re}\sigma>1/2$, so
$\operatorname{Re}\sigma-(2-2b)+1/2>0$ in the linear heat estimate.
We first solve the heat equation with the viscous heating of the pressureless
profile and then
continue the profile and its sixth mode to the coupled system.
Transporting the cold pressure as a separate variable allows us
to correct the periodic approximation. Near a circle, we translate
all three fields together and match the expansions at distance
$t^{b/2}$. In the presence of exterior vacuum, an annulus of
positive density controls the mean temperature on expanding
cubes. A damping term fixes the velocity at infinity, and the corresponding
loss of energy tends to zero.

The paper is organized as follows. Sections~\ref{sec:base}
and~\ref{sec:instability} treat the rotating profile, its
instability and the barotropic comparison fields.
Section~\ref{sec:global} proves Theorem~\ref{main} and
Corollary~\ref{dense}. Section~\ref{sec:periodic} treats heat
conduction and straight periodic singularities.
Section~\ref{sec:localization} proves Theorem~\ref{gen:theorem}
and Corollary~\ref{gen:dense} and treats densities that tend to a positive
constant at infinity.

\section{The rotating profile and the linearized equations}\label{sec:base}

\subsection{The pressureless profile}\label{sec:profiles}

When $\varepsilon=R_{\rm g}/c_v=0$, the thermal pressure vanishes
and the two systems have the same leading density and velocity profiles. In the global barotropic construction we normalize
$a=\nu=1$ until the end of the proof of Theorem~\ref{main}.

Fix $1/2<b\le11/20$, $k>0$ and $\delta=2b-1$. We seek a planar
solution, with density $r$ and velocity $v$, of the pressureless system
$$
 r_t+\operatorname{div}(rv)=0,\qquad
 r(v_t+v\cdot\nabla v)=k\Delta v+(1-k)\nabla\operatorname{div}v .
$$
Here the subscript $t$ denotes the time derivative.
For $y=t^{-b}x$ and $s=|y|$, we set
\begin{equation}\label{similarity-ansatz}
 r(t,x)=t^{-\delta}R(s),\qquad
 v(t,x)=t^{b-1}V(y),\qquad V(y)=A(s)y+C(s)y^\perp .
\end{equation}
Write $B=b-A$, $H=\operatorname{div}V=2A+sA_s$ and
$J=\operatorname{curl}V=2C+sC_s$, where the subscript $s$ denotes $d/ds$.
Here $R$ and $V$ are the density and velocity profiles. The radial and
tangential components of $V$ are $sA(s)$ and $sC(s)$, respectively, so
$C(s)$ is the angular velocity and $-sB(s)$ is the radial component of
$V-by$. We identify a radial function of $y$ with its function of $s$. In polar
coordinates,
$(V-by)\cdot\nabla=-Bs\partial_s+C\partial_\vartheta$, so
$$
 (b-1)V+((V-by)\cdot\nabla)V
 =(-BH+\delta A-A^2-C^2)y+(-BJ+\delta C)y^\perp .
$$
Using $\Delta V=\nabla H+\nabla^\perp J$ and
$-\delta+b-2=-b-1$ in the two equations, we obtain
$$
 BsR_s=(H-\delta)R,\qquad
 sH_s=s^2R(-BH+\delta A-A^2-C^2),\qquad
 ksJ_s=s^2R(-BJ+\delta C).
$$
On the set where $R,B>0$, we use the mass coordinate $m=Bs^2R$. Since
$sB_s=2A-H$, we have
$$
 \frac{d\log m}{d\log s}=\frac{2A-H}{B}+2+\frac{H-\delta}{B}
 =\frac1B .
$$
In particular, $dm/ds=sR(s)$. For the profiles constructed below,
$m\to0$ as $s\downarrow0$, so $2\pi m(s)$ is the mass of the disk
of radius $s$ for the density $R$ in the similarity variables.
We use the same letters for the profiles as functions of $s$ or of $m$.
With primes denoting $d/dm$ and dots denoting $m\,d/dm$, we obtain
\begin{equation}\label{ode}
\begin{aligned}
 \dot A&=B(H-2A), &\qquad \dot C&=B(J-2C),\\
 H'&=-BH+\delta A-A^2-C^2, & kJ'&=-BJ+\delta C.
\end{aligned}
\end{equation}
Set $E=H+mA$ and $G=kJ+mC$. Differentiating and using $\delta+1=2b$, we obtain
\begin{equation}\label{profile-invariants}
  E'=A^2-C^2,\qquad G'=2AC .
\end{equation}

\begin{proposition}\label{prop:profile-map}
For $0\le\alpha<b$, $c\in\mathbb R$, there is a unique solution of
\eqref{ode} on $0<m<\infty$ satisfying
\begin{equation}\label{core-data}
 (A,C,H,J)\longrightarrow(\alpha,c,2\alpha,2c)
      \qquad (m\downarrow0).
\end{equation}
Here $\alpha$ and $c$ are the central values of the radial coefficient
$A$ and the angular velocity $C$, respectively. The solution satisfies
$B>0$. If $c>0$, then also $C,J>0$.
The map
$$
 \mathcal F(\alpha,c)=(E_\infty,G_\infty)
     :=\lim_{m\to\infty}(E,G)
$$
is real analytic on a neighborhood of every compact rectangle
$\mathcal K\subset [0,b)\times\mathbb R$. If $c>0$, then $G_\infty>0$. The functions
$E,G,mH,mJ$ extend smoothly to $1/m=0$. For fixed $b,k$, their Taylor
coefficients at $1/m=0$ are determined by $\mathcal F$.
\end{proposition}

\begin{proof}
Set $d=b-\alpha$, $W=(A-\alpha,C-c)$ and $Q=(H-2\alpha,J-2c)$.
Since $B=d-W_1$, we have $\dot W+2dW=dQ-W_1(Q-2W)$.
Integrating system~\eqref{ode} with data~\eqref{core-data}, we obtain
\begin{align*}
 Q(m)&=\int_0^m
 \left(-BH+\delta A-A^2-C^2,\frac{-BJ+\delta C}{k}\right)(u)\,du,\\
 W(m)&=\int_0^m\left(\frac{u}{m}\right)^{2d}
 \big[d\, Q-W_1(Q-2W)\big](u)\,\frac{du}{u}.
\end{align*}
In a complex neighborhood of $\mathcal K$ with
$\operatorname{Re}d>0$, we use the norm
$\sup_{0<m\le m_0}m^{-1}(|W(m)|+|Q(m)|)$.
In the iteration, $Q$ is computed first, and its new value is used only in the
linear term of the second integral. On a ball of radius $\Lambda$ with
$\Lambda m_0\le1$, the first integrand is uniformly bounded.
Hence the new pair satisfies
$$
 |Q(m)|\le C_1 m,\qquad |W(m)|\le |d| C_1m+3\Lambda^2m^2 ,
$$
with $C_1$ independent of $\Lambda$. We choose $\Lambda$ large and then
$m_0$ small so that the ball is invariant. For inputs at distance $N$,
the new values of $Q$ differ by $O_\Lambda(Nm^2)$, as do the old
quadratic terms. Integration against $(u/m)^{2d}\,du/u$ preserves
this order, so the Lipschitz constant is $O_\Lambda(m_0)$.
Thus the holomorphic iterates converge locally uniformly.

Conversely, any solution with the given limits satisfies $Q=O(m)$.
In $\dot W+2BW=BQ$, the propagator from $u$ to $m$, that is, the operator that
maps the value at $u$ of a solution of the homogeneous equation to its value at $m$,
is bounded by
$(u/m)^{\operatorname{Re}d}$ for $0<u\le m$ sufficiently small,
since $2\operatorname{Re}B\ge\operatorname{Re}d$. Integration from zero
gives $W=O(m)$, and uniqueness follows from the same contraction argument on
a larger ball. By system~\eqref{ode}, these bounds persist under
logarithmic differentiation. For fixed $d>0$, the local construction
includes $b=1/2$ and depends continuously on $b,k$, as does its
continuation on any finite interval where the solution stays bounded
with $B>0$.

As long as $B>0$, the equations give
$$
 H'+BH+C^2=B\left(1-B-\frac{b(1-b)}B\right)
 \le Bg_*,\qquad g_*=1-2\sqrt{b(1-b)}<\delta .
$$
Hence $H\le\max(2\alpha,g_*)$, and by system~\eqref{ode},
$A\le\max(\alpha,g_*/2)$. In particular,
$B\ge B_{\min}:=b-\max(\max_{\mathcal K}\alpha,g_*/2)>0$.
The system
\begin{equation}\label{angular-system}
 mC'=B(J-2C),\qquad kJ'=-BJ+\delta C
\end{equation}
is cooperative, that is, its off-diagonal coefficients are nonnegative. For $c>0$,
both components stay positive. Indeed, at a
first zero of either component its derivative would be positive
unless both components vanished, which is excluded by uniqueness. The case
$c<0$ follows by reflection, and uniqueness gives $C=J=0$ for $c=0$.
For $L>\max_{\mathcal K}|c|$, the pair $(L,2L)e^{\delta m/(2k)}$
is a supersolution for $(|C|,|J|)$. On each finite interval
$0<m\le M$, the region $A\ge-K$, $H\ge-2K$ is invariant for
large $K$. Indeed, $m(A+K)'\ge-2B(A+K)$ there, and by
concavity in $a$ we have, on the set $H=-2K$,
$$
 H'\ge \min_{-K\le a\le b-B_{\min}}
 \big(2K(b-a)+\delta a-a^2\big)-C^2
 \ge \min\{K^2+K,2KB_{\min}-1\}-L^2e^{\delta M/k}>0 .
$$
This proves continuation on every finite interval, with bounds
uniform on $\mathcal K$.

Fix $g_*/2<a_0<\delta/2$. For large $m$, we have
$H\le g_*+2e^{-B_{\min}m}\le a_0+g_*/2$, so
$\dot A\le-B_{\min}(a_0-g_*/2)$ whenever $A\ge a_0$.
Thus $B\ge B_0:=b-a_0>1/2$ for all sufficiently large $m$. Choose
$1/2<\beta<B_0$. Since $B_0>\delta$, the pair
$(1,1)Lm^{-\beta}$ is a supersolution of system~\eqref{angular-system}
for large $m$ by $\beta<B$ and $k\beta/m\le B-\delta$.
For sufficiently large $L$, we obtain $C,J=O(m^{-\beta})$. Since
$|\delta-A|\le B$ in this range, we have
$$
 m(|A|)'\le B(|H|-2|A|),\qquad
 (|H|)'\le -B|H|+B|A|+C^2 .
$$
Choose $\eta>0$ with $B_0(1-\eta)>\beta$. For large $m$ and $L\ge1$,
$$
 \beta(1+\eta)Lm^{-\beta-1}+C^2\le\eta BLm^{-\beta}
$$
since $C^2=O(m^{-2\beta})$. Comparison with
$(1,1+\eta)Lm^{-\beta}$ for large $L$ gives $A,H=O(m^{-\beta})$.
By identities~\eqref{profile-invariants} and $2\beta>1$, $E'$ and $G'$ are integrable on
the tail, so $E$ and $G$ are bounded. Since $mA=E-H$ and $mC=G-kJ$, it follows that
$A,C=O(m^{-1})$. The variation of constants
formula applied to the damped equations for $H,J$ then gives $H,J=O(m^{-1})$.
If $c>0$, then $0<mC<G$. Hence $G'/G\ge-2|A|/m$, and integration on the tail
gives $G_\infty>0$.

Set
$$
 w=(E,G),\quad z=(h,j)=(mH,mJ),\quad
 X=mA=E-h/m,\quad Y=mC=G-kj/m .
$$
Substitution in system~\eqref{ode} with $D_0=\operatorname{diag}(b,b/k)$
and $N=(\delta/b)D_0$ gives
\begin{equation}\label{profile-tail}
 w'=m^{-2}\mathcal U,\qquad z'=-D_0z+Nw+m^{-1}\mathcal V,
\end{equation}
where the polynomials in $(w,z,m^{-1})$ are
\begin{align*}
 \mathcal U&=(X^2-Y^2,\ 2XY),\\
 \mathcal V&=\big((1-\delta+X)h-X^2-Y^2,\ (1-\delta+X/k)j\big).
\end{align*}
Choose $K\ge1$ strictly larger than the uniform bounds for $w,z$
on $m\ge1$, with respect to the maximum norm. For complex initial values at
$M$ with $|w(M)|,|z(M)|<K$, consider the bounds $|w|\le2K$, $|z|\le4K$. As long
as they hold, integration and the variation of constants formula give
$$
 |w|\le K+O_K(M^{-1}),\qquad |z|\le K+2K\delta/b+O_K(M^{-1}).
$$
Since $\delta/b<1$, these bounds persist for every sufficiently large
fixed $M$. We may take $M$ large enough that $|X/m|<b/2$ throughout.
Analytic dependence on the compact interval $[m_0,M]$, together
with the construction at zero, puts all solutions in a complex
neighborhood of $\mathcal K$ within the strict initial bounds at $M$.
Uniform convergence of $w$ with error $O(m^{-1})$ gives a holomorphic
limit $w_0=\mathcal F$ there.

In this expansion $\sigma=m^{-1}$ denotes the reciprocal mass.
By system~\eqref{profile-tail}, we have $w=w_0+O(\sigma)$ and
$z=z_0+O(\sigma)$ with $z_0=D_0^{-1}Nw_0$.
Writing $w_n,z_n$ for the coefficients of $\sigma^n$ in the
expansions of $w,z$ in ascending powers of $\sigma$, we obtain
\begin{align*}
 w_{n+1}&=-\frac{[\sigma^n]\mathcal U}{n+1},\\
 z_{n+1}&=D_0^{-1}\big(Nw_{n+1}+n z_n+[\sigma^n]\mathcal V\big)
 \qquad(n\ge0).
\end{align*}
Here $[\sigma^n]$ denotes the coefficient of $\sigma^n$ after substitution of
the terms up to order $n$. If the remainders after order $n$ are
$O(\sigma^{n+1})$, integration from infinity in the first
equation gives the next term with error $O(\sigma^{n+2})$.
Subtracting the expansion of the second equation up to order $n+1$, we obtain
a damped linear equation with right-hand side $O(m^{-n-2})$, and convolution
with an exponential kernel preserves this order. By induction, the expansions
hold to arbitrary order. In the variable $\sigma$, the right-hand sides are
Laurent polynomials in $\sigma$ with polynomial dependence on $w,z$.
Repeated differentiation and substitution express each derivative in
the same form. By the recursion, its expansion agrees with the formal
derivative, and any finite loss of powers is compensated by taking
sufficiently many terms. This proves the smooth extension to $1/m=0$. By
Cauchy's formula, the estimates remain valid for derivatives with respect to
the parameters on smaller neighborhoods.
\end{proof}

\begin{proposition}\label{prop:profile-reconstruction}
For a solution of Proposition~\ref{prop:profile-map}, suppose that
$0<d=b-\alpha<1/32$, $\gamma>1$, $(\gamma-1)(1/d-2)>2$ and $\zeta\in\mathbb R$.
Set
\begin{equation}\label{profile:reconstruct}
 I(m)=\int_m^\infty A(u)\,\frac{du}{u},\qquad
 s=e^{-\zeta}m^b e^{I(m)},\qquad R=\frac m{Bs^2}.
\end{equation}
These formulas give a pressureless solution \eqref{similarity-ansatz}
with $R,V,R^{\gamma-1}$ of class $C^2$ on the plane, smooth away from the
origin, with $R(0)=0$ and $R(s)>0$ for $s>0$.
The parameter $\zeta$ fixes the radial scale by
$\lim_{m\to\infty}s/m^b=e^{-\zeta}$. The functions
$s/m^b$ and $m^\delta R$ are smooth in $1/m$ at infinity with
positive limits. The solution extends smoothly to $t=0$ away from the origin, with traces
\begin{equation}\label{profile-traces}
 r_0(x)=b^{-1}e^{\zeta/b}|x|^{-\delta/b},\qquad
 v_0(x)=e^{-\zeta/b}|x|^{-1/b}(E_\infty x+G_\infty x^\perp).
\end{equation}
All its time derivatives at $t=0$ are determined by $\zeta$ and $\mathcal F$.
\end{proposition}

\begin{proof}
Differentiating formulas~\eqref{profile:reconstruct}, we obtain
$\dot s=Bs$ and $\dot R/R=1-\dot B/B-2B=H-\delta$.
Since $I(m)=-\alpha\log m+O(1)$ at zero and $I(m)=O(m^{-1})$ at
infinity, the function $s$ increases from zero to infinity. The inverse change
of variables in system~\eqref{ode} recovers the pressureless equations.
As $s\downarrow0$, we have
$$
 R\asymp s^{1/d-2},\qquad A-\alpha,\ C-c=O(s^{1/d}).
$$
The upper bounds persist under $s\partial_s=B^{-1}m\partial_m$.
Both powers $1/d-2$ and $(\gamma-1)(1/d-2)$ exceed two. Thus the
Cartesian fields extend as stated and solve the equations at zero.

At infinity, we have $I(m)=\int_0^{1/m} X(1/u)\,du$, where $X=mA$ and $Y=mC$
are as in the proof of Proposition~\ref{prop:profile-map}. Thus $s/m^b$
and $m^\delta R=e^{2\zeta-2I}/B$ are smooth in $\sigma=1/m$,
with limits $e^{-\zeta}$ and $e^{2\zeta}/b$. Using
$(tm)^b=|x|e^{\zeta-I}$ and $2b-\delta=1$, we obtain
\begin{align*}
 t|x|^{-1/b}&=\sigma e^{(\zeta-I)/b},\\
 r(t,x)&=|x|^{-\delta/b}e^{(\zeta-I)/b}/B,\\
 v(t,x)&=|x|^{-1/b}e^{(I-\zeta)/b}(Xx+Yx^\perp).
\end{align*}
The first right-hand side has a positive derivative at $\sigma=0$.
By the inverse function theorem, we obtain the traces~\eqref{profile-traces}
and the assertion on time derivatives. Differentiating
$\log s+\zeta=b\log m+I(m)$ and $\log R=\log m-\log B-2\log s$
at fixed $s$ gives
\begin{equation}\label{profile:theta}
 \partial_\zeta\log m=1/B,\qquad
  \partial_\zeta\log R=2+(H-\delta)/B .
\end{equation}

The expansions at infinity and the bounds near zero imply
\begin{equation}\label{profile-decay}
 |\nabla^i R(y)|\le C (1+s)^{-\delta/b-i},\qquad
 |\nabla^i V(y)|\le C (1+s)^{1-1/b-i}
 \qquad (i=0,1,2).
\end{equation}
The leading homogeneous velocity has degree $1-1/b$ and is annihilated
by $(b-1)-b y\cdot\nabla$. The next term is $O(s^{1-2/b})$ with
the same order after any number of logarithmic radial derivatives.
In particular,
\begin{equation}\label{profile-acceleration}
 \big|(b-1)V+((V-by)\cdot\nabla)V\big|
 \le C(1+s)^{1-2/b}.
\end{equation}
\end{proof}

\subsection{Regular solutions and shooting at infinity}\label{sec:modes}

Fix $k,c>0$, $0<d=b-\alpha<1/32$ and $\zeta=0$.
Throughout the linearization we use the mass coordinate $m=Bs^2R$
of the unperturbed profile and write
$$
 D=m\partial_m=B s\partial_s,\qquad
 f=H',\qquad g=kJ',\qquad L=sR_s/R=(H-\delta)/B .
$$
Here $f,g$ are the coefficients of $y,y^\perp$ in the profile
acceleration and $L$ is the logarithmic slope of $R$.
Write $\tau=\log t$ and let $\sigma\in\mathbb C$ denote a time exponent.
The gap $d=b-\alpha$ retains its meaning from Section~\ref{sec:profiles}.
We first consider the radial mode $n=0$, with linear perturbations of
the scaled velocity and the logarithm of the scaled density of the form
$e^{\sigma\tau}(U,z)$, where
$$
 U=a(s)y+q(s)y^\perp,\qquad h=2a+sa_s,\qquad j=2q+sq_s .
$$
Here $a$ and $q$ are the variations of the radial and angular
velocity coefficients $A$ and $C$. Thus $h=\operatorname{div}U$ and
$j=\operatorname{curl}U$. The function $z$ is the
variation of $\log R$ on $s>0$, so the density and momentum variations
after removing the time factor are $Rz$ and $R(U+zV)$, respectively. We denote the source in the logarithmic continuity equation by $F_0$
and the two projected momentum sources by $F_1,F_2$. The linearized
equations with these sources for the higher orders are
\begin{equation}\label{ev:system}
\begin{aligned}
 Da&=B(h-2a), & Dq&=B(j-2q),\\
 Dz&=\sigma z+h+La+F_0,\\
 Dh&=m\big[-Bh+(\sigma+\delta+H-2A)a-2Cq+fz\big]+F_1,\\
 kDj&=m\big[-Bj+Ja+(\sigma+\delta)q+gz\big]+F_2 .
\end{aligned}
\end{equation}
Indeed, the linearized continuity equation is
$\sigma z-Dz+La+h=0$. In the two momentum equations, the
variations of $f$ and $g$ are computed from system~\eqref{ode} with the
variation $-a$ of $B$. Time differentiation adds $\sigma(a,q)$,
and the density variation adds $z(f,g)$. Multiplying the
viscous coefficients by $Bs^2$ gives $Dh$ and $kDj$.

A scalar function is called \emph{rapid} if the function and all its
derivatives with respect to $s\partial_s$ are $O(s^{-N})$ as $s\to\infty$ for
every $N$. In what follows, order bounds at zero are understood to include
all derivatives of the remainder with respect to $s\partial_s$.
For a vector or a finite sum of angular harmonics we apply these
conventions to each scalar coefficient. We assume that
the sources are smooth on $s>0$ and rapid, with $F_0=O(1)$
and $F_1,F_2=O(s^2)$ at zero. We look for solutions with
$$
 a=a_0+O(s^2),\qquad q=q_0+O(s^2),\qquad
 h=2a_0+O(s^2),\qquad j=2q_0+O(s^2),
$$
with $z$ bounded at zero for $\operatorname{Re}\sigma>0$. Here and below,
a solution of the linearized equations is called \emph{regular} if
all five scalar coefficients $a,q,h,j,z$ are bounded at zero.
Section~\ref{sec:odd} specifies the enlarged class needed for translations
in the first harmonic.

\begin{lemma}\label{ev:shoot}
For every $\sigma$ with $\operatorname{Re}\sigma>0$, there are exactly three free initial parameters.
They may be taken to be $a_0,q_0,z(m_*)$ for a sufficiently small
fixed $m_*>0$, locally uniformly in
$\sigma$. The outputs
\begin{equation}\label{ev:out}
 \lim_{m\to\infty}(m^{1-\sigma}a,\ m^{1-\sigma}q,\ m^{-\sigma}z)
\end{equation}
exist and depend affinely on these parameters. The homogeneous
output matrix, which maps the three parameters to the three outputs when the
sources vanish, depends continuously on the profile and $\sigma$.
The three outputs vanish if and only if all five unknowns are rapid.
\end{lemma}

\begin{proof}
Given bounded $h,j$, the first three equations in
system~\eqref{ev:system} give
\begin{align*}
 (a,q)(s)&=s^{-2}\int_0^s v\,(h(v),j(v))\,dv,\\
 z(m)&=(m/m_*)^\sigma z(m_*)-
  \int_m^{m_*}(m/u)^\sigma(h+La+F_0)(u)\,\frac{du}{u}.
\end{align*}
The two integral operators on bounded functions have norms that
are at most $1/2$ and $1/\operatorname{Re}\sigma$, respectively.
Integrating the last two rows from zero with values $2a_0,2q_0$
defines a map on $(h,j)$ with Lipschitz constant $O(m_*)$ in the
supremum norm, since each difference in those rows carries a factor $m$.
For small $m_*$, this gives a unique solution depending continuously
on the parameters and holomorphically on $\sigma$, locally in the
right half-plane. Since $m\asymp s^{1/d}$, integration of the last two rows
gives the stated $O(s^2)$ remainders. The derivative bounds follow
from the equations, which are linear and regular for $0<m<\infty$.

For large $m$, set
$$
 (u_1,u_2,u_3)=(m^{1-\sigma}a,m^{1-\sigma}q,m^{-\sigma}z),
 \qquad
 v=m^{1-\sigma}(h,j)-\frac{\sigma+\delta}{b}(u_1,u_2).
$$
By Section~\ref{sec:profiles}, $B=b+O(m^{-1})$, $A,C,H,J=O(m^{-1})$
and $f,g=O(m^{-2})$. We obtain
\begin{equation}\label{ev:tail}
 \begin{aligned}
 u'&=O(m^{-2})u+O(m^{-1})v+\mathcal F_u,\\
 v'&=-\operatorname{diag}(b,b/k)v+O(m^{-1})(u,v)+\mathcal F_v ,
 \end{aligned}
\end{equation}
where the $O$ terms multiplying vectors denote matrices of the indicated
orders. The transformed sources are rapid and are given by
$$
 \mathcal F_u=(0,0,m^{-1-\sigma}F_0),\qquad
 \mathcal F_v=m^{-\sigma}(F_1,F_2/k).
$$
In the homogeneous system
$$
 mu_1'=\Big(1-\sigma-2B+\frac Bb(\sigma+\delta)\Big)u_1+Bv_1,\qquad
 u_3'=m^{-\sigma-1}(h+La).
$$
The coefficient of $u_1$ vanishes at $B=b$ and hence is $O(m^{-1})$.
The same holds for $u_2$, and $u_3'=O(m^{-2})(u,v)$ since $L$ is bounded.
Using $m^{1-\sigma}fz=mfu_3=O(m^{-1})u_3$, we have
$$
 (m^{1-\sigma}h)'=-b\,m^{1-\sigma}h+(\sigma+\delta)u_1+O(m^{-1})(u,v)
 =-bv_1+O(m^{-1})(u,v).
$$
Since $u_1'=O(m^{-1})(u,v)$, this proves the equation for $v_1$.
The equation for $v_2$ follows in the same way with damping $b/k$.
These estimates are uniform on compact parameter sets.

Choose $M$ large and set $\lambda_0=\min(b,b/k)/2$. The variation of constants
formula gives, on an interval $[M,t]$ in the mass coordinate,
$$
 |v(t)|\le e^{-\lambda_0(t-M)}|v(M)|
 +C\int_M^t e^{-\lambda_0(t-r)}
  \big(r^{-1}|u(r)|+|\mathcal F_v(r)|\big)\,dr.
$$
By Fubini's theorem and $r\le t$, on every $[M,T]$,
$$
 \int_M^T |v(t)|\,\frac{dt}{t}
 \le\frac{C}{M}\left(|v(M)|+\sup_{[M,T]}|u|
                           +\int_M^T|\mathcal F_v(r)|\,dr\right).
$$
In the first equation of system~\eqref{ev:tail}, we can now absorb the term
$CM^{-1}\sup|u|$. Thus $u$ is bounded, $v=O(m^{-1})$ and $u$
converges with error $O(m^{-1})$, locally uniformly in the parameters.
If the limit is zero and $u=O(m^{-j})$, then the convolution bound gives
$v=O(m^{-j-1})$. Integration from infinity then gives $u=O(m^{-j-1})$.
Rapid decay follows by iteration from $j=0$ and differentiation of the
equations, since $s\asymp m^b$ at infinity. The converse is immediate.
\end{proof}

\subsubsection*{Exclusion of large growth rates}
The following estimate holds for all integer angular frequencies,
including the translation modes of Section~\ref{sec:odd}.
Assume that $0<d<1/4$, and consider a homogeneous solution that is rapid at
infinity, with $U$ of class $C^2$ at zero and $z=O(1/s)$ there.
Write $\mathcal L=k\Delta+(1-k)\nabla\operatorname{div}$ for the Lam\'e operator,
and set $W=V-by$ and $Q=(b-1)V+W\cdot\nabla V$.
In this estimate $U$ and $z$ include their angular dependence, with
the factor $e^{\sigma\tau}$ removed.
In Cartesian coordinates, the equations read
\begin{align*}
 (\sigma+W\cdot\nabla)z&=-\operatorname{div} U-U\cdot\nabla\log R,\\
 \mathcal L U
 &=R\big((\sigma+b-1)U+W\cdot\nabla U+U\cdot\nabla V+zQ\big).
\end{align*}
Set $Z=\|\sqrt R z\|_2$, $X=\|\sqrt R U\|_2$ and
$Y=\|\nabla U\|_2$ on the plane. We have $|\nabla\log R|\le C/s$ and
$$
 \|\sqrt R\,U/s\|_2\le C(X+Y).
$$
Indeed, $\sqrt R/s$ is bounded on the unit disk since $1/d>4$.
By Poincar\'e's inequality on the disk of radius two, the $L^2$ norm
of $U$ on the unit disk is controlled by $Y$ and the $L^2$ norm of $U$
on $1<s<2$, where $R$ is bounded below. Outside the unit disk
we use $\sqrt R\,|U|/s\le\sqrt R\,|U|$.

The profile equation gives $\operatorname{div}(RW)=-R$.
For $G=z$ and $G=U$, integration over annuli therefore gives
$$
 \operatorname{Re}\int R\,(W\cdot\nabla G)\cdot\bar G\,dy
 =\frac12\int RW\cdot\nabla|G|^2\,dy=\frac12\int R|G|^2\,dy .
$$
Furthermore,
$$
 -\operatorname{Re}\int\mathcal LU\cdot\bar U\,dy
 =k\|\operatorname{curl}U\|_2^2+\|\operatorname{div}U\|_2^2
 \ge\min(k,1)\|\nabla U\|_2^2 .
$$
Multiplying the first equation by $R\bar z$ and the second by $\bar U$,
integrating and taking real parts, we obtain
$$
 (\operatorname{Re}\sigma+1/2)Z\le C(X+Y),\qquad
 (\operatorname{Re}\sigma+b-1/2)X^2+\min(k,1)Y^2
 \le C(X^2+ZX).
$$
Here $R,\nabla V,Q$ are bounded by
estimates~\eqref{profile-decay}--\eqref{profile-acceleration},
whose proofs for $R,V$ require only $d<1/4$.
At the inner boundary, the transport flux is $O(s^{1/d-2})$ even
for $z=O(1/s)$, since $W=O(s)$. The outer flux vanishes in the limit by rapid decay.
For $\operatorname{Re}\sigma>0$, substituting the first bound into
the second and using Young's inequality, we obtain
$$
 (\operatorname{Re}\sigma+b-1/2)X^2+\tfrac12\min(k,1)Y^2\le C X^2 .
$$
Thus $U=z=0$ for large $\operatorname{Re}\sigma$, uniformly
in the frequency.

For the radial mode ($n=0$), the output matrix of Lemma~\ref{ev:shoot}
is therefore injective at large real exponents. We choose a common
$m_*$ on any relatively compact connected region in the right
half-plane joining a given point to such an exponent.
By locally uniform convergence, the determinant is holomorphic
there and has only isolated zeros. Hence the inverse is meromorphic.

\subsubsection*{Even angular harmonics}\label{sec:harmonic}

For even $n\ge2$, we allow $0<d<1/4$, since the linearization
involves no power $R^{\gamma-1}$. Set $D_s=s\partial_s=B^{-1}D$
and let $\operatorname{Re}\sigma>0$. For the perturbation
$e^{\sigma\tau+in\vartheta}(a y+q y^\perp,z)$ of the velocity and the
logarithm of the density, we set
$$
 h=(D_s+2)a+in q,\qquad j=(D_s+2)q-in a,\qquad S=\sigma+inC .
$$
Thus $h$ and $j$ are the scalar amplitudes of the divergence and the curl.
We suppress $e^{in\vartheta}$ in the equations for the radial
coefficients. Thus $z=z(s)$ denotes the amplitude of the logarithmic
density perturbation and $F_0,F_1,F_2$ are the source amplitudes at frequency $n$.
The inhomogeneous system is
\begin{equation}\label{ang:system}
\begin{aligned}
 Da&=B(h-2a-in q),\qquad Dq=B(j-2q+in a),\\
 Dz&=Sz+h+La+F_0,\\
 Dh&=inkBj+m[-Bh+(S+\delta+H-2A)a+(inB-2C)q+fz]+F_1,\\
 kDj&=-inBh+m[-Bj+(J-inB)a+(S+\delta)q+gz]+F_2 .
\end{aligned}
\end{equation}
Angular transport replaces $\sigma$ by $S$, and the two acceleration
coefficients before the density variation are
$$
 \begin{aligned}
 (S-1+H)a-BD_s a-2Cq
    &=-Bh+(S+\delta+H-2A)a+(inB-2C)q,\\
 (S-1+2A)q-BD_s q+Ja
    &=-Bj+(J-inB)a+(S+\delta)q.
 \end{aligned}
$$
The viscous coefficients after multiplication by $Bs^2$ are
$Dh-inkBj$ and $kDj+inBh$. The system for $-n$ is obtained by complex
conjugation, with $\sigma$ replaced by $\bar\sigma$. For $n=0$, we recover
system~\eqref{ev:system}.

\begin{lemma}\label{ang:shoot}
Suppose $F_0,F_1,F_2$ are smooth for $s>0$, rapid at infinity,
and $F_0=O(1)$, $F_1,F_2=O(s^2)$ at zero. As before, the bounds at zero
include all logarithmic radial derivatives. The solutions of
\eqref{ang:system} that are bounded at zero form an affine space of complex
dimension three.
For $n=2$, there is a constant $a_*$ with
\begin{equation}\label{ang:center}
 (a,q,h,j)=a_*(1,i,0,0)+O(s^{3/2}),\qquad z=O(1).
\end{equation}
For even $n\ge4$, the same holds with $a_*=0$. The three outputs
\eqref{ev:out} exist, and they vanish simultaneously if and only if the solution
is rapid. The inverse with zero output, that is, the map from the sources to the
solution whose outputs vanish, is meromorphic in
$\operatorname{Re}\sigma>0$ and has no poles for sufficiently
large $\operatorname{Re}\sigma$. The latter bound can be chosen
independently of the even harmonic.
\end{lemma}

\begin{proof}
Near zero we use the derivative $D_s$. For the first four components
$X=(a,q,h,j)$, the constant-coefficient part of the equation is $D_s X=M_nX$,
where
$$
 M_n=
 \begin{pmatrix}
 -2&-in&1&0\\ in&-2&0&1\\
 0&0&0&ink\\ 0&0&-in/k&0
 \end{pmatrix}.
$$
Its diagonal blocks have eigenvalues $-2\pm n$ and $\pm n$,
all distinct. The eigenvectors for $n-2$ and $n$ are
\begin{equation}\label{ang:vectors}
 e_-=(1,i,0,0),\qquad
 e_+=\left(\frac{n+2-n/k}{4(n+1)},
       \frac{i(n-(n+2)/k)}{4(n+1)},1,-i/k\right).
\end{equation}
The remaining terms in the $X$ equation are $O(m)(X,z)$ and the
fixed sources of order $s^2$.

Choose $s_*>0$ small and let $m_*$ be the corresponding mass. We prescribe
$z(m_*)$ and the two coordinates of $X(s_*)$ corresponding to nonnegative
eigenvalues. Given a bounded $X$, we integrate the equation for $z$ backwards
using the propagator
$$
 K(m,u)=\exp\left(-\int_m^u S(v)\,\frac{dv}{v}\right),\qquad
 |K(m,u)|=(m/u)^{\operatorname{Re}\sigma}\quad(m\le u).
$$
The resulting $z$ is bounded with Lipschitz constant in $X$ uniform on compact
subsets of the half-plane. For each eigencoordinate $x$, that is, each coordinate of $X$ in the basis of
eigenvectors of $M_n$, satisfying
$D_s x=\lambda x+r$ with $\lambda\ge0$, we use
$$
 x(s)=(s/s_*)^\lambda x(s_*)-\int_s^{s_*}(s/v)^\lambda r(v)\,\frac{dv}{v}.
$$
For $\lambda<0$, we integrate from zero to $s$ without a homogeneous
term. Both kernels are bounded by one. Since
$|r(v)-\tilde r(v)|\le Cv^{1/d}\|X-\tilde X\|_\infty$ for two inputs,
the Lipschitz constant is bounded by $C\int_0^{s_*}v^{1/d}\,dv/v$.
This gives a locally holomorphic family of bounded solutions with
precisely the prescribed free data. Integrating the $O(s^2)$ terms
gives at worst $O(s^2(1+|\log s|))$ after the constant term.
Consequently, expansion~\eqref{ang:center} holds, also after logarithmic
differentiation by the equations. For $n=2$, the term
$e^{2i\vartheta}(y+i y^\perp)=(y_1+i y_2)(1,i)$ is linear in
Cartesian coordinates. The remaining velocity is $O(s^{5/2})$
with derivatives of orders one and two bounded by $Cs^{3/2}$
and $Cs^{1/2}$. Thus the velocity extends to a $C^2$ field at the origin.

Near infinity we set $u=(m^{1-\sigma}a,m^{1-\sigma}q,m^{-\sigma}z)$ and
$$
 v=m^{1-\sigma}(h,j)-
 \begin{pmatrix}(\sigma+\delta)/b&in\\-in&(\sigma+\delta)/b\end{pmatrix}
 (u_1,u_2)^{\mathsf T},
$$
where $u$ and $v$ are regarded as column vectors. We again obtain
system~\eqref{ev:tail}. Indeed, $C=O(1/m)$, the extra angular viscous terms in the
ordinary $m$ equations are $O(1/m)(h,j)$, and the off-diagonal
entries in the displayed matrix cancel the angular terms of order
$1/m$ in the first two rows for $u$. The estimates in
Lemma~\ref{ev:shoot} use the positive damping $\min(b,b/k)$ and
apply to complex vectors on compact sets of exponents. This proves the
assertions on the outputs and on rapid decay, as well as the local holomorphy
of the output matrix and of the particular output.

By expansion~\eqref{ang:center}, the energy estimate above applies
to each homogeneous solution with zero output. Hence the matrix
is invertible for large $\operatorname{Re}\sigma$, uniformly in $n$.
The same continuation as for $n=0$ gives the meromorphic inverse,
with the center and infinity estimates uniform on compact sets
avoiding its poles.
Indeed, for two choices of the small endpoint, evaluating one basis
in the free coordinates of the other gives a holomorphic change of
basis, invertible by uniqueness of the center problem. Thus the
determinants have the same zero orders, and the inhomogeneous
solutions with zero output agree off the zeros by uniqueness.
Their meromorphic continuations therefore agree on overlaps.
\end{proof}

We next consider sources that are polynomial in $\tau$. The argument
also applies to the coupled equations below. Let $\mathcal T(\sigma)$ denote the
linear operator in system~\eqref{ang:system} with the sources on the right.
In the order of the five equations the source vector is $F=(0,0,F_0,F_1,F_2)$.
For fixed $F$, let $X(\sigma)$ denote the full meromorphic solution
$(a,q,h,j,z)$ with zero output. For the source $\tau^N F$ with
$N$ a nonnegative integer, take
$$
 N![w^N]\big(e^{w\tau}X(\sigma+w)\big),
$$
where $[w^N]$ denotes the coefficient of $w^N$ in the Laurent expansion at $w=0$.
Indeed,
$\mathcal T(\sigma+\partial_\tau)(e^{w\tau}X(\sigma+w))=e^{w\tau}F$.
The principal part is finite, so the resulting solution is polynomial
in $\tau$ even at a pole. Cauchy's formula on a small circle preserves
the center bounds and rapid decay. The equations for $Da$ and $Dq$, which
we call the kinematic equations, are independent of the exponent and hold
coefficientwise.

\subsubsection*{The normalized exterior determinant}

Let $\mathcal A_n$ denote the matrix of the homogeneous system
\eqref{ang:system} with respect to $D$ and the ordering $(a,q,h,j,z)$, and let
$\mathcal A_n^{[3]}$ denote the induced infinitesimal action on the third
exterior power, that is, the sum of the actions on the three factors. Let
$\mathbf e_z=(0,0,0,0,1)$ and regard $e_-,e_+$ as vectors in $\mathbb C^5$
with zero $z$ component. Define $P$ by
\begin{equation}\label{ang:wedge}
 DP=(\mathcal A_n^{[3]}-(S+(2n-2)B)\,{\rm Id})P,\qquad
 P(0)=e_-\wedge e_+\wedge\mathbf e_z .
\end{equation}
Here $\wedge$ is the exterior product, and $P_{aqz}$ denotes the
coefficient of $\mathbf e_a\wedge\mathbf e_q\wedge\mathbf e_z$ in $P$,
where $\mathbf e_a,\mathbf e_q,\mathbf e_z$ are the coordinate vectors
in the $a$, $q$ and $z$ directions, in that order.

\begin{lemma}\label{ang:det}
Equation \eqref{ang:wedge} has a unique solution continuous at
zero. The holomorphic function
\begin{equation}\label{ang:evans}
 \mathcal D_n(\sigma)=
 \lim_{m\to\infty} m^{-2(\sigma-1-(n-1)b)}P_{aqz}(m)
\end{equation}
vanishes precisely when there is a nonzero homogeneous rapid solution
in Lemma~\ref{ang:shoot}. Its zeros have the same multiplicities as
those of the shooting determinant, that is, the determinant of the output matrix
of Lemma~\ref{ang:shoot}, which is defined locally in $\sigma$.
\end{lemma}
\begin{proof}
The matrix at zero in the original five-dimensional system is
block triangular with diagonal blocks $dM_n$ and $\sigma+inc$.
The subspace for the three eigenvalues of nonnegative real part
is spanned by $e_-,e_+,\mathbf e_z$. Their sum is
$\sigma+inc+(2n-2)d$. Every other triple includes one or both
of $-(n+2)d,-nd$ and has a sum with strictly smaller real part.
Hence the shifted exterior matrix at zero has a simple zero eigenvalue
and the remaining spectrum lies in the open left half-plane.
Its forward exponential in $\log m$ is bounded, and the perturbation
is $O(m)$. Variation of constants on $(-\infty,\log m]$
and a contraction argument on a sufficiently short mass interval give
existence and uniqueness with the stated limit, locally uniformly in $\sigma$.

Locally in $\sigma$, take the three homogeneous columns of
Lemma~\ref{ang:shoot} that are bounded at zero, obtained by prescribing
the three standard basis vectors as the free data. Their exterior product is then
holomorphic in $\sigma$. At each small
$m$, their span is a graph over $z$ and the two eigencoordinates of $X$
corresponding to nonnegative eigenvalues, that is, the two remaining
eigencoordinates are linear functions of these three, and the coefficients are $O(m)$. To prove this, we take this value of $m$ as the
upper endpoint in the contraction argument. On the preceding interval the
solutions are bounded by a fixed multiple of their three endpoint coordinates,
and the two integrals from zero gain a factor $m$. Thus the
projected three-dimensional linear system has trace
$S+(2n-2)B+O(m)$. Dividing the exterior product by
$\exp(\int_1^m (S+(2n-2)B)\,du/u)$, we obtain in the limit $m\downarrow0$ a
nonzero finite multiple of the prescribed exterior vector, since the error in
the trace is integrable with respect to $d\log m$. The multiplier
is locally holomorphic and nonvanishing. This argument does not require the
eigenvalues on the three-dimensional space to be distinct.
In particular, the argument near zero uses only $d>0$, the bounds
$B-d,C-c,H-2\alpha,J-2c=O(m)$ and $\operatorname{Re}\sigma>0$.
It applies also at $b=1/2$ on finite mass intervals, with $s$
defined up to a constant factor by $d\log s=B\,d\log m$.

At infinity, the same exponential is a nonzero holomorphic factor
times $m^{\sigma+(2n-2)b}(1+O(1/m))$, since $C,B-b=O(1/m)$.
The $aqz$ minor of the unnormalized columns, that is, the determinant of their $a$, $q$
and $z$ components, multiplied by
$m^{2-3\sigma}=m^{1-\sigma}m^{1-\sigma}m^{-\sigma}$, tends to the determinant of
their outputs by formula~\eqref{ev:out}. For the normalized exterior solution, the
exponent is $2-3\sigma+\sigma+(2n-2)b=-2(\sigma-1-(n-1)b)$.
Thus the limit in formula~\eqref{ang:evans} equals the shooting
determinant times a nonvanishing holomorphic factor.
\end{proof}

By a growing mode of frequency $n$ we mean a nonzero rapid solution of the homogeneous
system~\eqref{ang:system} that is bounded at zero, with
$\operatorname{Re}\sigma>0$. Under the restrictions below, we show that the corresponding
variations of the scaled density and momentum are both nonzero.
With $U=a y+q y^\perp$, these variations have spatial factors
$e^{in\vartheta}Rz$ and $e^{in\vartheta}R(U+zV)$, respectively.
Let $n\ge2$ be even, $\operatorname{Re}\sigma>0$, and suppose that $n<1/d$ and
$$
 k\ne\frac{n}{n+2+4(n+1)/L(0)},\qquad L(0)=\frac{1-2d}{d}.
$$
We claim that every nonzero homogeneous solution which is bounded
at zero and has zero output satisfies
$Rz\not\equiv0$ and $R(U+zV)\not\equiv0$, with the angular factors
understood. Indeed, if $z=0$, then $h+La=0$ by system~\eqref{ang:system}.
The integral formulas in the proof of Lemma~\ref{ang:shoot} yield
$$
 X=(a,q,h,j)=x_-s^{n-2}e_-+x_+s^n e_++O(s^{1/d})
$$
for constants $x_\pm$. In fact, the remainder in the equation for
$D_sX$ is $O(s^{1/d})X$, and $1/d$ exceeds both nonnegative
eigenvalues. Dividing $h+La=0$ by $s^{n-2}$ and passing to the limit
gives $L(0)x_-=0$, whence $x_-=0$. By formula~\eqref{ang:vectors},
the coefficient at order $s^n$ satisfies
$$
 \left(1+L(0)\frac{n+2-n/k}{4(n+1)}\right)x_+=0 .
$$
The restriction on $k$ gives $x_+=0$. All four eigencoordinates can
now be integrated from zero. For each eigenvalue $\lambda\le n$, the
integral of $(s/v)^\lambda v^{1/d}$ against $dv/v$ on $(0,s)$ equals
$s^{1/d}/(1/d-\lambda)$. Thus on a sufficiently short interval the
homogeneous integral equation is a contraction, and $X=0$.
This proves the first assertion, since $R>0$ for $s>0$.
If the momentum variation vanishes, the linearized continuity
equation in conservative form gives $(\sigma-\delta)Rz-bD_s(Rz)=0$.
A nonzero multiple of $s^{(\sigma-\delta)/b}$ cannot be rapid at
infinity. Hence $Rz=0$, a contradiction.

\subsection{Odd harmonics and translation of the center}\label{sec:odd}

We extend the inversion result to forces which, in Cartesian coordinates, need
not vanish at the center. In this subsection we write $d_0=b-\alpha$ for the
scalar central parameter and reserve the notation $d(t)$ for a two-dimensional
displacement. We assume $0<d_0<1/4$ and write
$L_0=(1-2d_0)/d_0$. All center estimates below include derivatives
by $D_s$ and $\partial_\vartheta$. We fix an exponent $0<\varrho<1$, for instance
$\varrho=1/2$. In this subsection and in
Section~\ref{sec:circle}, $\kappa$ denotes a time exponent and
$\chi(s)$ denotes a spatial cutoff. The heat coefficients in
Section~\ref{intro:laws} do not enter these equations.

\begin{lemma}\label{odd:shoot}
Let $\operatorname{Re}\kappa>0$ and consider \eqref{ang:system} with exponent
$\kappa$ and integer frequency $n$. Assume that the
sources are smooth for $s>0$, rapid at infinity and $F_0=O(1)$ at
zero. For $n\ge0$, suppose that
\begin{equation}\label{odd:source}
 (F_1,F_2)=
 \begin{cases}
 Bs P(1,i)+O(s^{1+\varrho}),& n=1,\\
 O(s^{1+\varrho}),& n\ne1,
 \end{cases}
\end{equation}
where $P$ is a complex scalar. For negative frequencies, the conjugate
conditions are imposed. In the fixed coordinates, we require $a,q,h,j,z$ to be
bounded at zero for $|n|\ne1$. For $n=1$, we allow
$(a,q)=u(1,i)/s+O(s)$, $(h,j)=O(s)$ and $z=O(1/s)$, with the
conjugate convention for $n=-1$. Here $u$ is a free complex scalar,
independent of $s$ and polynomial in $\tau$ when the sources are.

For a fixed exponent and sources independent of $\tau$, there
are three free complex parameters at the center. For polynomial
data the same three parameters are prescribed coefficientwise
before imposing any conditions at infinity. The zero-output
inverse is meromorphic in the open right half-plane, with no poles for
sufficiently large real part uniformly in $n$. In particular, for sources
polynomial in $\tau$ and every such $\kappa$, the system in which the exponent
is replaced by $\kappa+\partial_\tau$ has a solution which is polynomial in
$\tau$ with rapid coefficients. The resulting Cartesian velocity, including
its angular factor, has the form
\begin{equation}\label{odd:jet}
 U(y)=U(0)+T_1 y+Q_2(y)+O(s^{2+\varrho}),
\end{equation}
where $T_1$ is a matrix independent of $y$ and $Q_2$ is a vector-valued
homogeneous quadratic polynomial in $y$. For polynomial data,
$U(0)$, $T_1$ and the coefficients of $Q_2$ may depend polynomially on $\tau$. Only $|n|=1$
can contribute to $U(0)$. For $n=1$, one has $U(0)=u(1,i)$ and
the radial coefficient of the logarithmic density is
\begin{equation}\label{odd:pole}
 z(s)= -\frac{L_0}{s}
    (\kappa+d_0+ic+\partial_\tau)^{-1}u+O(1).
\end{equation}
Here and below, inverses of constant shift operators act on
polynomials in $\tau$. Explicitly, if $a\ne0$ and $p$ is a polynomial
of degree at most $j$, then
$(a+\partial_\tau)^{-1}p=\sum_{l=0}^j(-1)^l a^{-l-1}\partial_\tau^l p$.
\end{lemma}

\begin{proof}
First fix $\kappa$ and take sources independent of $\tau$.
For $n\ge2$, the four eigenvalues in Lemma~\ref{ang:shoot} are
distinct, also for odd $n$. With forcing $O(s^{1+\varrho})$,
the same integral formulas give a remainder of this order
after retaining the exponents below $1+\varrho$ among $n-2,n$.
Only $n=2,3$ contribute, via $e_-$ in formula~\eqref{ang:vectors}.
In Cartesian coordinates these terms are multiples of
$(y_1+i y_2)^{n-1}(1,i)$. For $n=0$, the proof of Lemma~\ref{ev:shoot}
applies with $s^{1+\varrho}$ in place of $s^2$, so the velocity
is linear up to $O(s^{2+\varrho})$.

For $n=1$, the eigenvalue $-1$ of the four-dimensional matrix is double. Set
$Y=(a,q)^{\mathsf T}$ and $Z=(h,j)^{\mathsf T}$. These vectors satisfy $$
D_sY=N Y+Z,\qquad D_s Z=M Z+G,\qquad
 N=\begin{pmatrix}-2&-i\\i&-2\end{pmatrix},\qquad
 M=\begin{pmatrix}0&ik\\-i/k&0\end{pmatrix}.
$$
Here
$$
 G=sP(1,i/k)^{\mathsf T}+O(s^{1+\varrho})+O(m)(Y,Z,z).
$$
The eigenvalues of $N$ are $-1,-3$. For given $Z=O(s)$, we obtain $Y$ by adding
$u(1,i)^{\mathsf T}/s$ to the two integrals from zero
with the corresponding powers of $s/v$. This gives
$Y-u(1,i)^{\mathsf T}/s=O(s)$. Next, we prescribe $z(m_*)$ and integrate
backwards as in Lemma~\ref{ang:shoot}, with $m_*$ corresponding
to a small $s_*$. Since $\operatorname{Re}\kappa>0$, the integral
with data $O(1/s)$ is $O(1/s)$. In particular, $m(Y,Z,z)$ is
$O(s^{1/d_0-1})$.

The two eigenvectors of $M$ are $v_+=(1,-i/k)^{\mathsf T}$ and
$v_-=(1,i/k)^{\mathsf T}$, for the eigenvalues $1$ and $-1$, respectively.
The leading part of the source is a multiple of $v_-$. Thus the coordinate of
$G$ along $v_+$ is $O(s^{1+\varrho})$, and no term $s\log s$ occurs.
Integrating both coordinates from zero and adding a free term $u_+s v_+$, we
obtain
$$
 Z=s(u_+v_++P v_-/2)+O(s^{1+\varrho}).
$$
This iteration is a contraction in $\sup_{s\le s_*}|Z|/s$.
Indeed, for fixed $u,u_+,z(m_*)$, inputs at distance $E$
give differences bounded by $CsE$ in $Y$ and $Cs_*E$ in $z$,
by the integrals from zero and the backward integral, respectively.
Thus the difference in $G$ is at most $Cs^{1/d_0}s_*E$.
Integration against $(s/v)^{\pm1}\,dv/v$ on $(0,s)$ bounds
the output difference in $Z/s$ by
$Cs^{1/d_0-1}s_*E\le C s_*^{1/d_0}E$.
Every solution in the stated class satisfies these integral
formulas. The contraction is locally uniform in $\kappa$, and hence the solution
depends holomorphically on $\kappa$.

Substituting $Z$ into the integrals for $Y$ gives
$Y=u(1,i)^{\mathsf T}/s+sY_1+O(s^{1+\varrho})$ for a constant vector $Y_1$.
The first term gives a Cartesian constant and the second gives
quadratic polynomials, since $s e^{i\vartheta}=y_1+i y_2$.
Since $B=d_0+O(m)$, $C=c+O(m)$ and $L=L_0+O(m)$,
subtracting $-L_0 u/((\kappa+d_0+ic)s)$ from $z$ leaves a
bounded source in its backward equation. This proves
expansion~\eqref{odd:pole} for constant coefficients. The bounds for the derivatives
also follow from the equations.
For the center problem with polynomial data, solve from the highest
power of $\tau$ downwards. At each step $\partial_\tau$ adds known
terms from the next coefficient. For $n=1$ these are $O(1/s)$ in
the backward equation for $z$ and $O(m/s)$ in the two equations
for $Z$, which the preceding integrals allow. For the other frequencies
the corresponding bounds are $O(1)$ and $O(m)$.
More explicitly, for $n=1$ let $z_{-1}$ denote the polynomial multiplying
$s^{-1}$ in $z$. At each degree the singular part of the backward
equation is removed by
$$
 (\kappa+d_0+ic+\partial_\tau)z_{-1}=-L_0u ,
$$
since $D(s^{-1})=-B/s$. The terms involving
$B-d_0,C-c,L-L_0$ are $O(m/s)$, and the bounded remainder at the
next higher degree contributes a bounded source. Backward integration
therefore leaves a bounded remainder at the current degree.

At infinity, we apply the proof of Lemma~\ref{ang:shoot} for each
fixed frequency. By expansion~\eqref{odd:jet} and the bound
$z=O(1/s)$, the weighted energy estimate in Section~\ref{sec:modes}
applies even for $n=1$. It excludes nonzero rapid homogeneous
solutions for large $\operatorname{Re}\kappa$, uniformly in $n$.
Matrix inversion and the Laurent coefficient argument following
Lemma~\ref{ang:shoot} give the polynomial solutions with the
same center bounds. The shift in formula~\eqref{odd:pole} is invertible
since $\operatorname{Re}(\kappa+d_0+ic)>0$. Negative frequencies
follow by conjugation.
\end{proof}

\begin{lemma}[Recentering]\label{odd:shift}
Let $\chi(s)$ be a smooth function equal to one for $s\le1$ and to zero for
$s\ge2$. Consider the chart
\begin{equation}\label{odd:chart}
 Y=\Phi_t(y)=y+\chi(s)d(t),\qquad x'=t^bY
\end{equation}
in the transverse plane relative to the fixed reference point, and pull back
the Cartesian components of the velocity by composition. The displacement
is given by a formal series $d(t)\sim\sum_\kappa t^\kappa d_\kappa(\tau)$,
$\tau=\log t$, with coefficients $d_\kappa$ polynomial in $\tau$.
Here $\operatorname{Re}\kappa>0$. The displacement $d(t)$ is measured
in the rescaled plane, so the physical position of the center is
$x'=t^b d(t)$ relative to the reference point. At a given order
$t^\kappa$, let $U_f,z_f$ be the fixed-coordinate
solution of Lemma~\ref{odd:shoot}, summed over the finitely many
frequencies of that order. The new displacement coefficient
$d_\kappa(\tau)$ and the two new field coefficients can be taken as
\begin{equation}\label{odd:gauge}
\begin{aligned}
 (\kappa+b+\partial_\tau-\nabla V(0))d_\kappa&=U_f(0),\\
 U_\kappa&=U_f+\chi(s)(d_\kappa\cdot\nabla)V,\\
 z_\kappa&=z_f+\chi(s)(d_\kappa\cdot\nabla)\log R .
\end{aligned}
\end{equation}
The coefficient $z_\kappa$ is bounded at zero and $U_\kappa$
satisfies \eqref{odd:jet} with
$U_\kappa(0)=(\kappa+b+\partial_\tau)d_\kappa$.
These changes do not affect the behavior at infinity.
\end{lemma}

\begin{proof}
At each new positive order, only the base profile contributes
to the linear variation of the chart. Here the new chart coefficient
and the two field coefficients are varied together in the
pulled-back equations. For $s>0$, the chain rule
adds $\chi(d_\kappa\cdot\nabla)(V,\log R)$ to the field coefficients
and zero to the base residual, that is, the error of the base profile in the
equations, which vanishes identically.

Since $\nabla V(0)y=\alpha y+cy^\perp$,
the matrix shift in formula~\eqref{odd:gauge} has scalar shifts
$\kappa+d_0\pm ic$ on the two complex eigenspaces, and both shifts are
invertible on polynomials. On $(1,i)$, the shift is
$\kappa+d_0+ic+\partial_\tau$. Since
$(1,i)\cdot\nabla\log R=e^{i\vartheta}L/s$ and
$L-L_0=O(m)$, the singular term in expansion~\eqref{odd:pole} cancels.
The corresponding cancellation for the negative frequency follows from the conjugate eigenspace.
Since $\nabla V(y)-\nabla V(0)=O(s^{1/d_0})$, the expansion \eqref{odd:jet} is
preserved. At zero we have $\chi=1$ and
$$
 U_\kappa(0)=U_f(0)+\nabla V(0)d_\kappa
 =(\kappa+b+\partial_\tau)d_\kappa
$$
by the first line of formula~\eqref{odd:gauge}.
\end{proof}

\subsubsection*{Compatibility at the center at higher orders}
For the pulled-back velocity $\mathcal V=V+U$, that is, the velocity written in the
variable $y$ of the chart, the rescaled transport
vector, which we also call the drift, is $\mathcal V-by-(b+\partial_\tau)d(t)$ on
$s\le1$.
By Lemma~\ref{odd:shift}, each coefficient vanishes at the center,
so its product with any previous logarithmic density gradient is
$O(s)O(1/s)=O(1)$. In a tube about a circle of positive radius,
the curvature term in the divergence is $t^b\mathcal V_1/r$,
where $r$ is the cylindrical radius, the $y_1$ axis points in the radial
direction and $\mathcal V_1$ is the radial component.
In this chart, the extra viscous terms are
$$
 \frac{t^b}{r}\big(k\partial_{y_1}\mathcal V
               +(1-k)\nabla_y\mathcal V_1\big)
       -\frac{t^{2b}}{r^2}\mathcal V_1(1,0).
$$
By expansion~\eqref{odd:jet} and the local expansion of $1/r$, at every order
they are the sum of a constant Cartesian vector and a term $O(s)$. Before
projection, the inertial and pressure sources are $O(R)$ and
$O(R^\gamma/s)$, respectively. They are $O(s)$, since
$1/d_0>4$ and $\gamma>1$. A constant Cartesian vector is a sum
of multiples of $(1,\pm i)$. For a Cartesian vector $p$, the projected
source has components $B(p\cdot y,p\cdot y^\perp)$, up to the sign of
the residual. For $p=(1,\pm i)$, these are
$Bs e^{\pm i\vartheta}(1,\pm i)$. The $O(s)$ remainder becomes
$O(s^2)$. This proves condition~\eqref{odd:source} at every successive
order. Terms from derivatives of the spatial cutoff are supported
in $1\le s\le2$.

In the summation by means of time cutoffs, we first subtract
$\chi(s)U_\kappa(0)$ from every velocity coefficient. We then sum the
resulting series and the displacement series, and add
$\chi(s)(b+\partial_\tau)d(t)$ to the summed velocity. Derivatives
of time cutoffs preserve the full asymptotic expansions, since
each individual cutoff is constant near zero and all its
logarithmic derivatives are uniformly bounded under dilation.
This choice gives the exact identity
$\mathcal V(t,0)=(b+\partial_\tau)d(t)$ for positive times,
so that the constant drift produces no error term of order $1/s$.
The chart is a diffeomorphism for small time since $d(t)\to0$.
At the center we use the coefficients in expansion~\eqref{odd:jet} and the
suprema of the remainders after applying $D_s^j\partial_\vartheta^l$
and dividing by $s^{2+\varrho}$. For the recentered logarithmic
density correction we use the suprema of
$D_s^j\partial_\vartheta^l z$, with $j,l\ge0$. In particular, these
seminorms control $\nabla U$, $\nabla^2U$, $(U-U(0))/s$ and
$s\nabla z$.

\section{Growing angular modes and barotropic comparison fields}\label{sec:instability}

\subsection{Instability of the fourth and sixth harmonics}\label{sec:analytic}

In this subsection $\epsilon=d=b-\alpha$ is the gap between $b$ and
the central radial coefficient. The thermal coupling $\varepsilon$
of~\eqref{eq:coeff} does not enter the spectral problem.

We first let $\epsilon\downarrow0$ at $b=1/2$ and compute the
determinant at the exit of the resulting transition layer. We then
increase $b$ with $b-\alpha$ fixed and transfer the zero count
to the determinant of Lemma~\ref{ang:det} at infinity.

\begin{proposition}\label{ev:mode}
For each $k>0$, one can choose $\epsilon\in(0,1/32)$ arbitrarily small
and then $1/2<b_*\le11/20$
such that, for each $1/2<b<b_*$, the profile with
$$
 \alpha=b-\epsilon,\qquad c=1
$$
has a growing mode for each of $n=4$ and $n=6$. More precisely,
$\mathcal D_n$ has a simple zero $\sigma_n$ with
$0<\operatorname{Re}\sigma_n<1$ and $\operatorname{Re}\sigma_6>1/2$.
The corresponding rapid mode has
nonzero density and momentum variations.
\end{proposition}

\begin{proof}
Fix $k>0$ and a positive even integer $n$. In this proof, the letters
$x,y,r,t,L$ denote scalar quantities of the spectral problem.
In particular, $L=-\log\epsilon$ replaces the earlier use of $L$
for the logarithmic slope of the density. Set
$$
 b=\frac12,\quad c=1,\quad Q=\frac14+c^2=\frac54,\quad
 I=in,\quad \epsilon=b-\alpha=e^{-L},\quad x=Qm .
$$
We keep $c$ in the formulas to show the dependence on the angular
velocity. At $b=1/2$ we only need the profile on finite mass intervals.
For $0<\epsilon<1/2$, the construction at zero in
Proposition~\ref{prop:profile-map} applies. While $B>0$,
$dH/dm+BH=-A^2-C^2$ implies $H\le 2\alpha$, and hence
$A\le\alpha$ and $B\ge\epsilon$. Also $0<J\le 2c$ and $0<C\le c$
by system~\eqref{angular-system} with $\delta=0$. The lower barriers
$H\ge-2K$, $A\ge-K$ used in that proposition still apply with
$B_{\min}=\epsilon$, so the solution continues to every finite mass.
No estimate at infinite mass for $b=1/2$ is needed.

Write $D=x\partial_x$, $S=\sigma+Ic$ and $S_x=\sigma+IC(x)$.
The subscript in $S_x$ indicates evaluation at $x$. The acceleration
coefficients retain their definitions $f=dH/dm=Q\,dH/dx$ and
$g=k\,dJ/dm=kQ\,dJ/dx$.
We take the limits uniformly for $\sigma$ in a fixed closed disk
in the strip $0<\operatorname{Re}\sigma<1$.
For $x>0$ and $\epsilon>0$, to remove the small denominators from
the coefficients, we set
$$
 y=a/B,\quad r=z-y,\quad e=h+ma,\quad t=kj+mq,\quad u=e/x,\quad v=t/m .
$$
Write $\Delta=E-1-(1/4-c^2)m$. Since $\delta=0$ and $2A+2B=1$,
$$
 D\log B=2A-H=x-(m+2)B-\Delta .
$$
Substituting $a=By$, $h=m(Qu-By)$ and $j=m(v-q)/k$
in system~\eqref{ang:system}, we use $H+2B+D\log B=1$ in
$Dr=Dz-Dy$. In $De=Dh+ma+mDa$, the terms containing $Bh$ and
$IBq$ cancel, while $BH+f=-A^2-C^2$. Similarly, $Ja+gz=gr$
in $Dt=kDj+mq+mDq$. Thus
\begin{align*}
 Dy&=x(u-y)+\Delta y-Iq,\\
 Dq&=m B(v-q)/k-2Bq+IB^2y,\\
 Dr&=S_xr+(S_x+1)y+Iq,\\
 Du&=-u+Q^{-1}[(S_x B-A^2-C^2)y-2Cq+fr+IB(v-q)],\\
 Dv&=-v+(S_x+2A)q+gr-IB(Qu-By).
\end{align*}
At zero, we work in the variables $(y,q,r,e,t)$. The row for $r$ is unchanged,
and the other four rows are
\begin{align*}
 Dy&=e+(\Delta-x)y-Iq,\\
 Dq&=B(t-mq)/k-2Bq+IB^2y,\\
 De&=IBt+m\big[(S_xB-A^2-C^2)y-(2C+IB)q+fr\big],\\
 Dt&=-IBe+m\big[(S_x+2A)q+gr+IB^2y\big].
\end{align*}
In particular, the coefficient matrix extends through $B=0$ without
inverting the change $a=By$ there. The profile satisfies
$$\begin{gathered}
 D\log B=x-(m+2)B-\Delta,\quad
 \Delta' =Q^{-1}(-B+B^2+c^2-C^2),\\
 J'=-BJ/(kQ),\quad DC=B(J-2C),
\end{gathered}$$
where primes denote derivatives with respect to $x$. When $B$ can
vanish we use the first equation in the form
$DB=B[x-(m+2)B-\Delta]$.
Moreover, $H=1-x+\Delta+(x/Q)B$ and
$f=-Q+xB(1-B/Q)-B\Delta-B^2+c^2-C^2$.

At $\epsilon=0$, we have $B=\Delta=0$, $C=c$ and $J=2c$ on any compact
positive mass interval. For $\epsilon>0$, we call the three-dimensional
space of values at $x>0$ of the homogeneous solutions bounded at zero
the regular plane at $x$. We show that these planes in the coordinates
$(y,q,r,e,t)$ extend analytically to $\epsilon=0$. At that endpoint
we use the continued plane and the transformed equations, in which
$y$ is an independent unknown since division by $B$ is no longer defined. At the center, for $\epsilon>0$,
the change of coordinates is
$$
 y=a/\epsilon,\qquad r=z-a/\epsilon,\qquad e=h,\qquad t=kj .
$$
On the subspace spanned by the three factors of the initial
exterior vector in equation~\eqref{ang:wedge}, we have
$$
 e=\frac{2(n+1)ik}{k+1}(q-i\epsilon y),\qquad t=-ie .
$$
Indeed, by formula~\eqref{ang:vectors}, $q-ia$ vanishes on
$e_-$ and $\mathbf e_z$, and its value on
$e_+$ is $-i(1+1/k)/(2(n+1))$. The $yqr$ minor of the transformed
exterior vector $e_-\wedge e_+\wedge\mathbf e_z$ is therefore
$$
 -\frac{i(1+1/k)}{2(n+1)\epsilon}.
$$
Dividing by this minor gives the exterior product of the three
columns of the graph over $(y,q,r)$. This product is analytic at
$\epsilon=0$ even though the four eigenvalues proportional to $\epsilon$ listed below
coalesce there.

Let $T(x)$ be the matrix of the transformed system in $(y,q,r,e,t)$
with respect to $D$. For $\epsilon>0$, the eigenvalues of $T(0)$ are
$$
 (n-2)\epsilon,\quad n\epsilon,\quad -(n+2)\epsilon,\quad
 -n\epsilon,\quad S .
$$
Thus the shift in the third exterior power at zero is
$S+(2n-2)\epsilon$. We use this constant shift for all $x$ near zero.
It differs from $S_x+(2n-2)B$ by $O(x)$, so the resulting exterior
solution differs from the one with variable shift by a nonvanishing
analytic factor. At degree $l\ge1$, the power series recursion requires
the inverse of
$$
 l\,\mathrm{Id}-\big(T(0)^{[3]}-(S+(2n-2)\epsilon)\mathrm{Id}\big).
$$
At $\epsilon=0$, the spectrum of the shifted exterior matrix is
contained in $\{0,-S\}$. The inverses are therefore bounded by
$C/l$ for sufficiently small $|\epsilon|$, uniformly on the disk.
Indeed, for large $l$ this follows from a Neumann series, and for
the remaining $l$ from continuity. If, for some $R>0$, the coefficient matrices of the normalized
system at order $j$ are bounded by $CR^{-j}$, then the exterior series
is majorized by a constant times $(1-x/R)^{-C'}$ for sufficiently
large $C'$, since the coefficients $p_l$ of $x^l$ in the expansion of
$(1-x/R)^{-C'}$ satisfy $l p_l=C'\sum_{j=1}^l R^{-j}p_{l-j}$. For the profile itself,
the iteration in the proof of Proposition~\ref{prop:profile-map}
remains valid at $\epsilon=0$ on a complex disk in $x$, with integration along
radial segments. The unknown deviations
vanish to order one, so the bound
$\int_0^1 t^{2\operatorname{Re}\epsilon}\,dt<\infty$
holds uniformly for $|\epsilon|<1/8$.
This supplies the common radius and coefficient bounds used in the
majorant. The initial graph product satisfies the degree-zero
equation also at $\epsilon=0$ by continuity. Its $yqr$ minor is one
at $x=0$, so this minor stays bounded away from zero on a common
small interval. The recursion determines the analytic continuation
there even though the spectral gap of the exterior equation closes
as $\epsilon\downarrow0$.
For positive $\epsilon$, the exterior solution represents the regular
plane by the argument at zero in the proof of Lemma~\ref{ang:det}
and the analytic invertible change of
variables at zero. This yields an analytic basis at $x=1$ by continuation from
a sufficiently small positive $x$.

To identify the limiting columns, we write the invariant subspace near zero as
a graph $(e,t)^{\mathsf T}=G(x)(y,q,r)^{\mathsf T}$.
Write $T_{ij}$ for the blocks of $T$ in this splitting.
For positive $\epsilon$, the graph is invariant, so
$$
 DG=T_{21}+T_{22}G-G(T_{11}+T_{12}G).
$$
Each entry of $G$ is a signed exterior minor divided by the $yqr$
minor. Hence the equation passes to $\epsilon=0$ by analyticity. In this case
$$
 G(0)(y,q,r)^{\mathsf T}=\frac{2(n+1)ik}{k+1}\,q(1,-i)^{\mathsf T}.
$$
For any solution of the limiting system, the error
$W=(e,t)^{\mathsf T}-G(x)(y,q,r)^{\mathsf T}$ satisfies
$DW=(T_{22}-GT_{12})W=O(x)W$. Indeed, the equations
for $De,Dt$ have a factor $x$, and $G(0)$ depends only on $q$
with $Dq=0$. Hence, if $W\to0$ at zero, then $W=0$ by
uniqueness for linear equations in $x$ with bounded coefficients. The two explicit solutions with $q=0$ given below have this property,
since $y,r$ are bounded and $e,t$ tend to zero. The graph at
small positive $x$ provides a third column with $q=1$. We define the
continuations of these three columns by keeping their projected coordinates at
such a point fixed. The resulting basis remains
holomorphic in $S$ and analytic in $\epsilon$ on the compact disk
for small $\epsilon$.

At $\epsilon=0$, the first explicit solution, which we call the gauge column, is
$$
 y_g=(S+x)e^{-x},\quad r_g=-(S+1)e^{-x},\quad
 u_g=e^{-x},\quad q_g=v_g=0.
$$
The second explicit solution also has $q=t=0$, and we call it the density column. For
this column, we have
$u=y+x^{-1}Dy$ and $r=-(D+2)y-x^{-1}D^2y$. Substitution in
$Dr=Sr+(S+1)y$, using $D(x^{-1}g)=x^{-1}(D-1)g$, gives
$$
 D\big[D(D-1-S)+x(D+1-S)\big]y=0.
$$
Setting the bracket applied to $y$ equal to zero and writing
$y=x^{S+1}F(x)$ gives $xF''+(S+2+x)F'+2F=0$.
Since $\operatorname{Re}(S+2)>2$, Kummer's equation and the
integral representation \cite[(13.2.1), (13.2.4), (13.4.1)]{DLMF13}
give, after multiplication of the normalized integral by
$\Gamma(S+2)$,
$$
 F(x)={}_1F_1(2;S+2;-x)
 =S(S+1)\int_0^1 e^{-xw}w(1-w)^{S-1}\,dw ,
$$
where ${}_1F_1$ denotes Kummer's confluent hypergeometric function.
By the differentiation formula and the expansion on the negative
real axis \cite[(13.3.16), (13.7.2)]{DLMF13}, for $j=0,1,2$,
$$
 F^{(j)}(x)=(-1)^j S(S+1)(j+1)!\,x^{-2-j}+O(x^{-3-j}).
$$
Uniformity on the disk follows from the integral above, since
$(1-w)^{S-1}=1+O(w)$ on $[0,1/2]$ and $\inf\operatorname{Re}S>0$.
Hence
$(y,u,r)=S(S+1)x^{S-1}(1,1,-S-1)+O(x^{\operatorname{Re}S-2})$
as $x\to\infty$. At zero, the density column satisfies $u=(S+1)x^S+O(x^{\operatorname{Re}S+1})$
and $r=-(S+1)^2x^S+O(x^{\operatorname{Re}S+1})$. Thus the
$(y,r)$ minor of the gauge and density columns at a small $x_0>0$ is
$$
 -S(S+1)^2x_0^S(1+O(x_0)).
$$
For a suitable common $x_0$, this minor is nonzero throughout the disk.
The third column, which we call the tangential column, has $q=1$ at $\epsilon=0$. As $x\to\infty$,
its limiting values satisfy $u=y$, $Sr+(S+1)y+I=0$,
$-2y-r-2c/Q=0$ and $v=S+1$, giving
$$
 y=u=y_q=\frac{2Sc/Q-I}{1-S},\qquad
 r=r_q=-2y_q-2c/Q,\qquad v=S+1 .
$$
Convergence to this equilibrium follows from the propagator
estimates below.

Let $G_\epsilon$ denote the continuation of the gauge column $G_0$.
Write $\mathcal A_\epsilon(x)$ for the coefficient matrix of the
system for $(y,q,r,u,v)$ with respect to $D$. The difference quotient
$\widetilde G_\epsilon=(G_\epsilon-G_0)/\epsilon$ satisfies
$$
 D\widetilde G_\epsilon=\mathcal A_\epsilon\widetilde G_\epsilon+F,
 \qquad F=\frac{\mathcal A_\epsilon-\mathcal A_0}{\epsilon}G_0 .
$$
Substitution of $G_0$ gives the forcing
\begin{align*}
 F_y&=\Delta(S+x)e^{-x}/\epsilon,\quad
 F_q=IB^2(S+x)e^{-x}/\epsilon,\quad
 F_r=I(C-c)(x-1)e^{-x}/\epsilon,\\
 Q F_u&=\big[((S_x+1)B-B^2+c^2-C^2)(S+x)
              -(S+1)(f+Q)\big]e^{-x}/\epsilon,\\
 F_v&=\big[BJ(S+1)-IB(Q-B(S+x))\big]e^{-x}/\epsilon .
\end{align*}
Here $Q-A^2-C^2=B-B^2+c^2-C^2$ and $g=-BJ$.
At $x=1$, the tangential column has $q=1+O(\epsilon)$, whereas the
continued gauge column has $q=O(\epsilon)$. We may therefore subtract a
holomorphic multiple of the tangential column from $G_\epsilon$ so
that $q(1)=0$. The multiplier vanishes at $\epsilon=0$, so this
normalization before division by $\epsilon$ leaves $G_0$ unchanged.
As $L,x\to\infty$ with $1\le x\le L-12\log L$,
estimates~\eqref{dk:base} below give $f+Q=xB+O((1+x)(\epsilon e^x)^2)$.
The terms $(S+1)xB$ in $\epsilon e^x QF_u$ cancel, so
$QF_u=S(S+1)+O((1+x)\epsilon e^x)$. Thus
$$
 (F_y/x,F_q,F_r,F_u,F_v)
 \longrightarrow (-1/Q,0,0,S(S+1)/Q,2c(S+1)-IQ).
$$
For the limiting forced system with $q=0$, we compute the equilibrium
at infinity. Convergence to it is proved below. The equation for $y$ gives $u-y=1/Q$, the equation for $r$ gives
$Sr+(S+1)y=0$, and the equation for $u$ gives
$$
 -\Big(y+\frac1Q\Big)-y-r+\frac{S(S+1)}Q=0,\qquad\text{so that}\qquad
 \frac{1-S}{S}\,y=\frac{1-S-S^2}{Q}.
$$
Thus the limiting incoming state, that is, the limiting state before the
transition layer described next, is
$$\begin{gathered}
 y=\lambda,\quad u=\lambda+1/Q,\quad
 r=r_*=-\frac{S+1}{S}\lambda,\\
 q=0,\quad v=2c(S+1)-IQ,\qquad \lambda=\frac{S(S^2+S-1)}{Q(S-1)} .
\end{gathered}$$

The transition layer is the region near $x=L$ where $B$ increases from small
values to values close to $Q$. In this analysis $\tau=x-L$ is the
coordinate across the layer. We use the two endpoints
$x_\pm=L\pm12\log L$. The limiting equation
$dB/d\tau=B(1-B/Q)$ with $B\sim e^\tau$ as $\tau\to-\infty$ gives,
as $L\to\infty$ at fixed $\tau$,
$$
 \frac BQ\longrightarrow P(\tau)=\frac{e^\tau}{Q+e^\tau}.
$$
For bounded $\tau$, we have $f/x\to QP(1-P)$ and
$e^{-\tau}B^2\to QP(1-P)$. Since $e^{-x}/\epsilon=e^{-\tau}$,
the two gauge sources satisfy
$$
 \frac{F_u}{x}=\frac{e^{-\tau}B^2(S+1-Q)}{Q^2}+o(1)
 \longrightarrow\frac{S+1-Q}{Q}P(1-P),\qquad
 \frac{F_v}{x}\longrightarrow IQP(1-P).
$$
The integration across the layer is justified by the estimates below. In the
limit, $r$ remains constant. The homogeneous contribution to the change
in $u$ is $r$, since $f/(Qx)\to P(1-P)=P'$ and
$\int_{\mathbb R}P'(\tau)\,d\tau=1$. Here $P'$ denotes differentiation
with respect to $\tau$. At the exit $x=x_+$, where
$\tau=12\log L\to\infty$, $y-u$ and $q-v$ tend to zero.
We normalize the density column by dividing by $S(S+1)L^{S-1}$.
At $x_-$ we use this normalized column, the tangential column
and the forced difference quotient $\widetilde G_\epsilon$.
Their limiting incoming triples $(u,v,r)$ are, respectively,
$$
 (1,0,-S-1),\qquad (y_q,S+1,r_q),\qquad
 (\lambda+1/Q,2c(S+1)-IQ,r_*) .
$$
At $x_-$, the $u$ component of $G_0/\epsilon$ equals
$e^{-x_-}/\epsilon=L^{12}$. At $x_+$, all components of
$G_0/\epsilon$ are $O(L^{-11})$. Thus, at the exit we can pass
from $\widetilde G_\epsilon$ to the homogeneous column
$G_\epsilon/\epsilon$ without changing the limit. The gauge forcing adds
$((S+1-Q)/Q,IQ,0)$ to the homogeneous change. Hence the limiting exit matrix, whose columns are the limits of
$(u,v,r)$ at $x_+$ for the three normalized homogeneous columns, is
$$
 M_0=
 \begin{pmatrix}
 -S&y_q+r_q&\lambda+(S+2-Q)/Q+r_*\\
 0&S+1&2c(S+1)\\
 -(S+1)&r_q&r_*
 \end{pmatrix}.
$$
Put $w=S+1$. Subtracting $2c$ times the second column of $M_0$ from
the third and expanding along the second row, we obtain
\begin{align*}
 \frac{\det M_0}{w}
 &=r_*+w\left(\lambda+\frac{S+2-Q}{Q}\right)-2c(wy_q+r_q)\\
 &=\frac{w(w^2-Q)}{Q}-2c\left(I-\frac{2cw}{Q}\right).
\end{align*}
In the last step we used $r_*=-w\lambda/S$ and
$wy_q+r_q=(S-1)y_q-2c/Q$. Thus $Q\det M_0=wP_n(w)$, where
$$
 P_n(w)=w^3+(4c^2-Q)w-2incQ
        =w^3+\frac{11}{4}w-\frac52 in,\qquad w=1+\sigma+in .
$$
Let $p>0$ be the unique positive solution of
$$
 p^3-\frac{11}{4}p=\frac52 n .
$$
Indeed, $p$ must exceed $\sqrt{11}/2$, and the left side is strictly
increasing on that interval. The factorization
$$
 P_n(w)=(w+ip)\left(w^2-ipw+\frac{11}{4}-p^2\right)
$$
gives the remaining roots $w_\pm=(ip\pm\sqrt{3p^2-11})/2$.
There is a root with $1<\operatorname{Re}w<2$ if and only if
$$
 4<3p^2-11<16
 \quad\Longleftrightarrow\quad \sqrt5<p<3
 \quad\Longleftrightarrow\quad \frac{9\sqrt5}{10}<n<\frac{15}{2}.
$$
The positive even integers in this interval are $4$ and $6$.
For each of them, $w_+$ is a simple root of the limiting polynomial.
For $n=6$, the value of $p^3-11p/4$ at $p=\sqrt{20/3}$ is
$(47/12)\sqrt{20/3}<15$. Hence $p>\sqrt{20/3}$ and
$$
 \operatorname{Re}(w_+-1-6i)=\tfrac12\sqrt{3p^2-11}-1>\tfrac12 .
$$

\subsubsection*{Uniform estimates for the singular limit}

In this part we justify the preceding limits for each fixed positive even $n$,
uniformly on any closed disk in the strip $0<\operatorname{Re}\sigma<1$.
All constants may depend on $n$, $k$ and the disk. Set $x_\pm=L\pm 12\log L$ and
$\eta=\epsilon e^x$. For $1\le x\le x_-$, we have
\begin{align}
 B&=\eta(1+O(\eta)),&
 J&=2c+O(\eta),&
 C&=c+O(\eta^2/x),&
 \Delta&=-\eta/Q+(1/Q-2)\epsilon+O(\eta^2).
 \label{dk:base}
\end{align}
Indeed, the local solution up to $x=1$ is analytic in $\epsilon$,
with first derivatives in $\epsilon$ given by $B_\epsilon=e^x$,
$C_\epsilon=0$ and $\Delta_\epsilon=-e^x/Q+1/Q-2$ at $\epsilon=0$. Assume that $B\le2\eta$.
Integrating first the equation for $J$ and then the equation for $C$, we
obtain the stated bounds, since $\int_1^x e^{2s}\,ds/s=O(e^{2x}/x)$.
It follows that $|\Delta|\le C_0\eta$, and integration of
$(\log(B/\eta))'=-(1/Q+2/x)B-\Delta/x$ gives the stated estimate for $B$,
which is stronger than the assumption $B\le2\eta$. By continuity, this assumption holds
on the whole interval. Inserting the estimate for $B$ into the equation for
$\Delta'$, we obtain the last estimate in~\eqref{dk:base}.

We next estimate the solutions of the linear equations on $[1,x_-]$. We write
these equations as a system with respect to $d/dx$ in the coordinates
$(y,u,r,v,q)$. At $\epsilon=0$, the forward propagator from $s$ to $x$ is
bounded uniformly for $1\le s\le x<\infty$. To prove this, set $\widetilde y=y-u$ and
$U=(u,r,v)^{\mathsf T}$. The equations have the form
$$\begin{gathered}
 \widetilde y'=-\widetilde y+O(1/x)(\widetilde y,U,q),\quad
 DU=M U+O(1)\widetilde y+b_0 q,\quad Dq=0,\\
 M=\begin{pmatrix}-2&-1&0\\S+1&S&0\\0&0&-1\end{pmatrix}.
\end{gathered}$$
The coefficients multiplying $\widetilde y$ and $q$ in the second equation
are the constant vectors $(-1,S+1,0)^{\mathsf T}$ and
$b_0=(-2c/Q,I,S+1)^{\mathsf T}$, respectively.
The eigenvalues of $M$ are $-1,-1,S-1$. Since
$\sup\operatorname{Re}S<1$ on the disk, the semigroup of $M$ satisfies
$\|\exp(\ell M)\|\le C_0 e^{-\kappa\ell}$ for some
$\kappa>0$ and all $\ell\ge0$, where $\ell=\log(x/s)$ for evolution
from $s$ to $x$. For sufficiently large $s$, the supremum of $|\widetilde y|$ on
$[s,x]$ is bounded by $C_0|\widetilde y(s)|+C_0s^{-1}\sup|(U,q)|$
by variation of constants, and
the supremum of $|U|$ is bounded by $C_0(|U(s)|+|q(s)|+\sup|\widetilde y|)$.
Absorbing the resulting terms, we obtain the asserted bound.
For inhomogeneous terms in $\widetilde y'$ and $DU$ that are bounded and
converge to constants, with $q$ constant, the same estimates give
boundedness. Then $\widetilde y$ converges to the limit of the forcing in its equation
and, since all eigenvalues of $M$ have negative real parts, $U$ converges to the
corresponding equilibrium. The convergence is uniform for $\sigma$ in the disk if the
forcing
converges uniformly.

Let $\mathcal M_\epsilon(x)$ denote the coefficient matrix in $(y,u,r,v,q)$
with respect to $d/dx$. By estimates~\eqref{dk:base},
$$
 \|\mathcal M_\epsilon(x)-\mathcal M_0(x)\|\le C_0\eta,\qquad
 \int_1^{x_-}\|\mathcal M_\epsilon(x)-\mathcal M_0(x)\|\,dx=O(L^{-12}).
$$
In particular, the term $f+Q=O(x\eta)$ occurs with the factor $1/(Qx)$.
The bounded propagator and Gronwall's inequality give a uniform error
$O(L^{-12}+\epsilon)$ in the columns with analytic initial data.
For the density column, this error is still $o(1)$ after multiplication
by $L^{1-S}/(S(S+1))$, whose modulus is at most $C_0 L$.
For the difference
quotient $(G_\epsilon-G_0)/\epsilon$, inserting estimates~\eqref{dk:base} into the five
formulas for the components of $F$ shows that the forcing in the system with
respect to $d/dx$ differs from its limit at fixed $x$ by at most
$C_0(1+x)\eta$. For fixed $x$, the limiting sources in the equations for $D$ are
$$\begin{gathered}
 F_q=F_r=0,\qquad F_y=\big[-1/Q+(1/Q-2)e^{-x}\big](S+x),\\
 F_u=S(S+1)/Q,\qquad F_v=2c(S+1)-IQ .
\end{gathered}$$
In particular, $F_y/x\to-1/Q$ as $x\to\infty$.
The initial state converges at $x=1$ by analyticity, and
the normalization gives $q(1)=0$. The argument for bounded forcing in the
preceding paragraph applies, since the forcing terms in the equations for $\widetilde y'$
and $DU$ are $F_y/x-F_u/x$ and $(F_u,F_r,F_v)$, respectively. Thus the
limiting state converges to the incoming values given above. The integral of
the error in the forcing is $O(L^{-11})$, and comparison with this bounded
limiting state gives an error $o(1)$ at $x_-$. This proves all the asserted
incoming limits.

For $x_-\le x\le x_+$, we write $\tau=x-L$. The inequalities $0<J\le2c$
and $0<C\le c$ follow from the equations at $b=1/2$. As long as $B\le 2Q$, the differential equation for $\Delta$ gives
$|\Delta|\le C_0\log L$, because $\Delta'$ is bounded on this interval of length $24\log L$ and
$\Delta(x_-)=o(1)$. The equation
$$
 \frac{dB}{dx}=B\Big(1-\frac BQ-\frac{2B+\Delta}{x}\Big)
$$
then shows that $B$ is decreasing whenever $B\ge\frac32Q$ and $L$ is large, which
gives the strict inequality $B<2Q$. Put
$\varepsilon_L=(\log L)^2/L$. The reciprocal satisfies
$$
 (1/B)'=-(1-\Delta/x)/B+1/Q+2/x .
$$
Since $\int_{x_-}^{x_+}|\Delta|\,dx/x=O(\varepsilon_L)$,
the homogeneous propagator from $s$ to $x$ is
$e^{-(x-s)}(1+O(\varepsilon_L))$ for $x_-\le s\le x\le x_+$.
By estimate~\eqref{dk:base}, $B(x_-)=L^{-12}(1+O(L^{-12}))$.
Consequently,
\begin{align*}
 B^{-1}&=e^{-\tau}(1+O(\varepsilon_L))
       +(Q^{-1}+O(\varepsilon_L))(1-e^{-(x-x_-)}),\\
 B&=QP(\tau)(1+O(\varepsilon_L)).
\end{align*}
The second estimate is relative and uniform even at the incoming
end, since $e^{-(x-x_-)}=L^{-12}e^{-\tau}$. In particular,
$B\le C_0\min(e^\tau,1)$. For $\tau\le0$, integration of
$J'=-BJ/(kQ)$ from $x_-$ gives $|J-2c|\le C_0e^\tau$.
Writing $D(C-c)+2B(C-c)=B(J-2c)$ and using the nonnegative
damping, we obtain
$$
 |C(x)-c|\le |C(x_-)-c|
 + C_0\int_{x_-}^x e^{2(v-L)}\,\frac{dv}{v}
 \le C_0e^{2\tau}/x .
$$
The equation for $\Delta'$ now gives $|\Delta|\le C_0e^\tau$.
For $\tau\ge0$, integration from $x=L$ gives
$|C-c|\le C_0(1+\tau)/L$ and $|\Delta|\le C_0(1+\tau)$.
We also use that
$H(L)<0$ for large $L$ and that $B\ge Q/2$ beyond some fixed $\tau_0$.
The equation $QH'=-BH-A^2-C^2$ then implies
$|H|\le C_0(1+Le^{-\tau/2})$, and in particular $H(x_+)=O(1)$. Indeed, $H(L)=O(L)$ by the formula for $H$, and
$B/Q\ge1/2$ for $\tau\ge\tau_0$, so integration of the damped equation gives this
bound.

In the equations for $(u,v,r)$ on this interval, written with respect to
$d/dx$, the only coefficient whose integral does not vanish in the limit is
the coefficient $f/(Qx)$ of $r$. It converges locally to $P(1-P)$
and is bounded by $C_0(e^{-|\tau|/2}+L^{-1})$ by the estimates
for $B,H$. For the difference quotient, expanding the source before
estimating its terms gives the identity
\begin{align*}
 Q e^\tau F_u
 &= S(S_x+1)B+I(C-c)xB
   +\left(\frac{S+1}{Q}-1\right)xB^2\\
 &\quad +(S+1)B\Delta+B^2+(x-1)(c^2-C^2).
\end{align*}
In particular, the terms $(S+1)xB$ cancel. For $\tau\le0$,
use $B=O(e^\tau)$ and $C-c=O(e^{2\tau}/x)$. For $\tau\ge0$,
use $B=O(1)$ and $|\Delta|=O(1+\tau)$.
Together with the formulas for the other sources, this gives
$$
 \frac{|F_u|+|F_v|}{x}\le C_0(e^{-|\tau|}+L^{-1}),\quad
 \frac{|F_r|}{x}\le C_0/L,\quad
 \frac{|F_y|}{x}\le C_0,\quad \frac{|F_q|}{x}\le C_0B .
$$
On $6\log L\le\tau\le12\log L$, both $F_y/x$ and $F_q/x$
are $o(1)$ uniformly. For the homogeneous columns, all sources vanish.

We first take suprema on $[x_-,x]$.
Since $1-\Delta/x\ge1/2$, the equation
$y'=-(1-\Delta/x)y+u-Iq/x+F_y/x$ gives
$\sup|y|\le C_0(1+\sup|u|)+C_0L^{-1}\sup|q|$.
The damping $d_q=B/(kQ)+2B/x$ in the equation for $q$ may be
small on the incoming side. Nevertheless,
$$
 |q'+d_q q|\le d_q(|v|+C_0+C_0L^{-1}|y|),\qquad
 \int_{x_-}^x e^{-\int_s^x d_q(a)\,da}d_q(s)\,ds\le1 .
$$
It follows that $\sup|q|\le C_0(1+\sup|v|)+C_0L^{-1}\sup|y|$.
After absorption, both suprema are bounded by $C_0N(x)$, where
$N(x)=1+\sup_{[x_-,x]}|(u,v,r)|$. Integrating the remaining three
equations now gives
$$
 N(x)\le C_0+C_0\int_{x_-}^x
   \big(L^{-1}+e^{-|s-L|/2}\big)N(s)\,ds .
$$
The integral of the coefficient is bounded independently of $L$.
Gronwall's inequality proves uniform boundedness on the whole layer.
Consequently, $r=r(x_-)+O((\log L)/L)$ throughout the layer.
For each fixed $T>0$, the integrals of $|f|/(Qx)$, $|F_u|/x$ and
$|F_v|/x$ over the part with $|\tau|>T$ are bounded by
$C_0(e^{-T/2}+(\log L)/L)$. Thus we can first pass to the limit
on $[-T,T]$ and then let $T\to\infty$ to obtain the stated changes
in $u,v$. On $6\log L\le\tau\le12\log L$, we have $u',v'=o(1)$
and $B\ge Q/2$. Subtracting $u'$ and $v'$ from the equations for $y'$ and
$q'$, we obtain
\begin{align*}
 (y-u)' +(y-u)&=\Delta y/x-Iq/x+F_y/x-u',\\
 (q-v)' +d_q(q-v)&=(IB^2 y-2Bv)/x+F_q/x-v'.
\end{align*}
Both right-hand sides tend uniformly to zero. The damping rates
are at least $\min(1,1/(2k))$ and the interval has length $6\log L$.
Thus $y-u,q-v=o(1)$ at $x_+$ for each fixed $k>0$. Finally,
$G_0(x_+)/\epsilon=O(L^{-11})$ at the exit of the layer. Hence the homogeneous
column $G_\epsilon(x_+)/\epsilon$ has the same limit as
$\widetilde G_\epsilon(x_+)$, and we use the homogeneous column
in the determinant below.

\subsubsection*{Transfer from the exit of the layer}

At $x_+$, the three normalized columns satisfy
$(a,q,z)=(Qu,v,u+r)+o(1)$ uniformly on the disk, since $B\to Q$,
$y-u\to0$ and $q-v\to0$. Hence their projected determinant in
$(a,q,z)$ is $Q\det M_0+o(1)=wP_n(w)+o(1)$.
For $n=4,6$, let $\mathcal B_n$ be a small closed disk about
$w_+-1-in$ in the $\sigma$-plane. We choose the disks disjoint and
contained in $0<\operatorname{Re}\sigma<1$, each containing only the
specified simple zero of the corresponding $wP_n(w)$. We take
$\mathcal B_6$ inside $\operatorname{Re}\sigma>1/2$. Since the two
frequencies use the same base profile, we may take $L$ sufficiently
large for both disks. All basis changes have nonzero holomorphic
determinants there. By Rouch\'e's theorem, the projected determinant
at $m=M=x_+/Q$ has winding number one on each corresponding boundary.
Moreover, $h/m=Qu-By$ and $kj/m=v-q$ tend to zero for the normalized
columns. On $\partial\mathcal B_n$, the projected matrix has a uniformly
bounded inverse. Hence $Z=o(M)X$ at $m=M$ for all regular solutions as
$L\to\infty$, uniformly on $\partial\mathcal B_n$, where
$$
 X=\max(|a|,|q|,|z|),\qquad Z=\max(|h|,|j|).
$$

In choosing $L$, we also require $\epsilon=e^{-L}<1/32$ and
$$
 k\ne\frac{n}{n+2+4(n+1)\epsilon/(1-2\epsilon)}
 \qquad(n=4,6).
$$
Each condition excludes at most one value of $\epsilon$. In particular,
$L$ can be arbitrarily large and $\epsilon$ arbitrarily small. We now
fix $L$ and increase $b$ slightly above $1/2$, keeping
$\alpha=b-\epsilon$. For this continuation we need only a finite
mass interval at $b=1/2$. In the construction of Lemma~\ref{ang:shoot},
the ratios of radii and the integration measure can be written as
$$
 s(m)/s(u)=\exp\left(\int_u^m B(v)\,\frac{dv}{v}\right),
 \qquad ds/s=B(m)\,dm/m .
$$
Since $B=\epsilon+O(m)$ uniformly for $b$ close to $1/2$, the
homogeneous integral equations are contractions at a common small
mass $m_*$, with $\epsilon$ fixed. At $b=1/2$, evaluate the three normalized homogeneous columns
in these free coordinates at $m_*$. The resulting matrix is
holomorphic and invertible on each corresponding disk, including
the zero of the projected determinant at $M$, since the full
columns are independent and the center coordinates are an
isomorphism. Keeping this matrix fixed as $b$ varies and solving
up to $M$ gives bases holomorphic in $\sigma$ and continuous in $b$. This argument does not require
a normalization of the radius at infinity for $b=1/2$. The projected determinants
therefore remain nonzero on the two boundaries and retain their
winding numbers. The ratio $Z/(MX)$ on both boundaries can be made as
small as desired, first by choosing $L$ large and then by restricting
$b$ to a common interval $(1/2,b_*)$.

For all such parameters, the profile coefficients $A,C,H,J$ are
uniformly bounded for $m\ge M$, with
$B\ge3/8$. At the exit of the layer, $A\to1/2-Q=-3/4$, $H$ is bounded
and negative, $C\le c$ and $J\le2c$ for $b=1/2$. On the upper faces
$A=1/8,H=1/4,C=c+1,J=2(c+1)$, the vector field points inward or
is tangent for small $\delta$ by system~\eqref{ode}, and
for the lower bounds we may use the faces
$A=-K,H=-2K$ of Proposition~\ref{prop:profile-map} with fixed large $K$.
The functions $C$ and $J$ remain positive.
The last two homogeneous equations and the kinematic and density
rows imply, for some $\kappa>0$ depending only on $k$,
$$
 DX\ge-C_0(X+Z),\qquad DZ\le-\kappa m Z+C_0(Z+mX).
$$
Here the norm inequalities hold almost everywhere since the maximum
of finitely many locally Lipschitz functions is locally Lipschitz.
For $X>0$, write $R=Z/X$ locally in this comparison. The ratio satisfies
$DR\le-\kappa m R+C_1(m+R+R^2)$.
Choose $K_1\ge8C_1/\kappa$, $0<\eta_1\le\kappa/(8C_1)$
and $M\ge8C_1/\kappa$. Then
$DR\le-\kappa mR/2$ on $K_1\le R\le\eta_1m$, also for
upper one-sided derivatives of the ratio of the maximum norms.
This follows by bounding $C_1m$, $C_1R$ and $C_1R^2$ separately
by $\kappa mR/8$.
We may require $K_1\le\eta_1M$ in the choice of $L$.
On the disk boundary, any nonzero regular solution satisfies
$X(M)>0$ and $R(M)<\eta_1M$. As long as $X>0$ and $R\le\eta_1m$,
we have $dR/dm\le-\kappa R/2$ almost everywhere on $\{R>K_1\}$.
Integrating the inequality for the positive part gives
$$
 (R(m)-K_1)_+\le (R(M)-K_1)_+ e^{-\kappa(m-M)/2}.
$$
Thus $R(m)\le\max\{K_1,R(M)\}<\eta_1m$ for $m>M$. Integrating
$D\log X\ge-C_0(1+R)$ and using $R(M)/M<\eta_1$ gives
$$
 X(m)\ge X(M)e^{-2C_0\eta_1/\kappa}
           (m/M)^{-C_0(1+K_1)} .
$$
These estimates exclude a first contact with $R=\eta_1m$ or a first
zero of $X$, so they hold on $[M,\infty)$. The constants depend only
on $k$, $n$ and the disk.

For $b>1/2$, Lemma~\ref{ang:shoot} gives locally uniform convergence
of the normalized projections
$(m^{1-\sigma}a,m^{1-\sigma}q,m^{-\sigma}z)$.
If the limiting projection had a nontrivial kernel at some point of the
boundary of the disk, the corresponding nonzero regular solution would be
rapid, contrary to the lower bound. Hence the determinants for $M\le
m\le\infty$ form a homotopy of nonvanishing loops. The normalization at mass
$M$ contributes the factor $M^{2-3\sigma}$, whose winding number is zero.
Here the convergence as $m\to\infty$ is used on the closed disks
for each fixed $b>1/2$, after $L$ and $b$ have been chosen. Thus, for each
$n\in\{4,6\}$, the determinant of the limiting projection has winding number
one on $\partial\mathcal B_n$. By Lemma~\ref{ang:det},
$\mathcal D_n$ has exactly one zero $\sigma_n$ in $\mathcal B_n$,
counted with multiplicity. Hence this zero is simple. Since $d=\epsilon$ and
$1/\epsilon>6$, the parameter restrictions above give the nonvanishing
of both variations by the last argument in Section~\ref{sec:modes}.
\end{proof}

\subsection{Expansion near a circle}\label{sec:circle}

We choose $d_0=b-\alpha=\epsilon$ in Proposition~\ref{ev:mode}
so that $(\gamma-1)(1/d_0-2)>15/4$. This condition holds automatically for
$\gamma>9/8$, since $d_0<1/32$. We then take $b>1/2$ so close
to $1/2$ that $\gamma\delta<1$. We use $\zeta=0$
in formula~\eqref{profile:reconstruct} and $\varrho=1/2$ in
Lemma~\ref{odd:shoot}.

Write $r_c=(x_1^2+x_2^2)^{1/2}$ and let $\mathcal C=\{r_c=1,\ x_3=0\}$. In a
small tube around $\mathcal C$, that is, the set of points whose distance to
$\mathcal C$ is less than a small constant, we use the transverse coordinates
$\xi'=(r_c-1,x_3)$ and the polar angle $\phi$ about the
third axis. The volume element is $(1+\xi'_1)\,d\xi'\,d\phi$.
We use an axisymmetric comparison velocity that has only radial and vertical
components in cylindrical coordinates. The compactness argument below does not
require any symmetry. Set
$$
 Y=t^{-b}\xi',\qquad r=t^{-\delta}\mathcal R,\quad
 v=t^{b-1}\mathcal V,\qquad \omega=1-\gamma\delta>0,\quad \tau=\log t .
$$
Here $r$ and $v$ are the comparison density and velocity, and
$\mathcal R$ and $\mathcal V$ are their scaled fields in $(\tau,Y)$.
The two components of $\mathcal V$ are in the radial and vertical
directions, respectively. We write $a_t=t^b/(1+t^bY_1)=t^b/r_c$
for the curvature coefficient at time $t$ and set
$\mathfrak D=\partial_\tau+(\mathcal V-bY)\cdot\nabla_Y$.
Let $\mathcal L_2=k\Delta_Y+(1-k)\nabla_Y\operatorname{div}_Y$,
and let $\mathcal V_1$ and $\partial_1$ denote the radial component and the
derivative in $Y_1$. The dimensionless residuals are
\begin{equation}\label{circ:res}
\begin{aligned}
 \mathfrak c&=\mathfrak D\log\mathcal R+
        \operatorname{div}_Y\mathcal V+a_t\mathcal V_1-\delta,\\
 \mathfrak p&=\mathcal L_2\mathcal V+
 a_t[k\partial_1\mathcal V+(1-k)\nabla_Y\mathcal V_1]
 -a_t^2\mathcal V_1(1,0)\\
 &\quad -t^\omega\nabla_Y\mathcal R^\gamma
 -\mathcal R[(b-1)\mathcal V+\mathfrak D\mathcal V] .
\end{aligned}
\end{equation}
Indeed, the cylindrical divergence adds $v_1/r_c$ to the planar
divergence. The vector Laplacian and the gradient of the divergence
both contribute $-v_1(1,0)/r_c^2$, with first-order corrections
$r_c^{-1}\partial_{\xi'_1}v$ and $r_c^{-1}\nabla_{\xi'}v_1$,
respectively. Since $\partial_t+v\cdot\nabla_{\xi'}=t^{-1}\mathfrak D$
and $t^{1+b}\nabla_{\xi'}r^\gamma=t^\omega\nabla_Y\mathcal R^\gamma$,
the physical logarithmic
continuity error, that is, the error in the continuity equation divided by the
density, is $t^{-1}\mathfrak c$, and the additive force error
is $t^{-1-b}\mathfrak p$. We evaluate the logarithmic residual $\mathfrak c$
only where $\mathcal R>0$ and set it equal to zero at the moving
center. There the continuity equation in its original form follows from the
$C^1$ regularity proved in Proposition~\ref{realize}.

We use the chart \eqref{odd:chart} with $x'=\xi'$ and set
$\mathcal R\circ\Phi_t=R e^z$, $\mathcal V\circ\Phi_t=V+U$.
Thus the pullback of $\nabla_Y$ involves the inverse transpose of the spatial
Jacobian matrix, and the transport vector in the variable $y$ is
$$
 (\partial_y\Phi_t)^{-1}
 [V+U-b\Phi_t-\partial_\tau\Phi_t].
$$
Let $(U_1,z_1)$ denote the rapid mode for the fourth harmonic in
Proposition~\ref{ev:mode}, including its angular factor
$e^{4i\vartheta}$, and set $\sigma_*=\sigma_4=\lambda+i\beta$,
where $\lambda=\operatorname{Re}\sigma_4>0$ and
$\beta=\operatorname{Im}\sigma_4$.

\subsubsection*{Matching the algebraic terms at infinity}
For large $s=|y|$, the chart is the identity. For each real $p$,
we denote by $\mathcal S_p$ the
class of functions which, for large $m$, are of the form $m^p$ times a
function of $1/m$ smooth up to $1/m=0$. This class is preserved by
$D_s=B^{-1}D$ and contains all rapid functions. In particular,
$\mathcal S_{p-j}\subseteq\mathcal S_p$ for each nonnegative integer $j$,
and a product of functions in $\mathcal S_p$ and $\mathcal S_q$
belongs to $\mathcal S_{p+q}$. The assertions on growth apply
to each angular coefficient.

\begin{lemma}\label{circ:tail}
Consider \eqref{ang:system}, including the case $n=0$, with exponent
$\kappa>0$, where $\kappa$ is replaced by $\kappa+\partial_\tau$ when it acts
on coefficients polynomial in $\tau$. Suppose that the sources satisfy the
assumptions at the center of Lemma~\ref{odd:shoot},
that their coefficients of degree zero in $\tau$ belong to $\mathcal
S_{\kappa-1}$ at infinity, and that their coefficients of positive degree in
$\tau$ are rapid. Then there is a fixed-coordinate solution with
the center conditions of Lemma~\ref{odd:shoot} whose coefficients
of degree zero satisfy
$$
 (a,q,h,j)\in\mathcal S_{\kappa-2},\qquad
 z\in\mathcal S_{\kappa-1}
$$
and whose coefficients of positive degree are rapid.
After recentering by Lemma~\ref{odd:shift}, the coefficients solve
the pulled-back equations with the chart variation included. They
have the same expansion at infinity and bounded logarithmic density
correction at the center.
\end{lemma}
\begin{proof}
We first match the sources of degree zero in $\tau$ for large $m$. In the variables $u,v$ of system~\eqref{ev:tail} with the angular matrix of
Lemma~\ref{ang:shoot}, the system is
$$
 \begin{aligned}
 u'&=m^{-2}M_1u+m^{-1}M_2v+(0,0,m^{-1-\kappa}F_0),\\
 v'&=-D_0v+m^{-1}(M_3u+M_4v)+m^{-\kappa}(F_1,F_2/k).
 \end{aligned}
$$
We call $u$ the slow variables and $v$ the fast variables, since only $v$ is damped
at a rate that does not tend to zero.
Here $D_0=\operatorname{diag}(b,b/k)$, primes denote derivatives with respect
to $m$, and the $M_i$ are smooth in $1/m$ by
Proposition~\ref{prop:profile-map}. The sources have orders
$m^{-2}$ and $m^{-1}$. Write $u\sim\sum_{j\ge1}u^{[j]}m^{-j}$ and
$v\sim\sum_{j\ge1}v^{[j]}m^{-j}$. At order $m^{-j}$, the fast
equation determines $v^{[j]}$ from lower coefficients by inversion
of $D_0$. At order $m^{-j-1}$, the slow equation then determines
$u^{[j]}$ by division by $-j$. Since the angular change of variables
subtracts a constant linear combination of $u_1,u_2$ from
$m^{1-\kappa}(h,j)$, the four coefficients $a,q,h,j$ start at
order $m^{\kappa-2}$ and $z=m^\kappa u_3$ at order $m^{\kappa-1}$.
By the one-point case of Whitney's extension theorem
\cite[Theorem~I, p.~65]{Whitney}, we realize these jets by smooth
functions of $1/m$, cut off away from infinity. We then
redefine $h=(D_s+2)a+in q$ and $j=(D_s+2)q-in a$.
The errors caused by this redefinition and the remaining errors are rapid,
since they vanish to arbitrary order after removal of fixed powers. The rapid
remainder, including all terms of positive degree in $\tau$, is obtained
from Lemma~\ref{odd:shoot} in fixed coordinates.
The recentering in Lemma~\ref{odd:shift} leaves this expansion
unchanged for $s\ge2$.
\end{proof}

\subsubsection*{Formal solution and its two scales}
We construct a formal series whose terms are indexed by integers $j,l,p,q\ge0$
with positive sum. Let $w\in\mathbb C$ denote the amplitude of the fourth mode
$(U_1,z_1)$, that is, the coefficient with which this mode enters the series. The
terms contain the factors
\begin{equation}\label{circ:series}
 w^p\bar w^q t^\kappa,\qquad
 \kappa=jb+l\omega+p\sigma_*+q\bar\sigma_* .
\end{equation}
Here $j$ counts the powers of $t^b$ due to the curvature and $l$ counts the
powers of $t^\omega$ due to the pressure. The indices $p,q$ count
the copies of the growing mode and its conjugate, respectively.
In this indexing, $q$ is an integer, whereas $q(s)$ denotes a velocity
coefficient in the radial equations. Terms with different indices are
treated separately even if their exponents coincide. At each order, the
coefficients are polynomials in $\tau$ with finitely many angular harmonics.
The spatial fields with indices $p,q$ interchanged are complex conjugates of
each other. For $p=q$, the reconstructed fields are real, with conjugate
Fourier coefficients at opposite frequencies. We call $\operatorname{Re}\kappa$ the real order of a term. There are finitely many
terms below any given real order.
At the index $(0,0,1,0)$, we prescribe the growing mode $(U_1,z_1)$, and at
$(0,0,0,1)$ its conjugate. These two terms form the leading pair. By expansion~\eqref{ang:center} with $n=4$ and $a_*=0$,
$U_1=O(s^{5/2})$ at zero, so the displacement vanishes at this order.

At any other index, let $c_*,p_*$ be the coefficients of the pulled-back
residuals \eqref{circ:res} formed with the terms of strictly
smaller real order. Curvature and pressure increase that order by
at least $b$ and $\omega$, respectively. The new unknowns enter
through the linearized pressureless planar system and the chart
variation \eqref{odd:gauge}. Thus the sources in system~\eqref{ang:system}
at frequency $n$ are
$$
 F_0=[c_*]_n,\qquad
 (F_1,F_2)=-B[(p_*\cdot y,p_*\cdot y^\perp)]_n ,
$$
where $[\,\cdot\,]_n$ denotes the $n$th Fourier coefficient,
$[F]_n=(2\pi)^{-1}\int_0^{2\pi} F(\vartheta)e^{-in\vartheta}\,d\vartheta$,
taken componentwise for vector-valued $F$.
Indeed, the linear logarithmic residual contains $-Dz$, whereas the
two projected viscous terms contain $Dh$ and $kDj$ with positive
signs. The required bounds at the center were proved in Section~\ref{sec:odd}.

For the common series, which consists of the terms with $p+q=0$ and does not depend
on $w$, we verify the hypotheses at
infinity of Lemma~\ref{circ:tail} by induction. At order $Nb$ in $t$, with
$N\ge1$ an integer, $a_t$ contributes $(-Y_1)^{N-1}$ and $a_t^2$ contributes a
multiple of $Y_1^{N-2}$ for $N\ge2$. Thus the divergence and the
projected viscous terms contribute $s^N\in\mathcal S_{Nb}$ times
a velocity coefficient or its logarithmic or angular derivatives.
Indeed, projection restores the power of $s$ lost to differentiation.
The resulting products belong to $\mathcal S_{\kappa-1}$ on the
profile and $\mathcal S_{\kappa-2}$ on any previous correction.

For two previous orders $\kappa'+\kappa''=\kappa$, velocity and
logarithmic density coefficients have orders $\kappa'-2$ and
$\kappa''-1$, respectively. Their transport product has order
$\kappa-3$. In the projected inertia, the factor $m e^z$ gives
orders $1+(\kappa'-2)+(\kappa''-2)=\kappa-3$ for two velocities
and $\kappa-2$ for a mixed product. Two density factors multiply
$m(f,g)\in\mathcal S_{-1}$, which gives order $\kappa-3$. Each further factor
lowers the order by one. The pressure contributes
$t^\omega B(D_s,\partial_\vartheta)(R^\gamma e^{\gamma z})$,
where $R^\gamma\in\mathcal S_{\omega-1}$ because $R\in\mathcal S_{-\delta}$ and
$-\gamma\delta=\omega-1$. All orders obtained in this way
differ from the required order by nonnegative integers, because each
lower-order coefficient contributes a loss of one or two integer powers of
$m$. Terms of positive degree in $\tau$ contain a rapid factor, and the terms
due to the chart are supported in $s\le2$. This completes the induction for
the common series.

For $p+q>0$, all sources beyond the prescribed mode contain a previous
amplitude term and are rapid. Hence Lemma~\ref{odd:shoot} applies directly,
with recentering. The exponents of these terms, except for the leading pair,
have real part at least $\lambda+2\eta$ by formula~\eqref{circ:series},
where $\eta=\frac12\min(b,\omega,\lambda)>0$.

\subsubsection*{Realization and correction of the time derivatives}

\begin{proposition}\label{realize}
On a fixed small tube and for each amplitude $w\in\mathbb C$, there exist real
comparison fields for sufficiently small positive times, with traces
\eqref{profile-traces} in the variable $\xi'$. For every $N$, their
residuals satisfy
$$
 \|\mathfrak c(t)\|_\infty+\|\mathfrak p(t)\|_\infty=O_N(t^N).
$$
They extend smoothly near every $(0,x)$ with $x\notin\mathcal C$
in the tube. For positive
times, the functions $r,r^{\gamma-1},v$ are of class $C^1$, and $v$ has locally
bounded second spatial derivatives. At the same $Y=t^{-b}\xi'$, the differences between the fields
for two fixed amplitudes $w,\widetilde w$ satisfy
\begin{equation}\label{ring:diff}
 \begin{aligned}
 \mathcal R_w-\mathcal R_{\widetilde w}
 &=2\operatorname{Re}((w-\widetilde w)t^{\sigma_*}R z_1)
                  +O(t^{\lambda+\eta}),\\
 (\mathcal R\mathcal V)_w-(\mathcal R\mathcal V)_{\widetilde w}
 &=2\operatorname{Re}((w-\widetilde w)t^{\sigma_*}R(U_1+z_1 V))
                  +O(t^{\lambda+\eta}).
 \end{aligned}
\end{equation}
Each error term is bounded on the entire rescaled tube by
$C_jt^{\lambda+\eta}(1+|Y|)^{-j}$ for every $j\ge0$. The profiles
on the right-hand side are evaluated at the unshifted variable $Y$.
\end{proposition}

\begin{proof}
Choose a smooth positive function $M(s)$ equal to one on $s\le2$
and equal to $m(s)$ for $s\ge s_0$ sufficiently large. We sum the formal
solution with cutoffs in $P=tM(s)$ and the displacement with
cutoffs in $t$.

For bounded $s$, we use the center seminorms of Section~\ref{sec:odd}
and the usual $C^j$ seminorms away from zero. For large $s$, we use the two
independent variables $P,h$, where $h$ now denotes reciprocal mass,
$$
 P=tm(s),\qquad h=1/m(s),\qquad t=Ph,\quad
 |\xi'|=P^b S(h),\quad S(h)=s/m^b .
$$
Here $S$ is smooth and positive at $h=0$. By Lemma~\ref{circ:tail},
the scalar components $(a,q,z)$ of a common term of order $\kappa$
and degree zero in $\tau$ are $P^\kappa(h^2,h^2,h)$ times
componentwise smooth functions of $(h,\vartheta)$ up to $h=0$.
The terms of positive degree have additional powers of $\log P$, with
coefficients flat in $h$,
since powers of $\log h$ are absorbed by rapid decay.
For every amplitude-dependent term, the coefficients are flat in
$h$ as well. As seminorms, we take the suprema of the derivatives with respect
to $\partial_h$, $\partial_\vartheta$ and $P\partial_P$ after componentwise
division by $(h^2,h^2,h)$. For the flat terms, we also include the
weights $h^{-j}$ for every integer $j\ge0$. These seminorms are finite
for each individual coefficient after removal of the scalar
powers and logarithms of $P$.

In the common series and in the amplitude-dependent series separately, we group
the terms by increasing real order $\rho_i$. We multiply group $i$ by
$\chi_0(P/P_i)$, where $\chi_0$ is smooth, equal to one near zero
and to zero on $[1,\infty)$. For the displacement, we use $\chi_0(t/P_i)$
and restore the constant velocity as in Section~\ref{sec:odd}.
Since $P=t$ for $s\le2$, the extra terms from differentiating the
displacement cutoff are supported there and preserve the exact
drift at zero.

We choose $P_i\downarrow0$ so that, for $|w|\le i$, the first $i$ seminorms
of the cut-off group, including the extra terms and the first $i$
logarithmic time derivatives, are bounded by $2^{-i}P^{\rho_i/2}$
for large $s$. On $s\le s_0$ and for the displacement, we require
the bound $2^{-i}t^{\rho_i/2}$, using $P\asymp t$ in that region. This choice
is possible, since each group has finitely many powers of $\log P$, and for
large $s$ the cutoff
is independent of $h$ at fixed $P$. The sums are locally finite for
$t>0$. Given any fixed seminorm, amplitude and $N$, the tail is
$O(P^N)$ since $\rho_i/2>N$ for all large $i$. The finitely many
earlier cutoffs equal one for sufficiently small $P$. In particular,
the common series is summed identically for all amplitudes.

For bounded $s$, the resulting residuals are flat in $t$, that is, $O(t^N)$ for
every $N$. Indeed, by the estimates at the center and the exact cancellation
of the constant drift, the products in formulas~\eqref{circ:res} preserve the
expansions. At the center, $R\asymp s^{1/d_0-2}$ with $d_0<1/32$.
Since $(\gamma-1)(1/d_0-2)>15/4$, for $a=1$ and $a=\gamma-1$
the spatial gradient of $R^a e^{az}$ is
$O(s^{a(1/d_0-2)-1})$ and hence tends to zero. The same bound holds
for $\partial_t(R^a e^{az})$ at fixed physical position on compact
positive time intervals, since the chart velocity is bounded there. The
Cartesian velocity has the expansion \eqref{odd:jet}. This gives the stated
regularity. In particular, the equations contain no distribution concentrated
at the moving center.

For large $s$, we have $r=P^{-\delta}\widehat R$ and
$v=P^{b-1}\widehat V$ with $\widehat R$ bounded away from zero
on a sufficiently small tube. The functions $\widehat R$ and $\widehat V$ have
the expansions just described and are smooth up to $h=0$ for each $P>0$, with
bounded derivatives under $P\partial_P,\partial_h$ and
$\partial_\vartheta$. Indeed,
$m^\delta R$, $mA$, $mC$ and $S(h)$ are smooth up to zero.
More explicitly, on this region $Y=y$ and
$$
 \widehat R=m^\delta R e^z,\qquad
 \widehat V=S(h)\big[m(A+a)e_s+m(C+q)e_s^\perp\big],
 \qquad e_s=y/s ,
$$
where $a,q$ are the summed coefficients in $U=a y+q y^\perp$,
including their angular factors. Thus the factors $h^2$ in
$a,q$ leave a factor $h$ in the velocity correction.
At $h=0$, all corrections to $\widehat R$ and $\widehat V$ vanish, which gives
the required traces. Moreover, $D\log s=B$ implies $b-hS'(h)/S(h)=B$.
Differentiating $t=Ph$ and $|\xi'|=P^bS(h)$, we obtain
$$
 \left.\partial_t\right|_{\xi'}=
 \frac{b\partial_h-(S'/S)P\partial_P}{PB},\qquad
 \left.|\xi'|\partial_{|\xi'|}\right|_t=
 \frac{P\partial_P-h\partial_h}{B}.
$$
Since $B\to b$ and $S(0)>0$, each physical time derivative produces a factor
$P^{-1}$ and each spatial derivative a factor $P^{-b}$, with smooth
coefficients multiplying the derivatives displayed above and
$\partial_\vartheta$. Consequently, the physical logarithmic
continuity and momentum errors, multiplied by $P$ and $P^{1+b}$,
respectively, are smooth in $h$ and have expansions in $P$.
The pressure contributes the factor $P^\omega$, and the geometric factors are
smooth functions of $P^b S(h)\cos\vartheta$.
All coefficients of these expansions vanish. To see this, we fix $h>0$ and
substitute $t=Ph$ in the formal equations, which have already been solved.
After grouping equal exponents, the resulting polynomials in $\log P$ vanish
identically, and by continuity the same holds at $h=0$ together with all
derivatives. Thus, for every $N$, the two physical
errors are $O(P^N)$, also after any fixed number of physical derivatives,
since arbitrarily many terms of the expansion may be used. These statements
hold up to $t=0$ away from the circle.

On a fixed tube, $P$ need not tend to zero as $t\to0$. We therefore
correct the time derivatives of $(\log r,v)$ at $t=0$. Away from
$\xi'=0$, these are determined recursively by the equations, since
the initial density is positive. The differences from the summed
jets are flat at $\xi'=0$ with all spatial derivatives.
Indeed, the fields agree initially and $P\asymp|\xi'|^{1/b}$ at
$t=0$. At every subsequent differentiation, each difference contains
a derivative of the flat residual or an earlier jet difference.
All other factors, including derivatives of the reciprocal density,
grow at most polynomially in $1/|\xi'|$. The jet differences are
independent of the amplitude by flatness of the amplitude terms in $h$.

On a smaller closed tube, we prescribe the required jet differences
on $t=0$ and the zero jet on $\xi'=0$.
The jet on the first face includes all spatial derivatives of
each prescribed time derivative, extended by zero at $\xi'=0$. These jets satisfy Whitney's
compatibility conditions by Taylor's formula on each face and
flatness at the intersection, since the distance between
$(0,\xi')$ and $(t,0)$ is at least $|\xi'|$.
By Whitney's extension theorem \cite[Theorem~I, p.~65]{Whitney}, the
correction is smooth, and each mixed derivative is $O_N(|\xi'|^N)$
uniformly for small $t$. We multiply it by a cutoff in
$t/|\xi'|^{1/b}$ equal to one near zero and supported where $s\ge s_0$,
and add the product to $(\log r,v)$. The cutoff preserves the
prescribed jets for $\xi'\ne0$ and the estimates in $P$, since
its derivatives are bounded by fixed powers of $1/|\xi'|$.
Indeed, there $|\xi'|\asymp P^b$ and the cutoff depends only on
$hS(h)^{-1/b}$. Every derivative of the correction is still
$O(P^N)$ for every $N$. The same holds for the change of the
physical residuals, since the uncorrected fields, the reciprocal
density and their derivatives grow at most as fixed powers of
$1/P$.
For $s\ge s_0$, all physical time derivatives of the residuals
are now uniformly bounded and vanish at $t=0$. Taylor's formula
at fixed $\xi'$ gives $O_N(t^N)$ uniformly, since the segment to
$t=0$ stays in this region. For $s<s_0$, the correction vanishes.

To prove estimates~\eqref{ring:diff}, we first work in the pulled-back variables
on bounded sets. The leading pair has zero displacement. The common
corrections and displacement are $O(t^{2\eta}(1+|\log t|)^j)$ for
some $j$, while all later amplitude-dependent terms are
$O(t^{\lambda+\eta})$. In particular, the two displacements differ
by $O(t^{\lambda+\eta})$, as do the two inverse charts by their
uniform Lipschitz bounds.
We can therefore compare both pairs in a single chart with that error,
using the uniform first derivative bounds on the density and momentum.
Evaluating the leading pair at $Y$ instead of $\Phi_t^{-1}(Y)$ introduces an error
$O(t^{\lambda+2\eta}(1+|\log t|)^j)$ by the same bounds on
$Rz_1$ and $R(U_1+z_1V)$.

For large $s$, the common corrections are $O(P^\eta)$ in
$\widehat R,\widehat V$, including the corrections of the time
derivatives. The latter are independent of the amplitude. In the
difference, every such term contains a rapid factor from an amplitude
term. After removing the leading pair, the resulting errors are
$O_J(P^{\lambda+\eta}h^J)$ for every $J$, since the coefficients of
the amplitude terms are flat in $h$. This gives the asserted weights
by $t=Ph$ and $1+|Y|\asymp h^{-b}$.
\end{proof}

\subsection{Compatible data at the vacuum boundary}\label{sec:edge}
For the local constructions in both systems, we write $\rho$ for the
physical density divided by $\nu$ and divide the equations by $\nu$
to normalize the longitudinal viscosity. We write $p_c$ for the
resulting cold pressure, with coefficients $A_j=a_j\nu^{\gamma_j-1}$,
and use $\varepsilon,\chi$ from formula~\eqref{eq:coeff}. Thus $\chi$
again denotes the normalized heat conductivity. For the barotropic
problem we set $\varepsilon=0$ and omit the thermal equation and
all terms involving the thermal energy. For the global construction
we apply the same lemma in the units $a=\nu=1$, so
$p_c(\rho)=\rho^\gamma$.

\begin{lemma}\label{edge}
Consider finitely many circles with disjoint closed tubes about them,
and let the ball $B_{R_o}$ contain these tubes in its
interior. Fix $\eta>0$ and, in the thermal case, a boundary value $e_b>0$ of the
specific thermal energy.
There exist smooth radial data in a thin inner collar of the
sphere $|x|=R_o$, that is, in a set $R_o-h_0<|x|<R_o$ with small $h_0>0$,
with $\rho_0=\eta\exp(-1/(R_o-|x|))$ and, in the thermal case,
$e_0\ge e_b/2$. The fields $\rho,u,e-e_b$ and all their formal
time derivatives at $t=0$, which are determined recursively by the equations, extend
smoothly by zero across the sphere. They admit smooth comparison fields with these jets,
positive density inside the collar and $e\ge e_b/2$ in the
thermal case. The residual of the continuity equation divided by the density, which
we call the logarithmic mass residual, and the residuals of the momentum and
thermal equations, which are not divided by the density, are $O(t^j)$ uniformly there
for every $j$, together with any fixed number of derivatives.
\end{lemma}

\begin{proof}
Set $r=|x|$, $h=R_o-r$, $E=e^{-1/h}$, $D=r\partial_r$ and
$$
 \rho=\eta E e^Z,\qquad u=xW,\qquad e=e_b+F,\qquad Z(0,r)=0 .
$$
Here $h$ is the inward distance to the boundary, $D$ is the
logarithmic radial derivative in $r$, and $Z$ is the correction
to the initial logarithmic density. The velocity has radial component
$rW$ and $F$ is the deviation of the specific thermal energy from $e_b$.
For $a>0$, let $\mathcal A_a$ denote the class of functions of $r$
whose derivatives of every order, including order zero, are $O(h^{-N}E^a)$, where $N$ may
depend on the derivative. Products add indices, differentiation
preserves them, and every function in $\mathcal A_a$ is flat at $h=0$. Both $D(D+3)$
and $D(D+1)$ have right inverses preserving each $\mathcal A_a$.
Indeed, we may integrate the factors successively with zero terminal
values at $R_o$. Their kernels are bounded on $0<h<R_o/2$ and
$\int_0^h y^{-N}e^{-a/y}\,dy=O(h^{-N'}e^{-a/h})$.

The velocity is a gradient field. Using
$\operatorname{div}(xW)=(D+3)W$,
$r^2\nabla\operatorname{div}(xW)=xD(D+3)W$ and
$r^2\Delta F=D(D+1)F$, we obtain
\begin{equation}\label{gen:collar}
\begin{aligned}
 Z_t&=-(3+D)W-WD(\log E+Z),\\
 D(D+3)W&=D[p_c(\rho)+\varepsilon\rho(e_b+F)]
       +r^2\rho(W_t+W^2+WDW),\\
 \chi D(D+1)F&=r^2\rho[F_t+WDF+
       \varepsilon(e_b+F)(D+3)W]-r^2\Phi(xW).
\end{aligned}
\end{equation}
Here $\Phi(xW)=\Phi_{\rm ph}(xW)/\nu$ denotes the normalized
viscous heating evaluated at the velocity field $u=xW$.
We start with zero formal time series for $W,F$. At each iteration
we compute $Z$ recursively from the first equation and apply the two
right inverses coefficientwise to the other right-hand sides.
This iteration is on the entire sequence of coefficients. In
particular, if $W=\sum_{j\ge0} W_j(r)t^j$, then the term $W_t$
uses $(j+1)W_{j+1}$ from the preceding iterate at order $j$.
The same convention applies to $F_t$.

All coefficients remain in $\mathcal A_1$. If two inputs differ
coefficientwise in $\mathcal A_q$, $q\ge1$, then their $Z$ coefficients
also differ in $\mathcal A_q$, since $D\log E=O(h^{-2})$ with
polynomially bounded derivatives. Their outputs differ in
$\mathcal A_{q+1}$. Indeed, each pressure and inertia term
contains $E^{\gamma_j}$ or $E$, and $\Phi(xW)$ is quadratic in
$W,DW$. Since the index is uniform in the time coefficients,
time differentiation does not affect this gain.

For each coefficient, we sum the successive differences with smooth
cutoffs equal to one near $h=0$ and supported in successively
smaller collars. We choose the $n$th cutoff so that the term and
all its derivatives of order at most $\sqrt n$ are bounded by
$2^{-n}E^{\sqrt n}$ for large $n$. This is possible by the gain
of one index per step and polynomial growth of the cutoff derivatives.
For any fixed $q$ and derivative order $j$, the terms with
$\sqrt n\ge\max(q,j)$ then have a summable bound $2^{-n}E^q$
for that derivative. Each earlier cutoff equals one near zero. Thus the
coefficients agree with every sufficiently late iterate modulo
$\mathcal A_q$.
They solve system~\eqref{gen:collar} modulo
$\mathcal A_\infty=\bigcap_{q\ge1}\mathcal A_q$.

We keep the resulting initial coefficients and now compute the
exact time derivatives in the open collar. At degree $j$ the
first row fixes $Z_{j+1}$ from coefficients through $j$. In the
other two rows the only unknown terms are
$(j+1)r^2\eta E W_{j+1}$ and $(j+1)r^2\eta E F_{j+1}$,
respectively. Division by $\eta E$ preserves
$\mathcal A_\infty$ because $E^{-1}\mathcal A_{q+1}\subseteq
\mathcal A_q$ for every $q\ge1$. Induction therefore shows that
the exact coefficients differ from the summed ones by elements
of $\mathcal A_\infty$ and still belong to $\mathcal A_1$. We apply Whitney's extension theorem
\cite[Theorem~I, p.~65]{Whitney} on a smaller closed collar to these jets at
$t=0$ and the zero jet on $h=0$ for $(Z,W,F)$. Flatness at their
intersection gives compatibility as in Proposition~\ref{realize}.
In particular, the product of $D\log E$ with $W$ is smooth across the sphere.
All time jets of the indicated residuals vanish at $t=0$.
Indeed, if $\mathcal M=\partial_t\rho+\operatorname{div}(\rho u)$,
then for each component $f$ of $u$ or for $f=e$ we have
$$
 \partial_t(\rho f)+\operatorname{div}(\rho f u)
 =\rho(\partial_t+u\cdot\nabla)f+f\mathcal M .
$$
Thus the conservative residuals also have zero time jets. Taylor's
formula gives the uniform bounds, and shortening the collar and
time interval ensures $e_b/2\le e\le2e_b$ in the thermal case.
\end{proof}

\section{Global barotropic solutions in three dimensions}\label{sec:global}

\subsection{Approximation with artificial pressure}\label{sec:compact}

With $a=\nu=1$, the dissipation in Section~\ref{intro:laws} satisfies
$$
 \mathcal D(w)=-\langle\mathcal Lw,w\rangle\ge\min(k,1)\|\nabla w\|_2^2,
 \qquad \mathcal L=k\Delta+(1-k)\nabla\operatorname{div}.
$$

For a density argument $z\ge0$, an artificial pressure exponent
$\Gamma>\max(6,\gamma)$ and a coefficient $\iota\ge0$, put
$$
 p_\iota(z)=z^\gamma+\iota z^\Gamma,\qquad
 H_\iota(z)=\frac{z^\gamma}{\gamma-1}
                 +\frac{\iota z^\Gamma}{\Gamma-1}.
$$
We first construct solutions for fixed $\iota>0$. The damping term will
control the lower-order term in the scaled Sobolev inequality
on expanding tori.
The artificial pressure $\iota z^\Gamma$ controls large densities.
In Lemma~\ref{loc:compact} we first keep $\iota$ fixed while removing
the Galerkin projection and then the density diffusion.
In Lemma~\ref{whole:compact} we let $\iota$ tend to zero. For the
whole-space existence proof the period also tends to infinity,
with $h=L^{-2}$, where $h$ is the damping coefficient.

\begin{lemma}\label{loc:compact}
Let $k>0$, $\gamma>1$, $\iota>0$ and $h\ge0$. On $\mathbb T_L^3$,
smooth initial data with strictly positive density admit a global
renormalized weak solution with pressure $p_\iota$ and additional
force $-hu$ in the momentum equation. Both inequalities in \eqref{en}
hold with internal energy $H_\iota$ and dissipation $\mathcal D(u)+h\|u\|_2^2$.
The density and momentum are weakly continuous in $L^\Gamma$ and
$L^{2\Gamma/(\Gamma+1)}$, respectively.
\end{lemma}

\begin{proof}
For the regularization method, see Lions \cite[p.~1336]{Lions93}
and \cite[Section~7.3]{Lions98}. Following Feireisl, Novotn\'y and
Petzeltov\'a \cite{FNP}, we combine a Galerkin approximation with
artificial viscosity and artificial pressure. We give the argument
on the torus with damping $-hu$ and arbitrary $k>0$. Fix $L,\iota,h$ and $T>0$. All bounds below may
depend on these parameters and the data. We specify the dependence
on the diffusion coefficient $0<\epsilon\le1$.
We note for later use that, if $\int\rho\ge M_*>0$ and $\|\rho\|_\gamma\le C_*$,
then the set $G=\{\rho\ge M_*/(2|\Omega|)\}$ on $\Omega=\mathbb T_L^3$ has mass
at least $M_*/2$ and hence measure at least $(M_*/(2C_*))^{\gamma/(\gamma-1)}$.
By the Sobolev--Poincar\'e inequality with the mean taken over $G$ and the bound
$\|w\|_{L^2(G)}\le(2|\Omega|/M_*)^{1/2}\|\sqrt\rho\,w\|_2$, we have
\begin{equation}\label{loc:mean}
 \|w\|_6\le C\big(\|\nabla w\|_2+\|\sqrt\rho\,w\|_2\big).
\end{equation}

\subsubsection*{Galerkin approximation with diffusion}
Consider the system
\begin{align}
 \partial_t\rho+\operatorname{div}(\rho u)&=\epsilon\Delta\rho,\notag\\
 \partial_t m+\operatorname{div}(m\otimes u)+\nabla p_\iota(\rho)
 &=\mathcal L u-hu-\epsilon\sum_i\partial_i\rho\,\partial_i u .
 \label{loc:diff}
\end{align}
Let $\Pi_n$ be the orthogonal projection in $L^2$ onto real
trigonometric vector fields with frequencies $\zeta\in(2\pi/L)\mathbb Z^3$
of Euclidean length at most $n$.
We solve the first equation with $\rho_n(0)=\rho_0$ and project the
second onto this space, taking $u_n(0)=\Pi_nu_0$ with $u_0=m_0/\rho_0$. Thus the initial
term for $\Pi_n m_n$ is $\Pi_n(\rho_0\Pi_nu_0)$, which converges to
$\rho_0u_0$ in $L^2$. The initial energies also converge.

For continuous velocity paths in a fixed ball about $\Pi_nu_0$,
the first equation preserves mass and positivity. Its solution map
into $C([0,t];C^1)$ has Lipschitz constant $O_{\epsilon,n}(\sqrt t)$
for small $t$. Indeed, in Duhamel's formula the source is
$-u\cdot\nabla\rho-\rho\operatorname{div}u$.
The $C^0$ to $C^1$ heat bound gives the factor
$C_{\epsilon,n}(t+\sqrt t)$, so the term containing the difference
of the densities can be absorbed. The mass matrix with the entries
$\int\rho e_i\cdot e_j$, where $(e_i)$ is an orthonormal basis of the range of
$\Pi_n$, is uniformly positive on this ball for short times.
Its inverse has the same Lipschitz bound. We integrate the projected
momentum equation in time and multiply by this inverse. The
time integral of the forces, including convection, has Lipschitz
constant $O_{\epsilon,n}(t)$ by testing against the fixed modes.
The resulting map preserves the ball and is a contraction for small $t$.

We omit the index $n$ and write $\mathcal E_\iota$ for the energy
with internal energy $H_\iota$, that is,
$$
 \mathcal E_\iota(\rho,m)=
 \int_{\mathbb T_L^3}\left(\frac{|m|^2}{2\rho}+H_\iota(\rho)\right)\,dx
$$
with the vacuum convention of Section~\ref{intro:laws}. Testing the momentum equation with $u$ and
the continuity equation with $H_\iota'(\rho)$, we obtain
$$
 \frac d{dt}\mathcal E_\iota(\rho,m)+\mathcal D(u)+h\|u\|_2^2
       +\epsilon\int H_\iota''(\rho)|\nabla\rho|^2=0 .
$$
Indeed, $\rho H_\iota'(\rho)-H_\iota(\rho)=p_\iota(\rho)$, and the
two diffusion terms in the kinetic balance cancel since
$$
 \frac{\epsilon}{2}\int|u|^2\Delta\rho
       =-\epsilon\sum_i\int\partial_i\rho\, u\cdot\partial_i u .
$$
Thus $\rho$ and $m$ are bounded in $L^\infty_t L^\Gamma$ and
$L^\infty_t L^{p_\Gamma}$, respectively, where $p_\Gamma=2\Gamma/(\Gamma+1)>6/5$.
By coercivity and estimate~\eqref{loc:mean}, $u$ is bounded in $L^2_tH^1$.
For fixed $n$, this bounds every spatial $C^j$ norm of $u$ in
$L^1_t$. The maximum principle gives
$$
 (\min\rho_0)e^{-\int_0^t\|\operatorname{div}u\|_\infty\,ds}
 \le\rho(t,x)\le
 (\max\rho_0)e^{\int_0^t\|\operatorname{div}u\|_\infty\,ds}.
$$
The energy identity then bounds the velocity coefficients pointwise in time.
The differentiated density equation bounds $\|\nabla\rho\|_\infty$
by Gronwall's inequality. By these bounds, the approximate solution extends
to $[0,T]$.

Testing the first equation with $\rho$, we obtain
\begin{equation}\label{loc:l2rho}
 \tfrac12\frac d{dt}\|\rho\|_2^2+\epsilon\|\nabla\rho\|_2^2
 =-\tfrac12\int \rho^2\operatorname{div}u\,dx .
\end{equation}
The right-hand side is at most $\frac12\|\rho\|_4^2\|\operatorname{div}u\|_2$.
Since $\Gamma>6$, this bounds $\sqrt\epsilon\,\nabla\rho$ in $L^2_{t,x}$
independently of $n,\epsilon$ for fixed $\iota$.

\subsubsection*{Limit at fixed diffusion}
We first fix $\epsilon>0$. By H\"older's inequality,
$m_n=\rho_nu_n$ is bounded in $L^2_tL^{6\Gamma/(\Gamma+6)}_x$
and hence in $L^2_{t,x}$. The first equation bounds
$\partial_t\rho_n$ in $L^2_tH^{-1}$. Applying
\cite[Corollary~4, p.~85]{Simon} with $H^1\Subset L^2$ and
$L^\Gamma\Subset H^{-1}$, we obtain, after extraction of a subsequence,
$$
 \rho_n\to\rho\quad\text{in }L^2_{t,x}\cap C([0,T];H^{-1})
             \quad\text{and in }C([0,T];L^\Gamma_{\rm weak}).
$$
The last convergence follows by density and the uniform
$L^\infty_t L^\Gamma$ bound. Moreover, $\rho_n^{\Gamma/2}$ is bounded
in $L^\infty_t L^2\cap L^2_tH^1$, since
$$
 \frac{4\epsilon\iota}{\Gamma}|\nabla\rho_n^{\Gamma/2}|^2
 \le\epsilon H_\iota''(\rho_n)|\nabla\rho_n|^2 .
$$
Interpolation with $L^2_tL^6$ gives the $L^{10/3}_{t,x}$ bound
for $\rho_n^{\Gamma/2}$, or equivalently a bound for $\rho_n$ in
$L^{5\Gamma/3}_{t,x}$. Interpolating with strong $L^2_{t,x}$ convergence
and using the finite measure of the cylinder for $q<2$ gives strong
convergence $\rho_n\to\rho$ in
$L^q_{t,x}$ for $1\le q<5\Gamma/3$, in particular for $q=4$ and $q=\Gamma$.
Hence the pressures and the internal energy densities converge in $L^1$.

For $s>5/2$, $\partial_t\Pi_n m_n$ is bounded in $L^1_t H^{-s}$.
Indeed, $\Pi_n$ is a contraction on $H^s\hookrightarrow W^{1,\infty}$,
and the diffusion correction is bounded in $L^1_{t,x}$.
For the projected momenta the time derivative is only bounded in
$L^1$. We give the compactness argument for the varying projections.
Fix a positive integer $M$. For $n\ge M$, each Fourier coefficient
of $\Pi_M\Pi_n m_n=\Pi_M m_n$ is bounded in $L^\infty(0,T)$ by the
bound on $m_n$ in $L^\infty_t L^{p_\Gamma}$. Its total variation is
bounded by the derivative estimate, with a constant depending on $M$.
These finitely many coefficients are precompact in $L^1(0,T)$ and
hence in $L^2(0,T)$ by interpolation. The remaining modes satisfy
$$
 \|(1-\Pi_M)\Pi_n m_n\|_{L^2_t H^{-1}}
 \le C_L M^{-1}\|m_n\|_{L^2_{t,x}} .
$$
The right-hand side tends to zero uniformly in $n$ as $M\to\infty$.
This gives compactness of $\Pi_n m_n$ in $L^2_t H^{-1}$. Moreover,
$$
 \|(1-\Pi_n)m_n\|_{L^2_t H^{-1}}
 \le C_L n^{-1}\|m_n\|_{L^2_{t,x}} .
$$
The density convergence identifies the limit of $m_n$ as $m=\rho u$,
where $u_n\rightharpoonup u$ in $L^2_t H^1$. Pairing the strong
$L^2_t H^{-1}$ convergence of $m_n$ with this weak convergence
identifies the convective term.

To pass to the limit in the diffusion correction, we test the limiting
continuity equation with $\rho$. We have $\rho\in L^2_tH^1$ and
$\partial_t\rho\in L^2_tH^{-1}$, so $\rho\in C_tL^2$ and
$\langle\partial_t\rho,\rho\rangle=\frac12\frac d{dt}\|\rho\|_2^2$.
For the spatial integration by parts in \eqref{loc:l2rho}
we use $1/\Gamma+1/6+1/2<1$ and $2/\Gamma+1/2<1$. The right-hand side converges
after integration in time, since $\rho_n^2\to\rho^2$ strongly in
$L^2_{t,x}$ and $\operatorname{div}u_n$ converges weakly there.
The initial densities agree and $\rho_n(T)\rightharpoonup\rho(T)$
in $L^2$. Comparing the integrated identities, we obtain
$$
 \epsilon\limsup_n\int_0^T\|\nabla\rho_n\|_2^2\,dt
 \le \epsilon\int_0^T\|\nabla\rho\|_2^2\,dt .
$$
Hence $\nabla\rho_n\to\nabla\rho$ in $L^2_{t,x}$.
The product of the two gradients in system~\eqref{loc:diff}
therefore converges in distributions. Passing to the limit against
each fixed Fourier mode gives the equations with their initial
terms. The Fourier coefficients of $m$ are absolutely continuous,
so the $L^\infty_t L^{p_\Gamma}$ bound gives weak continuity.

The kinetic energy integrals converge against bounded time weights
by the duality between $L^2_t H^{-1}$ and $L^2_tH^1$. For nonnegative weights,
weak lower semicontinuity applies to the integrated dissipation
in the form
$k\|\operatorname{curl}u\|_2^2+\|\operatorname{div}u\|_2^2+h\|u\|_2^2$.
Omitting the nonnegative density dissipation, we obtain the
distributional energy inequality. For the first inequality in
\eqref{en}, we integrate the Galerkin energy balance from zero to $t$
and then against a nonnegative time test $\zeta(t)$. The weight on
the dissipation at $s$ is $\int_s^T\zeta(t)\,dt$. Passing to the
limit gives the inequality for almost every $t$ and hence for every $t$ by
weak continuity and convexity of the energy in $(\rho,m)$.

We also need an entropy inequality, that is, an inequality for
$\int\rho\log\rho\,dx$, that includes the initial term.
For $B(z)=z\log z$, $B(0)=0$, positivity at the Galerkin level gives
$$
 \frac d{dt}\int B(\rho_n)+\int\rho_n\operatorname{div}u_n
       =-\epsilon\int\frac{|\nabla\rho_n|^2}{\rho_n}\le0 .
$$
We test against nonnegative functions in $C_c^\infty([0,T))$ and
pass to the limit. Strong $L^2_{t,x}$ convergence of $\rho_n$
gives $B(\rho_n)\to B(\rho)$ in $L^1_{t,x}$ and suffices for
the product with $\operatorname{div}u_n$.

\subsubsection*{Removal of the diffusion}
Fix a sequence $\epsilon\downarrow0$ and denote the preceding
solutions by $(\rho_\epsilon,u_\epsilon)$. By
identity~\eqref{loc:l2rho} and the energy inequality,
$$
 \|\epsilon\nabla\rho_\epsilon\|_{L^2_{t,x}}
 +\epsilon\sum_i\|\partial_i\rho_\epsilon\,
                       \partial_i u_\epsilon\|_{L^1_{t,x}}
 \le C\sqrt\epsilon .
$$
Thus the error terms, tested against each smooth function of the space
variable, give uniformly integrable functions of time. The remaining terms
are bounded in $L^2_t$ against such test functions. By equicontinuity, the
energy bounds and a density argument, a subsequence satisfies
$$
 \rho_\epsilon\to\rho\ \text{in }C([0,T];L^\Gamma_{\rm weak}),
 \qquad m_\epsilon\to m\ \text{in }C([0,T];L^{p_\Gamma}_{\rm weak}).
$$
Both convergences are strong in $C_tH^{-1}$ by compact embedding,
since $p_\Gamma>6/5$. Pairing with $u_\epsilon\rightharpoonup u$
in $L^2_tH^1$ identifies $m=\rho u$ and the convective term.

In the next computation we write $(\rho,m,u)$ for
$(\rho_\epsilon,m_\epsilon,u_\epsilon)$. Put
$\mathcal A=\nabla\Delta^{-1}$ on mean-zero functions, extended
by zero on constants, and $Q_{ij}=\partial_j\mathcal A_i$.
By the periodic $L^q$ estimates for the Poisson equation,
$Q_{ij}$ is bounded on $L^q$ for $1<q<\infty$ and
$\|\mathcal A\rho\|_\infty\le C_L\|\rho\|_\Gamma$.
Here $\langle f\rangle=L^{-3}\int_{\mathbb T_L^3}f\,dx$ denotes the spatial
mean. Thus $\Delta^{-1}f$ is the mean-zero periodic solution of
$\Delta w=f-\langle f\rangle$, and
$\operatorname{div}\mathcal A f=\sum_{i=1}^3 Q_{ii}f=f-\langle f\rangle$.
Testing
the momentum equation with $\mathcal A\rho$ and using the first equation
of system~\eqref{loc:diff}, we obtain
\begin{align}
 \frac{d}{dt}\int m\cdot\mathcal A\rho
 &=\int (p_\iota(\rho)-\operatorname{div}u)
                      (\rho-\langle\rho\rangle)
   +\int m_i[u_j,Q_{ij}]\rho-h\int u\cdot\mathcal A\rho
   \notag\\
 &\quad
   -\epsilon\int\sum_i\partial_i\rho\,\partial_i u\cdot\mathcal A\rho
   +\epsilon\int m\cdot\nabla\rho .
 \label{loc:flux}
\end{align}
Here $[u_j,Q_{ij}]\rho=u_j Q_{ij}\rho-Q_{ij}(u_j\rho)$, with
summation over repeated indices. We have used
$$
 \mathcal L\mathcal A\rho=\nabla\rho,\qquad
 \partial_t\mathcal A_i\rho=-Q_{ij}m_j+\epsilon\partial_i\rho .
$$
Thus viscosity contributes
$-\int(\rho-\langle\rho\rangle)\operatorname{div}u$
in \eqref{loc:flux} for every $k>0$.

To justify this computation, we multiply the test function by a smooth time
cutoff in $(0,T)$ and regularize $\mathcal A\rho$ in space and time.
The time derivative above is in $L^2_{t,x}$ and pairs with $m$
in the same space. At fixed $\epsilon$,
$\rho\in L^{5\Gamma/3}_{t,x}\subset L^{\Gamma+1}_{t,x}$, so the
pressure pairs with the regularized divergence by duality.
Moreover, $m\otimes u$ is bounded in $L^2_tL^q_x$ with
$$
 \frac1q=\frac1{p_\Gamma}+\frac16,\qquad
 \frac1q+\frac1\Gamma=\frac23+\frac3{2\Gamma}<1 .
$$
The regularizations of $Q\rho$ converge strongly in
$L^2_tL^\Gamma_x$, which suffices for convection and viscosity.
The regularizations of $\mathcal A\rho$ converge almost everywhere and are
uniformly bounded, as required for the $L^1$ diffusion correction.
By the bounds above, the last two terms of \eqref{loc:flux} are
$O(\sqrt\epsilon)$ in $L^1_t$.

Let $p_\Gamma'=p_\Gamma/(p_\Gamma-1)$ be the conjugate exponent of $p_\Gamma$.
Since $1/p_\Gamma'-1/4-1/\Gamma=(\Gamma-6)/(4\Gamma)>0$,
the multiplier bounds give
$$
 \|[u_j,Q_{ij}]\rho\|_{L^2_t L^{p_\Gamma'}_x}
 \le C_L\|u\|_{L^2_tL^4_x}\|\rho\|_{L^\infty_tL^\Gamma_x}.
$$
We test identity~\eqref{loc:flux} with functions in $C_c^\infty(0,T)$
between zero and one, tending to one with derivatives bounded
in $L^1$ by two. The pairing $\int m\cdot\mathcal A\rho$ is
uniformly bounded in time. The commutator estimate, the energy inequality and the
conservation of mass bound the time integrals of all terms on the
right-hand side other than $\int p_\iota(\rho)\rho$. Since
$p_\iota(\rho)\rho\ge\iota\rho^{\Gamma+1}$, Fatou's lemma gives
\begin{equation}\label{loc:higher}
 \sup_\epsilon\int_0^T\!\!\int_{\mathbb T_L^3}\rho_\epsilon^{\Gamma+1}
       \le C_{\iota,L,T}.
\end{equation}

We now restore the subscripts and replace $u_\epsilon$ in the commutator
by $\Pi_N u_\epsilon$.
The preceding commutator bound controls the error uniformly, since
interpolation between $L^2$ and $L^6$ gives
$$
 \|(1-\Pi_N)u_\epsilon\|_{L^2_tL^4}
 \le C_L N^{-1/4}\|u_\epsilon\|_{L^2_tH^1}.
$$
For a mode $e(x)=e^{i\ell\cdot x}$ with wave vector
$\ell\in (2\pi/L)\mathbb Z^3$, the symbol of $[e,Q_{ij}]$
at input frequency $\zeta$ and output frequency $\zeta+\ell$ is
$q_{ij}(\zeta)-q_{ij}(\zeta+\ell)$, where
$q_{ij}(\zeta)=\zeta_i\zeta_j/|\zeta|^2$ for $\zeta\ne0$ and $q_{ij}(0)=0$.
This difference is $O_{\ell,L}((1+|\zeta|)^{-1})$ by the mean value
theorem for $|\zeta|>2|\ell|$ and boundedness elsewhere.
Thus $[e,Q_{ij}]$ and $\mathcal A$ map $H^{-1}$ to $L^2$ and
$L^2$ to $H^1$. Applied to $\rho_\epsilon$, their outputs converge
strongly in $C_tL^2$ and are bounded in $L^\infty_t H^1$.
Interpolation gives convergence in $C_tL^{p_\Gamma'}$ since
$p_\Gamma'<6$. Their pairings with $m_\epsilon$ converge uniformly
in time, by approximating the compact range of each limiting path
in $L^{p_\Gamma'}$ by a finite net. We can therefore pass to the limit in the
time derivative in \eqref{loc:flux} in the sense of distributions. For fixed $N$, the Fourier
coefficients of $u_\epsilon$ converge weakly in $L^2_t$, so the
commutator term converges by first letting $\epsilon\downarrow0$
and then $N\to\infty$. The damping term converges by weak
$L^2_{t,x}$ convergence of $u_\epsilon$.

\subsubsection*{Identification of the pressure}
By estimate~\eqref{loc:higher}, we may take weak limits of
$\rho_\epsilon$ and $p_\iota(\rho_\epsilon)$ in $L^{\Gamma+1}_{t,x}$
and its dual, respectively. We denote the latter limit by
$\overline{p_\iota}$. By the preceding duality estimates, $\mathcal A\rho$ is
also an admissible test function for the equations with this pressure.
Write $\overline{\rho\operatorname{div}u}$ for the weak limit of
$\rho_\epsilon\operatorname{div}u_\epsilon$ in
$L^2_tL^{2\Gamma/(\Gamma+2)}_x$ and put
$$
 D(t)=\int\big(\overline{\rho\operatorname{div}u}
                     -\rho\operatorname{div}u\big)(t,x)\,dx .
$$
In this compactness argument an overbar on a nonlinear expression
denotes its weak limit along the chosen subsequence. The scalar $D(t)$
measures the integrated defect in the product $\rho\operatorname{div}u$,
whereas $\mathcal D(u)$ denotes viscous dissipation.
We subtract the limiting flux identity from \eqref{loc:flux}
tested against $0\le\psi\in C_c^\infty(0,T)$ and pass to the
limit. The means of all densities equal $\langle\rho_0\rangle$.
The identity fixes the limit of the integral of
$\psi\rho_\epsilon p_\iota(\rho_\epsilon)$ after subtraction of the
mean term. We need no weak $L^1$ compactness of this product.
Using weak convergence in the two cross terms, we obtain
\begin{equation}\label{loc:ef}
\begin{aligned}
 \int_0^T\psi D\,dt
 &=\lim_{\epsilon\downarrow0}\iint\psi(\rho_\epsilon-\rho)
                   \big(p_\iota(\rho_\epsilon)-p_\iota(\rho)\big)\\
 &\ge\iota\limsup_{\epsilon\downarrow0}\iint
                   \psi|\rho_\epsilon-\rho|^{\Gamma+1}\ge0 .
\end{aligned}
\end{equation}
Indeed, $(x-y)(x^\Gamma-y^\Gamma)\ge |x-y|^{\Gamma+1}$
for $x,y\ge0$. In particular, $D\in L^2(0,T)$ is nonnegative.

We extend $\rho$ by $\rho_0$ and $u$ by zero to negative times.
The limiting continuity equation holds across zero. We apply
\cite[Lemma~II.1(ii), p.~516]{DL} on the periodic lift to the transport
equation with source $-\rho\operatorname{div}u$.
Since $u\in L^1_tW^{1,2}$ and $\rho\in L^\infty_tL^\Gamma$,
the commutator tends to zero locally in $L^1_tL^{2\Gamma/(\Gamma+2)}_x$.
The mollified chain rule gives renormalization with the initial term.

To use $B(z)=z\log z$, we take $z\log(z+\delta)$ for $z\le R$, where $R\ge1$,
and continue it by its tangent at $R$. We denote this function by
$B_{\delta,R}$. We subtract its final slope times $z$ before
renormalizing and then add back the corresponding multiple of
the continuity equation. For $s=\min(z,R)$ and $0<\delta\le1$,
$$
 zB_{\delta,R}'(z)-B_{\delta,R}(z)=\frac{s^2}{s+\delta}\le z,
 \qquad |B_{\delta,R}(z)|\le C(1+z^2).
$$
We integrate in space and let $R\to\infty$, then $\delta\downarrow0$.
Since $\rho\in L^2_{t,x}$, this gives the entropy equality with
initial value $\int B(\rho_0)$.

For $0\le\zeta\in C_c^\infty(0,T)$, set
$\varphi(t)=\int_t^T\zeta(s)\,ds$. We test the entropy inequality
for $\rho_\epsilon$ and the equality for $\rho$ with $\varphi$.
Their initial terms agree. By weak lower semicontinuity of the
convex entropy and weak convergence of the divergence product
on the entire interval,
$$
 0\ge\liminf_{\epsilon\downarrow0}
       \iint\zeta\big(B(\rho_\epsilon)-B(\rho)\big)
               +\int_0^T\varphi D\,dt
 \ge\int_0^T\varphi D\,dt\ge0 .
$$
For any $I\Subset(0,T)$, we choose $\zeta$ of integral one supported
to the right of $I$, so that $\varphi=1$ on $I$. This gives $D=0$ almost
everywhere.
Taking $\psi=1$ on $I$ in \eqref{loc:ef}, we obtain $\rho_\epsilon\to\rho$
strongly in $L^{\Gamma+1}(I\times\Omega)$.
The uniform $L^\infty_t L^\Gamma_x$ bound controls the two
short end intervals, so the convergence is strong in
$L^\Gamma((0,T)\times\Omega)$. Hence the pressure and internal
energy converge strongly in $L^1_{t,x}$.

The kinetic energy integrals, tested against functions of time, pass to the
limit by the same duality as at fixed diffusion. For the distributional
energy inequality, we use weak lower semicontinuity of the weighted
dissipation. At each fixed $t$, we use weak convergence of the two
conserved variables at $t$ and the weight $\mathbf1_{(0,t)}$
on the dissipation. Both inequalities in \eqref{en} follow.
A diagonal extraction over $T\in\mathbb N$ completes the proof.
\end{proof}

\subsection{Compactness for \texorpdfstring{$\gamma>9/8$}{gamma > 9/8}}\label{sec:wholecompact}

For $p_\gamma=2\gamma/(\gamma+1)$, the local compact embedding
$L^{p_\gamma}\Subset H^{-1}$ requires $\gamma>3/2$. To treat all
$\gamma>9/8$, we control products at small spatial distances
by means of estimate~\eqref{new:mixed}. We first establish the determinant
and averaging bounds used in its proof.

\subsubsection*{A four-dimensional determinant bound}
We work on $\mathcal Q=(\mathbb R/\Lambda\mathbb Z)^4$, $\Lambda\ge16$, with
Lebesgue measure and constants independent of $\Lambda$. We write its points
as $z=(t,x)$, where $x$ consists of the last three coordinates.
For fields on $\mathcal Q$ in the determinant and averaging arguments,
$\|\cdot\|_q$ is the $L^q(\mathcal Q,dt\,dx)$ norm and
$\langle f\rangle=\Lambda^{-4}\int_{\mathcal Q} f\,dt\,dx$ is the
space-time mean. Here $\nabla$ and $\Delta$ act on all four coordinates,
while $\nabla_x$ and $\Delta_x$ act only on $x$. In particular, the test
field $\Phi$ has four components and $e(\Phi)$ is its full symmetric
gradient, with time as the first coordinate.
 For symmetric matrices, $A_1\ge A_2$ means that $A_1-A_2$ is positive semidefinite.
For a symmetric field
$B\ge0$ in $L^1(\mathcal Q)$, suppose that
\begin{equation*}\tag{D}\label{new:dual}
 \int_{\mathcal Q}\operatorname{tr} B\le C_0,\qquad
 \left|\int_{\mathcal Q}B:e(\Phi)\right|\le M,\qquad M\ge1,
\end{equation*}
for every smooth mean-zero periodic vector field $\Phi$ satisfying
$$
 E=e(\Phi)=\tfrac12(\nabla\Phi+\nabla\Phi^{\mathsf T})\ge-{\rm Id},
 \qquad \|E\|_{L^1+L^2}\le1 .
$$
The sum norm is the infimum of $\|E_1\|_1+\|E_2\|_2$ over
$E=E_1+E_2$, with Euclidean matrix norms. We claim that, with a constant $C(C_0)$
that depends only on $C_0$,
\begin{equation*}\tag{S}\label{new:serre}
 \int_{\mathcal Q}(\det B)^{1/3}\le C(C_0) M^{4/3}.
\end{equation*}

There exist a positive semidefinite symmetric matrix measure $\mu$
and a symmetric field $D$ satisfying
$$
 \operatorname{Div}(B+\mu+D)=0,\quad
 \operatorname{tr}\mu(\mathcal Q)\le M,\quad
 \max(\|D\|_\infty,\|D\|_2)\le M .
$$
Here $\operatorname{Div}$ acts by rows in four dimensions. In this
argument $\mu$ is a matrix-valued measure, with $\mu\ge0$ meaning
that $a^{\mathsf T}\mu a$ is a nonnegative measure for every
$a\in\mathbb R^4$.
Let $\mathcal K$ denote the set of pairs $(\mu,D)$ satisfying
the two norm bounds above, with $\mu\ge0$ and both matrices
symmetric, without a divergence constraint. This set is compact
and convex in the product of the weak star topology of measures
and the weak topology of $L^2$. In fact, the trace controls the
variation of a positive matrix measure, and the constraint
$|D|\le M$ almost everywhere is closed and convex in $L^2$. For arbitrary smooth
$\Phi$, put $a=\max(0,-\min_{\mathcal Q}\lambda_{\min}(E))$ and
$b=\|E\|_{L^1+L^2}$, where $\lambda_{\min}$ is the smallest
eigenvalue. The infimum of
$\int E:d\mu+\int E:D$ is $-M(a+b)$. For the first term, we use
a rank-one point mass or zero. For the second term, the dual unit ball of
$L^1+L^2$ is the intersection of the two dual unit balls, as one sees by
restricting a functional to each summand.
If $E\ne0$, we apply condition~\eqref{new:dual} to
$(\Phi-\langle\Phi\rangle)/\max(a,b)$, where brackets denote
the mean over $\mathcal Q$. Since the matrices are symmetric,
$$
 \inf_{\mathcal K}\left(\int_{\mathcal Q}(B+D):\nabla\Phi
                         +\int_{\mathcal Q}\nabla\Phi:d\mu\right)
 \le M\max(a,b)-M(a+b)\le0 .
$$
This also holds when $E=0$. The image of $\mathcal K$ under
$(\mu,D)\mapsto\operatorname{Div}(B+\mu+D)$ is compact and convex
in the weak topology of distributions. If zero were outside this
image, strict separation would give a smooth test field contradicting
the last inequality, after changing its sign if necessary.
This proves the existence of the required pair.

We smooth $B,\mu,D$ by the same nonnegative periodic approximate
identity of integral one and denote the resulting fields divided
by $2M$ by $b,w,d$, respectively. Put $X=b+w+d$.
Then $b,w\ge0$, $\|b\|_1+\|w\|_1\le(C_0+1)/2$ and
$\max(\|d\|_\infty,\|d\|_2)\le1/2$.
The field $\mathrm{Id}+X$ is divergence-free and at least
$\tfrac12{\rm Id}$. Applying Serre's periodic inequality
\cite[Theorem~2.1, (8), p.~1216]{Serre18} in dimension four, with
$F(Y)=(\det Y)^{1/3}$, we obtain
$$
 \langle F({\rm Id}+X)\rangle\le F({\rm Id}+\langle X\rangle).
$$
To keep a bound independent of the volume, put
$G(Y)=F({\rm Id}+Y)-1-\tfrac13\operatorname{tr}Y$.
The constant and linear terms cancel. Since
$$
 |\langle X\rangle|\le (C_0+1)/(2|\mathcal Q|)
                              +1/(2|\mathcal Q|^{1/2}),
$$
Taylor's formula along $\mathrm{Id}+t\langle X\rangle$, $0\le t\le1$,
gives
$$
 \int_{\mathcal Q}G(X)\le|\mathcal Q|G(\langle X\rangle)
 \le C(C_0)|\mathcal Q|\,|\langle X\rangle|^2\le C(C_0).
$$
All matrices on this segment are at least $\tfrac12{\rm Id}$.
By monotonicity of $F$ in the positive semidefinite order,
$$
 G(X)\ge F(b)-C\big(\operatorname{tr} b+
                        \operatorname{tr} w+|d|^2\big).
$$
For $\operatorname{tr} b\ge1$, use $\mathrm{Id}+X\ge b$ and $|d|\le1/2$.
Otherwise, compare with $\mathrm{Id}+d$ and use $G(d)\ge-C|d|^2$ and
$F(b)\le C\operatorname{tr} b$. Hence $\int F(b)\le C(C_0)$ uniformly
under smoothing. Along a sequence of smoothing radii tending to
zero, $b\to B/(2M)$ almost everywhere by $L^1$ convergence. Since $F$ is homogeneous
of degree $4/3$, estimate~\eqref{new:serre} follows from Fatou's lemma.

\subsubsection*{Bounds for the test fields}
For the normalized test fields in condition~\eqref{new:dual}, we have
\begin{equation*}\tag{V}\label{new:phi}
 \|\Phi\|_\infty+\Lambda^{-1}\|\Phi\|_2\le C,\qquad
 \|\nabla_x e^{\tau\Delta_x} E_{xx}\|_2\le C\tau^{-3/4}
 \quad(0<\tau\le1),
\end{equation*}
where $E_{xx}$ is the spatial $3\times3$ block of $E$ and $e^{\tau\Delta_x}$ is the
heat semigroup in the variable $x$.
We take $E=F+H$ with $\|F\|_1+\|H\|_2\le2$. Splitting according
to whether $|F|\ge |E|/2$, we obtain
$$
 |E|\mathbf1_{\{|E|>2\}}\le 2|F|+2|H|^2,\qquad
 |E|^2\mathbf1_{\{|E|\le2\}}\le4|F|+4|H|^2.
$$
Thus $E_1=E\mathbf1_{\{|E|>2\}}$ and $E_2=E-E_1$ satisfy
$\|E_1\|_1+\|E_2\|_2\le C$. This choice also gives
$|(E_1)_{xx}|\le |E_{xx}|$ pointwise.
We use $\Delta\Phi=2\operatorname{Div}E-\nabla\operatorname{tr}E$
and the mean-zero inverse on $\mathcal Q$. The kernel of
$\nabla\Delta^{-1}$ is bounded by $C\,{\rm dist}(z,0)^{-3}$.
This follows by scaling from the unit torus, where subtracting the
Euclidean fundamental solution times a cutoff leaves a smooth
remainder by elliptic regularity. The kernel has bounded $L^1$
norm on the unit ball and bounded $L^2$ norm outside it. Hence
$\int_{B_1(z)}|\Phi|\le C$ uniformly by Young's inequality for
the near kernel and the Cauchy--Schwarz inequality or Young's inequality for
the far kernel. Since $E\ge-{\rm Id}$,
$$
 \Phi(z+y)\cdot y\ge\Phi(z)\cdot y-|y|^2.
$$
Integrating the resulting lower bound for $|\Phi(z+y)|$
over $|y|<1$ with $\Phi(z)\cdot y\ge|\Phi(z)||y|/2$
gives $\|\Phi\|_\infty\le C$. The convolution of the near
kernel with $E_1$ has bounded $L^1$ norm. The remaining terms
have $L^2$ norm at most $C\Lambda$. Indeed, the far kernel has bounded $L^2$
norm, which controls its convolution with $E_1$, and the $L^1$ norm of the
full kernel, which acts on $E_2$, is $O(\Lambda)$. Pairing this decomposition with $\Phi$
gives $\|\Phi\|_2^2\le C+C\Lambda\|\Phi\|_2$.

Let $P_\tau=e^{\tau\Delta_x}$ act on space alone. Since
$E_{xx}+{\rm Id}\ge0$, we have
$|E_{xx}|\le 3+\sqrt3+\operatorname{div}_x\Phi_x$,
where $\Phi_x$ consists of the last three components.
By positivity of the heat kernel, for $0<\tau\le1$,
$$
 |P_\tau(E_1)_{xx}|\le P_\tau|E_{xx}|
 \le3+\sqrt3+\operatorname{div}_x P_\tau\Phi_x
 \le C(1+\tau^{-1/2}\|\Phi\|_\infty).
$$
Here $\|\nabla_xP_\tau\|_{L^\infty\to L^\infty}\le C\tau^{-1/2}$
by periodizing the Euclidean kernel. Interpolating with the
space-time $L^1$ bound and using the $L^2$ bound for $E_2$, we obtain
$\|P_\tau E_{xx}\|_2\le C\tau^{-1/4}$. Applying the $L^2$ heat
gradient bound at half the time proves estimate~\eqref{new:phi}.

\subsubsection*{Averages over accelerated trajectories}
For $z=(t,x)$ and $v\in\mathbb R^3$ with $|v|<1$, put
$$
 z_s=z-(s,s^2v),\qquad h_v(s)=(1,2sv),\qquad
 T_v f(z)=\int \kappa(s)f(z_s)\,ds,
$$
where $0\le\kappa\in C_c^\infty(1,4)$ equals one on $[3/2,7/2]$.
Here $\kappa$ is an averaging weight and $h_v(s)=-d z_s/ds$.
The translated arguments are taken modulo the periods of $\mathcal Q$.
Let $\eta=\phi^2$ with $\phi\in C_c^\infty(B_1)$ radial, positive
on $B_{1/2}$ and $\int\eta=1$. Write $f_r=\eta_r*_x f$ for the convolution in the variable $x$ with
$\eta_r=r^{-3}\eta(\cdot/r)$, using the spatially periodic lift of $f$.
For $0<r<1$ and any spatial matrix
field $S\in L^2(\mathcal Q)$, there is a $v$ such that, simultaneously
for all the test fields in condition~\eqref{new:dual},
\begin{equation*}\tag{A}\label{new:avg}
 \left|\int_{\mathcal Q}(T_v S_r):E_{xx}\right|
 \le C(1+|\log r|)\|S\|_2 .
\end{equation*}

Let $v$ be uniformly distributed on $B_1$, and write $\mathbb E$ for the
expectation. At the frequency
$(\omega,\xi)\in(2\pi/\Lambda)\mathbb Z^4$, the multiplier of
$T_v$ is $m_\omega(v\cdot\xi)$, where
$$
 m_\omega(a)=\int\kappa(s)e^{-i(\omega s+a s^2)}\,ds .
$$
With $y=s^2$, this is the Fourier transform of
$\kappa(\sqrt y)e^{-i\omega\sqrt y}/(2\sqrt y)$ on $(1,16)$,
extended by zero. Plancherel's identity gives
$$
 \int_{\mathbb R}|m_\omega(a)|^2\,da
 =2\pi\int_1^4\frac{|\kappa(s)|^2}{2s}\,ds .
$$
For $\xi\ne0$, slicing the unit ball gives the density
$\frac{3}{4|\xi|}(1-a^2/|\xi|^2)_+$ of $v\cdot\xi$ at $a$, where
$(\cdot)_+=\max(\cdot,0)$.
Thus $\mathbb E|m_\omega(v\cdot\xi)|^2\le C/|\xi|$ uniformly
in $\omega$. We use the orthonormal basis
$\Lambda^{-2}e^{i(\omega t+\xi\cdot x)}$ on $\mathcal Q$ and denote
the coefficients of $S$ by $\widehat S(\omega,\xi)$.
The spatial convolution has multiplier $\widehat\eta(r\xi)$,
where $\widehat\eta(\xi)=\int_{\mathbb R^3}\eta(x)e^{-ix\cdot\xi}\,dx$
is the Euclidean Fourier transform.
The gradient annihilates the modes with $\xi=0$. By Parseval's
identity and Tonelli's theorem,
\begin{align*}
 \mathbb E\|\nabla_xP_\tau T_v S_r\|_2^2
 &=\sum_\omega\sum_{\xi\ne0}|\xi|^2e^{-2\tau|\xi|^2}|\widehat\eta(r\xi)|^2
      \mathbb E|m_\omega(v\cdot\xi)|^2\,|\widehat S(\omega,\xi)|^2\\
 &\le C\|S\|_2^2\sup_{\xi\ne0}|\xi| e^{-2\tau|\xi|^2}|\widehat\eta(r\xi)|^2
 \le \frac{C}{r+\sqrt\tau}\|S\|_2^2 .
\end{align*}
The last supremum is bounded by $C\min(\tau^{-1/2},r^{-1})$ by
rapid decay, independently of the spacing of the frequencies.

For each $v$, integration by parts in space gives
\begin{align*}
 \langle T_v S_r,E_{xx}\rangle_{L^2}
 &=\langle P_1 T_v S_r,P_1 E_{xx}\rangle_{L^2}\\
 &\quad+2\int_0^1\langle\nabla_xP_\tau T_v S_r,
                       \nabla_xP_\tau E_{xx}\rangle_{L^2}\,d\tau .
\end{align*}
Indeed, we differentiate the pairing at time $\tau$ and integrate
from $\epsilon$ to one. The limit at zero follows by strong $L^2$
continuity and $\|\nabla_x T_v S_r\|_2\le C r^{-1}\|S\|_2$.
By estimate~\eqref{new:phi} and $\|P_1 E_{xx}\|_2\le C$,
the absolute value is bounded by
$$
 J(v)=C\|S\|_2+C\int_0^1\tau^{-3/4}
            \|\nabla_xP_\tau T_v S_r\|_2\,d\tau .
$$
This bound is independent of $\Phi$ and measurable in $v$ by
continuity of translations in $L^2$. By the Cauchy--Schwarz inequality in $v$,
$$
 \mathbb E J\le C\|S\|_2\left(1+
 r^{-1/2}\int_0^{r^2}\tau^{-3/4}\,d\tau+
 \int_{r^2}^1\frac{d\tau}{\tau}\right)
 \le C(1+|\log r|)\|S\|_2 .
$$
We choose $v$ with $J(v)\le2\mathbb E J$. This proves
estimate~\eqref{new:avg} for all the test fields at once, with $v$
depending only on $r,S,\Lambda$ for the fixed kernels.

We now use these bounds to construct global solutions and to
pass to the limit with varying initial data. For the solution fields
we return to the spatial norm convention of Section~\ref{intro:laws}.

\begin{lemma}\label{whole:compact}
Let $\gamma>9/8$, $k>0$ and $\Omega=\mathbb R^3$ or $\mathbb T_L^3$.
Every finite-energy datum with finite positive mass admits a global
renormalized weak solution conserving mass and satisfying \eqref{en}.
Suppose that a sequence of such solutions has initial data satisfying
\begin{equation}\label{whole:data}
 \rho_{0n}\to\rho_0\ \text{in } L^1\cap L^\gamma,\qquad
 m_{0n}\rightharpoonup m_0\ \text{in }L^{p_\gamma},\qquad
 \mathcal E(\rho_{0n},m_{0n})\to\mathcal E(\rho_0,m_0)<\infty
\end{equation}
with positive limiting mass. A subsequence converges to a solution
with these limiting data and the same properties. For every $T<\infty$,
$$
 \rho_n\to\rho\ \text{in }C([0,T];L^\gamma_{\rm weak})
                   \cap L^\gamma((0,T)\times\Omega),\qquad
 m_n\to m\ \text{in }C([0,T];L^{p_\gamma}_{\rm weak}).
$$
The velocity gradients converge weakly in $L^2((0,T)\times\Omega)$,
and the velocities converge weakly in $L^2(0,T;L^6(\Omega))$.
\end{lemma}

\begin{proof}
To prove existence, we approximate on the given torus or, for
$\Omega=\mathbb R^3$, on tori of periods $L_n\to\infty$ with cells
$(-L_n/2,L_n/2)^3$. Set $h_n=L_n^{-2}$ on expanding cells and
$h_n=0$ on a fixed torus. To prove stability, we start with the given
solutions on $\Omega$ and take $\iota_n=h_n=0$.
Fix $\Gamma>\max(6,\gamma)$ and use the notation
$P_n=p_{\iota_n}(\rho_n)$. Terms with a zero coefficient $\iota_n$
or $h_n$ are omitted. For the convergence on expanding cells, we extend
the fields and their interior derivatives separately by zero.
The equations are used on periodic lifts or in the interior of
a cell, so no zero extension is differentiated across a boundary.

Condition~\eqref{whole:data} implies
$m_{0n}\to m_0$ in $L^1\cap L^{p_\gamma}$. To see this, set
$v_n=m_{0n}/\sqrt{\rho_{0n}}$ and $v=m_0/\sqrt{\rho_0}$, with value
zero on the vacuum set. Then $\|v_n\|_2\to\|v\|_2$. Every weak limit $v_*$
satisfies $\sqrt{\rho_0}v_*=m_0$, since
$\sqrt{\rho_{0n}}\to\sqrt{\rho_0}$ in $L^2\cap L^{2\gamma}$.
Hence $\|v_*\|_2\ge\|v\|_2$, and weak lower semicontinuity implies
$v_*=v$ also on the vacuum set. This proves strong $L^2$ convergence
and the assertion for the momenta.

To prove existence, we approximate $\rho_0$ in $L^1\cap L^\gamma$ by
smooth positive periodic densities $\rho_{0n}$ and $v$ in $L^2$ by
smooth periodic fields $v_n$. On expanding cells, we first truncate
and smooth inside the cell and then add to the density a positive constant
of total mass tending to zero. Set
$$
 u_{0n}=\frac{v_n}{\sqrt{\rho_{0n}}},\qquad
 m_{0n}=\sqrt{\rho_{0n}}v_n,\qquad
 \iota_n=\frac{1}{n(1+\int\rho_{0n}^\Gamma)} .
$$
The velocity is smooth on each torus. H\"older's inequality
gives strong convergence of $m_{0n}$ in $L^1\cap L^{p_\gamma}$.
The initial kinetic energies equal $\|v_n\|_2^2/2$ and
$\iota_n\int\rho_{0n}^\Gamma\le1/n$. Thus \eqref{whole:data}
holds and the full initial energies converge to
$\mathcal E(\rho_0,m_0)$.

We apply Lemma~\ref{loc:compact} separately on each of these tori
with parameters $\iota_n,h_n$. Testing the continuity equation with the
function $1$, we obtain conservation of mass. By Lemma~\ref{loc:compact} in the
proof of existence, and by assumption in the proof of stability, we have
the renormalized continuity equation and both
energy inequalities with $H_{\iota_n}$ and dissipation
$\mathcal D(u_n)+h_n\|u_n\|_2^2$. We do not use any uniform bound in
\eqref{loc:higher} as $\iota_n\to0$ or $L_n\to\infty$.

On expanding cells, scaling the Sobolev inequality gives
\begin{equation}\label{whole:sobolev}
 \|w\|_{L^6(\mathbb T_{L_n}^3)}
 \le C\big(\|\nabla w\|_{L^2(\mathbb T_{L_n}^3)}
                +L_n^{-1}\|w\|_{L^2(\mathbb T_{L_n}^3)}\big).
\end{equation}
Here $L_n^{-1}=\sqrt{h_n}$, so the energy inequality controls the last term in
$L^2_t$ and $\|h_nu_n\|_{L^2_{t,x}}\le C/L_n$. On a fixed torus,
we use \eqref{loc:mean} with the common positive lower bound on the
masses and the energy bound on $\|\rho_n\|_\gamma$. In $\mathbb R^3$,
we use the homogeneous Sobolev inequality. On all domains,
$\|m_n\|_{p_\gamma}\le\|\rho_n\|_\gamma^{1/2}\|\sqrt{\rho_n}u_n\|_2$.
Write
$$
 S_n=k(\nabla u_n+\nabla u_n^{\mathsf T})
                +(1-2k)\operatorname{div}u_n\,{\rm Id},\qquad
 U_n=\rho_n u_n\otimes u_n+P_n\,{\rm Id}.
$$
Then $\operatorname{div} S_n=\mathcal L u_n$ and
$\partial_t m_n+\operatorname{div} U_n=\operatorname{div}S_n-h_nu_n$.
By conservation of mass and the energy inequality, we have on each $(0,T)$
\begin{align*}
 &\|\rho_n\|_{L^\infty_t(L^1\cap L^\gamma)}
 +\|m_n\|_{L^\infty_t(L^1\cap L^{p_\gamma})}
 +\|\rho_n|u_n|^2+P_n\|_{L^\infty_tL^1}\\
 &\qquad+\|\nabla u_n\|_{L^2_{t,x}}+\|S_n\|_{L^2_{t,x}}
 +\|u_n\|_{L^2_tL^6}+\sqrt{h_n}\|u_n\|_{L^2_{t,x}}\le C_T .
\end{align*}
Let $\chi_R(x)=\chi_1(x/R)$ be a smooth cutoff function equal to one on $B_R$
and to zero outside $B_{2R}$, with $0\le\chi_R\le1$ and
$|\nabla\chi_R|\le C/R$. Testing the continuity equation with $\chi_R$,
we obtain, on $\mathbb R^3$ and on cells with $L_n>4R$,
\begin{equation}\label{whole:tight}
 \sup_{t\le T}\int_{|x|>2R}\rho_n(t)
 \le\int_{|x|>R}\rho_{0n}+C_T/R .
\end{equation}
Indeed, we subtract the resulting identity from the conservation of mass and use
$\|m_n\|_1\le\|\rho_n\|_1^{1/2}\|\sqrt{\rho_n}u_n\|_2$.

\subsubsection*{A mixed moment of density and kinetic energy}
Let $I\Subset J\Subset(0,T)$ be open intervals. We omit the index $n$ and
put $K=\rho|u|^2$, $R=\rho_r$ and $s_*=\gamma+1/4$.
Here $K$ is twice the kinetic energy density. The symbols
$\rho,m,u,P,U,S,h$ stand for the density, momentum, velocity,
pressure, inviscid momentum flux $U_n$, viscous stress $S_n$ and damping
coefficient at the same index $n$. In particular
$P=\rho^\gamma+\iota_n\rho^\Gamma$ and $U=m\otimes u+P\,{\rm Id}$.
We prove
that, on the whole space or on one periodic cell,
\begin{equation}\label{new:mixed}
 \int_I\!\!\int R^{s_*}K_r\,dx\,dt
       \le C_I r^{-11/4}(1+|\log r|)^2,\qquad 0<r<1 .
\end{equation}
Here $R$ and $K_r$ are separate spatial convolutions with
$\eta_r$, using the lift in the periodic case. In particular,
$K_r=\eta_r*_x(\rho|u|^2)$ and $R=\eta_r*_x\rho$.
The power $s_*$ is taken after the convolution of $\rho$. The constant is
independent of the artificial pressure coefficient and uniform on
expanding cells. The proof uses only the inequality $P\ge\rho^\gamma$, the two
balance laws and the preceding uniform bounds.

We choose $0\le\zeta\le1$ in $C_c^\infty(J)$ equal to one on a
neighborhood of $\overline I$, with $\|\zeta'\|_{L^1(J)}=2$.
We take $0\le\chi\le1$ smooth, equal to one on $B_{2N}$, supported
in $B_{3N}$, with $|\nabla\chi|\le C/N$. On $\mathbb R^3$, we take
$N\ge10$ and work first on $D_N=B_N$. On a periodic lift, we take
$N=10+L$ and let $D_N$ be the centered cell. In either case,
$D_N\subset B_N$. We extend the following fields by zero and then
periodize in all four variables with period $\Lambda=20(N+T+10)$.
The norms of the resulting fields $A,S^0$ and of their source terms
$F,G$ are taken over $\mathcal Q$ with measure $dt\,dx$. Set
$$
 A=\zeta\chi\begin{pmatrix}\rho&m^{\mathsf T}\\m&U\end{pmatrix},
 \qquad S^0=\zeta\chi S .
$$
Since $A$ is the sum of $\zeta\chi\rho(1,u)\otimes(1,u)$ and
$\zeta\chi\operatorname{diag}(0,P\,{\rm Id})$, we have $A\ge0$.
The support meets a bounded number of cells on the periodic lift,
uniformly as $L\to\infty$. Thus
$\|\operatorname{tr} A\|_1+\|S^0\|_2\le C_T$.
By the balance laws,
\begin{align*}
 \operatorname{Div}\big(A-\operatorname{diag}(0,S^0)\big)&=F+G,\\
 F&=\zeta'\chi(\rho,m)+\zeta(m\cdot\nabla\chi,U\nabla\chi),\\
 G&=-\zeta(0,S\nabla\chi+h\chi u).
\end{align*}
The energy bounds give $\|F\|_1\le C_T$. Taking the norms of
$S$ and $u$ on the right over $(0,T)\times\operatorname{supp}\chi$,
we also have
$$
 \Lambda\|G\|_2\le C\frac{\Lambda}{N}\|S\|_2+
 \Lambda\sqrt h\,(\sqrt h\,\|u\|_2)\le C_T ,
$$
where the last term is omitted for $h=0$. Indeed, $\Lambda/N\le C_T$
and $\Lambda\sqrt h=20(1+(T+20)/L)$ on expanding cells.
Constants for a fixed torus may depend on its period.

We first estimate the distance on which the smoothed density remains comparable
to its value at a given point. We consider the fields without the cutoffs and write
$\phi_r=r^{-3/2}\phi(\cdot/r)$, so that $\eta_r=\phi_r^2$.
The continuity equation gives
$\partial_t R=-\sum_i(\partial_i\eta_r)*m_i$, while
$\nabla R=(\nabla\eta_r)*\rho$. Since $|m|=\sqrt\rho\sqrt K$,
the Cauchy--Schwarz inequality yields
$$
 |\partial_t R|+|\nabla R|\le
 C\sqrt R\,\|\nabla\phi_r\|_\infty
 \left(\int_{B_r(x)}(\rho+K)(t,y)\,dy\right)^{1/2}
 \le C_T r^{-5/2}\sqrt R .
$$
For fixed $r$, $R+K_r\le C_T r^{-3}$ by the mass and energy bounds, so
$R\in W^{1,\infty}$ on the space-time strip, using the lift
in the periodic case. Applying the chain rule to $\sqrt{R+\epsilon}$
and letting $\epsilon\downarrow0$ gives a representative satisfying
$$
 |\sqrt{R(z)}-\sqrt{R(z')}|\le C_T r^{-5/2}|z-z'|.
$$
We use this representative throughout.

Put $\mathcal U=\{(t,x)\in I\times D_N:R(t,x)\ge1\}$ and
$$
 W=\mathbf1_{\mathcal U} R^{s_*}K_r,\qquad D_*=\int_{I\times D_N} W\,dx\,dt .
$$
We extend $W$ and $\mathbf1_{\mathcal U}K_r$ by zero to $\mathcal Q$.
Since $\int_{I\times D_N} K_r\le C_T$, the part on $\{R<1\}$
is bounded, and $D_*\le C_T r^{-3s_*}$ for fixed $r$.
If $D_*=0$, then estimate~\eqref{new:mixed} holds on $I\times D_N$. Otherwise we put $w=W/D_*$, so that
$\int_{\mathcal Q}w=1$.

We choose $v$ by estimate~\eqref{new:avg} applied to $S^0$ and set
\begin{equation}\label{new:dust}
 B(z)=T_v A_r(z)+\int\kappa(s)w(z_s)
                          h_v(s)\otimes h_v(s)\,ds .
\end{equation}
This matrix field is positive semidefinite, and its trace has a bounded integral,
since $|2sv|\le8$ on the support of $\kappa$. The divergence of
the second term is the $L^1$ field
$$
 J_v(z)=\int(\kappa h_v)'(s)w(z_s)\,ds,\qquad
 \|J_v\|_1\le\|(\kappa h_v)'\|_1\le C .
$$
Indeed, in the distributional pairing, we translate the test field
to $\Phi(y+(s,s^2v))$ and integrate its $s$ derivative by parts.
No derivative of $w$ is needed. For every test field in
condition~\eqref{new:dual}, we therefore have
\begin{align*}
 \int_{\mathcal Q}B:e(\Phi)
 &=\int_{\mathcal Q}T_v(S^0)_r:E_{xx}
   -\int_{\mathcal Q}\big(T_v F_r+T_v G_r+J_v\big)\cdot\Phi .
\end{align*}
By estimates~\eqref{new:phi} and~\eqref{new:avg}, the absolute value
is at most
$$
 C\big((1+|\log r|)\|S^0\|_2+\|F\|_1+\Lambda\|G\|_2+1\big).
$$
Thus condition~\eqref{new:dual} holds with
$M=C_T(1+|\log r|)\ge1$, independently of $D_*$.
Applying estimate~\eqref{new:serre}, we obtain
\begin{equation}\label{new:up}
 \int_{\mathcal Q}(\det B)^{1/3}\le C_T(1+|\log r|)^{4/3}.
\end{equation}

Let $T_v^0$ denote integration along the same parabola with weight
$\mathbf1_{[2,3]}$. We put
$$
 X=T_v^0 W,\qquad Y=T_v^0(\mathbf1_{\mathcal U} K_r),\qquad
 p=T_v((\zeta\chi P)_r).
$$
We claim that, almost everywhere on $\mathcal Q$,
\begin{equation}\label{new:vol}
 \det B\ge \tfrac1{128}(T_v w)p^2Y .
\end{equation}
For the chosen $v$ and every null set $E\subset\mathcal Q$,
$$
 \int_{\mathcal Q}\int_1^4\mathbf1_E(z_s)\,ds\,dz=3|E|=0 .
$$
We apply this to the union of the exceptional sets in the convolution
bounds below. We may thus fix $z$ for which these bounds hold at
$z_s$ for almost every $s\in[1,4]$, with the same exceptional set in $s$
for all subintervals. We also take $B(z)$ and $p(z)$ finite.

For each fixed $z$, the symbols $\mu$ and $\lambda$ below denote scalar
measures on velocity space $\mathbb R^3$ associated with the fluid and
the auxiliary mass, respectively. For nonnegative Borel functions $f$,
they are defined by
\begin{align*}
 \int f\,d\mu
 &=\int_2^3\mathbf1_{\mathcal U}(z_s)
                 \big(\rho f(u)\big)_r(z_s)\,ds ,\\
 \int f\,d\lambda&=\int\kappa(s)w(z_s)f(2sv)\,ds .
\end{align*}
In the first integral, the convolution is evaluated only when
$z_s\in\mathcal U$. There $\kappa=1$, $\zeta=1$ and $\chi=1$
on the whole convolution ball, since $D_N+B_r\subset B_{2N}$.
Consequently, the fluid contribution defining $\mu$ is obtained
by discarding positive semidefinite matrices from the kinetic
part of $T_v A_r$. In particular,
$$
 B\ge \mathsf M+p\operatorname{diag}(0,{\rm Id}),\qquad
 \mathsf M=\int(1,a)\otimes(1,a)\,d(\mu+\lambda)(a).
$$
Here the indices of $\mathsf M$ run from $0$ to $3$.
The measures have finite second moments. Jensen's inequality gives
$P_r\ge R^\gamma\ge R$ on $\mathcal U$, whence
$$
 \int d\mu\le p,\qquad \int |a|^2\,d\mu(a)=Y,\qquad
 \int d\lambda=T_vw,\qquad |b|\le8\ \text{on }\operatorname{supp}\lambda .
$$
By monotonicity of the determinant on positive semidefinite
matrices and nonnegativity of all principal minors of $\mathsf M$,
the terms of degree three and two in $p$ give
\begin{align*}
 \det B&\ge p^3\mathsf M_{00}+p^2\sum_{i=1}^3
       (\mathsf M_{00}\mathsf M_{ii}-\mathsf M_{0i}^2)\\
 &\ge p^2\iint(1+|a-b|^2)\,d\mu(a)\,d\lambda(b).
\end{align*}
Indeed, $p\mathsf M_{00}\ge(\int d\mu)(\int d\lambda)$, and the sum
is half the integral of $|a-b|^2$ against the product measure
$(\mu+\lambda)\otimes(\mu+\lambda)$.
The two cross terms are equal. Since
$|a|^2\le2|a-b|^2+128\le128(1+|a-b|^2)$, this proves
inequality~\eqref{new:vol} without dividing by $p$ or $T_vw$.

We next bound $p(z)$ from below. Fix $s_0\in[2,3]$ with
$z_{s_0}\in\mathcal U$.
We work on the lift containing this point in $I\times D_N$.
Put $R_0=R(z_{s_0})$ and
$\delta=c_I r^{5/2}\sqrt{R_0}$. Since $R_0\le C_T r^{-3}$,
we have $\delta\le C_T c_I r$. We choose $c_I>0$ so small
that $\delta\le1/2$ and $\zeta=1$ within distance $\delta$ of $I$.
For $|s-s_0|\le\delta$, we have $\kappa(s)=1$ and $8\delta+r<N$,
so the spatial convolution at $z_s$ stays in $B_{2N}$.
The period $\Lambda$ contains this entire neighborhood.
Since $|h_v|\le9$, decreasing $c_I$ once more if necessary, we obtain
$$
 |\sqrt{R(z_s)}-\sqrt{R_0}|
 \le 9 C_T r^{-5/2}\delta\le\tfrac12\sqrt{R_0}.
$$
Although $z_s$ may leave $\mathcal U$, the cutoffs still equal one
on the convolution ball. For almost every $s$ in this interval, we have
$(\zeta\chi P)_r(z_s)=P_r(z_s)\ge R(z_s)^\gamma$. Thus
$$
 p(z)\ge\int_{s_0-\delta}^{s_0+\delta}P_r(z_s)\,ds
       \ge 2\delta(R_0/4)^\gamma
       \ge c'_I r^{5/2}R_0^{\gamma+1/2}.
$$
All choices are uniform in $r,N,n,v$.

For almost every $s\in[2,3]$ with $z_s\in\mathcal U$, we use the last bound
with $s_0=s$ and then the inequalities $R^\gamma\le P_r$ and $K_r\le C_T r^{-3}$.
Since $2s_*=(\gamma+1/2)+\gamma$, we obtain
$$
 (R^{2s_*}K_r)(z_s)\le C_I r^{-11/2}p(z)P_r(z_s).
$$
The Cauchy--Schwarz inequality with weight $\mathbf1_{\mathcal U}K_r$ gives
\begin{align*}
 X^2&\le Y\,T_v^0(\mathbf1_{\mathcal U}R^{2s_*}K_r)\\
    &\le C_I r^{-11/2}Yp\,T_v^0(\mathbf1_{\mathcal U}P_r)
     \le C_I r^{-11/2}Yp^2 .
\end{align*}
Here the last inequality uses the same cutoffs as in the mass
bound for $\mu$. Since $\kappa=1$ on $[2,3]$, we have $T_v w\ge X/D_*$.
Combining these two bounds with inequality~\eqref{new:vol}, we obtain
$$
 \det B\ge c_I r^{11/2}X^3/D_*,\qquad
 \int_{\mathcal Q}X=\int_2^3\int_{\mathcal Q}W(z_s)\,dz\,ds=D_* .
$$
Taking cube roots and using estimate~\eqref{new:up}, we obtain
$$
 c_I r^{11/6}D_*^{2/3}
 \le \int_{\mathcal Q}(\det B)^{1/3}
 \le C_T(1+|\log r|)^{4/3}.
$$
Raising this inequality to the power $3/2$, we obtain
$D_*\le C_I r^{-11/4}(1+|\log r|)^2$. Adding the part with $R<1$
proves estimate~\eqref{new:mixed} on $I\times D_N$.
In the whole space we let $N\to\infty$ and use monotone convergence.
Only the integral of the original fields over $I\times D_N$
enters this limit, so no convergence of the selected $v$ is needed.

\subsubsection*{Products at small spatial distances}
We choose
\begin{equation}\label{new:beta}
 \frac{11}{4\gamma+1}<\beta<2,\qquad a=1-\frac{\beta}{2}>0 .
\end{equation}
The interval is nonempty precisely for $\gamma>9/8$.
The exponent $\beta$ in~\eqref{new:beta} is local to the compactness
proof and is independent of the phase of the fourth mode.
Indeed, $11<2(4\gamma+1)$ is equivalent to $8\gamma>9$.
The letter $a$ in the following estimates denotes this positive
gain in the power of the spatial radius. The pressure coefficient
has already been normalized to one.
Below, $C_I$ may also depend on the fixed exponents and cutoffs.
We use H\"older's inequality for the measure $K_r\,dx\,dt$
and the exponents $s_*$ and $s_* /(s_*-1)$ in
estimate~\eqref{new:mixed}. With all integrals over
$I\times\Omega$, we obtain
\begin{align*}
 \iint RK_r
 &\le\left(\iint R^{s_*}K_r\right)^{1/s_*}
                 \left(\iint K_r\right)^{1-1/s_*}\\
 &\le C_I r^{-11/(4\gamma+1)}(1+|\log r|)^{2/s_*}
 \le C_{I,\beta} r^{-\beta}.
\end{align*}
The last inequality uses the strict lower bound on $\beta$ in
condition~\eqref{new:beta}. Write $M_\sigma f(x)=|B_\sigma|^{-1}\int_{B_\sigma(x)}|f(y)|\,dy$.
Thus $M_\sigma m$ is a scalar average of the magnitude of the
momentum at a fixed time.
By the Cauchy--Schwarz inequality and $\min_{\overline B_{1/4}}\eta>0$,
$$
 (M_\sigma m)^2\le M_\sigma\rho\,M_\sigma K\le C\rho_{4\sigma} K_{4\sigma}
 \qquad(0<\sigma<1/4).
$$
Consequently,
\begin{equation}\label{new:positive}
 \|M_\sigma m\|_{L^2(I\times\Omega)}\le C_I \sigma^{a-1}
 \qquad(0<\sigma\le1).
\end{equation}
For $1/4\le \sigma\le2$, the same bound follows from
$\|m\|_{L^\infty_tL^1_x}\le C_T$ by Young's inequality.
Here $\Omega$ can also be an expanding cell. For periodic averages
of radius at most two, we need only a bounded number of neighboring
cells, uniformly for $L\ge1$.

For $0<d\le1$, define the truncated spatial potential
$J_d f(x)=\int_{|x-y|<d}|x-y|^{-2}|f(y)|\,dy$.
We take $q>3/a$ finite and $1/p=1/2+1/q$, or $q=\infty$, $p=2$.
Here the exponents $p,q$ are local to the product estimates.
On the whole space, for every measurable scalar function
$l=l(t,x)$ with $0\le l\le |m|$, we have
\begin{equation}\label{new:near}
 \int_I\!\!\int l J_d f
 \le C_I d^{a-3/q}\|f\|_{L^2(I;L^p)} .
\end{equation}
For periodic data, we restrict $l$ to finitely many cells and
use the lifted $f$ within distance one of them, extended by zero
elsewhere. The averages $M_{2\sigma}l$, $\sigma\le1$, are supported
within distance two of these cells and bounded by the corresponding
periodic averages of $|m|$. Thus, for $L\ge1$, the number of cells
needed below is bounded in terms of the number chosen initially.
For $0<\sigma\le1$, we have $M_\sigma l\le 8M_\sigma(M_{2\sigma}l)$ by the
inclusion $B_\sigma(x)\subset B_{2\sigma}(y)$ for $y\in B_\sigma(x)$.
Writing $1/p'=1/2-1/q$, we obtain from Young's inequality and
estimate~\eqref{new:positive}, extended to radius two,
$$
 \|M_\sigma l\|_{L^2_tL^{p'}_x}
 \le C \sigma^{-3/q}\|M_{2\sigma}l\|_{L^2_{t,x}}
 \le C_I \sigma^{a-1-3/q}.
$$
By Fubini's theorem, the contribution of $\sigma/2<|x-y|\le \sigma$ to the
left-hand side of inequality~\eqref{new:near} is at most
$C\sigma\iint (M_\sigma l)|f|$. Summing over $\sigma=2^{-j}d$, $j\ge0$,
proves inequality~\eqref{new:near}, since $a-3/q>0$.
The summation factor is $(1-2^{-(a-3/q)})^{-1}$.

For a Sobolev function $v$, averaging along segments from $x$ gives
$|v(x)-\eta_d*v(x)|\le C J_d(\nabla v)(x)$ for almost every $x$. Applying
inequality~\eqref{new:near} with $q=\infty$, we obtain
\begin{equation}\label{new:vel}
 \int_I\!\!\int |m|\,|u-u_d|\le C_I d^a .
\end{equation}
On $\{\rho>A\}$, we have $\int|m|\le C A^{(1-\gamma)/2}$ at
each time. Since $\|u_d(t)\|_\infty\le C d^{-1/2}\|u(t)\|_6$,
\begin{equation}\label{new:tail}
 \int_I\!\!\int_{\rho>A} K
 \le C_I(d^a+d^{-1/2} A^{(1-\gamma)/2}) .
\end{equation}
In particular, taking $d=A^{-(\gamma-1)/(1+2a)}$ for $A\ge1$
bounds the left-hand side by $C_I A^{-a(\gamma-1)/(1+2a)}$.

\subsubsection*{The effective flux test in physical space}
In this part we test the momentum equation with $\zeta\mathcal A f$, where
$\mathcal A=\nabla\Delta^{-1}$, $\zeta$ is a test function and $f$ is a localized
function of the density. Up to commutators and terms with derivatives of $\zeta$, the
pressure and the viscous stress then enter through the effective viscous flux
$P-\operatorname{div}u$, where $\nu=1$. In this argument $\theta$ denotes an additional
density exponent. We first prove the pressure estimate
\begin{equation}\label{whole:higher}
 \sup_n\int_I\!\!\int P_n\rho_n^\theta\le C_I
 \quad\text{for some }\theta>0 .
\end{equation}
On $\mathbb R^3$,
$\Delta^{-1}$ is convolution with $-1/(4\pi|z|)$ on compactly
supported data. Write $\mathcal A=\nabla\Delta^{-1}$,
$Q_{ij}=\partial_j\mathcal A_i$ and $Qf=(Q_{ij}f)_{i,j=1}^3$.
In particular $\operatorname{div}\mathcal A f=\operatorname{tr}(Qf)=f$,
with no subtraction of a spatial mean. For $z\ne0$, the kernels are
$$
 A_i(z)=\frac{z_i}{4\pi|z|^3},\qquad
 Q_{ij}(z)=\frac{\delta_{ij}|z|^2-3z_i z_j}{4\pi|z|^5},
$$
where $\delta_{ij}$ is the Kronecker symbol. These kernels are bounded by
$C|z|^{-2}$ and $C|z|^{-3}$, respectively. The full kernel of the
operator $Q_{ij}$ is the principal value of the displayed kernel plus
$\delta_{ij}\delta_0/3$, where $\delta_0$ is the unit mass at zero. For $q>3/a$ finite,
$$
 \|\mathcal A f\|_2+\|\mathcal A f\|_\infty+\|Qf\|_2
 \le C_q(\|f\|_1+\|f\|_q).
$$
This follows from Sobolev duality with $L^{6/5}$, a decomposition of the first
kernel at radius one, and the boundedness of the Fourier multiplier $Q$.

We take a smooth scalar test function $\zeta$ with compact support inside the
space-time domain, using a periodic lift when necessary. Let
$v$ be a smooth spatial cutoff times $u$, equal to $u$ near the
support of $\zeta$. Suppose that $f\in L^\infty_{t,x}$ and $g\in L^2_{t,x}$ have fixed
compact spatial support and satisfy $\partial_t f+\operatorname{div}(fv)=g$.
Define
$$
 \mathcal C_i(v,f)(x)=\int_{\mathbb R^3} Q_{ij}(x-y)
                   (v_j(x)-v_j(y)) f(y)\,dy .
$$
Repeated spatial indices are summed. We claim
\begin{equation*}\tag{T}\label{whole:test}
\begin{aligned}
 0={}&\iint\zeta(P f-S:Q f)
       +\iint\zeta m_i\big(\mathcal C_i(v,f)+\mathcal A_i g\big)\\
 &+\iint\big((\partial_t\zeta)m-h\zeta u\big)\cdot\mathcal A f
        +\iint(U-S)_{ij}(\partial_j\zeta)\mathcal A_i f .
\end{aligned}
\end{equation*}
We understand integrals containing $\mathcal C_i$ as integrals
of the full product against $m_i$. Only the local energy bounds,
the momentum equation with $U=m\otimes u+P\,{\rm Id}$ and
estimate~\eqref{new:positive} are needed here.

To bound the near-diagonal contribution, that is, the contribution of the points with
small $|x-y|$, we apply
inequality~\eqref{new:near} on an interior interval containing the time
support. Write $l=|m|$ restricted to the spatial support of $\zeta$.
For $\sigma/2<|x-y|\le \sigma\le1/4$, averaging along segments to points
in the common ball $B_\sigma(x)\subset B_{2\sigma}(y)$ gives
$$
 |v(x)-v(y)|\le C\big(J_{2\sigma}\nabla v(x)+J_{2\sigma}\nabla v(y)\big).
$$
Indeed, the average of $|v(x)-v(z)|$ on $B_\sigma(x)$ is at most
$C J_\sigma\nabla v(x)$ by polar integration, and the estimate at $y$
uses the volume ratio. The bound holds first for smooth fields and then
almost everywhere by local Sobolev approximation. For the term at $x$, we use
$M_\sigma f\le C \sigma^{-3/q}\|f(t)\|_q$ and inequality~\eqref{new:near} with $p=2$.
More precisely, the contribution at $x$ is at most
$$
 C \sigma^{-3/q}\|f\|_{L^\infty_t L^q_x}\iint l J_{2\sigma}\nabla v
 \le C_I \sigma^{a-3/q}\|f\|_{L^\infty_t L^q_x}\|\nabla v\|_{L^2_{t,x}} .
$$
For the term at $y$, we use
\begin{align*}
 \iint (M_\sigma l)|f|J_{2\sigma}\nabla v
 &\le \|M_\sigma l\|_{L^2_{t,x}}\|f\|_{L^\infty_tL^q_x}
                   \|J_{2\sigma}\nabla v\|_{L^2_t L^{p'}_x}\\
 &\le C_I \sigma^{a-3/q}\|f\|_{L^\infty_tL^q_x}\|\nabla v\|_{L^2_{t,x}} ,
\end{align*}
by Young's inequality with
$\||z|^{-2}\mathbf1_{\{|z|<2\sigma\}}\|_{q'}=
C_q\sigma^{1-3/q}$, where $q'=q/(q-1)<3/2$.
These two annular estimates also hold for $q=\infty$, $p=p'=2$,
using the $L^1$ kernel norm $C\sigma$. Summing over the annuli
and applying inequality~\eqref{new:near} to $g$, we obtain
\begin{align*}
 &\iiint_{|x-y|<d} l(x)
 \left(\frac{|v(x)-v(y)||f(y)|}{|x-y|^3}
          +\frac{|g(y)|}{|x-y|^2}\right)dy\,dx\,dt\\
 &\qquad\le C_I d^{a-3/q}
 \big(\|\nabla v\|_{L^2_{t,x}}\|f\|_{L^\infty_t L^q_x}
                   +\|g\|_{L^2_t L^p_x}\big),\qquad d\le1/4 .
\end{align*}
At distances at least $1/4$, we use the boundedness of the kernels, the bounds
$\int l|v|\le\int_{\operatorname{supp}_x\zeta} K$ and
$\|l\|_1\le C_T$ for almost every time, and the spatial $L^1$ norms of
$f,vf,g$, with $\|vf\|_1\le\|v\|_6\|f\|_{6/5}$. Here $\operatorname{supp}_x\zeta$
is the projection of $\operatorname{supp}\zeta$ to the spatial variables.

To justify identity~\eqref{whole:test}, we use the test field
$\zeta\mathcal A(\eta_\epsilon*f)$ in the momentum equation.
For fixed $\epsilon$, the time derivative of the potential is
$\mathcal A_i(\eta_\epsilon*g)-Q_{ij}(\eta_\epsilon*(v_j f))$
in $L^2_t C^j_{\rm loc}$ for every $j$. Time mollification therefore
gives admissible test fields converging in $H^1_t C^1$ on the support of $\zeta$.
Put $Q_{ij}^\epsilon=Q_{ij}*\eta_\epsilon$, with convolution
of the distributional kernel. We combine the transport term with
the convective term before passing to the limit. Their sum, after multiplication
by $\zeta m_i$, has the spatial factor
\begin{align*}
 &v_j(x)(Q_{ij}^\epsilon*f)(x)-
               (Q_{ij}^\epsilon*(v_jf))(x)\\
 &\qquad=\int Q_{ij}^\epsilon(x-y)(v_j(x)-v_j(y))f(y)\,dy .
\end{align*}
The kernels $Q_{ij}^\epsilon$ and $A_i*\eta_\epsilon$ satisfy
the same size bounds as the original kernels for $z\ne0$,
uniformly in $\epsilon$. Outside $B_{2\epsilon}$ this follows
by comparison of distances. Inside, we use
$Q_{ij}^\epsilon=A_i*\partial_j\eta_\epsilon$ and scaling.
In particular, the term $\delta_{ij}\delta_0/3$ in the
distributional Hessian of $-1/(4\pi|z|)$ gives a kernel
$\delta_{ij}\eta_\epsilon/3$ that need not cancel at fixed
$\epsilon$. Since $\eta_\epsilon(z)\le C|z|^{-3}
\mathbf1_{\{|z|<\epsilon\}}$ for $z\ne0$, its contribution after
pairing with $\zeta m$ is $O(\epsilon^{a-3/q})$ by the preceding
estimate. For the full kernels, we first pass to the limit away
from a fixed neighborhood of the diagonal, where convergence is
smooth, and then shrink the neighborhood, using the same estimate.
For the pressure, we use
$\operatorname{div}\mathcal A(\eta_\epsilon*f)=\eta_\epsilon*f$
and bounded convergence almost everywhere against $P\in L^1_{\rm loc}$.
For the stress, we use strong $L^2$ convergence of the regularized
$Qf$. The remaining terms converge by the potential bounds and the
spatial continuity of $\mathcal A f$ for almost every time. This proves
identity~\eqref{whole:test}.

\subsubsection*{The pressure moment}

Fix $3/a<q<\infty$, $1/p=1/2+1/q$ and $0<\theta<\min(1,\gamma/q)$.
For a smooth nonincreasing cutoff function $\varphi$ equal to one on
$[0,1]$ and to zero on $[2,\infty)$, define
$b_{N,\theta}(z)=\int_0^z\theta(1+y)^{\theta-1}\varphi(y/N)\,dy$.
Thus $b_{N,\theta}(z)$ increases to $(1+z)^\theta-1$ as $N\to\infty$.
Since $|b_{N,\theta}(z)|+|zb_{N,\theta}'(z)|\le C\min(z,z^\theta)$
and $\theta q<\gamma$, the $q$-th power of this sum is bounded by
$C(z\mathbf1_{\{z\le1\}}+z^\gamma\mathbf1_{\{z>1\}})$.
Hence, on one cell or on $\mathbb R^3$,
$$
 \|b_{N,\theta}(\rho)\|_{L^\infty_t(L^1\cap L^q)}
 +\|\rho b_{N,\theta}'(\rho)\|_{L^\infty_t(L^1\cap L^q)}\le C .
$$
On a periodic lift we take $\chi_R(x)=\chi_1(x/R)$ as in
estimate~\eqref{whole:tight}, with $R=L$ so that $\chi_R=1$ on the cell.
In the whole space we take any $R\ge1$. Put
$$
\begin{aligned}
 f&=\chi_{2R} b_{N,\theta}(\rho),\\
 g&=\chi_{2R}\big(b_{N,\theta}(\rho)-\rho b_{N,\theta}'(\rho)\big)\operatorname{div}u
          +b_{N,\theta}(\rho)u\cdot\nabla\chi_{2R}.
\end{aligned}
$$
The renormalized equation gives $\partial_t f+\operatorname{div}(fu)=g$.
For fixed $N,R$, $f$ is bounded and $g\in L^2_{t,x}$, both with
compact spatial support. Uniformly in $N,R$,
$$
 \|f\|_{L^\infty_t(L^1\cap L^q)}
   +\|g\|_{L^2_t(L^1\cap L^p)}\le C_T .
$$
Indeed, $\|\nabla\chi_{2R}\|_3\le C$, so $u\cdot\nabla\chi_{2R}$
is bounded in $L^2_{t,x}$, and $b_{N,\theta}(\rho)$ is bounded in
$L^\infty_t(L^2\cap L^q)$ on the support. The same cutoff
estimate gives $\|\nabla(\chi_{8R}u)\|_{L^2_{t,x}}\le C_T$.
All cutoffs meet a bounded number of cells in the periodic case.

We take $v=\chi_{8R}u$ and $\zeta=\alpha\chi_R$ with
$0\le\alpha\in C_c^\infty(J)$ equal to one on $I$.
Together with estimate~\eqref{new:positive} on $J$ within a slightly larger
interval, the preceding absolute estimates bound the second
integral in identity~\eqref{whole:test} by $C_I$. The potential estimates
bound the stress term and the term with $\alpha'$.
Terms involving $\nabla\chi_R$ are bounded by
$$
 \frac C R\big(\|U\|_{L^1_{t,x}}\|\mathcal A f\|_{L^\infty_{t,x}}
                +\|S\|_{L^2_{t,x}}\|\mathcal A f\|_{L^2_{t,x}}\big)
$$
with the field norms taken on $\operatorname{supp}\chi_R$.
The damping term is at most
$Ch\|u\|_{L^2_{t,x}}\|\mathcal A f\|_{L^2_{t,x}}=O_T(\sqrt h)$
on the same set. Since $\chi_{2R}=1$ on $\operatorname{supp}\chi_R$,
the pressure term is exactly $\iint\alpha\chi_R P b_{N,\theta}(\rho)$
and is bounded above by $C_I$ independently of $N,R,n$.
In the periodic case we restrict to one cell, and in the whole space we apply
Fatou's lemma as $R\to\infty$. We then let $N\to\infty$ and use
monotone convergence. Since $(1+z)^\theta-1\ge c_\theta z^\theta$
for $z\ge1$, the energy bound on $\{\rho\le1\}$ gives
estimate~\eqref{whole:higher}.

\subsubsection*{Limits of the conserved variables}

Fix $T<\infty$. On a fixed torus, we use the periodic lift for local
test functions and integrate global bounds over one cell. Constants on
a compact subset of the lift may depend on the number of cells
it meets. On expanding cells we take $n$ so large that all
cutoffs in a given calculation are supported inside the cell.
After extraction, $u_n\rightharpoonup u$ in $L^2_tL^6_x$ and
$\nabla u_n\rightharpoonup\nabla u$ in $L^2_{t,x}$. Indeed, compactly
supported test functions identify the weak limit of the interior gradients.
For each spatial cutoff $\xi\in C_c^\infty(\mathbb R^3)$, the equations give
$$
 \|\partial_t(\xi\rho_n)\|_{L^2_tH^{-s}}
 +\|\partial_t(\xi m_n)\|_{L^2_tH^{-s}}\le C_{\xi,T,s},
 \qquad s>5/2,
$$
by $H^s\hookrightarrow W^{1,\infty}$ and the bounds on $m_n,U_n,S_n$
and $h_nu_n$. Equicontinuity against smooth test functions, uniform bounds and
density in the dual spaces give, along a subsequence,
$$
 \rho_n\to\rho\ \text{in }C([0,T];L^\gamma_{\rm weak}),\qquad
 m_n\to m\ \text{in }C([0,T];L^{p_\gamma}_{\rm weak}).
$$
This includes the zero extensions on expanding cells, since each
fixed compact set is eventually in the interior. In particular, the
initial values are $\rho_0,m_0$. Testing with spatial cutoffs and
using estimate~\eqref{whole:tight} and condition~\eqref{whole:data}, we obtain
$\int\rho(t)=\int\rho_0$ for every $t$ in the whole-space limit.
On a fixed torus, the same identity follows by testing with a constant.
At each time, weak lower semicontinuity gives a uniform bound on
$\mathcal E(\rho(t),m(t))$. For the kinetic part, we use
$|m|^2/(2\rho)=\sup_w(m\cdot w-\rho|w|^2/2)$ with the vacuum convention of
Section~\ref{intro:laws}.

We specify the countable family of density functions for which the
same subsequence will be used. Throughout the rest of this compactness
proof $b$ denotes a function of the density. Choose a smooth
nonincreasing function $\omega:[0,\infty)\to[0,1]$ equal to one on
$[0,1]$ and to zero on $[3,\infty)$. For $j\in\mathbb N$ and $z\ge0$, put
$$
\begin{aligned}
 T_j(z)&=\int_0^z\omega(y/j)\,dy,
 &b_j(z)&=\int_0^z\min(jy,1)T_j'(y)\,dy,\\
 B_j(z)&=\int_0^z(z-y)\frac{b_j'(y)}{y}\,dy,
 &c_j&=\int_0^\infty\frac{b_j'(y)}{y}\,dy .
\end{aligned}
$$
Here $T_j$ agrees with the identity up to $j$ and is constant from
$3j$ onward. The modification $b_j$ makes $b_j'(y)/y$ continuous at
zero with value $j$. Thus $c_j$ is the slope of $B_j$ on $[3j,\infty)$.
We take $b$ from the family $T_j,b_j,B_j-c_j\mathrm{id}$, where
$\mathrm{id}(z)=z$. All three functions have compactly supported
derivatives. The first is used to identify the momentum and control
oscillations. The other two will be used to prove strong convergence
of the density.

For any fixed $C^1$ function $b$ with compactly supported derivative,
$\xi b(\rho_n)$ is bounded in $L^\infty_tL^2_x$ and its time
derivative in $L^2_tH^{-1}$ by the renormalized continuity equation. In fact,
both $b(z)$ and $zb'(z)$ are bounded. On fixed compact supports,
$L^{p_\gamma}\Subset H^{-s}$ and $L^2\Subset H^{-1}$ by duality
and Rellich's theorem on a larger ball. By
\cite[Corollary~4, p.~85]{Simon}, after extraction,
$$
 \xi m_n\to\xi m\quad\text{in }C([0,T];H^{-s}),\qquad
 \xi b(\rho_n)\to\xi\overline{b(\rho)}
             \quad\text{in }C([0,T];H^{-1}).
$$
Here and below, bars denote weak limits along the same subsequence.
A bar over a product denotes the limit of the entire product. For
example, $\overline{\rho^\gamma b(\rho)}$ is the weak limit of
$\rho_n^\gamma b(\rho_n)$, and $\overline{\rho^\gamma}\,\overline{b(\rho)}$
is the product of two separate limits. We will identify their
difference in~\eqref{whole:flux}.
On a countable exhaustion, we extract simultaneously for the family
specified above and for the oscillation terms. We include the products of $b(\rho_n)$ with $\rho_n^\gamma$
and $\operatorname{div}u_n$, as well as those of $\rho_n b'(\rho_n)$
with $\operatorname{div}u_n$. For each fixed $b$, the bounds follow from
estimate~\eqref{whole:higher} and the energy inequality.
Cutoffs equal to one on successive balls suffice, since
multiplication by a fixed smooth cutoff is continuous on these
Sobolev spaces. In particular,
$b(\rho_n)u_n\to\overline{b(\rho)}u$ locally in the sense of distributions by
the duality between $H^{-1}$ and $H^1$.

We next prove that, for each $I\Subset(0,T)$,
$$
 \xi m_n\longrightarrow \xi m\quad\text{in }L^2(I;H^{-1}(\mathbb R^3)).
$$
The limit $m$ inherits estimate~\eqref{new:positive} on bounded
sets. Indeed, for $D+B_\sigma\subset D'$ with $D'$ bounded,
$w\mapsto\|M_\sigma w\|_{L^2(I\times D)}$ is convex and lower
semicontinuous on $L^{p_\gamma}(I\times D')$ by Fatou's lemma.
Weak lower semicontinuity gives the bound with constants uniform
for $0<\sigma\le2$ on fixed supports.

Write $M$ for either $\xi m_n$ or $\xi m$. As in the proof of
estimate~\eqref{new:vel}, by inequality~\eqref{new:near} with
$q=\infty$, for $w\in C_c^\infty(I\times\mathbb R^3)$ we have
$$
 \iint_{I\times\mathbb R^3}|M|\,|w-\eta_d*w|
      \le C_{I,\xi}d^a\|\nabla w\|_{L^2_{t,x}},\qquad 0<d<1 .
$$
Taking $d=1/2$ and using $\|M\|_{L^\infty_tL^1_x}\le C_{T,\xi}$ for
the smoothed part gives
$\iint |M|\,|w|\le C_{I,\xi}\|w\|_{L^2(I;H^1)}$.
By density and Fatou's lemma, this holds for all $w\in L^2(I;H^1)$,
so the duality pairing with $M$ agrees with integration. Since
$\eta$ is even, the difference estimate gives
$\|M-\eta_d*M\|_{L^2(I;H^{-1})}\le C_{I,\xi}d^a$.
For fixed $d$, convolution maps $H^{-s}$ continuously to $H^{-1}$.
Consequently,
$$
 \|\xi(m_n-m)\|_{L^2(I;H^{-1})}
 \le 2C_{I,\xi}d^a+C_{I,d,s}\|\xi(m_n-m)\|_{C_tH^{-s}} .
$$
Letting first $n\to\infty$ and then $d\downarrow0$, we obtain the
asserted convergence without the restriction $\gamma>3/2$.

The concave truncations $T_j$ defined above increase to the identity.
Write $Z_j=\overline{T_j(\rho)}$ for the weak limit of $T_j(\rho_n)$
as $n\to\infty$ at fixed $j$. Thus $Z_j$ is a function of $(t,x)$. On each domain,
\begin{align*}
 \|\rho_n-T_j(\rho_n)\|_{L^\infty_tL^1_x}&\le C j^{1-\gamma},\\
 \|m_n-T_j(\rho_n)u_n\|_{L^\infty_tL^1_x}
 &\le \|\sqrt{\rho_n}u_n\|_{L^\infty_tL^2_x}
      \|\rho_n-T_j(\rho_n)\|_{L^\infty_tL^1_x}^{1/2}.
\end{align*}
For each fixed $j$, we may pass to the distributional limit
in both differences. By duality against smooth bounded test functions
on a compact cylinder $K$, that is, the product of a compact time interval and a
compact set in space, we obtain
$$
 \|\rho-Z_j\|_{L^1(K)}\le C_T j^{1-\gamma},\qquad
 \|m-Z_j u\|_{L^1(K)}\le C_T j^{(1-\gamma)/2}.
$$
Since $Z_j$ increases, it converges to $\rho$ almost everywhere. The second
bound identifies the pointwise limit of $Z_j u$ with $m$. It follows
that $m=\rho u$ and $\rho|u|^2\in L^\infty_tL^1_x$. Pairing the
strong $L^2(I;H^{-1})$ convergence of the localized momenta with
the weak $L^2(I;H^1)$ convergence of the localized velocities
gives $m_n\otimes u_n\to m\otimes u$ in distributions on
$(0,T)\times\Omega$.

To obtain weak $L^1$ convergence on compact interior cylinders, put
$K_{n,A}=\mathbf1_{\{\rho_n\le A\}}\rho_n|u_n|^2$. Interpolation gives
$$
 \iint K_{n,A}^{5/3}
 \le \|K_{n,A}\|_{L^\infty_tL^1_x}^{2/3}
       \int\|K_{n,A}(t)\|_3\,dt\le C_T A .
$$
Combining this bound with estimate~\eqref{new:tail} on
$\{\rho_n>A\}$ gives uniform integrability. By the Dunford--Pettis
theorem on a larger interior cylinder and the distributional limit,
both the tensors and their traces converge weakly in $L^1$ on
compact interior cylinders.

By estimate~\eqref{whole:higher}, $\rho_n^\gamma$ is bounded in
$L^{1+\theta/\gamma}(I\times\Omega)$. The artificial pressure can
be removed on the entire spatial domain. Indeed, for $A\ge1$,
$$
 \iint_{I\times\Omega}\iota_n\rho_n^\Gamma
 \le \iota_n A^{\Gamma-1}\iint_{I\times\Omega}\rho_n+C_I A^{-\theta},
$$
using mass on $\{\rho_n\le A\}$ and estimate~\eqref{whole:higher}
on its complement. Letting $n\to\infty$ and then $A\to\infty$, we obtain
$P_n\rightharpoonup\overline{\rho^\gamma}$ locally in $L^1$
at positive times. Testing the energy bound with nonnegative time weights and
exhausting the domain, we also have $\overline{\rho^\gamma}\in L^\infty_tL^1_x$.
The limiting momentum equation has this
pressure and no damping. Both equations retain the initial terms.
Indeed, in their weak formulations with a fixed smooth test function, the
integrals over $(0,\epsilon)$ are $O(\epsilon+\sqrt\epsilon)$
uniformly by the flux, stress and damping bounds. The initial
terms converge by condition~\eqref{whole:data}.

\subsubsection*{Effective viscous flux}

Fix $b$ in the preceding family and a smooth test function $\zeta$ with
compact support in $I\times\mathbb R^3$, working on the lift for
a fixed torus. We take $\chi,\psi\in C_c^\infty(\mathbb R^3)$ with
$\chi=1$ near the spatial support of $\zeta$ and $\psi=1$ near
$\operatorname{supp}\chi$. Put $v_n=\psi u_n$, $v=\psi u$,
$f_n=\chi b(\rho_n)$ and
$$
 g_n=\chi\big(b(\rho_n)-\rho_n b'(\rho_n)\big)\operatorname{div}u_n
       +b(\rho_n)u_n\cdot\nabla\chi .
$$
By the renormalized continuity equation, $\partial_t f_n+\operatorname{div}(f_n v_n)=g_n$.
We have $f_n\to\bar f=\chi\overline{b(\rho)}$ in $C_tH^{-1}$
and $g_n\rightharpoonup\bar g$ in $L^2_{t,x}$. Moreover,
$f_nv_n\rightharpoonup\bar f v$ in $L^2_{t,x}$ by the uniform bound
and the distributional limit. Hence
$\partial_t\bar f+\operatorname{div}(\bar f v)=\bar g$.
We check the hypotheses of identity~\eqref{whole:test} for this
limit. The uniform bound for $f_n$ and its distributional convergence
give $\bar f\in L^\infty$, and $\bar f,\bar g$ have fixed compact
spatial support. We have already proved $m=\rho u$, the local
energy bounds and estimate~\eqref{new:positive} for $m$. The limiting
momentum equation has $h=0$ and
$U=m\otimes u+\overline{\rho^\gamma}\,{\rm Id}\in L^1_{\rm loc}$.
Thus we can use~\eqref{whole:test} with $\bar f,\bar g$ and
$P=\overline{\rho^\gamma}$. This step uses neither the renormalized
equation for $\rho$ nor the identification of either barred quantity.

We compare the terms in identity~\eqref{whole:test} containing
$\mathcal C_i$ and $\mathcal A_i g$. Let $0<\delta<1/8$ be a spatial cutoff radius. We multiply
both kernels $Q_{ij}(z),A_i(z)$ by a smooth cutoff function with values
between zero and one that vanishes on $B_\delta$ and equals one outside
$B_{2\delta}$. We denote the resulting kernels by $Q_{ij,\delta},A_{i,\delta}$.
By the annular estimates with $q=\infty$, the error is at most
$$
 C_{I,\zeta}\delta^a
   \big(\|\nabla v_n\|_{L^2_{t,x}}\|f_n\|_{L^\infty_{t,x}}+
                      \|g_n\|_{L^2_{t,x}}\big)
 \le C_{I,\zeta,b}\delta^a
$$
for the sequence, with the same bound for the limit. The constants
may depend on the cutoffs and on $b$, which stays fixed.

For fixed $\delta$, the expression paired with $\zeta m_{n,i}$ is
$$
 v_{n,j}(Q_{ij,\delta}*f_n)-Q_{ij,\delta}*(v_{n,j} f_n)
                                  +A_{i,\delta}*g_n .
$$
It converges weakly in $L^2(I;H^1)$ on every ball to the same
expression with $v,\bar f,\bar g$. Indeed, for $K=Q_{ij,\delta}$,
$$
 \|K*(f_n-\bar f)\|_{L^\infty_t W^{1,\infty}_x}
 \le C\|K\|_{H^2}\|f_n-\bar f\|_{C_tH^{-1}}\longrightarrow0 .
$$
This proves the assertion for the first term by the weak
$L^2_tH^1$ convergence of $v_n$. For the other two terms,
convolution with either cut kernel maps $L^2$ functions on the
fixed support continuously into $H^1$ on each ball. We can now
pair with $\zeta m_n\to\zeta m$ strongly in $L^2(I;H^{-1})$.
Thus the integrals with truncated kernels converge for every fixed $\delta$.

The potentials $\mathcal A f_n$ converge uniformly to $\mathcal A\bar f$.
Indeed, for $0<d<1/8$, the kernel on $B_{2d}$ has $L^1$ norm at most
$Cd$, while $A_{i,d}\in H^1$. Hence
$$
 \|\mathcal A(f_n-\bar f)\|_{L^\infty_{t,x}}
 \le Cd\|f_n-\bar f\|_{L^\infty_{t,x}}+C_d\|f_n-\bar f\|_{C_tH^{-1}} .
$$
We let $n\to\infty$ and then $d\downarrow0$. The terms containing
derivatives of $\zeta$ converge by local weak $L^1$ convergence of
$m_n,U_n$ and weak $L^2$ convergence of $S_n$. The damping term
tends to zero, since $h_nu_n\to0$ in $L^2$.

It remains to compare the principal pressure and stress terms.
By symmetry of $Q_{ij}$ and $\partial_j Q_{ij}f=\partial_i f$,
integration by parts gives
$$
 \iint\zeta S_n:\nabla\mathcal A f_n
 =\iint\zeta f_n\operatorname{div}u_n
 +2k\iint u_{n,i}\big((\partial_i\zeta) f_n
                       -(\partial_j\zeta)Q_{ij} f_n\big).
$$
For clarity, $Q_{ij}=\partial_i\partial_j\Delta^{-1}$
is symmetric in $i,j$, and the sum over $j$ in $\partial_j Q_{ij}f$
is $\partial_i f$. For smooth fields the two integrations by parts give
\begin{align*}
 \iint\zeta\,\partial_j u_{n,i}\,Q_{ij}f_n
 &=-\iint u_{n,i}(\partial_j\zeta)Q_{ij}f_n
       -\iint \zeta u_{n,i}\,\partial_i f_n\\
 &=\iint\zeta f_n\operatorname{div}u_n+
 \iint u_{n,i}\big((\partial_i\zeta)f_n-(\partial_j\zeta)Q_{ij}f_n\big).
\end{align*}
The two gradient terms of $S_n$ supply two copies with coefficient $k$.
The term proportional to the identity contributes $(1-2k)\operatorname{div}u_n$
paired with $\zeta f_n$, since $\sum_i Q_{ii}f_n=f_n$.
Thus the first coefficient is $2k+(1-2k)=1$.
The identity extends by approximation in $H^1$ for the localized velocity
and in $L^2$ for $f_n$.
The last integral converges by the duality between $H^1$ and $H^{-1}$, since
$Q_{ij}$ is bounded on $H^{-1}$ and $f_n\to\bar f$ in $C_tH^{-1}$.
We subtract the two identities, using $\chi=1$ on the support of $\zeta$.
For every fixed $\delta$, the preceding bounds give
$$
 \limsup_{n\to\infty}\left|\iint\zeta\left[
 (P_n-\operatorname{div}u_n)b(\rho_n)
 -(\overline{\rho^\gamma}-\operatorname{div}u)\overline{b(\rho)}
                         \right]\right|
 \le C_{I,\zeta,b}\delta^a .
$$
Since $a>0$, letting $\delta\downarrow0$ gives a zero limit. The artificial
pressure tends to zero in $L^1(I\times\Omega)$, and $b$ is bounded.
By localization, we therefore obtain, almost everywhere,
\begin{equation}\label{whole:flux}
 \overline{\rho^\gamma b(\rho)}
       -\overline{\rho^\gamma}\ \overline{b(\rho)}
 =\overline{b(\rho)\operatorname{div}u}
       -\overline{b(\rho)}\operatorname{div}u .
\end{equation}
We denote the left-hand side by $C[b]$, a function of $(t,x)$
which measures the difference between the weak limit of the product
and the product of the weak limits. For fixed $b$, the two barred
products in~\eqref{whole:flux} are the respective weak limits of
$\rho_n^\gamma b(\rho_n)$ in $L^{1+\theta/\gamma}$ and of
$b(\rho_n)\operatorname{div}u_n$ in $L^2$ on compact interior cylinders.
The order of limits here is important. The cut kernels are kept
fixed while $n\to\infty$, and the estimate with $\delta^a$ then
removes the kernel cutoff. In particular, when $b=T_j$ the index
$j$ remains fixed throughout these two limits. The family of
truncations is countable, so a single null set suffices for all $j$.

\subsubsection*{Oscillations of the truncated densities}

Feireisl \cite[Theorem~1.1 and proof of Proposition~6.1]{Fei} treats
bounded Lipschitz domains in $\mathbb R^3$ with $\gamma>3/2$.
Here we localize estimates (6.1)--(6.2) of that paper and use
the flux identity~\eqref{whole:flux} proved above for $\gamma>9/8$.
For each fixed $j$, we have $0\le T_j\le3j$, and hence, after extraction,
$$
 |T_j(\rho_n)-T_j(\rho)|^{\gamma+1}
 \overset{*}{\rightharpoonup} W_j
 \quad\text{in }L^\infty((0,T)\times\Omega).
$$
Here we use zero extensions on expanding cells.
For $x,y\ge0$, we use the inequality following (6.1) in
\cite[p.~94]{Fei},
$$
 (x^\gamma-y^\gamma)(T_j(x)-T_j(y))\ge |T_j(x)-T_j(y)|^{\gamma+1}.
$$
We apply it with $x=\rho_n$ and $y=\rho$ and integrate against a nonnegative
test function. By the weak convergence of the pressure and of its product with
$T_j(\rho_n)$, and by the weak star convergence of the truncations,
the left-hand side converges in the sense of distributions to
$$
 C[T_j]-(\overline{\rho^\gamma}-\rho^\gamma)(T_j(\rho)-Z_j).
$$
By convexity of $z^\gamma$ and concavity of $T_j$, both factors
in the subtracted product are nonnegative. Hence, using convexity
once more for $|\,\cdot\,|^{\gamma+1}$, we have
$$
 C[T_j]\ge W_j+
 (\overline{\rho^\gamma}-\rho^\gamma)(T_j(\rho)-Z_j)
 \ge W_j\ge |T_j(\rho)-Z_j|^{\gamma+1}.
$$

For a compactly supported cutoff $0\le\zeta\le1$ in the open
space-time domain, the right-hand side of identity~\eqref{whole:flux} gives
\begin{align*}
 \iint\zeta W_j
 &\le \lim_n\iint\zeta(T_j(\rho_n)-Z_j)\operatorname{div}u_n\\
 &\le C_T\limsup_n
   \left(\iint\zeta|T_j(\rho_n)-T_j(\rho)|^2\right)^{1/2}.
\end{align*}
Indeed, by local weak $L^2$ convergence to $Z_j$,
$$
 \iint\zeta|T_j(\rho_n)-T_j(\rho)|^2
 =\iint\zeta|T_j(\rho_n)-Z_j|^2+\iint\zeta|Z_j-T_j(\rho)|^2+o(1).
$$
Put $w_n=T_j(\rho_n)-T_j(\rho)$. By conservation of mass,
$\iint\zeta|w_n|\le C_T$. Interpolating with respect to
$\zeta\,dx\,dt$, we obtain
$$
 \left(\iint\zeta|w_n|^2\right)^{1/2}
 \le \left(\iint\zeta|w_n|\right)^{(\gamma-1)/(2\gamma)}
      \left(\iint\zeta|w_n|^{\gamma+1}\right)^{1/(2\gamma)} .
$$
It follows that $\iint\zeta W_j\le C_T(\iint\zeta W_j)^{1/(2\gamma)}$,
independently of the volume of the support. On a fixed torus, we take
periodic cutoffs and integrate over one cell. By exhaustion,
$$
 \sup_j\iint_{(0,T)\times\Omega}W_j\le C_T .
$$
Moreover, $0\le T_j(\rho)-Z_j\le \rho-Z_j\le
j^{1-\gamma}\overline{\rho^\gamma}$ by the definition of $T_j$.
Interpolating the resulting $L^1$ convergence with the uniform
$L^{\gamma+1}$ bound yields
$$
 \|T_j(\rho)-Z_j\|_{L^2((0,T)\times\Omega)}\longrightarrow0 .
$$

\subsubsection*{Renormalization and strong convergence}

We extend densities by their initial values and velocities by zero to
$-1<t<0$. Both the continuity and the truncated equations hold across zero
for the approximations, by their initial terms. The limit continuity
equation also holds across zero. The compactness
argument for $T_j(\rho_n)$ applies also on this extended interval,
with $Z_j=T_j(\rho_0)$ for negative times by condition~\eqref{whole:data}.
Consequently,
$$
 \partial_t Z_j+\operatorname{div}(Z_j u)=G_j,\qquad
 G_j=\overline{(T_j(\rho)-\rho T_j'(\rho))\operatorname{div}u},
$$
where $G_j$ is a local weak $L^2$ limit. To see explicitly what
happens at the initial time, let $D$ be a bounded spatial set.
The integral of the absolute value of the approximating source over
$(0,h)\times D$ is bounded by
$3j(h|D|)^{1/2}\|\operatorname{div}u_n\|_{L^2((0,h)\times D)}$.
The corresponding bound for the integrand defining $W_j$ is
$(3j)^{\gamma+1}h|D|$. Both tend to zero uniformly in $n$ for
fixed $j$. Thus the extension of the source by zero has no measure
at $t=0$, and the weak star limit defining $W_j$ also applies on
cylinders reaching zero.

For $B\in C^1$ with $B'=0$
on $[M,\infty)$, the bounded function $Z_j$ satisfies
$$
 \partial_t B(Z_j)+\operatorname{div}(B(Z_j)u)
 +(Z_jB'(Z_j)-B(Z_j))\operatorname{div}u=B'(Z_j)G_j .
$$
Indeed, we apply the commutator lemma
\cite[Lemma~II.1(ii), p.~516]{DL} to the transport form with
$Z_j\in L^\infty$ and $u\in L^1_t W^{1,2}_{\rm loc}$ on the
extended interval. The error tends to zero in $L^1_tL^2_{\rm loc}$.
The source $G_j-Z_j\operatorname{div}u$ is locally in $L^2$,
so the mollified chain rule passes to the limit. To remove the
truncation, we follow \cite[proof of Proposition~7.1, pp.~94--96]{Fei} with
the local bound above.

For $j>2M$, we have, on $\{Z_j\le M,\ \rho_n>j\}$,
$$
 0\le T_j(\rho_n)-\rho_nT_j'(\rho_n)
 \le T_j(\rho_n)\le2|T_j(\rho_n)-Z_j|,
 \qquad |T_j(\rho_n)-Z_j|\ge j/2 .
$$
The coefficient vanishes on $\{\rho_n\le j\}$. On every bounded
cylinder $K\subset(0,T)\times\Omega$, including $(0,t)\times D$
for bounded $D$, we use $|T_j(\rho)-Z_j|^{\gamma+1}\le W_j$ and
weak star convergence against $\mathbf1_K$ to obtain
$$
 \limsup_n\int_K|T_j(\rho_n)-Z_j|^{\gamma+1}
 \le 2^{\gamma+1}\int_K W_j\le C_T .
$$
On $\{|w|\ge j/2\}$, one has
$|w|^2\le (j/2)^{1-\gamma}|w|^{\gamma+1}$. Hence, by weak lower
semicontinuity for fixed $j$ and the Cauchy--Schwarz inequality,
\begin{align*}
 \|B'(Z_j)G_j\|_{L^1(K)}
 &\le 2\|B'\|_\infty\limsup_n
 \|\operatorname{div}u_n\|_{L^2(K)}
 \left((j/2)^{1-\gamma}\int_K|T_j(\rho_n)-Z_j|^{\gamma+1}\right)^{1/2}\\
 &\le C_{B,T}j^{(1-\gamma)/2}\longrightarrow0 .
\end{align*}
For fixed $j$, the sources are bounded locally in $L^2$ across
zero and vanish for negative times. Since $Z_j\uparrow\rho$
and the other coefficients involving $B$ are bounded, passage to
the limit on the extended interval gives the renormalized continuity equation
with initial value $B(\rho_0)$.

To eliminate the oscillations, we use $b_j$ and $B_j$ introduced
when selecting the common subsequence. Recall that
$b_j'(y)=\min(jy,1)T_j'(y)$ and $B_j''(y)=b_j'(y)/y$ for $y>0$,
with $b_j(0)=B_j(0)=B_j'(0)=0$.
Since $b_j'(y)/y=j$ for $0<y<1/j$, the function $B_j$ is of class $C^2$ up to
zero. It is convex, and it is affine at infinity. Moreover,
$$
 zB_j'(z)-B_j(z)=b_j(z),\qquad 0\le T_j(z)-b_j(z)\le\min(z,1/j).
$$
Recall that $c_j=B_j'(3j)$ is the final slope of $B_j$. We apply renormalization
to $B_j(z)-c_jz$ and add $c_j$ times the continuity equation.
For the approximations, the nonlinear part of the transport flux
then converges by local
$C_tH^{-1}$ compactness of $B_j(\rho_n)-c_j\rho_n$ and weak
$L^2_tH^1_{\rm loc}$ convergence of $u_n$. The linear part is
$c_j m_n$, and $B_j(\rho_{0n})\to B_j(\rho_0)$ in $L^1$ since
$B_j$ is Lipschitz for fixed $j$. At positive times the difference of
the two divergence terms is, by~\eqref{whole:flux},
$$
 \overline{b_j(\rho)\operatorname{div}u}-b_j(\rho)\operatorname{div}u
 = C[b_j]+\big(\overline{b_j(\rho)}-b_j(\rho)\big)\operatorname{div}u .
$$
Subtracting the equation for the limit density from the limit of the
approximating equations gives, for $d_j=\overline{B_j(\rho)}-B_j(\rho)$,
$$
 \partial_t d_j+\operatorname{div}(d_j u)+C[b_j]
   =\big(b_j(\rho)-\overline{b_j(\rho)}\big)\operatorname{div}u
$$
with zero initial term. By convexity $0\le d_j\le c_j\rho$.
Moreover,
$$
 |C[T_j]-C[b_j]|\le (2/j)\overline{\rho^\gamma},\qquad
 |b_j(\rho)-\overline{b_j(\rho)}|
 \le T_j(\rho)-Z_j+2\min(\rho,1/j).
$$
Indeed, both $T_j(\rho)-b_j(\rho)$ and its barred counterpart
are bounded by $\rho$ and by $1/j$. The last bound above tends
to zero in $L^2_{t,x}$ by the oscillation estimate and
$\min(\rho,1/j)^2\le\rho/j$.
For fixed $j$, the products $b_j(\rho_n)\operatorname{div}u_n$
are bounded locally in $L^2$ across time zero. Thus the equation
for $d_j$ holds on $(-1,T)$ with $d_j=0$ for negative times, where
we extend $C[b_j]$ by zero. For positive times,
$|C[b_j]|\le2\|b_j\|_\infty\overline{\rho^\gamma}$ is integrable.
We integrate in space by periodicity, or test with $\chi_R$ and let
$R\to\infty$ with $j$ fixed. Since $|d_j u|\le c_j|m|$, the
transport error is at most $Cc_j\|m\|_{L^1_{t,x}}/R$.
Consequently, $D_j(t)=\int_\Omega d_j(t)$ belongs to $W^{1,1}(-1,T)$,
and its continuous representative satisfies $D_j(0)=0$ and $D_j(T)\ge0$.
Integrating over $(0,T)$, we obtain
$$
 D_j(T)+\iint C[b_j]
   =\iint\big(b_j(\rho)-\overline{b_j(\rho)}\big)\operatorname{div}u .
$$
It follows that
$$
 \iint W_j\le\iint C[T_j]\le
 \frac2j\iint\overline{\rho^\gamma}
 +\|b_j(\rho)-\overline{b_j(\rho)}\|_{L^2_{t,x}}
       \|\operatorname{div}u\|_{L^2_{t,x}}\longrightarrow0 .
$$
On each compact interior cylinder $K$, it follows that
$$
 \limsup_n\int_K|\rho_n-\rho|
 \le C_T j^{1-\gamma}
     +|K|^{\gamma/(\gamma+1)}\left(\int_K W_j\right)^{1/(\gamma+1)} .
$$
Letting $j\to\infty$, we obtain strong $L^1(K)$ convergence. Since
$\rho_n$ is bounded in $L^{\gamma+\theta}(K)$ by
estimate~\eqref{whole:higher}, interpolation gives strong
$L^\gamma(K)$ convergence. Thus $P_n\to\rho^\gamma$ in $L^1(K)$
and $\overline{\rho^\gamma}=\rho^\gamma$ almost everywhere.

\subsubsection*{Energy and spatial tails}

On a fixed torus, the interior convergence suffices to pass to the limit in the
energy integrals tested against smooth functions of time. In the whole-space
limit, estimate~\eqref{whole:higher} bounds the integral of $P_n$ over
$\{(t,x):t\in I,\ \rho_n(t,x)>A\}$ by $C_I A^{-\theta}$.
The corresponding kinetic integral tends uniformly to zero
by estimate~\eqref{new:tail}. On $\{\rho_n\le A\}$, we have
$P_n\le C_A\rho_n$ since $\sup_n\iota_n<\infty$. By H\"older's inequality,
$$
 \int_I\!\!\int_{B_R^c\cap\{\rho_n\le A\}}\rho_n|u_n|^2
 \le C_T A^{1/3}\left(\sup_{t\le T}\int_{B_R^c}\rho_n(t)\right)^{2/3}.
$$
Indeed, $\rho_n^{3/2}\le A^{1/2}\rho_n$ there, and $u_n$ is bounded
in $L^2_tL^6_x$. For fixed $A,R$, we take the upper limit in $n$.
On expanding cells, we have $L_n>2R$ for all large $n$, so
estimate~\eqref{whole:tight} with radius $R/2$ gives
$$
 \limsup_n\sup_{t\le T}\int_{B_R^c}\rho_n(t)
 \le\int_{B_{R/2}^c}\rho_0+2C_T/R
$$
by condition~\eqref{whole:data}. Letting $R\to\infty$ and finally
$A\to\infty$, we obtain
$$
 \lim_{R\to\infty}\limsup_{n\to\infty}
 \int_I\!\!\int_{|x|>R}(P_n+\rho_n|u_n|^2)=0 .
$$
Thus $\rho_n\to\rho$ in $L^\gamma(I\times\Omega)$ by local
convergence and the preceding limit as $R\to\infty$. Together with the $L^1(I\times\Omega)$
convergence of the artificial pressure to zero, this gives
$$
 H_{\iota_n}(\rho_n)=\frac{\rho_n^\gamma}{\gamma-1}
       +\frac{\iota_n\rho_n^\Gamma}{\Gamma-1}
 \longrightarrow \frac{\rho^\gamma}{\gamma-1}
 \quad\text{in }L^1(I\times\Omega).
$$
By weak $L^1$ convergence of the traces of the convective
tensors on compact cylinders and the same tail bound, the total
energies converge against smooth functions of time supported in $I$.
For $I=(\epsilon,T-\epsilon)$, the $L^\infty_tL^\gamma_x$ bounds
give
$$
 \int_{(0,T)\setminus I}\|\rho_n-\rho\|_\gamma^\gamma\,dt
 \le C_T\epsilon .
$$
Letting $\epsilon\downarrow0$ after $n\to\infty$ proves the
asserted strong convergence on $(0,T)\times\Omega$.

For every bounded nonnegative time weight, weak lower semicontinuity
of the integrated dissipation follows from its representation as
$k\|\operatorname{curl}u\|_2^2+\|\operatorname{div}u\|_2^2$.
On expanding cells, we use the zero extensions of the interior curls
and divergences. Omitting the damping dissipation, we obtain the
distributional inequality in \eqref{en}. For each fixed $t$, the first
inequality in \eqref{en} follows from the weight $\mathbf1_{(0,t)}$, the
weak convergence of the density and momentum at $t$, the convexity of the
energy and the convergence of the initial energies.
A diagonal extraction over $T\in\mathbb N$ gives the same
subsequence on all finite time intervals. Letting $t\to\infty$
in the dissipation bound gives $\nabla u\in L^2_{t,x}$ globally
in time. On $\mathbb R^3$, the homogeneous Sobolev inequality
then gives $u\in L^2(0,\infty;\mathcal D^{1,2})$.
\end{proof}

For $\gamma>9/8$, the conclusion of Lemma~\ref{whole:compact}
also holds on $\mathbb T_L^2$. To prove existence, we first construct
the solutions with artificial pressure on this torus with $h_n=0$.
The proof of Lemma~\ref{loc:compact} applies in two dimensions
by the embedding $H^1\hookrightarrow L^6$. To prove stability, we start with the
given solutions and $\iota_n=0$. In both cases, we extend the solutions
to $\mathbb T_L^3$ independently of $x_3$, with $u_3=0$.
Averaging test functions in $x_3$ gives the equations, including the
renormalized continuity equation with its initial term. Mass, energy and
dissipation are multiplied by $L$. We apply the compactness argument
in the proof of Lemma~\ref{whole:compact} to these lifted sequences.
The limits are again independent of $x_3$ with $u_3=0$, and hence they
descend to $\mathbb T_L^2$.

\subsection{Separation of global solutions}\label{sec:local}

In the proof of Theorem~\ref{main}, we keep $a=\nu=1$. For $f=p_c$ and $f=H_c$,
we write $f(z\mid r)=f(z)-f(r)-f'(r)(z-r)$.
Fix $d_0$ as in Section~\ref{sec:circle}, so that
$(\gamma-1)(1/d_0-2)>15/4$. With this choice, take $b>1/2$
in Proposition~\ref{ev:mode} so close to $1/2$
that $\gamma\delta<1$, $p\delta<2b$ and $2b+\delta<2$,
where $\delta=2b-1$ and $p$ is the prescribed integrability exponent.
Returning to the notation of Section~\ref{sec:circle}, put
$\lambda=\operatorname{Re}\sigma_4$ and $\beta=\operatorname{Im}\sigma_4$.
Thus $t^{\sigma_4}=t^\lambda e^{i\beta\log t}$, and $\beta$ here
has a different meaning from the exponent in~\eqref{new:beta}.
We denote the amplitude
in expansion~\eqref{circ:series} by $\varphi\in\mathbb C$ and reserve $w$
for the velocity difference. Constants may depend on $\varphi$.
The choices of $d_0,b$, the mode and the initial fields below are
common to the entire family. Each comparison is made on a time
interval that may depend on the amplitude.

\subsubsection*{Common data and global comparison fields}

Near the circle, we prescribe the traces \eqref{profile-traces} with $\zeta=0$
in the cylindrical frame of Section~\ref{sec:circle}.
The velocity has no azimuthal component, that is, no component in the direction of the
angle $\phi$, and in the tube the data are smooth
away from the circle. In the following initial estimates $s=|\xi'|$
is the physical distance to the circle. For sufficiently small $s>0$ we have
$$
 \rho_0\asymp s^{-\delta/b},\qquad
 |u_0|\asymp s^{-(1-b)/b},\qquad
 \rho_0|u_0|^2\asymp s^{-1/b}.
$$
Here $G_\infty>0$ by Proposition~\ref{prop:profile-map}.
Since $1/b<2$ and $\gamma\delta<1$, both energy terms are
integrable against the transverse area element $s\,ds\,d\vartheta$.
Likewise, the inequality $p\delta<2b$ gives $\rho_0\in L^p$, and
$u_0\in L^q$ for $1\le q<2b/(1-b)$. The upper endpoint exceeds two.

We use Lemma~\ref{edge} on a collar of a sphere enclosing the tube,
and interpolate the initial fields smoothly with positive density
in between. There the equations determine all time derivatives
at $t=0$, and we realize them by Whitney's theorem \cite[Theorem~I, p.~65]{Whitney}
on the initial slice. On each overlap, the two constructions have the
same jets, since their residuals vanish to every order and the
initial density is positive. We join them by fixed cutoffs and extend
by zero outside the ball. By Proposition~\ref{realize} and
Lemma~\ref{edge}, the resulting pair $(r,v)$ satisfies
\begin{equation}\label{loc:errors}
 \begin{aligned}
 r_t+\operatorname{div}(rv)&=rg,\qquad
 F=v_t+v\cdot\nabla v+\nabla H_c'(r),\\
 \mathcal L v&=rF+e,\qquad
 \|g(t)\|_\infty+\|e(t)\|_\infty\le C_jt^j\quad(j\ge1).
 \end{aligned}
\end{equation}
Here $g$ is the residual of the continuity equation divided by $r$ on
$\{r>0\}$. We set $g=0$ on the vacuum set and estimate $e$ without dividing by $r$.
In this barotropic argument $e=\mathcal Lv-rF$ is the vector residual
in the momentum equation. The scalar thermal energy $e=c_v\theta$
will reappear in Section~\ref{sec:periodic}.
On compact positive time intervals, the functions $r,H_c'(r),v$ are of class
$C^1$ across both vacuum sets, and $v$ has bounded weak second spatial derivatives.
Mollification therefore permits their use as test functions.

Fix a tube $\mathcal T$ with small square cross-section centered at $\xi'=0$
and a ball $\mathcal B$ containing the supports of the comparison fields
and their residuals for all sufficiently small times. The weak solution
need not be supported in this ball. Let $S=t^\delta r$ be the rescaled
comparison density and put
$$
 \lambda_0=\min(1+\delta/b,2/b-1)>1,\qquad
 \psi=\mathbf1_{\mathcal T}(1+|\xi'|t^{-b})^{-\lambda_0}
             +t^{b+\delta}\mathbf1_{\mathcal B}.
$$
We have
\begin{equation}\label{loc:weights}
 0\le S\le M,\qquad |\nabla S|\le Ct^{-b}\psi,\qquad
 \|\nabla v\|_\infty\le C/t,\qquad |F|\le Ct^{b-2}\psi
\end{equation}
for $0<t\le T_0$, where $M$ is a constant and $T_0\in(0,1]$ is a fixed
small time up to which the comparison fields and bounds~\eqref{loc:errors}
are used.
Indeed, on sets where $|\xi'|t^{-b}$ is bounded, the estimates in the proof of
Proposition~\ref{realize} bound $\mathcal R$, $\mathcal V$,
$\nabla_Y\mathcal R$, $\nabla_Y\mathcal R^{\gamma-1}$, $\nabla_Y\mathcal V$ and
$\mathfrak D\mathcal V$ uniformly in $t$. Here $Y=t^{-b}\xi'$ is the rescaled transverse coordinate.
Since $\omega=1-\gamma\delta>0$, these estimates give
the asserted bounds, with the factors $1/r_c$ uniformly bounded. In the region where $|\xi'|t^{-b}$ is
large, we use the variables $P,h$ introduced in the proof of that proposition.
Explicitly, $P=tm(s)$ and $h=1/m(s)$, where $s=|Y|$ in this region
and $m(s)$ is the scalar profile mass coordinate.
There
$P\asymp |\xi'|^{1/b}$, $P\gtrsim t$, and
$$\begin{gathered}
 |\nabla S|\le Ct^\delta P^{-b-\delta},\quad
 |\nabla v|\le CP^{-1},\\ |v_t|+|v\cdot\nabla v|\le CP^{b-2},\quad
 |\nabla H_c'(r)|\le CP^{-b-(\gamma-1)\delta}\le CP^{b-2}.
\end{gathered}$$
Here $-b-(\gamma-1)\delta\ge b-2$, since $\gamma\delta<1$.
Since $b\lambda_0=\min(b+\delta,2-b)$ and
$(t/P)^{b\lambda_0}\le C\psi$, these bounds imply
estimates~\eqref{loc:weights}. Away from the tube, we have
$|\nabla S|\le Ct^\delta$ and $|F|\le C$. These bounds suffice, since $2b+\delta<2$.

Throughout the tube, we have $r^\gamma+r|v|^2\le C|\xi'|^{-1/b}$
by the bounds for bounded $|\xi'|t^{-b}$ and by the estimates in terms of
$P$ elsewhere. By dominated convergence, the functions
$r,\sqrt r\,v,rv$ tend strongly to the common data in
$L^1\cap L^\gamma,L^2,L^{p_\gamma}$, respectively, as $t\downarrow0$.
In particular, the initial energies converge, and the data at $t=\tau$
satisfy condition~\eqref{whole:data} as $\tau\downarrow0$.

\subsubsection*{A density estimate at vacuum}

In the rest of this argument $\tau>0$ denotes a small initial time
in physical variables. Let $(\rho,u)$ be a solution given by
Lemma~\ref{whole:compact} that starts at time $\tau$ from the data
$r(\tau),(rv)(\tau)$. Set
$$
 w=u-v,\qquad
 E(t)=\int\left(\frac{|m-\rho v|^2}{2\rho}+H_c(\rho\mid r)\right)dx .
$$
We call $E$ the relative energy of $(\rho,u)$ with respect to $(r,v)$.
We use the weakly continuous representatives and the vacuum
convention of Section~\ref{intro:laws}. The kinetic integrand
equals $\rho|w|^2/2$ at almost every time. We adapt the tests used by
Feireisl, Jin and Novotn\'y \cite{FJN} to derive their relative
energy inequality. They require a strictly positive comparison
density. Here $r$ may vanish. We subtract the momentum identity tested
with $v$ from the energy inequality and add the continuity
identity tested with $|v|^2/2-H_c'(r)$. In the resulting expression, we use
$H_c(\rho\mid r)=H_c(\rho)-\rho H_c'(r)+p_c(r)$ and
$$
 (\partial_t+v\cdot\nabla)H_c'(r)=p_c'(r)(g-\operatorname{div}v),
 \qquad
 (\partial_t+v\cdot\nabla)p_c(r)=rp_c'(r)(g-\operatorname{div}v).
$$
Both identities follow from system~\eqref{loc:errors} on $r>0$ and
extend to the vacuum set, since $g$ is bounded and $p_c'(0)=0$.
Integrating the second identity in space leaves the pressure
terms $-p_c(\rho\mid r)\operatorname{div}v-(\rho-r)p_c'(r)g$
and $-\rho w\cdot\nabla H_c'(r)$. The latter combines with the
acceleration to give $-\rho F\cdot w$. The viscous contribution is
$-\mathcal D(w)+\int\mathcal L v\cdot w\,dx$. Since $E(\tau)=0$, we obtain
\begin{align}
 E(t)+\int_\tau^t \mathcal D(w)\,ds&\le\int_\tau^t\mathcal R(s)\,ds,\notag\\
 \mathcal R&=\int\big[-\rho w\otimes w:\nabla v
 -p_c(\rho\mid r)\operatorname{div}v+(r-\rho)F\cdot w\notag\\[-2pt]
 &\hspace{37mm}{}+e\cdot w-(\rho-r)p_c'(r)g\big]\,dx .
 \label{loc:relative}
\end{align}

Near the vacuum set the relative internal energy need not control the square of the
difference of the densities. Moreover, on the set $\{\rho>Kt^{-\delta}\}$ it
controls the mass only with the factor $t^{\delta(\gamma-1)}$, whereas the
factor $t^{1-\delta}$ is needed. We therefore use two renormalizations. Fix
$K>2M+2$ and a smooth nondecreasing function $\chi$ equal to the identity on $[0,K]$
and constant on $[2K,\infty)$. Let $T$ be a smooth convex function equal to
zero on $[0,K/2]$ with $T'=1$ on $[3K/4,\infty)$.
In particular, $T(z)\ge z/4$ for $z\ge K$.
Define
$$
 z=t^\delta\rho,\quad q=\chi(z)-S,\quad
 A(t)=t^{-1}\int(q^2+T(z))\,dx,\qquad L(t)=E(t)+A(t).
$$
We justify the absolute continuity of $A$ below. Here $L(t)$ is the
sum of the relative energy and the nonnegative correction $A(t)$.
We suppress the time argument in $E,A,L$ when no ambiguity arises.
Here $\chi$ is a truncation of the rescaled density $z$, and $T(z)$
measures the part at high density. In particular, $q$ agrees with $z-S$
for $z\le K$. The factor $t^{-1}$ in $A$ ensures that the two regions
contribute at the same time scale to the relative energy estimate.
For almost every sufficiently small $t$ with $L(t)\le t^2$, we claim that
\begin{equation}\label{loc:weighted-P}
 \|\psi w\|_2\le Ct^b\big(\|\nabla w\|_2+t^{-1/2}\sqrt L\big).
\end{equation}
For the second summand of $\psi$, the Sobolev inequality gives
$t^{b+\delta}\|w\|_{L^2(\mathcal B)}\le Ct^b\|\nabla w\|_2$.
For the first summand, we argue on each slice $\phi=\mathrm{const}$, with the
variable $y=t^{-b}\xi'$ in the rescaled square. Write $W(y,\phi)=w(t,x)$,
where the Cartesian components are used. The factor $1+\xi'_1$ in the measure
is bounded above and below by positive constants.
On $1\le |y|\le2$, the inverse charts converge uniformly to the
identity and the logarithmic correction tends uniformly to zero.
Since $R$ has a positive minimum on $1/2\le |y|\le3$, we have
$S\ge c>0$ on the first annulus, uniformly in $\phi$. We say that a slice is
good if $z\ge c/2$ on a subset of this annulus of at least half its measure.
In the other slices, we have $z<c/2$, and hence $|q|=|z-S|\ge c/2$, on a subset
of at least half its measure. Since $dx$ is comparable to $t^{2b}\,dy\,d\phi$ and
$\int q^2\,dx\le tA\le tL$, the set $B_*$ of such slices satisfies
\begin{equation}\label{loc:bad}
 |B_*|\le Ct^{-2b}\int q^2\,dx\le Ct^{-\delta}L.
\end{equation}

On a good slice, we write $J(\phi)=\int\rho|w|^2\,d\xi'$, where the integral is
over its physical cross-section. In the slice estimates
$\|\nabla_y W\|_2$ is the two-dimensional $L^2$ norm on the rescaled
square, at fixed $t,\phi$. The integral of $|W|^2$ on the part of the
annulus with $z\ge c/2$ is at most $Ct^{\delta-2b}J(\phi)=
Ct^{-1}J(\phi)$. As in estimate~\eqref{loc:mean}, this controls the
square of the mean on a fixed square containing the annulus up to
$C\|\nabla_y W\|_2^2$. By the two-dimensional Poincar\'e inequality,
each doubling of the square changes the mean by at most
$C\|\nabla_yW\|_2$. Thus, on the shell $2^i\le1+|y|\le2^{i+1}$,
the weighted squared norm is bounded by
$$
 C2^{-2i(\lambda_0-1)}(1+i)^2
 \big(\|\nabla_yW\|_2^2+t^{-1}J(\phi)\big).
$$
For the last shell, we use the full square of comparable size.
We sum in $i$ using $\lambda_0>1$, rescale by $d\xi'=t^{2b}\,dy$
and integrate in $\phi$. Since $\int J\,d\phi\le CE$ and
$\int\|\nabla_yW\|_2^2\,d\phi\le C\|\nabla w\|_2^2$, this proves
estimate~\eqref{loc:weighted-P} on the good slices.

On the remaining slices, estimate~\eqref{loc:bad} and the
homogeneous Sobolev inequality give
$$
 \|\mathbf 1_{B_*}\mathbf1_{\mathcal T}
 (1+|\xi'|t^{-b})^{-\lambda_0}w\|_2
 \le C(t^{2b}|B_*|)^{1/3}\|w\|_6
 \le C(tL)^{1/3}\|\nabla w\|_2 .
$$
Indeed, the integral of $(1+|\xi'|t^{-b})^{-3\lambda_0}$ over each
cross-section is $O(t^{2b})$, since $3\lambda_0>2$. Since $L\le t^2$, we have
$(tL)^{1/3}\le t\le t^b$, which proves inequality~\eqref{loc:weighted-P}.

On $\{z\le K\}$, we have $\rho-r=t^{-\delta}q$. Moreover,
$\|q\|_2\le\sqrt{tL}$. Thus bounds~\eqref{loc:weights},
\eqref{loc:weighted-P} and the identity $2b=1+\delta$ give
$$
 \int_{\{z\le K\}}|\rho-r||F||w|\,dx
 \le Ct^{b-2-\delta}\|q\|_2\|\psi w\|_2
 \le C\big(t^{-1/2}\sqrt L\,\|\nabla w\|_2+t^{-1}L\big).
$$
On $\{z>K\}$, we have $S\le M<K/2$, and hence $\rho>2r$. Moreover, $T(z)\ge z/4$ gives
$$
 \int_{\{z>K\}}\rho\,dx\le 4t^{1-\delta} A .
$$
By the Cauchy--Schwarz inequality, this set contributes at most
$$
 Ct^{b-2}\Big(\int_{\{z>K\}}\rho\,dx\Big)^{1/2}\Big(\int\rho|w|^2\,dx\Big)^{1/2}
 \le Ct^{b-2+(1-\delta)/2}\sqrt{AE}\le Ct^{-1}L,
$$
because $b+(1-\delta)/2=1$.

We derive the identity for $A$ directly from the renormalized
continuity equation. For $G=\chi,\chi^2,T$, we have
on $[\tau,T_0]$
$$
 \partial_tG(z)+\operatorname{div}(G(z)u)
 =\frac\delta t zG'(z)
  +\big(G(z)-zG'(z)\big)\operatorname{div}u .
$$
Indeed, for $G(z)=\chi(z)$, $\chi(z)^2$ and $T(z)-z$, the functions
$(t,\rho)\mapsto G(t^\delta\rho)$ have density derivatives
supported in a common compact interval. On that interval we
approximate in $C^1$ by finite sums of products of time and
density functions, extending constantly in density beyond the
interval. For instance, one can use Bernstein polynomials in
time with coefficients $G(t_i^\delta\rho)$ at mesh points $t_i$.
For $T$, we add the identity
$\partial_tz+\operatorname{div}(zu)=\delta z/t$.
In particular, for $T$ only the bounded difference $T(z)-zT'(z)$
multiplies $\operatorname{div}u$. When $\gamma<2$, the energy bounds do not
imply that $\rho\operatorname{div}u$ is integrable.

For bounded $q$ we define the material derivative in the physical
variables by the distributional formula
$D_uq=\partial_tq+\operatorname{div}(qu)-q\operatorname{div}u$.
Since $(\partial_t+u\cdot\nabla)S
=S(\delta/t-\operatorname{div}v+g)+w\cdot\nabla S$, the identities
for $\chi$ and $\chi^2$, with $S$ as a $C^1$ multiplier, give
\begin{align*}
 D_uq&=(z\chi'(z)-S)(\delta/t-\operatorname{div}v)
      -z\chi'(z)\operatorname{div}w-w\cdot\nabla S-Sg,\\
 \partial_t(q^2)+\operatorname{div}(q^2u)
     &=2qD_uq+q^2\operatorname{div}u .
\end{align*}
In the second equality we have expanded
$q^2=\chi(z)^2-2S\chi(z)+S^2$ before applying the two transport
identities. This justifies the product $2qD_uq$ since the first
equality represents $D_uq$ by a locally integrable function.
Adding the identity for $T$ and integrating with spatial cutoffs, we obtain
in the limit
\begin{align*}
 A'&=-t^{-1}A+t^{-1}\int\big(2qD_uq+q^2\operatorname{div}u\big)\,dx\\
 &\quad+t^{-1}\int\big(\delta zT'(z)/t+
              (T(z)-zT'(z))\operatorname{div}u\big)\,dx .
\end{align*}
Spatial cutoffs of radius $R$ give vanishing boundary terms
as $R\to\infty$, since $q^2+T(z)\le C(z+S)$ and $\rho |u|$
is integrable. Indeed, $z|u|=t^\delta\rho|u|$ is integrable by
the mass and kinetic energy bounds, and
$\int S|u|\,dx\le M|\mathcal B|^{5/6}\|u\|_6$ is integrable in time.
On $[\tau,T_0]$, the functions $q$ and $z\chi'(z)$ are bounded,
$\nabla S$ has fixed compact support, and $T-zT'$ is bounded
and supported where $z>K/2$, a set of bounded measure. Thus
the energy bounds suffice to obtain $A'\in L^1$. The initial term vanishes since
$z(\tau)=S(\tau)\le M$, so $A$ has a nonnegative absolutely
continuous representative with $A(\tau)=0$.

For $z>K/2$, we have $q\ge K/2-M>1$ and $T-zT'$ is bounded. Hence
$$
 zT'(z)\le C(T(z)+q^2),\qquad
 |T(z)-zT'(z)|\le C\min(|q|,q^2).
$$
Moreover, $|z\chi'(z)-S|\le C|q|$, since it equals $|q|$ for
$z\le K$ and $q\ge K-M>1$ otherwise. Splitting
$\operatorname{div}u=\operatorname{div}v+\operatorname{div}w$
and using bounds~\eqref{loc:weights}, we bound the terms of $A'$ other
than the one containing $g$ by
$$
 C t^{-1}\big(A+\|q\|_2\|\nabla w\|_2+
                       t^{-b}\|q\|_2\|\psi w\|_2\big).
$$
The terms containing $g$ in $\mathcal R+A'$ are bounded by
$$
 \|g\|_\infty\left(2t^{-1}\|q\|_\infty\|S\|_1
       +\|p_c'(r)\|_\infty(\|\rho\|_1+\|r\|_1)\right)
 \le Ct^{\delta-1}\|g\|_\infty ,
$$
since $\|S\|_1=O(t^\delta)$ and $\gamma\delta<1$. Using
$\|q\|_2\le\sqrt{tL}$, we see that the last two products in the
bound for $A'$ contribute at most
$C(t^{-1/2}\sqrt L\|\nabla w\|_2+t^{-1}L)$ by estimate
\eqref{loc:weighted-P}. The first two terms of $\mathcal R$
are bounded by $Ct^{-1}E$, since $p_c(\rho\mid r)=(\gamma-1)H_c(\rho\mid r)$,
and $|\int e\cdot w|\le C\|e\|_{6/5}\|\nabla w\|_2$.
By Young's inequality, coercivity and bounds~\eqref{loc:errors}, we obtain
\begin{equation}\label{loc:linear}
 \mathcal R+A'\le \tfrac12 \mathcal D(w)+C_0t^{-1}L+C_jt^j
 \qquad\text{whenever }L\le t^2 .
\end{equation}
Here $C_0$ is independent of $j,\tau$, since $e$ has fixed bounded
support and both errors in system~\eqref{loc:errors} vanish to every order.

Set $Y(t)=A(t)+\int_\tau^t(\mathcal R-\mathcal D(w)/2)\,ds$. Then $Y$
is absolutely continuous, $Y(\tau)=0$, and inequality
\eqref{loc:relative} gives
$$
 L(t)+\tfrac12\int_\tau^t \mathcal D(w)\,ds\le Y(t)
 \qquad\text{for almost every }t .
$$
Choose an integer $j$ with $j+1>\max(C_0,2)$. Up to the first time
at which $Y(t)=t^2$, inequality \eqref{loc:linear} gives
$Y'\le C_0t^{-1}Y+C_jt^j$ almost everywhere. Multiplying by $t^{-C_0}$
and integrating, we obtain
\begin{equation}\label{loc:small}
 Y(t)\le \frac{C_j}{j+1-C_0}t^{j+1}.
\end{equation}
We choose $0<T_1\le T_0$ independently of $\tau$ so that the right-hand
side is strictly less than $t^2$ for $0<t\le T_1$. By continuity,
$Y(t)<t^2$ on $[\tau,T_1]$. On this same interval
we may now integrate the differential inequality for every larger
$j$. Thus $E(t)\le L(t)\le Y(t)$ almost everywhere, with the bound
in \eqref{loc:small} for every such $j$.

\begin{proof}[Conclusion of the proof of Theorem~\ref{main}]
By convexity of the energy and weak continuity of the pairings
with the compactly supported $C^1$ comparison fields, $E$ is lower
semicontinuous on $[\tau,T_1]$. Hence $E\le Y$ everywhere.

For fixed $\varphi$, let $(\rho_\tau,m_\tau)$ denote the solution
starting at $\tau$. We apply Lemma~\ref{whole:compact} to
$t\mapsto(\rho_\tau(t+\tau),m_\tau(t+\tau))$. Its data at zero
satisfy~\eqref{whole:data}, so a subsequence converges as
$\tau\downarrow0$ to a global solution with the common initial datum.
We select one such limit for each $\varphi$ separately and denote
its energy relative to $(r_\varphi,v_\varphi)$ by $E_\varphi$.
Fix $0<t<T_1$ and take $\tau<T_1-t$. Estimate~\eqref{loc:small}
applies at $t+\tau$, while the translated pairs converge weakly
at the fixed time $t$. Lower semicontinuity and uniform convergence
of the comparison fields on their fixed support give
$$
 E_\varphi(t)\le \frac{C_j}{j+1-C_0}t^{j+1}.
$$
The subsequence is independent of $j$, so $E_\varphi(t)=O_L(t^L)$
as $t\downarrow0$ for every $L>0$. In this notation $L$ is an arbitrary
exponent and the implicit constant may depend on it.

For $\gamma\ge2$, we have $H_c(z\mid r)\ge c|z-r|^\gamma$.
For $1<\gamma<2$, we have $H_c(z\mid r)\ge c(z+r)^{\gamma-2}|z-r|^2$
if $(z,r)\ne(0,0)$. In this case, H\"older's inequality and the uniform
$L^\gamma$ bounds give
$$
 \int|\rho-r|^\gamma\,dx
 \le\Big(\int(\rho+r)^{\gamma-2}|\rho-r|^2\,dx\Big)^{\gamma/2}
 \Big(\int(\rho+r)^\gamma\,dx\Big)^{1-\gamma/2}\le CE^{\gamma/2}.
$$
Consequently,
$$
 \|\rho_\varphi(t)-r_\varphi(t)\|_\gamma
 \le C E_\varphi(t)^{1/\max(2,\gamma)}=O_L(t^L).
$$
At every positive time, finite energy implies that $m=0$ almost
everywhere on the vacuum set.
Since $1/p_\gamma=1/(2\gamma)+1/2$, H\"older's inequality gives
$\|m-\rho v\|_{p_\gamma}\le\|\rho\|_\gamma^{1/2}\sqrt{2E}$.
Using the fixed support of $v$, $\|v\|_\infty\le Ct^{b-1}$
and $p_\gamma\le\gamma$, we obtain
$$
 \|m_\varphi-r_\varphi v_\varphi\|_{p_\gamma}
 \le C\left(E_\varphi^{1/2}
 +t^{b-1}E_\varphi^{1/\max(2,\gamma)}\right)=O_L(t^L).
$$

For two amplitudes, we use expansion~\eqref{ring:diff} with
$w=\varphi$, $\widetilde w=\widetilde\varphi$.
The dimensional factors for density and momentum are $t^{-\delta}$
and $t^{-b}$, respectively, since $b-1-\delta=-b$. The differences
outside the inner tube are flat in time and have fixed bounded support.
Let $O_\theta$ denote rotation through angle $\theta$ in the plane.
The scalar and vector factors $D_1=Rz_1$ and $D_2=R(U_1+z_1V)$ satisfy
$$
 D_1(O_\theta y)=e^{4i\theta}D_1(y),\qquad
 D_2(O_\theta y)=e^{4i\theta} O_\theta D_2(y).
$$
For each $\psi\in\mathbb R$, a rotation through $\theta=\psi/4$
absorbs the phase $e^{i\psi}$. Since $O_\theta$ is orthogonal, the
norms of the real parts on a centered disk are independent of the
phase of $(\varphi-\widetilde\varphi)e^{i\beta\log t}$. In
the normalized variables, the constants
$$
 c_\rho=(2\pi)^{1/\gamma}\|2\operatorname{Re}D_1\|_{L^\gamma(\mathbb R^2)},
 \qquad
 c_m=(2\pi)^{1/{p_\gamma}}\|2\operatorname{Re}D_2\|_{L^{p_\gamma}(\mathbb R^2)}
$$
are strictly positive. Indeed, taking $\theta=\pi/8$ shows that if
the real part of either field vanished identically, its imaginary
part would also vanish, contrary to Proposition~\ref{ev:mode}. In the tube,
we change variables, with
$dx=t^{2b}(1+t^bY_1)\,dY\,d\phi$. The factor $1+t^bY_1$ converges
locally uniformly to one and remains bounded on the tube.
The rescaled cross-sections exhaust the plane. The rapid weights
in expansion~\eqref{ring:diff} give an integrable majorant uniform in the phase
and make the remainders smaller by a factor $O(t^\eta)$ in the
rescaled norms. The orthonormal cylindrical frame preserves the
vector norm. Thus the transverse change of variables gives the powers
$t^{\lambda+2b/\gamma-\delta}$ and
$t^{\lambda+2b/p_\gamma-b}=t^{\lambda+b/\gamma}$.
The differences between the exact solutions and the comparison fields are
smaller than every power of $t$. This proves the
asymptotics~\eqref{separation} in normalized variables for
any choice of the convergent subsequences.

To restore $a,\nu>0$, we include a spatial scale $L>0$ for use also
in Corollary~\ref{dense}. Set
$$
\begin{gathered}
 \eta=(\nu^2L^2/a)^{1/(\gamma+1)},\qquad \sigma=\nu L^2/\eta,\\
 \widetilde\rho(t,x)=\eta\rho(\sigma t,Lx),\qquad
 \widetilde u(t,x)=(\sigma/L)u(\sigma t,Lx).
\end{gathered}
$$
Since $\eta\sigma=\nu L^2$ and $a\eta^{\gamma-1}=\sigma^2/L^2$,
the new fields solve system~\eqref{ns} with $\mu=k\nu$ and $\xi=(1-k)\nu$.
Mass, momentum and energy acquire the respective factors
$\eta/L^3$, $\eta\sigma/L^4$ and $\eta\sigma^2/L^5$. The last
factor also applies to the integrated dissipation, so both energy
inequalities are preserved. Taking $L=1$ proves the theorem,
with $c_\rho,c_m$ multiplied by $\eta\sigma^{\lambda+2b/\gamma-\delta}$
and $\eta\sigma^{1+\lambda+b/\gamma}$, respectively.
\end{proof}

\subsection{Approximation at fixed energy}\label{global:approx}

\begin{proof}[Proof of Corollary~\ref{dense}]
We use the preceding rescaling, which preserves the asserted strong
convergences in both directions. On the torus, the normalized
period is $L$. We take $L$ so large that the dilated open set contains $N$
disjoint closed tubes around translates of the unit circle. On the torus, the
fundamental cell is translated if necessary. We transform the given data by
this rescaling and may thus work in the normalized variables, where $M,P,E_0$
denote the transformed mass, total momentum and energy.
Specifically, these are the prescribed physical integrals divided
by $\eta/L^3$, $\eta\sigma/L^4$ and $\eta\sigma^2/L^5$, respectively.
Here $P$ is a vector, $L$ is the spatial dilation and $\sigma$ is
the positive time dilation of the preceding change of variables.
On the torus the normalized minimum energy is
$$
 \frac{|P|^2}{2M}+\frac{L^3}{\gamma-1}(M/L^3)^\gamma .
$$
Multiplication by $\eta\sigma^2/L^5$ gives the physical minimum
in~\eqref{eq:minimum}, since $a\eta^{\gamma-1}=\sigma^2/L^2$.
The strict energy gap is therefore preserved.

We prescribe the same traces \eqref{profile-traces} in the $N$
tubes and smooth positive density elsewhere, using the outer
collar of Lemma~\ref{edge} and zero extension in $\mathbb R^3$.
We apply Proposition~\ref{realize} with amplitude $\varphi_i$ in
tube $i$ and glue the pairs as in system~\eqref{loc:errors}.

In estimates~\eqref{loc:weights}, we sum the first weight over the disjoint
tubes, and in the periodic case $\mathcal B$ is the full cell.
Estimate \eqref{loc:weighted-P} follows by the same argument
on each tube with the global $L(t)$, after summation of finitely many bounds.
On the torus, we apply Lemma~\ref{whole:compact} with the fixed period
$L$. At initial time $\tau$, the masses
are bounded below uniformly for small $\tau$ by strong convergence.
Thus estimate~\eqref{loc:mean} gives
$\|w\|_6\le C(\|\nabla w\|_2+\sqrt E)$.
In the bad slices and on the constant part of the weight, the
additional term is bounded by $Ct^b\sqrt E$ under $L(t)\le t^2$.
The additional contribution of the force error is at most
$C\|e\|_{6/5}\sqrt E$ and is absorbed in inequality~\eqref{loc:linear}.
The rest of the comparison argument applies on either domain. Since the tubes are disjoint, their leading
contributions to the $\gamma$th power of the density norm and to the ${p_\gamma}$th
power of the momentum norm add up. Outside the tubes, the differences of the
comparison fields are flat in time. This
proves both asserted norm formulas. We do not need estimates that are uniform in the
widths of the tubes or in the given vector of amplitudes.

We carry out the adjustment of the three integrals in a form that is
also used in Sections~\ref{per:results} and~\ref{gen:proof}.
For any cold law \eqref{gen:law} with $J\ge1$, we first take convex
combinations of the given density and momentum with a reference pair of
the same mass and momentum but smaller energy. On a torus of either dimension,
we use the constant state $(M,P)/|\Omega|$, whose energy is smaller than $E_0$ by
condition~\eqref{eq:minimum}. On $\mathbb R^3$,
we take the density $M R^{-3}f(x/R)$, where $f$ is a smooth compactly
supported probability density, and the velocity $P/M$. Its kinetic
energy is the minimum $|P|^2/(2M)$, and each internal energy
integral is $O(R^{-3(\gamma_j-1)})$. Since the internal energy of the given
state is positive, the energy of this pair is below $E_0$ for large $R$.

We call the convex combinations above mixtures.
By convexity, each mixture with weight $\epsilon\in(0,1)$ on
the reference pair has energy below $E_0$. As $\epsilon\downarrow0$,
the densities converge in $L^1$ and in each $L^{\gamma_j}$, and also
in $L^p$ whenever the given density belongs to $L^p$. The weighted
velocities $m/\sqrt\rho$ converge in $L^2$ by pointwise convergence,
also on the vacuum set, and domination of their squares by twice the sum
of the two kinetic energy densities. Thus the momenta converge in $L^1$
by the Cauchy--Schwarz inequality.

For the present corollary, we fix a mixture of density $\rho_{\rm mix}$.
We approximate its velocity in $L^2(\rho_{\rm mix}\,dx)$ by smooth
fields, compactly supported on $\mathbb R^3$. We next truncate and mollify the
density. For fixed smooth velocity, the error in the weighted velocity is bounded by
$\|u\|_\infty\|\rho_1-\rho_2\|_1^{1/2}$. We add a small positive
constant on the torus. On $\mathbb R^3$, we add a small smooth
background density that is positive inside a ball containing the tubes and the
supports and flat at its boundary. We interpolate with the data
of Lemma~\ref{edge} on a thin collar. Their flatness at the sphere
makes this error arbitrarily small for each fixed ball.

In each tube, we insert the traces~\eqref{profile-traces} for $s<h$ and interpolate
density and velocity separately on $h<s<2h$. For fixed smooth
approximations, the $p$th power of density and the kinetic energy
density are bounded by $C(1+s^{-p\delta/b})$ and $C(1+s^{-1/b})$,
respectively. Both are integrable against $s\,ds\,d\vartheta$,
so the resulting error tends to zero as $h\downarrow0$. This gives data
$(r_n,u_n)$ converging to the fixed mixture.

To restore the mass and the momentum, we choose $0\le\chi\le1$ smooth
and compactly supported away from the circles, with
$\int\chi\rho_{\rm mix}>0$. We choose the balls so large
and the tubes so thin that $r_n$ is smooth and positive
on the support of $\chi$. Set
$$
 \begin{aligned}
 c_n&=\frac{M-\int r_n}{\int\chi r_n},&
 r'_n&=(1+c_n\chi)r_n,\\
 v_n&=\frac{P-\int r'_nu_n}{\int\chi r'_n},&
 u'_n&=u_n+\chi v_n .
 \end{aligned}
$$
Both denominators tend to $\int\chi\rho_{\rm mix}$, and
$c_n,v_n\to0$. In particular, for $|c_n|\le1/2$,
$$
 \|\sqrt{r'_n}\,u'_n-\sqrt{r_n}\,u_n\|_2
 \le C|c_n|\|\sqrt{r_n}\,u_n\|_2+|v_n|M^{1/2}.
$$
The same estimates apply to varying cutoffs taking values in
$[0,1]$ if the first denominator remains bounded below, since
$\int r_n|u_n|^2$ is bounded. Thus positivity and the asserted
convergences persist, and for large $n$ the corrected energy
$E'_n$ is below $E_0$.

We choose a smooth vector field $h_n$ compactly supported in an
open set of positive density away from the tubes and collar, with
$$
 \int r'_n h_n=0,\qquad \int r'_n u'_n\cdot h_n=0,\qquad
 \int r'_n|h_n|^2=1 .
$$
This is possible by normalizing a nonzero element of the common kernel of the
finitely many linear constraints. Adding $\sqrt{2(E_0-E'_n)}\,h_n$ to
$u'_n$ restores the energy exactly and preserves the momentum. For
$\epsilon\downarrow0$, we choose $n$ so that the errors in the
stated norms and in the energy relative to the mixture are below
$\epsilon$ and $E'_n<E_0$. The mixture energies tend to $E_0$,
so the last correction tends to zero in weighted $L^2$.
All corrections preserve the local profiles. On a torus, the
density has a positive lower bound by compactness away from the
circles and the prescribed singular behavior near them.

Reversing the rescaling multiplies each density norm by
$\eta L^{-3/\gamma}$ and each momentum norm by
$\eta\sigma L^{-1-3/{p_\gamma}}$, with time replaced by $\sigma t$.
These factors are common to every tube and preserve the two
amplitude norms in the corollary.
\end{proof}

\section{Heat conduction and periodic solutions}\label{sec:periodic}

\subsection{The rotating profile with heat conduction}\label{sec:heat}
For the periodic and whole-space local constructions, we divide
the physical density by $\nu$ and retain the notation $\rho$.
Here we treat the single cold pressure power $a\rho^\gamma$ of
Theorem~\ref{thm:main}, allowing $a=0$ in the thermal case.
With $a_*=a\nu^{\gamma-1}$, the coefficients defined in formula~\eqref{eq:coeff},
$\mathbb S(u)=2kD(u)+(1-2k)\operatorname{div}u\,{\rm Id}$,
$\Phi(u)=\mathbb S(u):\nabla u$ and
$\mathcal L=k\Delta+(1-k)\nabla\operatorname{div}$, we obtain
\begin{equation}\label{eq:physical}
\begin{aligned}
 &\partial_t\rho+\operatorname{div}(\rho u)=0,\\
 &\partial_t(\rho u)+\operatorname{div}(\rho u\otimes u)
     +\nabla(a_*\rho^\gamma+\varepsilon\rho e)=\mathcal Lu,\\
 &\partial_t(\rho e)+\operatorname{div}(\rho e u)
     -\chi\Delta e+\varepsilon\rho e\operatorname{div}u=\Phi(u).
\end{aligned}
\end{equation}
Dividing the physical stress and viscous heating by the original
longitudinal viscosity $\nu$ gives $\mathbb S(u)$ and $\Phi(u)$,
respectively, with $\operatorname{div}\mathbb S(u)=\mathcal Lu$.
In these units, $\nu=1$ and $\kappa=\chi c_v$. In the barotropic
case, we set $\varepsilon=0$, omit the thermal variable and its
equation throughout, and allow any $k>0$.

We denote the gap $\epsilon=b-\alpha$ of Proposition~\ref{ev:mode}
by $d$, reserving $\varepsilon$ for $R_{\rm g}/c_v$. Here $\beta$ will denote the thermal scaling exponent, in place of
the phase coefficient used for the fourth harmonic. We choose
$d\in(0,1/32)$ and $1/2<b<b_*$ as in that proposition, taking
$b$ sufficiently close to $1/2$ that
$$
 0<\delta=2b-1<d,\qquad \beta=1-\delta,\qquad
 \omega_c=1-\gamma\delta>0 .
$$
In the variables $\tau=\log t$ and $y=t^{-b}x$, put
$$
 q=t^\delta\rho,\quad v=t^{1-b}u,\quad E=t^\beta e,\qquad
 D_v=\partial_\tau+(v-by)\cdot\nabla_y .
$$
We use the notation $D_V$ for the same operator with a velocity field $V$ in
place of $v$. In these variables, $D_v$ represents
$t(\partial_t+u\cdot\nabla_x)$, and the spatial operators in the
scaled equations act on $y$. The scaled system reads
\begin{equation}\label{eq:scaled}
\begin{aligned}
 D_vq+q(\operatorname{div}v-\delta)&=0,\\
 q(D_vv+(b-1)v)+a_*t^{\omega_c}\nabla q^\gamma
                  +\varepsilon\nabla(qE)&=\mathcal Lv,\\
 q(D_vE-\beta E)+\varepsilon q E\operatorname{div}v
 &=\chi\Delta E+\Phi(v).
\end{aligned}
\end{equation}
Since $\delta+\beta=1$, only the cold pressure carries a positive
power of $t$. We omit this term until Section~\ref{sec:per-series}.
In Sections~\ref{sec:heat} and~\ref{per:linear}, we consider the
thermal system with $0<k\le k_\ell\le1$, so that $\Phi\ge0$ on planar
fields. We retain the heat equation also at $\varepsilon=0$.

We take $c=1$ in Proposition~\ref{prop:profile-map} and apply
Proposition~\ref{prop:profile-reconstruction} with auxiliary exponent $2$.
Since $A-\alpha=O(m)$ at zero, we may choose $\zeta$
in formula~\eqref{profile:reconstruct} so that $s/m^d\to1$ as
$m\downarrow0$. This rescales $s,R$ and preserves the coefficients
of system~\eqref{ang:system} and the outputs~\eqref{ev:out}
in the mass coordinate. A change of the basis of regular solutions multiplies
the determinant by a nonvanishing holomorphic factor. Thus the
simple zero $\sigma_6$ of Proposition~\ref{ev:mode}, denoted by $\sigma_0$
in this section, still satisfies $1/2<\operatorname{Re}\sigma_0<1$.
To describe the dependence on the conductivity, we set
\begin{equation}\label{eq:scaleP}
 \mathcal P(\chi)=
 \begin{cases}
 \chi^{2d-\delta},&0<\chi\le1,\\
 \chi^b/\sqrt{1+\log\chi},&\chi\ge1 .
 \end{cases}
\end{equation}
\subsubsection*{A positive temperature profile}

We retain the notation of Section~\ref{sec:profiles} and denote the
stationary profile of the scaled specific thermal energy $E$ by $T$.
Thus the corresponding absolute temperature is
$\theta(t,x)=t^{-\beta}T(t^{-b}|x|)/c_v$ in the plane.
We put $D_s=s\partial_s$ and $L=D_sT$.
In the planar variables $s=|y|$ and $V=A(s)y+C(s)y^\perp$, we use
$$
 B=b-A,\qquad H=\operatorname{div}V,\qquad J=\operatorname{curl}V,
 \qquad m=Bs^2R .
$$
Here $R$ is the density profile and $m$ is the radial mass coordinate,
so $dm=sR\,ds$.
The continuity equation still gives $D=m\partial_m=B D_s$ and
$D\log R=H-\delta$. Substituting in system~\eqref{eq:scaled}
and using $\mathcal LV=\nabla H+k\nabla^\perp J$, we obtain
\begin{equation}\label{eq:profile}
\begin{aligned}
 D\log s&=B,\qquad R=m/(Bs^2),\qquad DT=BL,\\
 DA&=B(H-2A),\qquad DC=B(J-2C),\\
 (H-\varepsilon RT)'&=-BH+\delta A-A^2-C^2=:f,\\
 kJ'&=-BJ+\delta C=:g,\\
 \chi DL&=m[(\varepsilon H-\beta)T-BL]-Bs^2\Phi(V).
\end{aligned}
\end{equation}
Here primes denote $d/dm$. We call $s,R,A,C,H,J$ the mechanical variables and $T,L$
the thermal variables. As before, the equations for $DA$ and $DC$ are called kinematic.
In particular,
\begin{equation}\label{eq:heatint}
 (\chi L+mT)'=(\delta+\varepsilon H)T-\Phi(V)/R .
\end{equation}
Indeed, $\Delta T=s^{-2}D_sL$ and $Bs^2=m/R$, so the last row of
\eqref{eq:profile} divided by $m$ reads
$\chi L'=(\varepsilon H-\beta)T-BL-\Phi(V)/R$.
Adding $(mT)'=T+BL$ gives \eqref{eq:heatint}.
The last source is locally integrable at zero, since $dm=sR\,ds$.
In the polar frame, the entries of $\nabla V$ are $H-A,-C,J-C,A$,
so $\Phi(V)$ is quadratic in $A,C,H,J$.

\begin{lemma}\label{lem:thermal}
Fix $\chi>0$. For the pressureless profile fixed above and all sufficiently
small $\varepsilon\ge0$, there is a solution of \eqref{eq:profile}
that has the same values of $A,C,s/m^d$ at zero as the given profile,
with $B$ bounded below by a positive constant and
$$
 \begin{gathered}
 T\asymp(1+m)^{-\beta}\quad(0<m<\infty),\\
 R\asymp s^{1/d-2}\quad(s\to0),\qquad
 R\asymp s^{-\delta/b}\quad(s\to\infty).
 \end{gathered}
$$
At infinity, the functions $s/m^b$, $mA,mC,mH,mJ$, $m^\beta T,m^\beta L$
extend smoothly in $1/m$ up to $1/m=0$. The profiles depend continuously on
$\varepsilon$ on compact subintervals of $m>0$ and in these weighted
limits.
\end{lemma}

\begin{proof}
We supplement the data~\eqref{core-data} by $T(0)=T_c$ and $L(0)=0$,
where $T_c$ is arbitrary. Put $Y=\log(s/m^d)$. We first show that
\begin{align*}
 H-\varepsilon RT-2\alpha,\ J-2&=O(m),\\
 A-\alpha,\ C-1,\ Y&=O(m^{1-2d}),&
 L,\ T-T_c&=O(m^{2d}).
\end{align*}
As in Section~\ref{sec:modes}, these bounds include logarithmic
derivatives. We iterate in the supremum
norm on $[0,m_*]$ for $(A,C,Y,H-\varepsilon RT,J,T,L)$ near their
initial values and recover $H$ from $R=m^{1-2d}e^{-2Y}/B$.
We first integrate the two equations for ordinary derivatives and the equation
for $DL$ from zero with the old variables. Their differences gain
factors $O(m_*)$ and $O(m_*^{2d})$, respectively. We use the new
$H-\varepsilon RT,J$ and the old $R,T$ to update $A,C$. For example,
we solve $D(A_{\rm new}-\alpha)+2B(A_{\rm new}-\alpha)=
B(H_{\rm updated}-2\alpha)$ with the old $B$. The kernel is bounded by
$(u/m)^d$ for $0<u<m$, since $B\ge d/2$.
The difference of two such equations has an additional term bounded
by the old difference times $O(m^{1-2d})$. Thus the new differences
in $A,C$ are $O(m^{1-2d})$ times the old norm. Finally, we integrate
$DY=-(A_{\rm new}-\alpha)$ and $DT=B L_{\rm new}$. The resulting map is a
contraction for small $m_*$. The equations give the differentiated
bounds. They also give continuity in the parameters. On compact
intervals away from zero, we use the standard continuous dependence as long as
$B>0$.

At infinity, we set
$$
 X=mA,\quad Y_1=mC,\quad U=mH,\quad W=mJ,\quad S=s/m^b,\quad
 P=m^\beta T,\quad Q=m^\beta L .
$$
We use the slow variables $l=(X,Y_1,S,P)$ and the remaining variables
$z=(U-\delta X/b,W-\delta Y_1/b,Q+\beta P/b)$.
In this proof $\xi=1/m$, and primes still denote $d/dm$.
On bounded sets with $S,B$ bounded away from zero, the equations
have the form
\begin{equation}\label{eq:slow}
 l'=\xi M(l)z+\xi^2 F(\xi,l,z),\qquad
 z'=-\Lambda z+\xi G(\xi,l,z),\qquad
 \Lambda=\operatorname{diag}(b,b/k,b/\chi).
\end{equation}
We can take $M(l)$ to be the constant matrix given by
$M(l)(u,v,w)=b(u,v,0,w)$. The remaining terms define the
four components of $F$ and the three components of $G$.
All coefficients are smooth up to $\xi=0$. Indeed,
$DX=(1-2B)X+BU$, $DS=-AS$, $DP=\beta P+BQ$, and
$$
 m(RT)'=\frac{(H-\delta)P+BQ}{mBS^2},\qquad
 m^{\beta-1}Bs^2\Phi(V)=O(m^{-1}).
$$

For $M_0\ge1$, with $l(M_0)$ in a compact subset of $S>0$ and $z(M_0)$ bounded,
exponential convolution and integration up to the first exit from
a slightly larger set give
$$
 |z(m)|\le e^{-c(m-M_0)}|z(M_0)|+C/m,\qquad
 |l(m)-l(M_0)|\le C(1+|z(M_0)|)/M_0 .
$$
For large $M_0$, this excludes an exit and gives a continuous limit
$l_\infty$ with $l-l_\infty,z=O(m^{-1})$. At order $m^{-j}$,
$j\ge1$, the fast equation determines $z_j$ by inversion of $\Lambda$.
The slow equation at order $m^{-j-1}$ then determines $l_j$ by
division by $-j$. If the remainders before this step are $O(m^{-j})$,
the factor $\xi$ in front of $G$ and exponential convolution improve
the fast remainder to $O(m^{-j-1})$. Integration from infinity
does the same for the slow remainder. Since, by system~\eqref{eq:slow}, each
$\xi$ derivative loses at most a fixed number of powers,
the expansions to all orders imply smoothness at $\xi=0$.

We now choose $T_c$ to obtain a positive temperature.
At $\varepsilon=0$, the mechanical variables are given, and the thermal
system is linear. Its normalized variables $P$ and $Z=Q+\beta P/b$
satisfy $|P'|\le C|Z|/m+C|P|/m^2$ and
$|Z'+(b/\chi)Z|\le C(1+|P|+|Z|)/m$ on the tail.
The preceding convolution estimate on each finite interval starting
at $M_0$ bounds $\sup|Z|$ by $|Z(M_0)|+
(C/M_0)(1+\sup|P|+\sup|Z|)$, and the integral for $P$ gives the
same small factor on the right-hand side in addition to
$|P(M_0)|+C|Z(M_0)|/M_0$. Absorption proves boundedness for every
finite $T_c$.

Let $T_h$ solve the homogeneous thermal problem with $T_h(0)=1$.
By identity~\eqref{eq:heatint} with the source $\Phi(V)/R$ omitted,
$\chi D_sT_h+mT_h=\delta\int_0^m T_h(u)\,du$.
At a first zero, the left-hand side would be nonpositive and the right-hand side
positive. Moreover, $\lim m^\beta T_h>0$. If this limit vanished,
the expansion would give $T_h,D_sT_h=O(m^{-\beta-1})$, contrary to the
same identity. Hence $(1+m)^\beta T_h$ is bounded below by a positive
constant. The forced solution with $T_c=0$ is bounded after the same
weighting. Adding a sufficiently large multiple of $T_h$ gives the
claimed strict lower bound. We fix the corresponding $T_c$. Continuous dependence near
zero and on compact intervals, followed by the tail estimates for
system~\eqref{eq:slow}, preserves the lower bounds for $B$ and
$(1+m)^\beta T$ in a neighborhood of $(\chi,0)$. A finite cover gives a common threshold for
$\varepsilon$ on compact intervals of positive conductivities,
allowing different choices of $T_c$.
\end{proof}

\subsubsection*{Control of the profiles as the conductivity varies}
We next seek uniform bounds along sequences satisfying
\begin{equation}\label{eq:endregime}
 \chi\longrightarrow0\ \text{or}\ \infty,\qquad
 0\le\varepsilon\le\varepsilon_{\max}(\chi),\qquad
 \varepsilon_{\max}(\chi)/\mathcal P(\chi)\longrightarrow0 .
\end{equation}
All $o(1)$ terms are uniform over this interval of $\varepsilon$.

\begin{lemma}\label{lem:uniform}
In the regime \eqref{eq:endregime} and for all sufficiently large indices, the
profiles in \eqref{eq:profile} can be chosen continuously in
$\varepsilon$ with the same mechanical data at zero as in
Lemma~\ref{lem:thermal}. For each fixed $\chi$, they have the regularity and
the tail expansions stated there. Uniformly,
\begin{align}
 &B\ge c,\quad H\le 2b-d,\quad
 |A|+|C|+|H|+|J|\le C_0/(1+m),\nonumber\\
 &s\asymp m^d\ (m\le1),\qquad s\asymp m^b\ (m\ge1),\label{eq:mechbd}\\
 &c T_c(1+m/\chi)^{-\beta}\le T\le T+|L|
       \le C_0 T_c(1+m/\chi)^{-\beta},\label{eq:Tbd}\\
 &T_c=
 \begin{cases}
 M\chi^{-\beta},&\chi\to0,\\
 M(1+\log\chi)/\chi,&\chi\to\infty,
 \end{cases}\nonumber
\end{align}
where $M$ is a sufficiently large fixed constant. On compact
subintervals of $0<m<\infty$, the mechanical variables converge to
their pressureless values.
\end{lemma}

\begin{proof}
We refer to the regimes $\chi\to0$ and $\chi\to\infty$ as the small and the
large case, respectively, and denote the pressureless variables by a
superscript $0$.
By Section~\ref{sec:profiles},
$H^0\le\max(2\alpha,g_*)=2b-2d$ since $g_*<\delta<2\alpha$.
We fix the constants in bounds~\eqref{eq:mechbd} so that the pressureless
profile satisfies them with strict margins. We also assume temporarily that
$|T|+|L|\le K T_c(1+m/\chi)^{-\beta}$ with $K>1$.
By the contraction at zero in Lemma~\ref{lem:thermal}, all these bounds
hold strictly near zero for fixed parameters. We restrict all estimates to
the interval up to the first equality. The $o(1)$ terms may depend on
$K,M$, whereas the mechanical bounds are fixed before choosing either.

Write $P_*=\varepsilon RT$. Since $DR=(H-\delta)R$,
$$
 |P_*|+|DP_*|\le C\varepsilon R(|T|+|L|).
$$
For $m\le1$, the right-hand side is bounded by a constant times
$\varepsilon m^{1-2d}(\chi+m)^{-\beta}$ in the small
case and $\varepsilon T_c m^{1-2d}$ in the large case.
Since $\beta-(1-2d)=2d-\delta>0$, it follows that
\begin{equation}\label{eq:press-small}
 \sup_{m\le1}|P_*|+
 \int_0^1 (|P_*|+|DP_*|)\,\frac{dm}{m}=o(1).
\end{equation}
Indeed, for $\chi\to0$ the integral of the majorant without
$\varepsilon$ satisfies
$$
 \int_0^1 m^{-2d}(\chi+m)^{-\beta}\,dm
 =\chi^{\delta-2d}\int_0^{1/\chi} x^{-2d}(1+x)^{-\beta}\,dx
 \le C\chi^{\delta-2d}.
$$
The integral in $x$ is bounded since $2d<1$ and $2d+\beta>1$.
The supremum of $m^{1-2d}(\chi+m)^{-\beta}$ has the same bound.
For $\chi\to\infty$ both estimates use
$\varepsilon T_c=o(\chi^{b-1}\sqrt{1+\log\chi})=o(1)$.
For $m\ge1$, the bound is $C\varepsilon/m$ in the small case
and $C\varepsilon T_c m^{-\delta}$ in the large case, with
$\varepsilon T_c=o(1)$ in the latter.

We subtract the equations for $(A,C,H-P_*,J)$
from their pressureless counterparts. On a fixed interval $[0,m_1]$,
let $D_1=|A-A^0|+|C-C^0|$ and
$D_2=|H-P_*-H^0|+|J-J^0|$. The equations for ordinary derivatives give
$D_2(m)\le C\int_0^m(D_1+D_2+|P_*|)\,du$. For the kinematic
equations, the difference of the $B$ factors multiplies
$H^0-2A^0,J^0-2C^0=O(m)$ near zero. Integration with the
damping $2B$ gives, for some $\eta>0$,
$$
 D_1(m)\le C\int_0^m (u/m)^\eta
       (D_2(u)+|P_*(u)|+uD_1(u))\,\frac{du}{u}.
$$
On a short fixed interval, the two estimates give
$\sup(D_1+D_2)=o(1)$ by absorption. Integrating the last bound
against $dm/m$ gives $\int D_1\,dm/m=o(1)$ there, since
$D_2(u)\le u\,o(1)$. Thus $\log(s/s^0)=o(1)$ there as well.
Continuous dependence away from zero extends these conclusions to
each fixed interval.

For the mechanical part of system~\eqref{eq:slow}, write $l_0=(X,Y_1,S)$ and
$z_0=(U-\delta X/b,W-\delta Y_1/b)$ in the notation of the proof of
Lemma~\ref{lem:thermal}. Since $U=mH$, the only additional forcing is
$mP_*'=DP_*$ in the first fast equation. The product $mP_*$, which need not be
bounded, does not occur. Thus, on the temporary bounded sets and for $m\ge m_1\ge1$,
\begin{align*}
 |z_0(m)|&\le Ce^{-c(m-m_1)}|z_0(m_1)|+
                  C/m+o(1)m^{-\delta},\\
 |l_0(m)-l_0(m_1)|&\le C(1+|z_0(m_1)|)/m_1+
                  o(1)m_1^{-\delta}/\delta .
\end{align*}
Since the pressureless fast variables tend to zero, we may first take
$m_1$ large and then use compact convergence to keep
$(l_0,z_0)$ in a fixed small neighborhood of its limiting
pressureless value. This improves the mechanical bounds,
including the upper bound for $H$.

Set $x=m/\chi$, $U_0(x)=T(m)/T_c$, $V_0(x)=L(m)/T_c$, and
$F(m)=\Phi(V)/R$. In the remainder of this proof, primes denote derivatives with
respect to $x$, and the coefficients on the right-hand side are evaluated at
$m=\chi x$. We have
\begin{equation}\label{eq:xheat}
 x U_0'=B V_0,\qquad
 V_0'=(-\beta+\varepsilon H)U_0-BV_0-F(\chi x)/T_c,\qquad
 (U_0,V_0)(0)=(1,0).
\end{equation}
The mechanical bounds give
\begin{equation}\label{eq:Frad}
 0\le F(m)\le C
 \begin{cases}
  m^{2d-1},&m\le1,\\
  m^{-1-\beta},&m\ge1 .
 \end{cases}
\end{equation}
For fixed $x>0$, the limiting value of $B(\chi x)$ is $a=d$ in
the small case and $a=b$ in the large case. With $B=a$ and
$\varepsilon H=F/T_c=0$, system~\eqref{eq:xheat} reduces to
$xU_a''+(1+ax)U_a'+a\beta U_a=0$ with $U_a(0)=1$. By Kummer's
equation and the differentiation formula
\cite[(13.2.1)--(13.2.4), (13.3.15)]{DLMF13}, we have
$$
 U_a(x)={}_1F_1(\beta;1;-ax),\qquad
 V_a(x)=xU_a'(x)/a=-\beta x\,{}_1F_1(\beta+1;2;-ax).
$$
Since $0<\beta<1$ and $a>0$, the integral representation and the
expansion on the negative real axis \cite[(13.2.4), (13.4.1), (13.7.2)]{DLMF13}
give $U_a\asymp(1+x)^{-\beta}$, $|V_a|\le C\min(x,x^{-\beta})$
and, as $x\to\infty$,
\begin{equation}\label{eq:beta-limit}
 x^\beta U_a\longrightarrow c_a=\frac{a^{-\beta}}{\Gamma(1-\beta)}>0,
 \qquad x^\beta(V_a+\beta U_a/a)=O(x^{-1}).
\end{equation}
Here ${}_1F_1$ is Kummer's confluent hypergeometric function, and $\Gamma(\cdot)$ is the
Gamma function.

For any fixed $X_0>1$, we claim that, for $0\le x\le X_0$,
\begin{equation}\label{eq:thermal-compact}
 |U_0-U_a|+|V_0-V_a|\le C_{X_0}/M+o(1).
\end{equation}
To check the singular endpoint, put $w(t)=1+\log(X_0/t)$.
We have
\begin{align*}
 \int_0^{X_0}w(t)(|B-a|+\varepsilon |H|)\,dt&=o(1),\\
 \int_0^{X_0}w(t)|F(\chi t)|\,dt/T_c&\le C_{X_0}/M .
\end{align*}
The estimate for $B$ uses compact convergence up to zero in the small
case and $|A|\le C/(1+\chi t)$ in the large case. For the term with $H$, we
use $\varepsilon=o(1)$ in the small case and the bound
$O_{X_0}(\varepsilon(1+\log\chi)^2/\chi)$ in the large case.
For the source, the bound in the small case is
$O_{X_0}(\chi^{2d-\delta}/M)$. In the large case, for $0<x\le X_0$ in the interval under consideration,
we have
$$
 \int_0^x w(t)\frac{F(\chi t)}{T_c}\,dt
 =\frac{\int_0^{\chi x}(1+\log(\chi X_0/m))F(m)\,dm}
         {M(1+\log\chi)}
 \le \frac{C_{X_0}}{M}
$$
by estimate~\eqref{eq:Frad}, since both majorants are integrable
with weight $1+|\log m|$ on their respective intervals.

Let $D_0=|U_0-U_a|+|V_0-V_a|$.
The two differences satisfy
\begin{align*}
 x(U_0-U_a)'&=B(V_0-V_a)+(B-a)V_a,\\
 (V_0-V_a)'&=-\beta(U_0-U_a)-B(V_0-V_a)-(B-a)V_a\\
 &\quad+\varepsilon H U_0-F(\chi x)/T_c .
\end{align*}
The integral of the second row enters the first with measure $dx/x$.
For any integrable function $g$ with $w g$ integrable, we have
$\int_0^x v^{-1}\int_0^v g(t)\,dt\,dv
 =\int_0^x\log(x/t)g(t)\,dt$. Integrating the second row of
system~\eqref{eq:xheat} and then the first, and using $|U_0|\le K$
and $|V_a(t)|/t\le C_{X_0}$, we obtain
$$
 D_0(x)\le C_{X_0}/M+o(1)+C_{X_0}\int_0^x w(t)D_0(t)\,dt .
$$
By Gronwall's inequality, we obtain estimate~\eqref{eq:thermal-compact}
with the coefficient of $1/M$ independent of $K,M$.

For $x\ge X_0$, let $P=x^\beta U_0$ and
$Z=x^\beta(V_0+\beta U_0/B)$. Direct differentiation gives
\begin{align}
 P'&=BZ/x,\nonumber\\
 Z'&=(-B+2\beta/x)Z+
 \left(-\frac{\beta^2}{Bx}-\frac{\beta B'}{B^2}
                 +\varepsilon H\right)P
              -x^\beta F(\chi x)/T_c .\label{eq:thermal-tail}
\end{align}
Here $B'=d[B(\chi x)]/dx=-B(H-2A)/x$, so $|B'|\le C/x$. The source
$G=x^\beta F(\chi x)/T_c$ satisfies
$$
 \sup_{x\ge X_0}|G|+\int_{X_0}^\infty |G|\,\frac{dx}{x}\le C/M .
$$
In the small case, this uses
$m^\beta F(m)\le C\min(m^{2d-\delta},m^{-1})$.
In the large case, we have $|G|\le C\chi^{-\beta}/(Mx)$.
Furthermore,
$$
 \sup_{x\ge X_0}\varepsilon |H|+
 \int_{X_0}^\infty\varepsilon |H|\,\frac{dx}{x}=o(1),
$$
by the bounds $C\varepsilon(1+|\log\chi|)$ for small $\chi$
and $C\varepsilon/\chi$ for large $\chi$.
For $X_0$ large, the damping in equation~\eqref{eq:thermal-tail} is at
least $\inf B/2$. Convolution, followed by integration of $P'$,
gives on each tail interval
\begin{align*}
 \sup |Z|&\le |Z(X_0)|+(C/X_0+o(1))\sup |P|+C/M,\\
 \sup |P-P(X_0)|&\le C|Z(X_0)|/X_0+
               (C/X_0+o(1))\sup |P|+C/M .
\end{align*}
For the second estimate, we use
$\int_t^\infty e^{-c(x-t)}\,dx/x\le1/(ct)$.
For each fixed $X_0>0$, we have $B(\chi X_0)\to a$ by the mechanical
estimates, so bound~\eqref{eq:thermal-compact} controls $P(X_0)$
and $Z(X_0)$. By the asymptotics~\eqref{eq:beta-limit}, we choose first $X_0$
large and then $M$ large, so that $P$ remains bounded, and bounded below
by $c_a/2$, on this tail for all sufficiently large
indices. On $[0,X_0]$, positivity follows since $U_a$ has a positive minimum
there. These choices give a fixed bound on
$(1+x)^\beta(|U_0|+|V_0|)$ independent of the temporary constant $K$.
We choose $K$ larger than twice that bound and finally take the indices
so large that the $o(1)$ terms are absorbed. Hence equality cannot occur in
the temporary bounds, which proves bounds~\eqref{eq:mechbd}
and~\eqref{eq:Tbd} globally.
For each fixed $\chi$, the variables in system~\eqref{eq:slow}
remain bounded, so the expansion and parameter dependence follow
as in Lemma~\ref{lem:thermal}.
\end{proof}

\subsection{Linearization and persistence of instability}\label{per:linear}
Let $n\in6\mathbb Z$ and let $\sigma\in\mathbb C$ be the growth exponent.
Write $e^{\sigma\tau+in\vartheta}(z,U,\xi)$ for the variation of
$(\log q,v,E)$ about $(\log R,V,T)$, where $\vartheta$ is the polar
angle and $U=a y+q_1 y^\perp$. Here $z,a,q_1,\xi$ depend on $s$.
The coefficient $q_1$ corresponds to $q$ in~\eqref{ang:system},
and $\xi$ denotes the variation of the scaled specific thermal
energy after removal of the exponential factor. Put
$$
\begin{gathered}
 h=(D_s+2)a+in q_1,\qquad j=(D_s+2)q_1-in a,\qquad l=D_s\xi,\\
 S=\sigma+in C,\qquad L_R=D_s\log R=(H-\delta)/B .
\end{gathered}
$$
Thus $h,j$ are the amplitudes of the divergence and curl of
$e^{in\vartheta}U$, and $L_R$ denotes the logarithmic density
derivative called $L$ in Section~\ref{sec:modes}. Here $L=D_sT$.
After removing the exponential factor, the density and momentum
variations are $Rz$ and $R(U+Vz)$, respectively.
The linearized equations, with the angular factor removed, are
\begin{equation}\label{eq:linear}
\begin{aligned}
 Da&=B(h-2a-in q_1),\qquad Dq_1=B(j-2q_1+in a),\\
 Dz&=Sz+h+L_Ra+F_0,\qquad D\xi=Bl,\\
 Dh&=inkBj+m[-Bh+(S+\delta+H-2A)a+(inB-2C)q_1+fz]\\
    &\quad+\varepsilon D[R(\xi+Tz)]+F_1,\\
 kDj&=-inBh+m[-Bj+(J-inB)a+(S+\delta)q_1+gz]\\
    &\quad+\varepsilon in B R(\xi+Tz)+F_2,\\
 \chi Dl&=\chi B n^2\xi+m\big[(S-\beta+\varepsilon H)\xi-Bl
               +aL+\varepsilon Th\\
   &\hspace{36mm}+z((\varepsilon H-\beta)T-BL)\big]
       -2Bs^2\Phi(V,U)_n+F_3 .
\end{aligned}
\end{equation}
Here $\Phi(\cdot,\cdot)$ is the polarization of the quadratic form $\Phi$, that is, the
symmetric bilinear form with $\Phi(u,u)=\Phi(u)$, and $\Phi(V,U)_n$ is the $n$th Fourier
coefficient of the polarized heating with the angular factor
included in the velocity perturbation. Explicitly,
using the complex bilinear extension of the polarization, we have
$$
 \Phi(V,U)_n=\frac{1}{2\pi}\int_0^{2\pi}
  \Phi\big(V,e^{in\vartheta}U\big)e^{-in\vartheta}\,d\vartheta ,
 \qquad U=a y+q_1 y^\perp .
$$
The derivatives in $\Phi$ act on the full velocity fields.
The mechanical unknowns are $a,q_1,z,h,j$, and the thermal unknowns are $\xi,l$.
Relative to system~\eqref{ang:system}, the pressure variation is
$\varepsilon R(\xi+Tz)$ and the variation of transport applied
to $T$ is $aL$. The acceleration is $f y+g y^\perp$ with
$f,g$ from system~\eqref{eq:profile}. The term $D[R(\xi+Tz)]$ is eliminated
by means of the equations for $z,\xi,T$ and the identity $DR=(H-\delta)R$.

The sources $F_0,\ldots,F_3$ vanish in the homogeneous mode
problem. Their projections for the higher orders are specified in
Section~\ref{sec:per-series}. For the shooting lemma below, we
suppose that these sources are rapid in the sense of
Section~\ref{sec:modes}, smooth for $s>0$, and satisfy at zero
\begin{equation}\label{eq:sources}
 F_0=O(1),\qquad F_1,F_2=O(s^{1/d-2}),\qquad F_3=O(s^2)
\end{equation}
with all logarithmic derivatives.
\begin{lemma}\label{lem:shoot}
Consider a profile of Lemma~\ref{lem:thermal} or Lemma~\ref{lem:uniform}.
For $\operatorname{Re}\sigma>0$, the solutions of \eqref{eq:linear} that are
bounded at zero form an affine space of complex dimension four. The map to
\begin{equation}\label{eq:outputs}
 \lim_{m\to\infty}
 (m^{1-\sigma}a,\ m^{1-\sigma}q_1,\ m^{-\sigma}z,\ m^{\beta-\sigma}\xi)
\end{equation}
is affine and locally holomorphic in $\sigma$ for fixed sources.
In the local coordinates given by the four free data used to
construct solutions bounded at zero, the matrix of its linear part
is continuous in $\varepsilon$ along each continuous family of profiles.
The output vanishes if and only
if all seven scalar functions $a,q_1,z,h,j,\xi,l$ are rapid. The inverse with zero output
is meromorphic on this half-plane.
\end{lemma}

\begin{proof}
By conjugation we may take $n\ge0$. The constant mechanical
block for $D_s$ is $M_n$ from the proof of Lemma~\ref{ang:shoot}
with eigenvalues $n-2,n,-n-2,-n$ for $n\ge6$. For $n=0$, it is
diagonalizable with double eigenvalues $0,-2$.
The thermal block on $(\xi,l)$ is
$\left(\begin{smallmatrix}0&1\\ n^2&0\end{smallmatrix}\right)$.
Including the terms with $z$, the perturbations are $O(s^{1/d-2})$
in the mechanical rows and $O(s^2)$ in the thermal rows.

We use the backward integral for $z$ and the mechanical kernels of
Lemmas~\ref{ev:shoot} and~\ref{ang:shoot}, prescribing at $s_*$ the value of
$z$ and the two mechanical coordinates corresponding to nonnegative
eigenvalues. For $n\ge6$, we
use the same kernels for the exponents $\pm n$, prescribing only
the coordinate with positive exponent there. This gives $\xi,l=O(s^2)$.
For $n=0$, we integrate $D_s l=O(s^2)$ and $D_s\xi=l$ from zero
with $l(0)=0$ and free $\xi(0)$. A nonzero $l(0)$ would make
$\xi$ unbounded. After elimination of $z$, the Lipschitz constant
in the supremum norm is $O(s_*^2)$ locally uniformly for
$\operatorname{Re}\sigma>0$. The contraction yields all bounded
solutions, with four parameters and holomorphic dependence on $\sigma$.
The equations bound all logarithmic derivatives. Hence $U=O(s)$ and
$\nabla U=O(1)$ with the harmonic included.

We denote the vector inside the limit in \eqref{eq:outputs} by $u_*$ and set
$$
 v_*=
 \begin{pmatrix}m^{1-\sigma}h\\m^{1-\sigma}j\\m^{\beta-\sigma}l\end{pmatrix}
 -
 \begin{pmatrix}
 (\sigma+\delta)/b&in&0&0\\
 -in&(\sigma+\delta)/b&0&0\\
 0&0&0&(\sigma-\beta)/b
 \end{pmatrix}u_* .
$$
In terms of ordinary derivatives with respect to $m$, the system takes the form
\begin{equation}\label{eq:linear-tail}
\begin{aligned}
 u_*'&=m^{-2}M_1u_*+m^{-1}M_2v_*+G_1,\\
 v_*'&=-\Lambda v_*+m^{-1}(M_3u_*+M_4v_*)+G_2 ,
\end{aligned}
\end{equation}
where the $M_i$ are bounded and smooth in $1/m$, the $G_i$ are
rapid, and $\Lambda$ is as in system~\eqref{eq:slow}. Indeed,
$f,g=O(m^{-2})$ by system~\eqref{eq:profile} and the expansions at infinity in
Lemma~\ref{lem:thermal}, and
$$
 (\varepsilon H-\beta)T-BL=O(m^{-\beta-1}),
 \quad R=O(m^{-\delta}),\quad \nabla V=O(m^{-1}).
$$
The first bound follows from $Q+\beta P/b=O(m^{-1})$ in the
notation of the proof of Lemma~\ref{lem:thermal}. Since $\beta+\delta=1$,
$m^{1-\sigma}R(\xi+Tz)$ and its derivative under $D$ are bounded
linear expressions in $(u_*,v_*)$ up to rapid sources.
The quantity $m^{\beta-\sigma}Bs^2\Phi(V,U)_n$ also has this property, since
$\beta+2b=2$. The factor $m^{-1}$ from the ordinary derivative
then gives the required order. The subtracted matrix cancels the
terms of order one in the fast equations and the terms of order
$m^{-1}$ in the slow equations involving $u_*$.

The convolution estimates for system~\eqref{eq:slow} apply on
$[M_0,m]$ for large $M_0$, locally uniformly in the parameters. They give
$v_*=O(m^{-1})$ and the convergence of $u_*$ with the stated dependence.
When the output vanishes, we have $u_*=O(m^{-1})$ as well. If both are
$O(m^{-j})$, convolution in the second row and integration from
infinity in the first give $O(m^{-j-1})$ for both. The equations
then imply that all derivatives are rapid.

We prove invertibility for sufficiently large $\operatorname{Re}\sigma$.
Consider a homogeneous solution with zero output. In the following estimates,
the fields contain their angular factors. Set
$$
 X=\|\sqrt R U\|_2,\quad Y=\|\nabla U\|_2,\quad
 Z=\|\sqrt R z\|_2,\quad W=\|\sqrt R\xi\|_2,\quad M=\|\nabla\xi\|_2 .
$$
Since $\operatorname{div}(R(V-by))=-R$, the real part of the
transport form contributes half the squared weighted norm.
Testing the continuity, momentum and heat equations in their Cartesian forms
with $R\bar z$, $\bar U$ and $\bar\xi$, respectively, gives, with
$a_0=\operatorname{Re}\sigma$ and $c>0$,
\begin{align*}
 (a_0+1/2)Z&\le C(X+Y),\\
 a_0 X^2+cY^2&\le C(X^2+Z^2+W^2),\\
 a_0 W^2+\tfrac{\chi}{2} M^2&\le C(X^2+Y^2+Z^2+W^2).
\end{align*}
Here $|\nabla\log R|\le C/s$ and
$\|\sqrt R\,U/s\|_2\le C(X+Y)$ as in Section~\ref{sec:modes}.
After integration by parts, the pressure contributes at most $C(W+Z)Y$.
For the heating term, Poincar\'e's inequality with the average over
$1<s<2$ and the bound $|\nabla V|\le C\sqrt R$ outside the unit disk give
$CY\|\xi\nabla V\|_2\le CY(W+M)$. In the transport of the profile
temperature, we use $aL=U\cdot\nabla T$ with $\nabla T$ bounded.
The profile acceleration and all remaining profile factors are bounded.
The integrations by parts are justified by the bounds at zero
($l\to0$ there) and rapid decay. We multiply the last inequality by a small
positive constant to absorb its $Y^2$ term. The first inequality
then excludes a nonzero solution for large $a_0$.
Consequently, the homogeneous output matrix is invertible there.
On a relatively compact connected region joining any exponent to
such a point, we may choose a common small $s_*$. Holomorphic
matrix inversion proves the meromorphic assertion.
\end{proof}

\subsubsection*{Persistence of the sixth mode}
We follow the simple zero $\sigma_0$ using the determinant of the
homogeneous output matrix in Lemma~\ref{lem:shoot}.
\begin{proposition}\label{prop:mode}
For the pressureless profile fixed above, there exists $c>0$, depending only on
$k$ and this profile,
such that, for all $\chi>0$ and $0\le\varepsilon\le c\mathcal P(\chi)$,
there is a coupled profile with the positivity, the regularity and the
asymptotics at zero and infinity stated in Lemma~\ref{lem:thermal}. It has a simple
growing mode at $n=6$ with $1/2<\operatorname{Re}\sigma<1$,
rapid decay, and nonzero variations of density and momentum.
\end{proposition}

\begin{proof}
Fix a small closed disk $\mathcal B$ about $\sigma_0$ in the indicated
strip that contains no other pressureless zeros. For $\varepsilon=0$, the output
matrix is block triangular, and its mechanical block is given by the
three outputs~\eqref{ev:out}.
The homogeneous heat equation
with $U=z=0$ has no nonzero solution that is bounded at zero and rapid, for
$\sigma$ in this disk. Indeed,
testing with $\bar\xi$ and taking the real part, we obtain
$$
 (\operatorname{Re}\sigma-\beta+1/2)\|\sqrt R\xi\|_2^2+
                   \chi\|\nabla\xi\|_2^2=0.
$$
Thus the determinant has winding number one on the boundary circle of
$\mathcal B$. For $\chi$ in a compact subinterval of $(0,\infty)$, the
continuous dependence in
Lemmas~\ref{lem:thermal} and~\ref{lem:shoot} gives the conclusion
for small $\varepsilon$ by a finite covering argument. The estimates used to
construct the bases and the outputs there are also locally uniform in $\chi$.
A nonzero minor of order three gives a continuous null vector at
the simple zero, and the two nonvanishing properties persist by
evaluation on compact annuli.

In regime~\eqref{eq:endregime}, we use the profiles of Lemma~\ref{lem:uniform}.
Consider any homogeneous regular solution with zero output for some
$\sigma\in\mathcal B$. We retain $X,Y,Z$ and the angular factors
from the proof of Lemma~\ref{lem:shoot} and put
$\Pi=\varepsilon R(\xi+Tz)$.
Since the Cartesian components of $U$ have frequencies $n\pm1$,
we have $\|a\|_2\le\|U/s\|_2\le Y/(n-1)$. We test
$$
 \sigma z+(V-by)\cdot\nabla z=-h-U\cdot\nabla\log R
$$
with $\bar z$ in unweighted $L^2(dy)$. Since $H-2b\le-d$,
$|\nabla\log R|\le C/s$, $h=\operatorname{div}U$ and $R$ is
bounded, we have
$(\operatorname{Re}\sigma+d/2)\|z\|_2\le C(Y+\|U/s\|_2)$, hence
\begin{equation}\label{eq:zbound}
 \|z\|_2+Z\le CY .
\end{equation}

We will prove that, uniformly for $\sigma\in\mathcal B$,
\begin{equation}\label{eq:Pi}
 \|\Pi\|_2\le o(1)Y .
\end{equation}
The heat equation reads
\begin{align*}
 R[(\sigma-\beta+\varepsilon H)\xi+(V-by)\cdot\nabla\xi]
   -\chi\Delta\xi
 &=2\Phi(V,U)\\
 &\quad-R[aL+\varepsilon Th+
               z((\varepsilon H-\beta)T-BL)] .
\end{align*}
For a positive radial weight $w=w(m)$, set
$$
 W=\|\sqrt{Rw}\xi\|_2,\quad G=\|\sqrt w\nabla\xi\|_2,\qquad
 \mathcal H=W+\sqrt\chi\,G .
$$
We have $\|\sqrt w\xi/s\|_2\le G/n$. After testing with $w\bar\xi$,
the real part of the left-hand side is
\begin{align*}
 &(\operatorname{Re}\sigma-\beta+1/2)W^2+\chi G^2
 +\tfrac12\int R(Dw)|\xi|^2\,dy\\
 &\hspace{12mm}+\varepsilon\int RwH|\xi|^2\,dy
 +\chi\operatorname{Re}\int\bar\xi\nabla w\cdot\nabla\xi\,dy .
\end{align*}
Here we have used $(V-by)\cdot\nabla w=-Dw$. For $\sigma\in\mathcal B$, the first
coefficient is bounded below by
$\delta+\min_{\sigma\in\mathcal B}(\operatorname{Re}\sigma-1/2)>0$. The endpoint
estimates in Lemma~\ref{lem:shoot} justify all integrations by parts.
In particular, the transport term due to the weight is nonnegative
when $Dw\ge0$, since
$\operatorname{div}(Rw(V-by))=-R(w+Dw)$.

For $\chi\to\infty$, we take $w=1$. Since
$s^2R|H|=m|H|/B\le C$ and $\varepsilon=o(\chi)$, we have
$$
 \varepsilon\int R|H||\xi|^2\,dy
 \le C\varepsilon\|\xi/s\|_2^2
 \le C\varepsilon G^2/n^2=o(\chi)G^2 .
$$
We also have
\begin{equation}\label{eq:largeR}
 \|R\xi\|_2\le C\chi^{-\delta/2}\mathcal H,\qquad
 \|\xi\|_\infty\le CG .
\end{equation}
Indeed, for $m\le\chi$ we have $s^2R^2=mR/B\le C\chi^{1-\delta}$,
and for $m\ge\chi$ we have $R\le C\chi^{-\delta}$. For the second
estimate, we apply the one-dimensional Sobolev inequality for $H^1$ in $\log s$
to the radial amplitude, using that the angular frequency is nonzero.
By bounds~\eqref{eq:mechbd}, $\|\nabla V\|_2\le C$, so the heating
term in the pairing is bounded by $CYG$.
Since $R$ is bounded and $|T|+|L|\le C T_c$, the terms involving $aL$ and
$z(-\beta T-BL)$ contribute at most $CT_cYW$ by estimate~\eqref{eq:zbound}.
The remaining source is $-\varepsilon RT(h+Hz)$, whose pairing is bounded by
$C\varepsilon T_cY\|R\xi\|_2$. Consequently,
\begin{align*}
 \mathcal H&\le C\big[\chi^{-1/2}+T_c(1+\varepsilon\chi^{-\delta/2})\big]
                    Y,\\
 \|\Pi\|_2&\le C\varepsilon\big[T_c+\chi^{-(1+\delta)/2}
                     +\varepsilon T_c\chi^{-\delta}\big]Y .
\end{align*}
Since $2b=1+\delta$ and $T_c=M(1+\log\chi)/\chi$, we have
$\varepsilon^2T_c\chi^{-\delta}
=M(\varepsilon/\mathcal P(\chi))^2=o(1)$.
Moreover, $\varepsilon T_c+\varepsilon\chi^{-b}=o(1)$ since $b<1$.
This proves estimate~\eqref{eq:Pi}.

For $\chi\to0$, we fix a large constant $L_0$ and use
$$
 w=\frac{m+L_0\chi}{1+m+L_0\chi}.
$$
Then $Dw\ge0$, and $s^2R=m/B$ gives
$$
 \chi|\nabla\log w|^2\le C\chi\frac{m^2}{s^2(m+L_0\chi)^2}
                    \le CR/L_0 .
$$
The last term on the left-hand side of the pairing is bounded by
$\chi G^2/2+CW^2/L_0$. The term with $H$ is absorbed since
$\varepsilon=o(1)$. By bounds~\eqref{eq:mechbd}--\eqref{eq:Tbd},
\begin{equation}\label{eq:smallR}
 \sup R/w\le C\chi^{-2d},\quad
 \sup\sqrt{wR}(|T|+|L|)\le C\chi^{\delta-d},\quad
 \sup RT\le C\chi^{\delta-2d}.
\end{equation}
Indeed, for $m\le1$ we use $R\asymp m^{1-2d}$,
$w\asymp m+\chi$ and $|T|+|L|\le C(m+\chi)^{-\beta}$,
and consider $m\le\chi$ and $m>\chi$ separately.
For instance, $\sqrt{wR}(|T|+|L|)$ is bounded by a constant times
$m^{1/2-d}\chi^{1/2-\beta}$ for $m\le\chi$ and
$m^{\delta-d}$ for $\chi<m\le1$, both at most $\chi^{\delta-d}$. For $m\ge1$, all three
quantities are bounded. Hence the terms on the right-hand side with a factor $R$
contribute at most
$C\chi^{\delta-d}(\|a\|_2+\|h\|_2+\|z\|_2)W
\le C\chi^{\delta-d}YW$ by the angular bound and estimate~\eqref{eq:zbound}.
To bound the viscous heating, we use
$w|\nabla V|^2/R\le C$ for $m\ge\chi$, and $w\le C\chi$,
$s\le C$ and the angular estimate for $m\le\chi$. This gives
$$
 \|w\xi\nabla V\|_2\le C(W+\sqrt\chi\,G),\qquad
 \mathcal H\le C\chi^{\delta-d}Y ,
$$
where $\delta<d$. Now
$\|R\xi\|_2\le(\sup R/w)^{1/2}W$, and hence
$\|\Pi\|_2\le C\varepsilon\chi^{\delta-2d}Y$.
This proves estimate~\eqref{eq:Pi} in both limits. If $Y=0$,
the angular bound and the estimates for $z,\mathcal H$ give
$U=z=\xi=0$.

If there are nonzero solutions along a subsequence, take
$X+Y=1$ and pass to a limit of the exponents in $\mathcal B$.
Let $F_v=(b-1)V+(V-by)\cdot\nabla V$. Testing the momentum
equation with $\bar U$ gives
\begin{align}
 (\operatorname{Re}\sigma+b-1/2)X^2+kY^2
 \le\int R\big(|\nabla V||U|^2+|F_v||z||U|\big)\,dy+o(1).
 \label{eq:mcompact}
\end{align}
Indeed, the pressure contributes at most $\|\Pi\|_2\|h\|_2$.
We have $|\nabla V|\le C/(1+m)$ and $|F_v|\le Cs/(1+m)$.
For $S>1$ sufficiently large, the contribution of $s>S$ is bounded by
$C(S^{-1/b}X^2+S^{1-1/b}ZX)$ since $m\asymp s^{1/b}$ there.
For $s<r<1$, the angular bound and the boundedness of
$R$ give $\|\sqrt R\,U\|_{L^2(s<r)}\le CrY$, so the contribution of this region is
bounded by $Cr^2(Y^2+ZY)$. By estimate~\eqref{eq:zbound}, these terms tend
uniformly to zero as $r\downarrow0$ and $S\to\infty$.
On each compact annulus, $U$ is bounded in $H^1$. Along a common
subsequence, $U$ converges strongly in $L^2$ and weakly in $H^1$
to $U^0$, while $z$ converges weakly in $L^2$ to $z^0$.
If $U^0=0$, both integrals on the annulus in inequality~\eqref{eq:mcompact}
tend to zero by Cauchy--Schwarz. The bounds at the two ends would then
contradict $X^2+Y^2\ge1/2$.
By Lemma~\ref{lem:uniform}, the kinematic equations and the identity
for $D\log R$, we have $(V,R)\to(V^0,R^0)$ in $C^1$ on compact annuli,
using $D\log s=B$ to return to $s$. In particular,
$$
 (Rz,R(U+Vz))\rightharpoonup
 (R^0z^0,R^0(U^0+V^0z^0))\quad\text{in }L^2
$$
on each such annulus. Since $\nabla\Pi\to0$ in $H^{-1}$ by
estimate~\eqref{eq:Pi}, the limit solves the homogeneous pressureless
mode equations in distributions. The radial system gives smoothness
for $0<s<\infty$.

By lower semicontinuity, the quantities $X,Y,Z,\|z\|_2$ and
$\|U/s\|_2$ of the limit are finite for the limiting profile. Near zero,
the functions $a,q_1,h,j,z$ belong to $L^2(s\,ds)$. In the mechanical block for
$D_s$, the remainder is $O(m)(|a|+|q_1|+|h|+|j|+|z|)$, which is integrable with
respect to $ds/s$ since $m\asymp s^{1/d}$. The homogeneous solutions with negative
exponents, $s^{-6}$ and $s^{-8}$, do not belong to $L^2(s\,ds)$ and are therefore
excluded. Forward integration for the negative exponents and backward integration
for the positive ones show that the mechanical variables are bounded. The
transport row then shows, by backward integration, that $z$ is bounded. At infinity,
we have
$$
 X^2=2\pi\int_0^\infty s^2(|a|^2+|q_1|^2)\,dm,\qquad
 Z^2=2\pi\int_0^\infty |z|^2\,dm .
$$
A nonzero velocity output in formula~\eqref{ev:out} gives an integrand
of order $m^{2b+2\operatorname{Re}\sigma-2}$ in $X^2$, and a nonzero
logarithmic density output gives one of order $m^{2\operatorname{Re}\sigma}$
in $Z^2$. Both powers are positive. Thus all three outputs vanish.
By Lemmas~\ref{ang:shoot} and~\ref{ang:det}, the limiting exponent is
$\sigma_0$, the only pressureless zero in $\mathcal B$. Its simplicity
makes the kernel one-dimensional, so both limiting variations are nonzero
by Proposition~\ref{ev:mode}.

Consequently, for all sufficiently large indices there is no nonzero
kernel on the boundary of the disk. No mode in the disk can have either
variation identically zero, since after taking a subsequence the same
variation would vanish in the weak limit on every compact annulus.
For each such index, we keep $\chi$ fixed and vary $\varepsilon$ from
zero to $\varepsilon_{\max}$. The construction at zero in
Lemma~\ref{lem:shoot} allows a common small $s_*$ on this compact
parameter interval and the whole disk. Thus the holomorphic
determinants give a continuous family of nonvanishing loops on the
boundary. Hence the winding number remains equal to one, and there is exactly one
simple zero inside.

Finally, if no common $c>0$ existed, the conclusion would fail for a sequence of
parameters with $\varepsilon_j/\mathcal P(\chi_j)\to0$. Along a subsequence, either
$\chi_j$ stays in a compact subinterval of $(0,\infty)$ or
condition~\eqref{eq:endregime} holds with $\varepsilon_{\max}=\varepsilon_j$.
Both possibilities have been excluded.
\end{proof}

\subsection{Periodic comparison fields}\label{sec:per-series}

In the heat-conducting case, assume $0<k\le k_\ell$, $\chi>0$ and
$0\le\varepsilon\le c\mathcal P(\chi)$ with $c$ as in
Proposition~\ref{prop:mode}. We take the planar profile $(R,V,T)$
and its sixth mode from that proposition. In the barotropic case,
we take the pressureless profile $(R,V)$ and the sixth mode of
Proposition~\ref{ev:mode} for any $k>0$. We write $\sigma$ for the growing
exponent, $\lambda_*=\operatorname{Re}\sigma$, and $(z_1,U_1,\xi_1)$ for the
mode in the logarithmic density, velocity and specific thermal
energy, including its angular factor.
We write $x'=(x_1,x_2)$, $y'=t^{-b}x'$ and $s=|y'|$. In dimension
three, the planar velocity is completed by a zero third component
near the axis $x'=0$. Away from this axis, the data may depend on
all three coordinates.

In the normalized variables of \eqref{eq:physical}, the common
data near the singular set, for $r'=|x'|>0$, are
\begin{equation}\label{eq:initial-data}
\begin{aligned}
 \rho_0(x)&=b^{-1}S_\infty^{-1/b}(r')^{-\delta/b},\\
 u_0(x)&=(S_\infty/r')^{1/b}(X_\infty x'+Y_\infty (x')^\perp),\\
 e_0(x)&=P_\infty(S_\infty/r')^{\beta/b}\qquad\text{in case (ii)} .
\end{aligned}
\end{equation}
Here $S_\infty,X_\infty,Y_\infty$ are the limits of $s/m^b,mA,mC$
as $m\to\infty$. In case (ii), $P_\infty$ is the limit of $m^\beta T$.
The constants $S_\infty$ and, when present, $P_\infty$ are positive.
We write $a$ for the real amplitude, that is, the coefficient with which the mode
enters the comparison fields, and retain $a_*$ for the cold
pressure coefficient.

On the expanding torus $\mathcal T_t=t^{-b}\mathbb T_2^\ell$,
let $(Q_a,V_a,F_a)$ denote the comparison fields for $(q,v,E)$.
Their physical traces are the limits of
$(t^{-\delta}Q_a,t^{b-1}V_a,t^{-\beta}F_a)(\log t,t^{-b}x)$
as $t\downarrow0$ for $x'\ne0$ in the normalization of~\eqref{eq:physical}.
In case (i), we omit $F_a$ and the thermal components of the
profile and mode.

\begin{proposition}\label{prop:approx}
Fix a smooth periodic extension of the data in
\eqref{eq:initial-data} away from $x'=0$ with positive density
and, when present, positive specific thermal energy.
For every $N>0$ and amplitude $a\in[0,1]$ there exist comparison fields
$(Q_a,V_a,F_a)$ with these physical initial traces and
$\Pi_a=a_*t^{\omega_c}Q_a^\gamma$ satisfying the regularity
requirements and estimates
\eqref{corr:lower}--\eqref{corr:flat} below.
The constants in \eqref{corr:lower}--\eqref{corr:background}
can be chosen independently of $N$ and $a$ by shortening the
time interval uniformly in $a$, and, for each $N$, the constant $C_N$ in
\eqref{corr:flat} can be chosen independently of $a$. With $r_*$ as in
\eqref{corr:lower}, we have
$\operatorname{div}V_a\le 2b-d$ for $|y'|\le r_*$.
On every compact annulus in the $y'$ plane, the fields converge
in $C^1$ in space to $(R,V,T)$ as $t\downarrow0$ and, for $a,\tilde a\in[0,1]$,
\begin{equation}\label{eq:split}
 \begin{aligned}
 &(Q_a-Q_{\tilde a},V_a-V_{\tilde a},F_a-F_{\tilde a})\\
 &\qquad=2(a-\tilde a)\operatorname{Re}
          \big[t^\sigma(Rz_1,U_1,\xi_1)\big]+o(t^{\lambda_*}) .
 \end{aligned}
\end{equation}
The remainder is measured in the supremum norm on the annulus. It is uniform
in $a,\tilde a$ and, when $\ell=3$, in the third coordinate.
\end{proposition}

\begin{proof}
On the punctured plane, put
$(q,v,E)=(R\exp Z,V+W,T+G)$. We divide the continuity equation
in system~\eqref{eq:scaled} by $q$ and keep the other equations
unchanged. When $a_*>0$, the pressure factor $t^{\omega_c}$ requires an
additional index even for the terms independent of $a$.
We expand $(Z,W,G)$ in terms of the form
$$
 a^{p_++p_-}t^\zeta P_{r,p_+,p_-}(\tau,y'),\qquad
 \zeta=r\omega_c+p_+\sigma+p_-\bar\sigma,\qquad \tau=\log t,
$$
where $r,p_+,p_-$ are nonnegative integers of positive total degree $r+p_++p_-$,
and $r=0$ if $a_*=0$. The index $r$ counts occurrences of the cold
pressure term, and $p_+,p_-$ count occurrences of the growing mode
and its conjugate, respectively. Each $P_{r,p_+,p_-}$ is polynomial in $\tau$ and has
frequency $6(p_+-p_-)$ in its scalar and polar components.
We prescribe the growing mode at $(0,1,0)$ and its conjugate at
$(0,0,1)$. At every other index, the equations for the unknown
coefficient are system~\eqref{eq:linear} with exponent
$\zeta+\partial_\tau$, or the mechanical system~\eqref{ang:system}
in the barotropic case. Their sources involve only coefficients of
lower total degree. To specify the projections and signs, write
$\mathfrak c_<,\mathfrak p_<,\mathfrak e_<$ for the contributions
of these lower degrees at the current index to the residuals
$$
 \begin{aligned}
 &D_v\log q+\operatorname{div}v-\delta,\\
 &\mathcal L v-q(D_vv+(b-1)v)-
                  \nabla(a_*t^{\omega_c}q^\gamma+\varepsilon qE),\\
 &\chi\Delta E+\Phi(v)-q(D_vE-\beta E+\varepsilon E\operatorname{div}v),
 \end{aligned}
$$
respectively. For a scalar function $\varphi$ let
$[\varphi]_n=(2\pi)^{-1}\int_0^{2\pi}\varphi e^{-in\vartheta}\,d\vartheta$.
With $n=6(p_+-p_-)$, the sources are
$$
 \begin{aligned}
 F_0&=[\mathfrak c_<]_n,\qquad
 F_3=-Bs^2[\mathfrak e_<]_n,\\
 (F_1,F_2)&=-B\big([\mathfrak p_<\cdot y']_n,
                       [\mathfrak p_<\cdot(y')^\perp]_n\big).
 \end{aligned}
$$
In particular, $y'\cdot\nabla=D_s$ and $(y')^\perp\cdot\nabla=\partial_\vartheta$.
Thus the projected cold pressure contributes the corresponding coefficient of
$$
 a_*t^{\omega_c} B(D_s,\partial_\vartheta)
                      (R^\gamma e^{\gamma Z}).
$$
Indices giving the same exponent can be treated separately.

Near zero, we use induction on the total degree. The scalar
coefficients and the coefficients of $y'$ and $(y')^\perp$ in the
velocity are bounded with all logarithmic radial derivatives.
Thus applying a velocity term to the gradient of any such scalar
gives a bounded term. The two projected momentum rows have a
factor $m$ in the inertial terms, $R$ in the thermal pressure and
$R^\gamma$ in the cold pressure. In the heat row, the transport
and compression terms have a factor $m$, and products of first derivatives
of velocities have a factor $Bs^2$. Since $R\asymp s^{1/d-2}$ near zero,
these facts give the source bounds in \eqref{eq:sources}. In
particular, the mechanical sources satisfy the hypotheses at zero of
Lemmas~\ref{ev:shoot} and~\ref{ang:shoot}.

For $p_++p_->0$, all sources at the indices following the prescribed pair contain a
previous amplitude-dependent coefficient and hence are rapid by
induction. For $p_+=p_-=0$, we need a more precise expansion at
infinity. We use the classes $\mathcal S_\alpha$ of
Lemma~\ref{circ:tail}, whose elements are, for large $m$, of the form $m^\alpha$
times a function of $1/m$ smooth up to $1/m=0$. They are preserved by $D_s$, and the
indices add under multiplication. Set $\alpha_r=-r\gamma\delta=r\omega_c-r$.
When $a_*>0$ and $r\ge1$, we denote the constant term in $\tau$
of $P_{r,0,0}$ by $(Z_r,W_r,G_r)$ and construct it with the bounds
\begin{equation}\label{per:tail}
 Z_r\in\mathcal S_{\alpha_r},\qquad
 W_r=A_r y'+C_r(y')^\perp,\qquad
 A_r,C_r\in\mathcal S_{\alpha_r-1},\qquad
 G_r\in\mathcal S_{\alpha_r-\beta}.
\end{equation}
All positive powers of $\tau$ will have rapid coefficients.

To see this, suppose that the claim holds for all smaller $r$. The constant
terms of the sources in system~\eqref{eq:linear} satisfy
$$
 F_0,F_1,F_2\in\mathcal S_{\alpha_r},\qquad
 F_3\in\mathcal S_{\alpha_r+1-\beta}.
$$
Indeed, $R^\gamma\in\mathcal S_{-\gamma\delta}$ and the indices
in the exponential in the cold pressure sum to $r-1$. In the
other terms, at degree $h$, the orders of a logarithmic density
factor, a velocity coefficient and a thermal factor are
$\alpha_h,\alpha_h-1,\alpha_h-\beta$, respectively. The velocity
coefficients and the temperature of the profile satisfy these bounds with $h=0$, and
$D_s\log R\in\mathcal S_0$. The transport of the logarithmic density
has order at most $\alpha_r$. The projected inertia has a factor $m$ and
at least one velocity coefficient. The thermal pressure has order
$\alpha_r-\delta-\beta=\alpha_r-1$. The heat transport has a factor $m$
and an energy factor. The viscous heating has a factor $s^2$ and
two velocity gradients, hence order $\alpha_r+2b-2=\alpha_r-\beta$.
The actual orders differ from the stated ones by nonnegative integers.
Terms of positive degree in $\tau$ contain a rapid factor.

In the variables $u_*,v_*$ of system~\eqref{eq:linear-tail}
at $\zeta=r\omega_c$, the sources now belong to
$\mathcal S_{-r-1}$ and $\mathcal S_{-r}$, respectively. Indeed,
the density source becomes $m^{-1-\zeta}F_0$. The sources in the fast rows
are $m^{-\zeta}(F_1,F_2/k)$ and
$m^{\beta-1-\zeta}F_3/\chi$. Eliminating $Dz$ in the pressure
derivative adds the term $\varepsilon m^{-\zeta}RT F_0$ of order $-r-1$.
We seek series in $1/m$ for both vectors starting at $m^{-r}$.
We use the recursion and the realization of the formal series by smooth functions in
the proof of Lemma~\ref{circ:tail}, starting at $j=r$. The fast matrix now
has the additional diagonal entry $b/\chi$, and the
division by $-j$ in the slow equation is possible since $r\ge1$. After cutting off
the realization away from infinity, we impose $l=D_s\xi$ and
the two mechanical kinematic identities. All three changes are
rapid since the formal identities hold to every order. For the
barotropic problem, we use only the mechanical components.

For the rapid remainders, including all amplitude-dependent
sources, we use Lemma~\ref{lem:shoot} in the coupled case and
Lemmas~\ref{ev:shoot} and~\ref{ang:shoot} in the mechanical case.
The Laurent coefficient argument following Lemma~\ref{ang:shoot}
applies to either inverse since both systems depend affinely
on the exponent. Thus all new logarithmic terms are rapid.
Taking conjugate coefficients upon
interchanging $p_+,p_-$, and real parts for equal indices, gives
a real expansion.

For each bounded polar coefficient as above, the Cartesian
derivatives of order $h$ are $O(s^{-h})$. After restoring the
density factor, the right-hand side of each Cartesian Lam\'e equation
is $O(s^{1/d-3})$ with the corresponding bounds for derivatives.
This includes the differentiated cold pressure since $\gamma>1$.
The right-hand side therefore extends as a $C^8$ function. The velocity
is $O(s)$ with bounded first derivatives, so the boundary terms on
shrinking circles vanish and the equation holds across zero.
Interior elliptic regularity gives at least $C^8$ regularity
of the velocity. In the heat equation, products of velocity
gradients are then $C^7$, and every remaining term on the right-hand side
of the Poisson equation has a density factor and is at least
$C^7$. Subtracting a regular particular solution leaves a bounded
harmonic function on a punctured disk, which extends across zero.
This also applies to the leading profile. The density $R\exp Z$
and the power $R^\gamma\exp(\gamma Z)$ extend by zero with
derivatives through order six, also after logarithmic time
differentiation. No regularity of $R^{\gamma-1}$ is needed.

We choose an integer $L_0>N+6$ and put
$\eta=\min(\lambda_*,\omega_c)$ if $a_*>0$ and
$\eta=\lambda_*$ otherwise. We keep all terms of total degree at
most $M_0$, where the integer $M_0$ satisfies $(M_0+1)\eta>L_0+6+\ell b$.
We write $(Q,V_a,F)$ for the resulting comparison fields,
suppressing the subscript $a$ on $Q_a,F_a$ and on the scaled
cold pressure $\Pi=\Pi_a=a_*t^{\omega_c}Q^\gamma$. The residuals in the scaled
mass, momentum and thermal equations are bounded pointwise by
$$
 C_{M_0}t^{(M_0+1)\eta}(1+|\log t|)^{C_{M_0}}
$$
together with the derivatives in bound~\eqref{corr:flat}.
Indeed, the integral Taylor formulas for $e^Z,e^{\gamma Z}$ give
this bound since all products through total degree $M_0$ cancel.
For $s\ge1$, the velocity factors are $O(s/m)$, each $\alpha_r$ with
$r\ge1$ is negative, and $D_s$ preserves the bounds. Near zero,
we first multiply the logarithmic mass residual by $Q$ and
then use the derivative estimates just proved. In particular,
if $r_0=D_{V_a}Q+Q(\operatorname{div}V_a-\delta)$, then
$$
 r_\pi=D_{V_a}\Pi-(1-\gamma\operatorname{div}V_a)\Pi
               =\gamma\Pi\,r_0/Q\qquad(s>0).
$$
Here $r_0/Q$ is the logarithmic residual, and its logarithmic
derivatives satisfy bounds of the same order in $t$. The factor $\Pi$ is
$O(s^{\gamma(1/d-2)})$ near zero, which gives the required two ordinary
spatial derivatives of $r_\pi$. Passing to $L^2$ norms on a subset of
the cell $\{|y_i|\le t^{-b}\}$ introduces a factor of at most $Ct^{-\ell b/2}$.

On a fixed physical annulus $0<c\le |x'|\le C$, put $S=s/m^b$. Since
$t|x'|^{-1/b}=m^{-1}S^{-1/b}$ with $S$ smooth and positive at
$1/m=0$, the inverse function theorem gives smoothness of
$1/m$ and $tm=(|x'|/S)^{1/b}$ up to $t=0$. The leading physical
density is $(tm)^{-\delta}/(BS^2)$, the velocity is
$(tm)^{-1}(mA x'+mC(x')^\perp)$, and the specific thermal energy
is $(tm)^{-\beta}m^\beta T$. This gives the traces~\eqref{eq:initial-data}.
By the expansions~\eqref{per:tail}, the additional
common coefficients in physical variables are smooth and start at
order $t^r$, since
$$
 t^{r\omega_c}m^{\alpha_r}=t^r(tm)^{-r\gamma\delta}.
$$
The amplitude terms and all terms involving $\log t$ are flat
on the annulus. In the sign convention of~\eqref{corr:defects}, the
physical mass residual is $t^{-1-\delta}r_0$ and the two physical
residuals in material form are $t^{-1-b}r_1$ and $t^{-2}r_2$.
Passing to conservative form subtracts $u\,t^{-1-\delta}r_0$ and
$e\,t^{-1-\delta}r_0$ from the latter two, respectively. Here $u,e$
are the physical comparison fields, smooth up to $t=0$ on this annulus.
Thus all physical residuals are smooth and $o(t^{L_0})$ there.
Since the initial density is positive, successive differentiation
of the equations determines the time derivatives of the fields
through order $L_0$ from the prescribed data.

We choose $0<\varrho<1/4$ such that formula~\eqref{eq:initial-data}
holds on $0<|x'|\le3\varrho$. We keep the planar fields for $|x'|<\varrho$.
For $|x'|\ge \varrho$, we compute the Taylor polynomial in $t$ of
degree $L_0$ of the physical fields recursively from
system~\eqref{eq:physical}, dividing
by the positive exterior density to solve for the time derivatives
of $u$ and, when present, $e$. We join the two fields in physical
variables by a smooth cutoff on $\varrho<|x'|<2\varrho$ and recover
$\Pi$ from the joined density. The discrepancy on this annulus,
including fixed spatial derivatives and $i\le2$ time derivatives,
is $O(t^{L_0+1-i})$. Hence the physical residuals in the exterior
are $O(t^{L_0})$ with first time derivatives $O(t^{L_0-1})$.
The scaled mass, momentum and heat residuals gain the factors
$t^{1+\delta},t^{1+b},t^2$, respectively. A scaled spatial
derivative gains a factor $t^b$, and $D_{V_a}$ corresponds to the physical
material derivative $\partial_t+u\cdot\nabla$ multiplied by $t$. The formula for $r_\pi$
continues to hold there, with $\Pi/Q=O(t^{1-\delta})$.
This proves estimate~\eqref{corr:flat}.

On the inner region, the bounds in
\eqref{corr:lower}--\eqref{corr:background} follow from the profile
bounds, regularity at zero and expansions~\eqref{per:tail}. In particular,
$Z=o(1)$ and $G/T=o(1)$ uniformly, and for $0\le h\le3$,
$$
 |\nabla^h\Pi|\le C(1+s)^{-\gamma\delta/b-h}.
$$
In the exterior, we have $1+s\asymp t^{-b}$ and $\Pi=O(t)$, which
suffices since $\gamma\delta<1$ when $a_*>0$.
For each truncation, the inner corrections and the rescaled exterior
Taylor terms of positive degree tend to zero in the weighted
norms of bounds~\eqref{corr:background}, uniformly in $a\in[0,1]$.
On the planar fields in the inner region, the material derivative is
$D_{V_a}=\partial_\tau-bD_s+\sum_{j=1}^2(V_a)_j\partial_{y_j}$.
Here $V_a=O(s)$ at zero, and for $s\ge1$ the last term acts by
bounded multiples of $D_s$ and $\partial_\vartheta$ with bounded
logarithmic derivatives. In the exterior one uses
$D_{V_a}=t(\partial_t+u\cdot\nabla_x)$ for the physical comparison
velocity $u$.
Shortening the interval thus makes the constants independent of
$N$. The divergence bound follows from $H(0)=2b-2d$ and local
$C^1$ convergence. In the difference of the two expansions, all
common terms cancel and each term after the prescribed pair has
$\operatorname{Re}\zeta\ge\lambda_*+\eta$. Expanding $R\exp Z$
gives formula~\eqref{eq:split}.
\end{proof}

\subsection{Correction on the expanding torus}\label{sec:correction}
We work on $\mathbb T_2^\ell=(\mathbb R/2\mathbb Z)^\ell$ with $\ell=2,3$.
In the normalization of Section~\ref{sec:heat} and with
$k_0=\min(k,1)$, integration by parts over a period gives
\begin{equation}\label{corr:coercivity}
 -\langle\mathcal Lu,u\rangle
 =k\|\operatorname{curl}u\|_2^2+\|\operatorname{div}u\|_2^2
 \ge k_0\|\nabla u\|_2^2 .
\end{equation}

To avoid differentiating $\rho^\gamma$ on the vacuum set, we replace
$a_*\rho^\gamma$ in system~\eqref{eq:physical} by an independent
unknown $p_c$ satisfying
\begin{equation}\label{corr:cold}
 \partial_t p_c+u\cdot\nabla p_c=-\gamma p_c\operatorname{div}u.
\end{equation}
We call the resulting system for $\rho,p_c,u$ and, in the thermal case, $e$ the
augmented system.
We will recover $p_c=a_*\rho^\gamma$ in the limit from the transport equations.

\subsubsection*{Local existence on the fixed torus}
\begin{lemma}\label{lem:restart}
For the augmented system with pressure $p_c+\varepsilon\rho e$,
let $(\rho_0,p_{c,0},u_0,e_0)$ belong to $H^2$ with
$\rho_0,e_0$ strictly positive. Then there exists a solution with
$\rho,e$ strictly positive on an interval whose length can be
chosen using only the coefficients, the initial $H^2$ bounds and
the two positive lower bounds. Writing $f=(u,e)$, we have
$$
\begin{gathered}
 \rho,p_c,f\in C H^2,\qquad \rho_t,\partial_t p_c\in C H^1,\\
 f\in L^2 H^3,\qquad f_t\in C L^2\cap L^2 H^1,\qquad
 f_{tt}\in L^2 H^{-1}.
\end{gathered}
$$
The solution can be continued while these spatial $H^2$ norms and
the reciprocals of the minima of $\rho,e$ remain bounded.
\end{lemma}

\begin{proof}
In this proof $a=1/\rho$ is the reciprocal density.
Put $\mathcal A=\operatorname{diag}(\mathcal L,\chi\Delta)$.
In addition to the mass equation and equation~\eqref{corr:cold}, we solve
$$
 f_t=a\mathcal A f+G,\qquad
 G=\begin{pmatrix}
 -u\cdot\nabla u-a\nabla p_c-\varepsilon(\nabla e+ae\nabla\rho)\\
 -u\cdot\nabla e-\varepsilon e\operatorname{div}u+a\Phi(u)
 \end{pmatrix}.
$$
We apply the orthogonal projection onto the Fourier modes of length at most
$j$ to each right-hand side and to the initial data. The projected data converge
uniformly and in $H^2$ as $j\to\infty$, so that, for large $j$, the
finite-dimensional systems start with positive $\rho,e$. We assume temporarily
that the $H^2$ norms and the reciprocals of the minima are bounded by $M$. Under
this assumption, $\|a\|_{H^2}\le C_M$ and
$$
 \|G\|_{H^1}+\|(\nabla a)\mathcal A f\|_2
      \le C_M(1+\|f\|_{H^3}^{1/2}).
$$
Indeed, $\|\nabla^2 f\|_3\le C\|f\|_{H^2}^{1/2}\|f\|_{H^3}^{1/2}$,
each first derivative is bounded in $L^6$,
and the undifferentiated factors are bounded. These estimates include
$\nabla a\,\Phi(u)$ by using three $L^6$ factors, and
$(\nabla a)\nabla p_c$ by using two $L^4$ factors.

We test the differentiated system with $-\mathcal A\partial_i f$ and sum
over $i$. The projections may be omitted, since the test functions lie in their
range. The principal term contributes
$\sum_i\int a|\mathcal A\partial_i f|^2$, which controls the third
derivatives by ellipticity. Testing also with $f$ gives
\begin{align*}
 E_2&=\|f\|_2^2-\sum_i\langle\mathcal A\partial_i f,\partial_i f\rangle
            \asymp\|f\|_{H^2}^2,\\
 E_2'+c_M\|f\|_{H^3}^2&\le C_M .
\end{align*}
For $r=\rho,p_c$, we differentiate the transport equation of $r$ up to
order two and integrate the leading transport term by parts.
The highest-order products are controlled by
$\|\nabla u\|_\infty\|r\|_{H^2}$,
$\|\nabla^2u\|_3\|\nabla r\|_6$ and
$\|\nabla^3u\|_2\|r\|_\infty$, which gives
$$
 \frac{d}{dt}\|r\|_{H^2}^2\le C_\gamma\|u\|_{H^3}\|r\|_{H^2}^2.
$$
Thus, on intervals of length $h\le1$, the integral of
$\|u\|_{H^3}$ is at most $C_M\sqrt h$.
The equations give bounds $C_M$ for $\rho_t,\partial_t p_c$ in $L^\infty H^1$
and $f_t$ in $L^2 H^1$. Interpolating the small changes in $H^1$
with the $H^2$ bounds gives small changes in $H^s\subset C^0$
for $3/2<s<2$. Choosing $M$ large in terms of the initial bounds and
the equivalence constants of $E_2$, and then $h$ small, we improve
all temporary bounds uniformly in $j$.

By Simon's compactness theorem \cite[Corollary~4, p.~85]{Simon}, using $H^2\Subset H^s\subset H^1$
and the $L^2 H^1$ bounds on time derivatives, a subsequence
converges in $C H^s$, $3/2<s<2$. Uniform convergence of the
coefficients and strong $L^2$ convergence of the first derivatives
suffice to pass to the limit in all products, including the quadratic heating.
The Hilbert space energy identity with pivot space $H^2$, for which $H^1$ is the dual
space of $H^3$, gives $f\in C H^2$
from $f\in L^2H^3$ and $f_t\in L^2H^1$.
Each second derivative $g$ of $\rho$ or $p_c$ is weakly continuous
in $L^2$ by the $C H^s$ convergence and the uniform $H^2$ bound.
Put $G_g=g_t+u\cdot\nabla g$. The transport product estimates above
give $G_g\in L^1L^2$. For a spatial mollifier $J_\epsilon$ on the
periodic lift, $u\in L^1 W^{1,\infty}$ and $g\in L^\infty L^2$ give
$$
 J_\epsilon(u\cdot\nabla g)-u\cdot\nabla J_\epsilon g
                     \longrightarrow0\quad\text{in } L^1L^2
$$
on one cell by DiPerna and Lions \cite[Lemma~II.1(ii), p.~516]{DL}.
At each endpoint $t_i$ of a subinterval $[t_1,t_2]$, the mollified
trace is $J_\epsilon g(t_i)$ by weak continuity. It converges strongly
in $L^2$ to $g(t_i)$. Passing to the limit in the mollified energy
identity therefore gives
$$
 \|g(t_2)\|_2^2-\|g(t_1)\|_2^2
 =\int_{t_1}^{t_2}\!\int
     \big(2gG_g+(\operatorname{div}u)|g|^2\big)\,dx\,dt .
$$
The resulting continuity of $\|g\|_2$ and the weak continuity of $g$
give $g\in C L^2$.

The equations now give $\rho_t,\partial_t p_c\in C H^1$ and $f_t\in C L^2$.
Differentiating in time gives $f_{tt}\in L^2 H^{-1}$. Indeed,
multiplication by $a\in C H^2$ preserves $H^1$ and its dual,
$a_t\mathcal A f\in L^2 L^{4/3}$, and the differentiated heating
contains $\nabla u\cdot\nabla u_t\in L^2 L^{4/3}$ up to fixed
tensor contractions. The force $-a\nabla p_c$ has time derivative
$-a_t\nabla p_c-a\nabla\partial_t p_c\in L^2 L^2$. The same product estimates apply to the other time derivatives.

Suppose the stated bounds persist on $[0,T_1)$ for a finite $T_1$.
The estimate for $E_2$ applies to the solution on every compact
subinterval by the same Hilbert space energy identity. Its constants
are uniform, so $f\in L^2(0,T_1;H^3)$ and the equation gives
$f_t\in L^2(0,T_1;H^1)$. Thus $f$ extends continuously in $H^2$ to
$T_1$. For $r=\rho,p_c$, the bound for $r_t$ in $L^\infty H^1$
gives an $H^1$ trace, which is also the weak $H^2$ trace by boundedness.
Since $u\in L^1(0,T_1;W^{1,\infty})$ and $G_g\in L^1(0,T_1;L^2)$,
the preceding mollification argument applies with $t_2=T_1$ and
this weak trace. It gives a strong $L^2$ trace for every second
derivative $g$ of $r$, hence a strong $H^2$ trace for $r$.
The positive lower bounds persist by $H^2\hookrightarrow C^0$.
We restart at $T_1$ from these traces. The equations ensure that
the first time derivatives match there.
\end{proof}

\subsubsection*{The estimate on the expanding torus}
We use the variables of system~\eqref{eq:scaled}, allowing
$0<\delta=2b-1<1/2$ with $\omega_c=1-\gamma\delta>0$.
If $a_*=0$, we use any auxiliary $\gamma>1$ satisfying this condition.
By equation~\eqref{corr:cold}, the scaled pressure satisfies
$$
 \pi=t p_c,\qquad D_v\pi=(1-\gamma\operatorname{div}v)\pi .
$$
Until we return to the physical variables, spatial norms are computed
on $\mathcal T_t=t^{-b}\mathbb T_2^\ell$ with Lebesgue measure $dy$.
The operator $D_v$ preserves periodicity with this time-dependent
period. For smooth periodic $G$, changing variables to $x$ gives
\begin{equation}\label{corr:reynolds}
 \frac{d}{d\tau}\int_{\mathcal T_t}G\,dy
 =\int_{\mathcal T_t}\{D_vG+(\operatorname{div}v-\ell b)G\}\,dy .
\end{equation}

For comparison fields $(Q,V,F)$, which we also call the background fields, put
$\Pi=a_*t^{\omega_c}Q^\gamma$. Thus $\pi$ and $\Pi$ denote the scaled
cold pressures of the augmented system and the comparison fields,
respectively. In the correction estimates, the letters
$A=D_V V+(b-1)V$ and $B=D_VF-\beta F$ denote the scaled material
derivatives of the physical comparison velocity and specific thermal energy.
We define the residuals of
the augmented system by
\begin{equation}\label{corr:defects}
\begin{aligned}
 r_0&=D_V Q+Q(\operatorname{div}V-\delta),\\
 r_\pi&=D_V\Pi+(\gamma\operatorname{div}V-1)\Pi,\\
 r_1&=\mathcal LV-Q A-\nabla\Pi-\varepsilon\nabla(QF),\\
 r_2&=\chi\Delta F-Q B-\varepsilon QF\operatorname{div}V+\Phi(V).
\end{aligned}
\end{equation}
For the pointwise bounds in the centered fundamental cell
$\{|y_i|\le t^{-b}\}$, we use the transverse weight $L$ and
decay exponents $a_G$ given by
$$
 L=(1+|y'|^2)^{1/2},\quad
 a_Q=\delta/b,\quad a_\Pi=\gamma\delta/b,\quad
 a_V=(1-b)/b,\quad a_F=\beta/b .
$$

\begin{proposition}\label{prop:correction}
Suppose $(Q,\Pi,V,F)$ are periodic in the physical coordinates
and on each compact interval of positive times belong in those
coordinates to $C_t H^2_x\cap L^\infty_t H^3_x$, with first time
derivatives in $C_t L^2_x\cap L^\infty_t H^2_x$ and second time
derivatives in $L^\infty_t L^2_x$. Assume also that their values at
each positive time belong to $H^3$. Suppose that, for some fixed $c_0,C_0,r_*>0$
and for $0<t\le T_*\le1$,
\begin{gather}
 Q\ge0,\qquad Q\ge c_0 L^{-a_Q}\quad (|y'|\ge r_*),
 \qquad F\ge c_0L^{-a_F},\label{corr:lower}\\
 \begin{aligned}
 |\nabla^jD_V^i G|&\le C_0 L^{-a_G-j}
 &&(G=Q,V,F,\quad 0\le i\le2,\ 0\le j\le 3-i),\\
 |\nabla^j\Pi|&\le C_0 L^{-a_\Pi-j} &&(0\le j\le3).
 \end{aligned}\label{corr:background}
\end{gather}
Let $K$ be sufficiently large in terms of the coefficients and
the constants in bounds~\eqref{corr:lower}--\eqref{corr:background}.
Assume that
\begin{equation}\label{corr:flat}
 \eta(t):=\|(r_0,r_\pi)\|_{H^2}+
 \sum_{i=1}^2\big(\|r_i\|_{H^1}+\|D_Vr_i\|_2\big)
 \le C_N t^N
\end{equation}
for some $N$ satisfying
$$
 N>2K+\ell b+2,\qquad N+\omega_c>1+\gamma\sup|\operatorname{div}V| .
$$
Then there are $T\in(0,T_*]$, depending only on $T_*$, the coefficients,
$c_0,C_0,r_*,K,N$ and $C_N$, and a solution of system~\eqref{eq:scaled}
on $(0,T]$, with $\pi=a_* t^{\omega_c}q^\gamma$, satisfying
\begin{equation}\label{corr:result}
 \|(q-Q,\pi-\Pi)\|_{H^2}+\|(v-V,E-F)\|_{H^2}
 \le C t^{K-\delta/2},\qquad q\ge0,\quad E\ge F/2 .
\end{equation}
If $\operatorname{div}V\le2b-c_1$ for $|y'|\le r_*$ with $c_1>0$,
then $q>0$ almost everywhere at every positive time.

Suppose in addition that the physical comparison fields
$(t^{-\delta}Q,t^{b-1}V,t^{-\beta}F)(\log t,t^{-b}x)$
converge almost everywhere as $t\downarrow0$ to $(\rho_0,u_0,e_0)$.
Then the solution has the same initial traces, with convergence
in $L^1$ of the mass, momentum, cold energy, thermal energy,
kinetic energy and entropy densities. It satisfies system~\eqref{eq:physical} in
the sense of distributions, the renormalized
continuity equation and the local total energy and entropy equalities, all
including the initial terms, and conserves the total energy. Moreover,
$u\in L^2_tH^1_x$, $\nabla e\in L^1_tL^2_x$ and $\nabla\log e\in L^2_{t,x}$. For the
barotropic system, the thermal assertions are omitted and the energy conclusion is
the mechanical energy balance with viscous dissipation.
\end{proposition}

\begin{proof}
We shorten the time interval so that the disk $|y'|\le2r_*+2$ is contained in
the projection of the cell to the first two coordinates. We call the set
$|y'|<r_*$ the inner region.

Throughout this proof, write
$$
 h=q-Q,\quad g=\pi-\Pi,\quad w=v-V,\quad z=E-F,\quad
 f=(w,z),\quad D=D_v .
$$
We start at $t_0>0$ with the data
$$
 (q,v,E,\pi)|_{t_0}=(Q+t_0^N,V,F,\Pi)|_{t_0}.
$$
We apply Lemma~\ref{lem:restart} in the fixed physical variables.
For each fixed $t_0$, the energy calculations below are valid on
compact subintervals of the interval of existence on which the minima are
positive. To justify the time derivatives, write
$\widetilde G(\tau,x)=G(\tau,t^{-b}x)$, where $t=e^\tau$. On the fixed torus,
$$
 \widetilde{DG}=\partial_\tau\widetilde G+t u\cdot\nabla_x\widetilde G,
 \qquad
 \int_{\mathcal T_t}G\,dy=t^{-\ell b}\int_{\mathbb T_2^\ell}\widetilde G\,dx .
$$
For $Z=\widetilde{Df}$, Lemma~\ref{lem:restart} and the regularity
of the comparison fields give $Z\in C L^2\cap L^2 H^1$ and
$\partial_\tau Z\in L^2 H^{-1}$. Indeed, differentiating the transport
product gives terms with $(\partial_\tau u)\cdot\nabla_x\widetilde f$ and
$u\cdot\nabla_x\partial_\tau\widetilde f$, which belong to
$L^2L^{3/2}$ and $L^2L^2$, respectively.
Since $\widetilde q$ is bounded away from zero for this fixed
approximation, $\sqrt{\widetilde q}\in C H^2$ acts by multiplication on
$H^1$ and $H^{-1}$, and
$(\partial_\tau\sqrt{\widetilde q})Z\in C L^{3/2}\subset L^2H^{-1}$.
We may therefore apply the $H^1,L^2,H^{-1}$ energy identity to
$\sqrt{\widetilde q}\,Z$. Changing variables back gives the weighted
identity below, with the term $-\ell b$ in~\eqref{corr:reynolds}
coming from the volume factor. Differentiated transport identities
use the mollification argument in Lemma~\ref{lem:restart} on the fixed torus.

The thermal product difference and the full scaled pressure
difference are $p=qE-QF=hF+qz$ and
$p_*=(\pi+\varepsilon qE)-(\Pi+\varepsilon QF)=g+\varepsilon p$,
respectively. Let $\Phi(V,w)$ denote the polarization of $\Phi$.
Subtracting equations~\eqref{corr:defects} gives
\begin{align}
 Dh&=(\delta-\operatorname{div}V)h-q\operatorname{div}w
       -w\cdot\nabla Q-r_0,\nonumber\\
 Dg&=(1-\gamma\operatorname{div}V)g-\gamma\pi\operatorname{div}w
       -w\cdot\nabla\Pi-r_\pi,\nonumber\\
 \mathcal Lw&=qDw+(b-1)qw+q w\cdot\nabla V+hA
                   +\nabla p_*-r_1,\nonumber\\
 \chi\Delta z&=qDz-\beta qz+q w\cdot\nabla F+hB
     +\varepsilon\big(p\operatorname{div}V+q(F+z)\operatorname{div}w\big)
       \nonumber\\[-2pt]
 &\hspace{24mm}-2\Phi(V,w)-\Phi(w)-r_2 .
 \label{corr:equations}
\end{align}
We use the quantities
$$
\begin{gathered}
 X^2=\|(h,g)\|_{H^2}^2+\|\sqrt q f\|_2^2+\|\nabla f\|_2^2
      +\|\sqrt q Df\|_2^2,\\
 J=\|\nabla Df\|_2,\qquad W_j=\|\nabla^j f\|_2 .
\end{gathered}
$$
Here $J$ measures the spatial gradient of the material derivative
of the correction, and $W_j$ includes all spatial derivatives of
order $j$ of its velocity and thermal components.
We work under the bounds $X\le t^K$, $W_2\le\eta_0$
with a fixed small $\eta_0>0$. Both are continuous quantities by
Lemma~\ref{lem:restart}, $W_2(t_0)=0$, and $X(t_0)<t_0^K$ by the estimate
of the initial values given below. Set
$Y=X+\eta$ and $P=t^{-\delta/2}$. Shrinking $T_*$ if necessary, we
have $Y\le2t^K$. All Sobolev inequalities with inhomogeneous norms
used below have constants uniform on these expanding cells. This
follows by localization on unit cubes of bounded overlap.
In particular, $\|(h,g)\|_\infty+\|\nabla(h,g)\|_4\le CX$.
Since $L^{-a_Q}\ge c t^\delta$, the lower bound for $Q$ persists
for $q$ outside the inner region, with $c_0/2$ in place of $c_0$, and
we have $0\le q\le C$ and $|\pi|\le C$ throughout the cell. For $M=L^{-a_Q/2}$ and
each $H^1$ function $\psi$ we have
\begin{equation}\label{corr:weighted}
 \|M\psi\|_2\le C(\|\sqrt q \psi\|_2+\|\nabla\psi\|_2),
 \qquad \|\psi\|_2\le CP\|M\psi\|_2 .
\end{equation}
Indeed, we apply Poincar\'e's inequality in the first two coordinates
with the average over the fixed annulus $r_*<|y'|<r_*+1$, where $q$ is
uniformly bounded below. In dimension three, we integrate the resulting
squared inequality over the third coordinate. This introduces no
dependence of the constant on the length of the tube. In particular,
$$
 \|Mf\|_2\le CX,\quad \|MDf\|_2\le C(X+J),\quad
 \|Df\|_4+\|Df\|_2\le CP(X+J).
$$

By Fourier series and the ellipticity of the constant-coefficient operators in
system~\eqref{corr:equations}, $W_2$ is bounded by the $L^2$ norm of the
right-hand sides and $W_3$ by the $L^2$ norm of their gradients.
No lower bound on the nonzero frequencies is required.
We have $\|g\|_{H^2}\le X$, $\|p\|_2+\|p_*\|_2\le CX$ and
$$
 \|\nabla p_*\|_2\le C X(1+\|z\|_\infty) ,
 \quad
 \|f\|_\infty\le C(PX+W_2),\quad
 \|\nabla f\|_4^2\le C(X+W_2)^2.
$$
The first estimate uses $|\nabla Q|\le CM$ and
estimate~\eqref{corr:weighted}. The last follows from $H^1\subset L^4$
in both dimensions. Inserting these bounds and $\|q Df\|_2\le CX$
into the elliptic estimate gives
$$
 W_2\le C Y+CX(PX+W_2)+C(X+W_2)^2 .
$$
We fix $\eta_0$ sufficiently small and then shorten the interval to
absorb the terms containing $W_2$ on the right-hand side. This gives
$$
 W_2\le CY\le\eta_0/2,\qquad \|f\|_\infty\le CPY.
$$
For the estimate of $W_3$, the terms with a derivative of the
density satisfy
\begin{align*}
 \|(\nabla q)Df\|_2
 &\le C\|MDf\|_2+\|\nabla h\|_4\|Df\|_4
 \le C(1+PX)(X+J),\\
 \|(\nabla^2 q)z\|_2+\|(\nabla q)\nabla z\|_2
 &\le C\big(\|Mz\|_2+\|\nabla z\|_2+
 X\|z\|_\infty+X\|\nabla z\|_4\big)\le CY .
\end{align*}
Thus $\|\nabla^2 p_*\|_2\le CY$, using also
$\|\nabla^2 g\|_2\le X$. For the gradient of
$q(F+z)\operatorname{div}w$, we use the same
product bounds and $\|\nabla f\|_4\le CY$. For the quadratic heating
term, we have
$$
 \|\nabla\Phi(w)\|_2\le C W_2\|\nabla w\|_\infty
 \le CY(Y+W_3).
$$
The terms with $A,B$ and the comparison gradients are bounded by
estimates~\eqref{corr:background} and \eqref{corr:weighted}. After absorption, we obtain
\begin{equation}\label{corr:elliptic}
 W_3+\|\nabla f\|_\infty+\|\nabla^2 f\|_4\le C(Y+J).
\end{equation}

We apply spatial derivatives of order at most two to the first two
equations in system~\eqref{corr:equations}. We have
$\|(Dh,Dg)\|_2\le CY$ and, for $(G,H)=(Q,h),(\Pi,g)$,
\begin{align*}
 \|w\cdot\nabla G\|_{H^2}&\le CY,\\
 \|(G+H)\operatorname{div}w\|_{H^2}
 &\le C\big(Y+W_3+\|\nabla H\|_4\|\nabla^2w\|_4+
             \|\nabla^2H\|_2\|\nabla w\|_\infty\big)\\
 &\le C(Y+J).
\end{align*}
Indeed, $|\nabla^i G|\le CM$ for $1\le i\le3$, and
$\|Mw\|_2\le CX$. The transport commutators are bounded in $L^2$
by $CX(1+\|\nabla w\|_\infty+\|\nabla^2w\|_4)$.
Using identity~\eqref{corr:reynolds}, $Dq=(\delta-\operatorname{div}v)q$,
and
$D\nabla f=\nabla Df-(\nabla(v-by))^{\mathsf T}\nabla f$
componentwise, we obtain, for every $\zeta>0$,
\begin{equation}\label{corr:first}
 \frac{d}{d\tau}\big(\|(h,g)\|_{H^2}^2+\|\sqrt q f\|_2^2+
                    \|\nabla f\|_2^2\big)
 \le \zeta J^2+C_\zeta Y^2 .
\end{equation}
For example, the derivative of the middle term on the left-hand side equals
$2\int q f\cdot Df-(\ell b-\delta)\int q|f|^2$ by
identity~\eqref{corr:reynolds}.

We apply $D$ to the last two rows of system~\eqref{corr:equations}
and take the pairings with $Dw$ and $\omega Dz$, respectively, for a fixed
$\omega\in(0,1]$ chosen below. For each component $\psi$ of $f$,
$$
 \int D(qD\psi)D\psi
 =\tfrac12\frac{d}{d\tau}\|\sqrt q D\psi\|_2^2
   +\tfrac{\ell b-\delta}{2}\|\sqrt q D\psi\|_2^2
   +\int (\delta-\operatorname{div}v)q|D\psi|^2.
$$
The last integral is bounded in absolute value by $C(1+Y+J)X^2$.
After commutation, the principal second-order terms give a dissipation of
at least $k_0\|\nabla Dw\|_2^2+\omega\chi\|\nabla Dz\|_2^2$ by
inequality~\eqref{corr:coercivity}.

Write $a=v-by$ for the drift in $D$. Its spatial derivatives
of positive order are periodic. For any indices $i,j$ we have
$$
 [D,\partial_i\partial_j]f
 =-\partial_i a\cdot\nabla\partial_j f
   -\partial_j a\cdot\nabla\partial_i f
   -\partial_i\partial_j a\cdot\nabla f .
$$
We integrate the first two terms by parts once, moving a derivative away from
$f$. In $D\nabla p_*=\nabla Dp_*-(\nabla a)^{\mathsf T}\nabla p_*$, we
also integrate by parts once. After these operations, all coefficients
are periodic. The sum of the absolute values of the resulting terms is bounded by
\begin{equation}\label{corr:comm}
 C\big(\|\nabla f\|_2+\|p_*\|_2\big)
   \big(\|\nabla a\|_\infty J+\|\,|\nabla^2v|\,|Df|\,\|_2\big)
       +C\|Dp_*\|_2J .
\end{equation}
Here $\|Dp\|_2+\|Dp_*\|_2\le CY$ by the bounds for $Dh,Dg$,
the formula $p=hF+qz$ and $\|q Dz\|_2\le CX$.
For the term $(Dq)z$, we use
$\|qz\|_2+\|q\|_\infty\|z\|_\infty\|\nabla w\|_2\le CY$.
Moreover,
$$
 \|\nabla a\|_\infty\le C(1+Y+J),\qquad
 \|\,|\nabla^2v|\,|Df|\,\|_2
 \le C(X+J)+CP(Y+J)^2 .
$$
The linear part in the second bound uses $|\nabla^2 V|\le CM$,
and the other part follows from H\"older's inequality with exponents
$4,4$ and estimate~\eqref{corr:elliptic}. Hence expression~\eqref{corr:comm} is at most
$C Y(Y+J)+CPY(Y+J)^2$.

\begin{itemize}
\item For $D(hA)$ and $D(hB)$, each background factor $A,B,DA,DB$
is bounded by $CM$ in view of bounds~\eqref{corr:background} and
$\|w\|_\infty\le CPY\le1$. Their pairings are bounded by
$CY(X+J)$, using $\|MDf\|_2$.
Indeed, $a_V-a_Q/2=(1-2\delta)/(2b)>0$ and $a_F=2a_V$,
so $L^{-a_V},L^{-a_F}\le M$. We use
$DA=D_V^2V+(b-1)D_VV+w\cdot\nabla A$ and the corresponding
formula for $DB$.
For $p=hF+qz$ we separate
$$
 D(p\operatorname{div}V)
 =D(hF\operatorname{div}V)+D(qz\operatorname{div}V).
$$
The first term has the same bound as $D(hB)$ in the pairing,
since $F\operatorname{div}V$ and its material derivative are
bounded by $CM$. For the second term we use the next estimate
with the factor $q$.
\item For $D(q f)$ and $D(qw\cdot\nabla G)$, $G=V,F$, the
pairings are bounded by $C(1+Y+J)X^2$, using $Dq/q=
\delta-\operatorname{div}v$ and the two weighted norms in $X$.
In $D(q(F+z)\operatorname{div}w)$, the differentiated divergence
has $L^2$ norm bounded by $CJ+C(1+Y+J)X$.
When $D$ acts on $z$, we use the bound
$\|\nabla w\|_\infty\|\sqrt q Dz\|_2^2$. These bounds give
$C(Y+J)Y+C(1+Y+J)Y^2$ for this pairing.
\item In $D\Phi(V,w)$, one factor is bounded by $CM$ since
$|\nabla V|+|D\nabla V|\le CM$. The other factor satisfies
$$
 \|\nabla w\|_2+\|D\nabla w\|_2
 \le C(X+\|\nabla Dw\|_2+\|\nabla w\|_4^2)
 \le C(Y+\|\nabla Dw\|_2).
$$
By inequality~\eqref{corr:weighted}, the pairing is bounded by
$C\omega(Y+\|\nabla Dw\|_2)(X+\|\nabla Dz\|_2)$.
The term with both derivatives is at most
$$
 \tfrac{k_0}{8}\|\nabla Dw\|_2^2+
 C\omega^2\|\nabla Dz\|_2^2 .
$$
We fix $\omega\in(0,1]$ such that $C\omega^2\le\omega\chi/8$.
For the quadratic heating term, we use
$$
 \left|\int D\Phi(w)\,Dz\right|
 \le C\|\nabla w\|_4\|D\nabla w\|_2\|Dz\|_4
 \le CPY(Y+J)^2 .
$$
\item Finally, $\|Dr_i\|_2\le\|D_Vr_i\|_2+
\|w\|_\infty\|\nabla r_i\|_2\le2\eta$ for $i=1,2$. Their
pairings are bounded by $CP\eta(X+J)$.
\end{itemize}

We denote by $\mathcal H$ the expression for $X^2$ in which
$\|\sqrt q Dz\|_2^2$ is multiplied by $\omega$. Then
$\omega X^2\le\mathcal H\le X^2$. Adding inequality~\eqref{corr:first}
with $\zeta$ small, using Young's inequality and shrinking $T_*$
so that $CPY$ is sufficiently small, yields
\begin{equation}\label{corr:gronwall}
 \mathcal H'+c J^2\le C\mathcal H+C t^{-\delta}\eta^2 .
\end{equation}
Here the prime denotes differentiation in $\tau$ and $c>0$.
In particular, the coefficient of $\mathcal H$ is independent of
$t_0,K,N,C_N$.

At $t_0$ we have $f=0$, $g=0$ and $h=t_0^N$. System~\eqref{corr:equations}
therefore gives
$$
 qDw=r_1-t_0^N(A+\varepsilon\nabla F),\qquad
 qDz=r_2-t_0^N(B+\varepsilon F\operatorname{div}V).
$$
Since $q\ge t_0^N$ and $|\mathcal T_{t_0}|=2^\ell t_0^{-\ell b}$,
we obtain
$X(t_0)^2\le C(1+C_N^2)t_0^{N-\ell b}$.
We choose $K\ge 4$ with $2K>C$, where $C$ is the constant in
inequality~\eqref{corr:gronwall}.
For $N>2K+\ell b+2$, Gronwall's inequality gives
$$
 \mathcal H(t)\le C'(1+C_N^2)
 \left[(t/t_0)^C t_0^{N-\ell b}+t^{2N-\delta}\right]
 \le C''(1+C_N^2)t^{2K+2}.
$$
This improves the assumed bound to $X\le t^K/2$ on a fixed short
interval. Integrating inequality~\eqref{corr:gronwall} also gives
$\int_{\log t_0}^{\log t}J^2\,d\tau\le C't^{2K}$.
The bound $\|z\|_\infty\le CPY$ implies $E\ge F/2$
since $F\ge c t^\beta$. For fixed $t_0>0$,
estimate~\eqref{corr:elliptic} controls
$\int_{\log t_0}^{\log T}\|\nabla v\|_\infty\,d\tau$
on the interval of existence, so the continuity equation bounds
$1/q$ there. Together with the $H^2$ bounds and the positive
lower bound for $E$, this provides a uniform restart time in
Lemma~\ref{lem:restart} for this fixed $t_0$. Finitely many
successive restarts reach $T$, which is independent of $t_0$.

Since $\omega_c+\gamma\delta=1$, the approximate pressure $\pi$
and $a_* t^{\omega_c}q^\gamma$ have the same transport factor
$1-\gamma\operatorname{div}v$ under $D$. At $t_0$ they differ by
at most $C t_0^{N+\omega_c}$ since $r^\gamma$ is Lipschitz on bounded
nonnegative intervals. On each interval
$[\log T-j-1,\log T-j]\cap[\log t_0,\log T]$, the Cauchy--Schwarz inequality,
estimate~\eqref{corr:elliptic} and the integral bound on $J^2$
bound the integral of $\|\nabla w\|_\infty$ by $C T^K e^{-jK}$.
Summing and integrating along the flow gives
$$
 \|\pi-a_*t^{\omega_c}q^\gamma\|_\infty
 \le C(t/t_0)^{1+\gamma\sup|\operatorname{div}V|}t_0^{N+\omega_c}
 \longrightarrow0
$$
uniformly for $t_0\le t\le T$ by the choice of $N$.

We return to the physical variables on each interval $[t_1,T]$ with $t_1>0$.
On these intervals, $\rho,p_c$ are bounded in $L^\infty H^2$
and the velocities and specific thermal energies in
$L^\infty H^2\cap L^2 H^3$.
The time derivatives of the latter two fields are bounded in
$L^2 H^1$ by inequality~\eqref{corr:weighted}, the bound on $J$ and the
product estimates in $H^2$. The transport equations bound
$\partial_t\rho,\partial_t p_c$ in $L^\infty H^1$. As in Lemma~\ref{lem:restart},
we extract a diagonal subsequence
converging in $C([t_1,T];H^s)$ for $3/2<s<2$ as $t_0\downarrow0$.
The gradients converge strongly in $L^2$, which suffices for
$\Phi(u)$, and the transport estimate identifies $p_c=a_*\rho^\gamma$
even on the vacuum set. The limit satisfies the equations,
bound~\eqref{corr:result} by lower semicontinuity, and the estimate
$\int_{\log t_1}^{\log t}J^2\,d\tau\le Ct^{2K}$ for each
$0<t_1<t\le T$ by weak convergence of the spatial
derivatives of the material derivatives. The latter are identified
by writing $Df$ in physical coordinates and using the strong
convergence of the transport products.

Assume now that the additional divergence bound holds. Fix $t_1>0$.
On $[t_1,T]$ we have $u\in L^2H^3\subset L^1 C^1$, so the physical
flow $\mathcal X(t,t_1,x)$ is a $C^1$ diffeomorphism in $x$.
Fix $t\in[t_1,T]$ and a smooth periodic test function $\varphi$.
The function $\phi(s,x)=\varphi(\mathcal X(t,s,x))$ belongs to
$C_s C^1_x\cap W^{1,1}_s C^0_x$ and solves
$\partial_s\phi+u\cdot\nabla\phi=0$ on $[t_1,t]$.
By smooth approximation in these spaces and continuity of $\rho$,
we may use $\phi$ in the mass balance to obtain
$$
 \int \varphi(x)\rho(t,x)\,dx
 =\int \varphi(\mathcal X(t,t_1,x))\rho(t_1,x)\,dx .
$$
Changing variables and using spatial continuity yields
$\rho(t,\mathcal X(t,t_1,x))\det\nabla_x\mathcal X(t,t_1,x)=\rho(t_1,x)$
at every point. Thus a trajectory ending in the vacuum set stays in
that set, hence in $|y'|<r_*$ in scaled coordinates.
The scaled Jacobian equals $(t_1/t)^{\ell b}\det\nabla_x\mathcal X$.
Its logarithmic derivative in $\tau$ is $\operatorname{div}v-\ell b$
along the trajectory. Writing $\tau_1=\log t_1$, we bound this Jacobian by
$$
 \exp\left(-(c_1+(\ell-2)b)(\tau-\tau_1)+
       C\int_{\tau_1}^{\tau}\|\nabla w\|_\infty\,d\sigma\right).
$$
For any interval $I=[\sigma_1,\sigma_2]\subset(-\infty,\log T]$
of length at most one, \eqref{corr:elliptic} and the integral bound on
$J^2$ give $\int_I\|\nabla w\|_{H^2}^2\,d\sigma\le Ce^{2K\sigma_2}$
for the approximations once $\log t_0\le\sigma_1$. This estimate
passes to the limit by weak lower semicontinuity on the fixed
physical torus after the change of variables. The uniform Sobolev
embedding and Cauchy--Schwarz then give
$\int_I\|\nabla w\|_\infty\,d\sigma\le Ce^{K\sigma_2}$.
Summing over intervals of unit length bounds the integral in
the Jacobian estimate uniformly as $\tau_1\to-\infty$. The zero set at $\tau_1$ has volume at
most $\pi r_*^2(2e^{-b\tau_1})^{\ell-2}$. After multiplication
by the Jacobian bound, the dependence on $\tau_1$ is at most a
constant times $e^{c_1\tau_1}$. Letting $\tau_1\to-\infty$ proves
the assertion.

In physical coordinates, we use the densities of
Section~\ref{intro:laws} with $H_c=p_c/(\gamma-1)$.
Even before recovering the pressure law, equation~\eqref{corr:cold}
gives $\partial_t H_c+\operatorname{div}(H_c u)=-p_c\operatorname{div}u$.
Testing the momentum equation with $u$ and using the continuity equation, we obtain
$$
 \partial_t\mathcal E_B+
 \operatorname{div}\big((\mathcal E_B+p_c+\varepsilon\rho e)u-
               \mathbb S(u)u\big)
   =-\Phi(u)+\varepsilon\rho e\operatorname{div}u .
$$
Adding the heat equation gives the energy identity in~\eqref{eq:thermid}.
Dividing the heat equation by $\theta=e/c_v$ and using the continuity equation
gives the entropy identity there, with $\kappa=\chi c_v$.
On compact intervals of positive times, both identities and the renormalized
continuity equation pass to the limit by uniform convergence, the lower
bound for $e$, the continuity of $\rho\log\rho$ at zero and the strong
$L^2$ convergence of the first derivatives.

Put $r=|x'|$ in the fundamental cell. Bounds~\eqref{corr:lower},
\eqref{corr:background} and \eqref{corr:result} imply
$$
 0\le\rho\le C(r+t^b)^{-a_Q},\qquad
 |u|\le C(r+t^b)^{-a_V},\qquad
 c(r+t^b)^{-a_F}\le e\le C(r+t^b)^{-a_F}.
$$
The differences from the physical comparison fields are
$O(t^{K-\delta/2}(t^{-\delta}+t^{b-1}+t^{-\beta}))=o(1)$ uniformly.
Since $\gamma\delta<1$, we have
$$
 \rho^\gamma+\rho|u|^2+\rho e\le C r^{-1/b},\qquad
 |\mathcal S|\le C\big(1+r^{-a_Q}(1+|\log r|)\big).
$$
Both majorants are integrable by $b>1/2$. Dominated convergence
proves the claimed $L^1$ traces and also gives convergence of $\rho$
in $L^\gamma$ and of $\sqrt\rho u$ in $L^2$. The momentum then
converges in $L^{2\gamma/(\gamma+1)}$ by H\"older's inequality.

The comparison velocity and energy have gradient bounds
$C(r+t^b)^{-a_V-1}$ and $C(r+t^b)^{-a_F-1}$, respectively.
We integrate the squares of these bounds in the two transverse variables. In dimension three,
the third variable contributes only a constant factor. For the corrections, the
spatial dilation multiplies the $L^2$ norm of the gradient by
$t^{(\ell-2)b/2}\le1$, so the corrections to the two gradient
norms are bounded in sum by
$Ct^{K-\delta/2}(t^{b-1}+t^{-\beta})$.
Using the lower bound on $e$ for each contribution gives
$$
 \|\nabla u\|_2^2+\|\nabla e\|_2\le C t^{-\beta},\qquad
 \|\nabla\log\theta\|_2^2\le C(1+|\log t|).
$$
Here all norms are in physical coordinates. Indeed,
$\int_0^2 r(r+t^b)^{-2}\,dr\le C(1+|\log t|)$ controls the
squared logarithmic gradient of the comparison term.
The bound $\|u\|_\infty\le Ct^{b-1}$ makes all transport
fluxes integrable. Since $a_V<1$, $\|u\|_2$ is bounded, so
$\mathbb S(u)u$ is integrable as well. For the pressure work, we use
$\rho e+\rho^\gamma\le C(r+t^b)^{-1/b}$. It follows that
$$
 \|\rho e+\rho^\gamma\|_2\le Ct^{b-1},\qquad
 \|(\rho e+\rho^\gamma)\operatorname{div}u\|_1\le Ct^{-\beta}.
$$
Since $\beta<1$, the terms for the pressure work, the heat flux, the viscous
heating and the entropy production are integrable up to time zero.
For each $B$ as in Section~\ref{intro:laws}, both $B(\rho)$ and $\rho B'(\rho)$
are bounded. We can therefore test each equation of system~\eqref{eq:physical}
and each of these identities from $t_1>0$
and let $t_1\downarrow0$ to recover all initial terms.
Spatially constant test functions give the conservation of the total energy in
the thermal case and, by identity~\eqref{corr:coercivity},
balance~\eqref{eq:bequality} in the barotropic case.
\end{proof}

\subsection{Proofs of the periodic results}\label{per:results}
\begin{proof}[Proof of Theorem~\ref{thm:main}]
In case (ii), fix $0<r\le1/2$. By Proposition~\ref{ev:mode},
we may choose $0<d<1/32$ with $2d<r$. We apply
Proposition~\ref{prop:profile-reconstruction} with auxiliary
exponent $2$, since the local construction needs no derivatives
of $R^{\gamma-1}$. We take $b>1/2$ so close to $1/2$ that
$$
 0<\delta<d,\qquad p\delta<2b,\qquad \gamma\delta<1.
$$
We fix these choices in terms of $k,\gamma,p,r$. By
formula~\eqref{eq:scaleP}, the ratio $\mathcal P(\chi)/\max(\chi^r,\sqrt\chi)$
is positive, continuous and tends to infinity at both ends of $(0,\infty)$, since
$2d-\delta<r$ and $b>1/2$. Its minimum times the constant of
Proposition~\ref{prop:mode} gives $c_{k,\gamma,p,r}$ in
condition~\eqref{gen:coeff}. Thus, for all admissible $\chi,\varepsilon$,
we may choose a coupled profile and its growing mode.
In case (i), we require the same inequalities with $r=1/2$ and use
Proposition~\ref{ev:mode} directly for any $k>0$.

We choose any positive smooth extension away from the singular set
of the scalar data in \eqref{eq:initial-data} and any smooth periodic
extension of the prescribed velocity there. The initial density is
bounded below by a positive constant. As $r'=|x'|\downarrow0$, its
$p$th power is of order $(r')^{-p\delta/b}$, which is integrable
since $p\delta<2b$. The integrability of the energy and the entropy follows from
the trace bounds in the proof of Proposition~\ref{prop:correction}.

By the uniform bounds of Proposition~\ref{prop:approx}, we may
choose $K$ with $K-\delta/2>\lambda_*$ and then $N$ satisfying both
conditions of Proposition~\ref{prop:correction} for all amplitudes.
We apply that proposition on a common short interval. By the divergence
bound, the density is positive almost everywhere, and $E\ge F/2$
implies $\theta\ge c>0$ in the thermal case.

For amplitudes $a_1\ne a_0$, let $(q_i,v_i)$ denote the corresponding
exact fields in similarity coordinates. The error estimate
\eqref{corr:result}, the uniform Sobolev embedding on the expanding
cells and expansion~\eqref{eq:split} give
$$
 \binom{q_1-q_0}{q_1v_1-q_0v_0}
 =2(a_1-a_0)\operatorname{Re}\left[
 t^\sigma\binom{Rz_1}{R(U_1+Vz_1)}\right]+o(t^{\lambda_*})
$$
on every fixed transverse annulus, uniformly in the remaining
coordinate if present. Here $V$ is the limiting planar velocity.
Projection onto frequency six removes the conjugate term in the
density and the polar components of the momentum. On a fixed
annulus on which neither $Rz_1$ nor $R(U_1+Vz_1)$ vanishes identically,
the suprema of $|q_1-q_0|$ and $|q_1v_1-q_0v_0|$ over this annulus are therefore
bounded below by
$c|a_1-a_0|t^{\lambda_*}$ for all sufficiently small $t$, depending
on the pair.

Finally, we multiply the density by $\nu$. This multiplies both energy
densities and their balances by $\nu$, since $a_*=a\nu^{\gamma-1}$
with $a$ here denoting the original cold pressure coefficient.
The entropy density becomes $\nu\mathcal S-\nu R_{\rm g}\rho\log\nu$.
The additional term is a multiple of the mass density, and the
mass equation gives precisely the corresponding change of flux.
Thus Proposition~\ref{prop:correction} gives the energy balance
\eqref{eq:bequality} in case (i) and both identities
\eqref{eq:thermid} in case (ii), including the initial terms.
\end{proof}

\begin{remark}[Continuation on the three-dimensional torus]\label{rem:continuation}
In case (i) with $\ell=3$ and $\gamma>9/8$, let $T_0$ be the
common existence time from the construction. We choose the time
$T$ in Theorem~\ref{thm:main} strictly between $0$ and $T_0$.
We set $t_*=T$ and apply Lemma~\ref{whole:compact} separately to the
state of each solution at $t_*$.
We first divide the density by $\nu$ as in Section~\ref{sec:heat}.
In these variables, with $c=a_*^{1/(\gamma+1)}$, the change
$r(s,x)=c\rho(s/c,x)$ and $v(s,x)=c^{-1}u(s/c,x)$
normalizes the pressure coefficient to one on the same torus.
The energy and the time integral of dissipation are both multiplied
by $c^{-1}$. After solving with these coefficients, we undo both
changes. The local traces of $\rho,m$ and of $B(\rho)$, for every $B$ as in
Section~\ref{intro:laws}, match those of the continuation.
Adding the weak formulations gives the equations across $t_*$,
and adding the energy balances gives both inequalities in
\eqref{en}. For the continuation, weak continuity, convexity and
the first inequality in \eqref{en} imply convergence of the energy
to its initial value as $t\downarrow t_*$. In the distributional
inequality, we use a time cutoff that increases from zero to one between
$t_*+\epsilon$ and $t_*+2\epsilon$. As $\epsilon\downarrow0$, the
term with its derivative cancels the terminal energy of the local
solution.
Each pair already differs on an interval contained in $(0,t_*)$.
\end{remark}

\begin{remark}[Regularity in the thermal case]\label{rem:thermal-gradient}
In case (ii) of Theorem~\ref{thm:main}, we have
$\nabla\log\theta\in L^2_{t,x}$ and $\nabla\theta\in L^1_tL^2_x$.
However, $\nabla\theta\notin L^2_{t,x}$. To see this, take a fixed annulus
$\mathcal A$ in the $y'$ plane on which the gradient of the nonconstant
profile $T$ has positive $L^2$ norm. Set
$\mathcal C_t=\{y\in\mathcal T_t:y'\in\mathcal A\}$ and
$L_t=(2t^{-b})^{\ell-2}$. By the planar expansion and
\eqref{corr:result},
$$
 L_t^{-1/2}\|\nabla E\|_{L^2(\mathcal C_t)}
                 \longrightarrow\|\nabla T\|_{L^2(\mathcal A)}>0.
$$
Indeed, the planar expansion converges in $H^1$ on the annulus, and
the remaining error tends to zero in the full $H^2$ norm.
Scaling back gives $\|\nabla\theta(t)\|_2\ge c t^{-\beta}$, since
$t^{(\ell-2)b/2}\sqrt{L_t}=2^{(\ell-2)/2}$. Since $2\beta>1$, this lower bound
is not square integrable near $t=0$. The same argument applied to $V$ on a suitable annulus gives
$\|\nabla u(t)\|_\infty\ge c/t$ for almost every small $t$ by
taking the mean square there. In particular,
$\nabla u\notin L^1(0,T;L^\infty)$.
\end{remark}

\subsubsection*{The three prescribed integrals}
\begin{proof}[Proof of Corollary~\ref{thm:dense}]
Let $M_0,P_0,E_0$ be the prescribed mass, momentum and energy
after normalization, so each equals the corresponding physical
integral divided by $\nu$. In case (i), we use the mixture of
Section~\ref{global:approx} with the constant state
$(M_0,P_0)/|\mathbb T_2^\ell|$, followed by a periodic mollification
of the density and the momentum with a nonnegative kernel. By convexity and
condition~\eqref{eq:minimum}, these smooth data with positive density
have the prescribed mass and momentum, and their energy is strictly below
$E_0$. As both parameters tend to zero, the strong convergence of the density
in $L^\gamma$ (also in $L^p$ when applicable) and lower semicontinuity
give the convergence of the energies. The strong convergence of the
weighted velocities follows as in the proof of Lemma~\ref{whole:compact}
from the convergence of the norms and the identification of the limit outside the
vacuum set. This argument is valid in both dimensions for every $\gamma>1$.

In case (ii), we first truncate the primitive variables $\rho,u,e$.
We keep the target state, that is, the given datum, where
$1/j\le\rho,e\le j$ and $|u|\le j$, and replace it by
$(1/j,0,1)$ elsewhere. By assumption~\eqref{eq:admiss}, the
dominated convergence theorem gives the required convergences
for $\rho$, $\sqrt\rho u$, $\rho e$ and $\mathcal S$. The same
argument applies to $\rho$ in each asserted higher norm. For each
$j$, we mollify $\rho,u,e$ separately. Positive lower bounds persist,
and the maps defining these products are Lipschitz on the relevant
compact ranges. We may therefore make the additional errors smaller
than $1/j$.

Fix the profile selected in the proof of Theorem~\ref{thm:main}.
In case (i), we also number the smooth states by $j$, along parameters
tending to zero. For each smooth state, we replace the fields $\rho,u$ and, when present,
$e$ by the data in \eqref{eq:initial-data} on $0<|x'|<r_j$.
We use a common smooth cutoff on $r_j<|x'|<2r_j$ to join them to
the smooth fields. For fixed $j$, the resulting error in each required norm
tends to zero as $r_j\downarrow0$. Indeed, the trace bounds in the proof of
Proposition~\ref{prop:correction} hold with constants depending
on the smooth state but independent of the small radius. The logarithmic terms
are controlled by the positive lower bounds for the density and the specific
thermal energy. We take $r_j<1/(10j)$ sufficiently
small for these errors to tend to zero.

We write $(\rho_j,u_j,e_j)$ for these fields, omitting $e_j$ in
case (i). We apply the mass and momentum corrections of
Section~\ref{global:approx} with a smooth function $0\le\psi_j\le1$ equal to zero on
$|x'|\le2r_j$ and to one on $|x'|\ge3r_j$. We denote the corrected fields by
$\widehat\rho_j=(1+\alpha_j\psi_j)\rho_j$ and $\widehat u_j$, where the constant
$\alpha_j$ is determined by the prescribed mass. Explicitly,
$$
 \alpha_j=\frac{M_0-\int\rho_j}{\int\psi_j\rho_j},
 \qquad
 \widehat u_j=u_j+\psi_j
 \frac{P_0-\int\widehat\rho_j u_j}{\int\psi_j\widehat\rho_j} .
$$
Since the support of $1-\psi_j$ shrinks to a null set and $\rho_j\to\rho$ in $L^1$,
we have $\int\psi_j\rho_j\to M_0>0$. Thus the corrections preserve
the stated convergences, with $\alpha_j\to0$.

In case (i), for each fixed $j$, we choose $r_j$ so small that
a positive energy gap remains after these changes, that is, the energy stays strictly
below $E_0$. This is possible since the
preliminary data already have the prescribed mass and momentum. We apply the
weighted orthogonal velocity correction of Section~\ref{global:approx}
away from the tube. The squared weighted norm of the correction
is twice the gap and tends to zero.

In case (ii), we replace $e_j$ by $(1+\eta_j\psi_j)e_j$ with
$$
 \eta_j=\frac{E_0-\int\big[
 \widehat\rho_j(|\widehat u_j|^2/2+e_j)+
 a_*\widehat\rho_j^\gamma/(\gamma-1)\big]}
 {\int\psi_j\widehat\rho_j e_j}.
$$
The denominator tends to the strictly positive integral $\int\rho e$
and the numerator tends to zero, including the cold energy term when
$a_*>0$. Thus $\eta_j\to0$. For large $j$, both multiplicative
factors are strictly positive. The change in the entropy density is bounded by
$$
 |\alpha_j||\mathcal S_j|+C(|\alpha_j|+|\eta_j|)\rho_j,
$$
where $\mathcal S_j$ is evaluated before these changes. Its integral
tends to zero. Since the corrections preserve the inner data,
the construction in the proof of Theorem~\ref{thm:main} applies
to each corrected extension. Undoing the normalization proves the
corollary.
\end{proof}

\section{Localization and the whole-space problem}\label{sec:localization}

\subsection{The coupled equations near circles}\label{gen:circles}
We use the normalization of Section~\ref{sec:heat} and the planar
profiles of Section~\ref{sec:per-series} with $d=b-\alpha<1/32$,
$c=1$ and $L_0=1/d-2$. We first allow a cold pressure with a single power of the density, which may be
absent in the thermal case. Thus $\rho$ denotes the density divided
by $\nu$, $e=c_v\theta$, $\delta=2b-1$, $\beta=1-\delta$,
$a_*=a\nu^{\gamma-1}$ and $\omega_c=1-\gamma\delta>0$.
When $a_*=0$ we use an auxiliary $\gamma>1$ as in
Section~\ref{sec:correction}. In the barotropic case we set
$\varepsilon=0$ and omit all thermal variables and equations.

\subsubsection*{The equations in a curved tube}
Up to a rigid motion, the circle has cylindrical coordinates
$r_c=R_c>0$, $x_3=0$, where $r_c=(x_1^2+x_2^2)^{1/2}$
and $R_c$ is the radius of the circle. Write $\xi'=(r_c-R_c,x_3)$,
$Y=t^{-b}\xi'$ and $a_t=t^b/(R_c+t^bY_1)$. As in
Section~\ref{sec:circle}, we work in a fixed small tube and use
axisymmetric fields with only radial and vertical velocity components.
Write $(\mathcal R,\mathcal V,\mathcal T)$ for the scaled density,
meridional velocity and specific thermal energy, respectively, where the meridional
velocity consists of the radial and vertical velocity components.
Thus $(\mathcal R,\mathcal V,\mathcal T)=(t^\delta\rho,t^{1-b}u,t^\beta e)$
in this frame, with $\tau=\log t$. We write $\partial_1=\partial_{Y_1}$
and $\mathcal V_1$ for the radial component. Set
$$
 \mathfrak D=\partial_\tau+(\mathcal V-bY)\cdot\nabla_Y,\qquad
 H_t=\operatorname{div}_Y\mathcal V+a_t\mathcal V_1.
$$
Here $H_t$ is the scaled three-dimensional divergence,
$H_t=t\operatorname{div}_x u$. Let
$\mathcal L=k\Delta_Y+(1-k)\nabla_Y\operatorname{div}_Y$ act in
the two meridional variables, and let $D_Y$ denote the symmetric
gradient in these variables. For the scaled viscous heating put
$$
 \Phi_t^{\rm ax}(\mathcal V)
 =2k\big(|D_Y\mathcal V|^2+a_t^2\mathcal V_1^2\big)+(1-2k)H_t^2 .
$$
We use the logarithmic continuity residual where $\mathcal R>0$,
with the convention of Section~\ref{sec:circle} at the moving center.
This residual and the additive momentum and heat residuals are
\begin{equation}\label{eq:heat-tube}
\begin{aligned}
 \mathfrak c&=\mathfrak D\log\mathcal R+H_t-\delta,\\
 \mathfrak p&=\mathcal L\mathcal V
 +a_t\big[k\partial_1\mathcal V+(1-k)\nabla_Y\mathcal V_1\big]
 -a_t^2\mathcal V_1(1,0)\\
 &\quad-\nabla_Y\big(a_*t^{\omega_c}\mathcal R^\gamma+
                  \varepsilon\mathcal R\mathcal T\big)
 -\mathcal R\big[(b-1)\mathcal V+\mathfrak D\mathcal V\big],\\
 \mathfrak e&=\chi\big(\Delta_Y\mathcal T+a_t\partial_1\mathcal T\big)
 +\Phi_t^{\rm ax}(\mathcal V)
 -\mathcal R\big[\mathfrak D\mathcal T-\beta\mathcal T+
             \varepsilon H_t\mathcal T\big].
\end{aligned}
\end{equation}
The meridional viscous terms agree with those in system~\eqref{circ:res}. The only
additional nonzero entry of the symmetric gradient is the
azimuthal diagonal entry $a_t\mathcal V_1$. Since $\delta+\beta=1$
and $\beta+2b=2$, the physical heat residual in material form
is $t^{-2}\mathfrak e$. We take diffusion and heating with positive
signs as in~\eqref{corr:defects}. With this sign convention, the
conservative heat residual also contains the term
$-e(\partial_t\rho+\operatorname{div}(\rho u))$.

\subsubsection*{All angular harmonics and translation of the center}

The curvature terms in system~\eqref{eq:heat-tube} produce harmonics
outside $6\mathbb Z$. We extend Lemma~\ref{lem:shoot} to these
sources with $\varrho=1/2$ in condition~\eqref{odd:source}.
We use the planar variables $y$, $s=|y|$ and polar angle $\vartheta$
of Section~\ref{per:linear}. Here $\vartheta$ measures angle in the
normal plane to the circle. We retain $D_s=s\partial_s$,
$D=m\partial_m=B D_s$, $L_R=D_s\log R$ and $L=D_sT$.
All bounds at zero include logarithmic radial and angular
derivatives of every order.

\begin{lemma}\label{circ:coupled}
In the thermal case, let $n\in\mathbb Z$ and $\operatorname{Re}\zeta>0$,
and replace $\sigma$ by $\zeta$ in \eqref{eq:linear}, which holds for every
integer $n$. Assume that the
sources are smooth for $s>0$, rapid at infinity and
satisfy at zero
$$
 F_0=O(1),\qquad (F_1,F_2)\ \text{as in \eqref{odd:source}},
 \qquad F_3=O(s^2).
$$
Impose the center conditions of Lemma~\ref{odd:shoot} on
$(a,q_1,h,j,z)$, with $q_1$ in place of the coefficient $q$ there,
and require the thermal variation $\xi$ and $l=D_s\xi$ to be bounded.
In Cartesian velocity estimates and values at zero we include the
angular factor, so $U(y)=e^{in\vartheta}(a y+q_1y^\perp)$.
Then there are four free complex parameters at the center for fixed
sources independent of $\tau$. The inverse with
zero output in \eqref{eq:outputs}, evaluated with $\sigma=\zeta$,
is meromorphic on the open right
half-plane. For polynomial sources in $\tau$, replacing $\zeta$
by $\zeta+\partial_\tau$ gives a solution polynomial in $\tau$
with rapid coefficients. The velocity satisfies \eqref{odd:jet}
and the thermal variation has bounded gradient. For $n=1$, if
$U(0)=u(1,i)$, then
$$
 z(s)=-\frac{L_0}{s}
  (\zeta+d+ic+\partial_\tau)^{-1}u+O(1),\qquad
 (\xi,l)=u_T s(1,1)+O(s^2).
$$
Here $u$ is the complex velocity coefficient of Lemma~\ref{odd:shoot}
and $u_T$ is a complex scalar giving the leading thermal coefficient. For polynomial sources, $u$ and $u_T$
are polynomials in $\tau$, and the inverse shift acts on this polynomial
space. The convention for $n=-1$ is conjugation of the full system.
\end{lemma}

\begin{proof}
By conjugation, it suffices to treat $n\ge0$. Fix $\zeta$.
By system~\eqref{eq:profile} and the bounds at zero in the proof of
Lemma~\ref{lem:thermal}, we have
$$
 m\asymp s^{1/d},\quad R\asymp s^{L_0},\quad
 B-d,\ C-c,\ L_R-L_0=O(s^{L_0}),\quad L,\ T-T(0)=O(s^2).
$$
For $n\ne1$, we use the integral equations of Lemma~\ref{lem:shoot}.
The mechanical eigenvalues $n-2,n,-n-2,-n$ are distinct for $n\ge2$.
After eliminating $Dz,D\xi$, the mechanical forcing consists
of $O(s^{1+\varrho})$ and terms linear in the unknowns with
coefficients $O(s^{L_0})$. The thermal forcing in the $D_s$
system is $O(s^2)$ for bounded unknowns since
$|\nabla U|\le C_n|(a,q_1,h,j)|$. The contraction factor is
still $O(s_*^2)$. Retaining the mechanical powers below $1+\varrho$
as in Lemma~\ref{odd:shoot}, we obtain expansion~\eqref{odd:jet}.
Integration of the thermal block gives
$$
 \begin{cases}
 \xi=\xi(0)+O(s^2),\quad l=O(s^2),&n=0,\\
 |\xi|+|l|=O(s^2(1+|\log s|)),&n=2,\\
 |\xi|+|l|=O(s^2),&n\ge3,
 \end{cases}
$$
where the logarithm for $n=2$ is due to resonance, since the order $s^2$ of the forcing
is then also the order of a homogeneous solution.

For $n=1$, we use the matrix $M$ and the eigenvectors $v_\pm$ in
the proof of Lemma~\ref{odd:shoot}. We take $P$ from
\eqref{odd:source} and let $m_*=m(s_*)$ for a small $s_*>0$.
Put $Z_0=(h,j)^{\mathsf T}$ and
$W_0=(\xi,l)^{\mathsf T}$. For $Z_0,W_0=O(s)$, the kinematic
and backward transport integrals there with data $u,z(m_*)$ give
$$
 (a,q_1)=u(1,i)/s+O(s),\qquad z=O(1/s),\qquad \nabla U=O(s),
$$
since the pole gives a constant Cartesian velocity. The remaining
rows are
\begin{align*}
 D_sZ_0&=M Z_0+sP v_-+\mathcal G,\\
 D_sW_0&=\begin{pmatrix}0&1\\1&0\end{pmatrix}W_0+
                  (0,\mathcal H)^{\mathsf T}.
\end{align*}
Here $\mathcal G=O(s^{1+\varrho})+O(s^{L_0-1})$ and
$\mathcal H=O(s^2)$. Indeed, the thermal pressure and its derivative under $D$
are $O(s^{L_0-1})$, the inertia is $O(m/s)$, and the
polarized heating has a factor $s^2$. Since $M v_-=-v_-$, integration
gives two free terms of exponent one. Denote their coefficients
along $v_+$ and $(1,1)^{\mathsf T}$ by $u_+$ and $u_T$,
respectively. We obtain
$$
 Z_0=s(u_+v_++P v_-/2)+O(s^{1+\varrho}),\qquad
 W_0=s u_T(1,1)^{\mathsf T}+O(s^2).
$$
Let $\Delta$ denote the difference for two inputs with the same data. If
$E_0=\sup_{s\le s_*}(|\Delta Z_0|+|\Delta W_0|)/s$, then the same integrals give
$|\Delta(a,q_1)|+|\Delta\nabla U|\le CsE_0$ and
$|\Delta z|+|\Delta Dz|\le Cs_*E_0$. Hence
$$
 |\Delta\mathcal G|\le Cs^{L_0}s_*E_0,\qquad
 |\Delta\mathcal H|\le C(s^3+ms_*)E_0 .
$$
Integration with the exponents $1,-1$ is contractive for small $s_*$.
Conversely, bounded thermal solutions in the stated mechanical
class have $\mathcal H=O(s^2)$, hence the displayed expansion.
Thus $u,u_+,u_T,z(m_*)$ exhaust the parameters. Expansion~\eqref{odd:jet} follows from the kinematic
integrals and the derivative bounds from the equations.

These constructions are locally holomorphic in $\zeta$.
For fixed $n$, the analysis of system~\eqref{eq:linear-tail} at infinity
and the large-exponent energy estimates of Lemma~\ref{lem:shoot}
apply. The velocity and thermal boundary terms vanish at zero,
and even for $|n|=1$ the transport boundary term is
$O(s^2R|z|^2)=O(s^{L_0})$. We use the bound for $\|\sqrt R\,U/s\|_2$
from Section~\ref{sec:modes}. Thus the output matrix is invertible
for large real part. Meromorphic inversion and the Laurent
coefficient argument following Lemma~\ref{ang:shoot} give the
polynomial solution. For $n=1$, matching the coefficient $z_{-1}$ of $1/s$ in $z$
gives $(\zeta+d+ic+\partial_\tau)z_{-1}=-L_0u$.
\end{proof}

We choose a smooth radial cutoff $\psi$ equal to one for $s\le1$ and
to zero for $s\ge2$, and use the chart
\begin{equation}\label{eq:coupled-chart}
 Y=\Phi_t(y)=y+\psi(s)D(t),\qquad
 (\mathcal R,\mathcal V,\mathcal T)\circ\Phi_t
    =(R e^Z,V+W,T+G).
\end{equation}
Here $y$ is the transverse coordinate in the chart, $s=|y|$,
and $Y$ is the unshifted coordinate. The displacement
$D(t)\in\mathbb R^2$ is measured in scaled coordinates, so the
physical center is at $\xi'=t^b D(t)$. We keep $D=m\partial_m$
in system~\eqref{eq:linear}. The corrections $Z,W,G$ are those of
the logarithmic density, velocity and specific thermal energy,
respectively, in this chart. At a given index, we write
$(D_\zeta,Z_\zeta,W_\zeta,G_\zeta)$ for the coefficients of $t^\zeta$, which
are polynomials in $\tau$ and are indexed separately even when
the exponents coincide. We write
$(\mathfrak c_<,\mathfrak p_<,\mathfrak e_<)$ for the
contributions to the pulled-back residuals from lower degrees.
With $[\,\cdot\,]_n$ denoting the coefficient of $e^{in\vartheta}$,
the fixed-coordinate linear problem has sources
\begin{equation}\label{circ:forcing}
 F_0=[\mathfrak c_<]_n,\quad
 (F_1,F_2)=-B[(\mathfrak p_<\cdot y,\mathfrak p_<\cdot y^\perp)]_n,
 \quad F_3=-Bs^2[\mathfrak e_<]_n .
\end{equation}
Indeed, the logarithmic residual contains $-Dz$, and the projected
viscous and heat operators contain $Dh,kDj,\chi Dl$ with positive
signs. As in Section~\ref{sec:circle}, we may first subtract a
particular solution at infinity, cut off away from zero, to obtain
rapid sources.

\begin{corollary}\label{circ:boot}
Suppose that the fixed-coordinate coefficients $(z_f,U_f,\xi_f)$
of the logarithmic density, velocity and specific thermal energy at the
current index, computed before adding the new displacement, solve the linearized equations with exponent
$\zeta+\partial_\tau$ and sources~\eqref{circ:forcing}, subject to the
center conditions of Lemma~\ref{circ:coupled}, or of Lemma~\ref{odd:shoot}
in the mechanical case. Sum over the finitely many harmonics of this
index and take
\begin{equation}\label{circ:regauge}
 \begin{aligned}
 (\zeta+b+\partial_\tau-\nabla V(0))D_\zeta&=U_f(0),\\
 (Z_\zeta,W_\zeta,G_\zeta)
  &=(z_f,U_f,\xi_f)+\psi(s)(D_\zeta\cdot\nabla)(\log R,V,T).
 \end{aligned}
\end{equation}
These coefficients solve the pulled-back equations at this index, and we have
$Z_\zeta=O(1)$ and $W_\zeta(0)=(\zeta+b+\partial_\tau)D_\zeta$.
Starting with the profile, these choices preserve the center
conditions on the sources in \eqref{circ:forcing} at each successive
degree. For $s\le1$, every coefficient of
$R e^Z$, $R^\gamma e^{\gamma Z}$, $V+W$ and $T+G$ is
$C^{8,1/2}$ across zero.
\end{corollary}

\begin{proof}
We apply the argument of Lemma~\ref{odd:shift} with the pole given by
Lemma~\ref{circ:coupled}. In the thermal case the bounds
$L_R-L_0,\nabla V(y)-\nabla V(0)=O(s^{L_0})$ suffice for the
same cancellation and velocity expansion. The chain rule also adds
$\psi(D_\zeta\cdot\nabla)T=O(s)$ with bounded gradient to the
thermal coefficient, since the base residual vanishes.
In formulas~\eqref{circ:regauge}, the pole therefore cancels,
and the velocity identity holds at zero.

For $s\le1$, the coefficients of the drift $V+W-by-(b+\partial_\tau)D(t)$ vanish
at zero. Thus the transport and geometric
viscous terms satisfy the bounds at the end of Section~\ref{sec:odd}.
The new pressure gradient is $O(s^{L_0-1})$. Since
$a_t\partial_1\mathcal T$ and the heating terms are bounded and
all remaining thermal sources carry a density factor, multiplication
by $Bs^2$ gives $F_3=O(s^2)$. These orders persist under angular
and logarithmic radial derivatives.

For the induction on regularity, suppose that the earlier coefficients
have the asserted regularity. At the new order, the velocity and
thermal coefficients have bounded gradients. Their derivatives
of order $j$ and those of the bounded logarithmic correction are
$O(s^{-j})$. For the coefficients of $Re^Z,R^\gamma e^{\gamma Z}$,
this improves to $O(s^{L_0-j})$. Consequently, all terms containing the
density in the momentum and heat equations have derivatives
through order $j=8$ bounded by $C_j s^{L_0-1-j}$ and extend by
zero in $C^{7,1/2}$ since $L_0>30$. This includes the time
derivatives at each polynomial degree in $\tau$. The geometric
terms contain at most first derivatives of earlier coefficients.
The equations hold in the sense of distributions across zero, since
the fields and their gradients are bounded on shrinking circles.
Interior Schauder regularity for the constant-coefficient Lam\'e operator
gives $C^{8,1/2}$ regularity of the velocity. The heating terms are then
$C^{7,1/2}$, so the same estimate for the Poisson equation gives
$C^{8,1/2}$ regularity of the thermal energy. At the base order, there are no
geometric terms, and the same argument applies.

In a finite truncation, the drift still vanishes at zero by
identities~\eqref{circ:regauge}. Exponentiation and differentiation in
$\tau$ at fixed $y$ preserve the density bounds, and the chart
is invertible for small $t$ since $D(t)\to0$.
\end{proof}

\subsection{Comparison fields near finitely many circles}\label{curved:expansion}

In three dimensions, we take $0<k\le3/4$ in the case with heat conduction
and any $k>0$ in the barotropic case.

\begin{proposition}\label{prop:ring-thermal}
Let $\mathcal C$ be a finite union of pairwise disjoint circles
of positive radii in $\mathbb R^3$ or in Euclidean coordinate balls of
a flat three-dimensional torus. In disjoint tubes, prescribe the data
\eqref{eq:initial-data} with $x'$ replaced by the meridional variable
$\xi'$ of each circle and with velocity components in the radial and
vertical directions of its cylindrical frame. Take any smooth
extension away from $\mathcal C$ with positive density and, when present,
positive temperature. In $\mathbb R^3$, assume that the state is constant
outside a ball.

For every $N>0$ and vector $\mathbf c$ of amplitudes $c_i\in[0,1]$,
one per circle, there are scaled comparison fields
$(Q_{\mathbf c},V_{\mathbf c},F_{\mathbf c})$ with these traces
in physical coordinates. They correspond to $(q,v,E)$ in
\eqref{eq:scaled}. Near a circle their radial and vertical velocity
components form $\mathcal V$, and the two scalars are
$\mathcal R,\mathcal T$ from~\eqref{eq:heat-tube}.
Omitting the index $\mathbf c$ of $Q,F$ and setting
$\Pi=a_*t^{\omega_c}Q^\gamma$, we obtain the regularity
requirements and bounds \eqref{corr:lower}--\eqref{corr:flat} with
$$
 x=t^b y,\qquad s_{\mathcal C}=t^{-b}\operatorname{dist}(x,\mathcal C),
 \qquad L=\big(1+\min(s_{\mathcal C},t^{-b})^2\big)^{1/2}.
$$
Here $y=t^{-b}x$ is the full spatial variable, and $L$ is the
truncated spatial weight used in the correction estimates. In a
sufficiently small tube $s_{\mathcal C}=|Y|$. The distance is
computed in the physical domain, using the periodic distance on a torus.
Thus $s_{\mathcal C}$ replaces $|y'|$ in the lower bound and
$\operatorname{div}V_{\mathbf c}\le 2b-d$ on $s_{\mathcal C}\le r_*$.
In the whole space, the physical fields are constant outside a fixed
ball. There the Sobolev regularity is understood after subtracting
that constant state. On every sufficiently large periodic box,
the bounds hold with the same constants. Since the state is constant outside a
ball, the residuals are supported
in a fixed compact set in physical coordinates in each fundamental
cell. The constants in \eqref{corr:lower}--\eqref{corr:background}
may be chosen independently of $N$ and the amplitudes after shortening
the time interval, and, for each $N$, the constant $C_N$ in \eqref{corr:flat}
independently of the amplitudes.

On a fixed compact annulus in $Y=t^{-b}\xi'$ about circle $i$, the
scaled fields in the meridional frame converge in $C^1$ to $(R,V,T)$.
Let $\sigma$ and $(z_1,U_1,\xi_1)$ denote the growing exponent and
the sixth mode, including its angular factor, as in
Section~\ref{sec:per-series}. Writing $\Delta$ for the fields at
$\mathbf c$ minus those at $\widetilde{\mathbf c}$, we have, at
the same physical point,
\begin{equation}\label{eq:ring-difference}
 (\Delta Q,\Delta V_{\mathbf c},\Delta F)
 =2(c_i-\widetilde c_i)\operatorname{Re}
       \big[t^\sigma(Rz_1,U_1,\xi_1)(Y)\big]+o(t^{\lambda_*}),
 \qquad \lambda_*=\operatorname{Re}\sigma .
\end{equation}
The remainder is measured in the supremum norm on the annulus and is uniform in
the amplitudes and along the circle.
\end{proposition}

\begin{proof}
On each circle, we add the curvature index $j$ to the expansion
of Proposition~\ref{prop:approx}. In chart~\eqref{eq:coupled-chart},
the terms of $(Z,W,G)$ and $D(t)$
have factors
$$
 c_i^{p_++p_-}t^\zeta,\qquad
 \zeta=jb+r\omega_c+p_+\sigma+p_-\bar\sigma,
$$
with nonnegative integer indices of positive sum, $r=0$ if
$a_*=0$, and polynomial coefficients in $\tau$ with finitely
many angular harmonics. The prescribed sixth mode and its
conjugate have $j=r=0$, $p_++p_-=1$ and zero displacement.
Since
$$
 a_t=\sum_{h\ge1}(-1)^{h-1}R_c^{-h}t^{hb}Y_1^{h-1},
$$
all curvature terms, even after composition with the chart, act
on lower degrees. Thus at all other indices the linearization is
planar with exponent $\zeta+\partial_\tau$ and chart variation
given by formulas~\eqref{circ:regauge}, even when exponents coincide.
Lemma~\ref{circ:coupled} and Corollary~\ref{circ:boot} give
the center bounds, with Lemmas~\ref{odd:shoot} and~\ref{odd:shift}
in the mechanical case.

For $p_+=p_-=0$, the terms constant in $\tau$ will satisfy,
componentwise in the classes of Lemma~\ref{circ:tail},
\begin{equation}\label{eq:ring-tail}
 Z\in\mathcal S_{\zeta-1},\qquad W/s\in\mathcal S_{\zeta-2},
 \qquad G\in\mathcal S_{\zeta-1-\beta}.
\end{equation}
Here $Z,W,G$ in~\eqref{eq:ring-tail} denote the indicated
coefficients at a fixed index. In the polar frame $W/s$ gives
the coefficients of $y$ and $y^\perp$ in $W$. Orders below are
powers of the radial mass variable $m$ in the classes $\mathcal S_p$
of Section~\ref{sec:circle}. The spatial
coefficients of positive powers of $\tau$ and those depending on an
amplitude will be rapid.

Suppose that these bounds hold at lower degrees. For the common terms
of degree zero in $\tau$, the sources in system~\eqref{eq:linear} satisfy
$$
 F_0,F_1,F_2\in\mathcal S_{\zeta-1},\qquad
 F_3\in\mathcal S_{\zeta-\beta}.
$$
Indeed, the chart is the identity at infinity. At a lower exponent
$\zeta'$, the orders of a velocity coefficient and a thermal factor
are at most $\zeta'-1,\zeta'-\beta$, respectively, with a gain of
one integer power of $1/m$ for every correction. The order of
each logarithmic density correction is $\zeta'-1$. In the
continuity and momentum rows, the geometric terms have the orders
computed in Section~\ref{sec:circle}. In particular, a curvature
term of degree $h$ contributes $s^h$ times a velocity coefficient
or its angular or logarithmic derivatives after projection.
The factor $m$ in the inertial terms is compensated by a velocity
coefficient and the gain from a correction, or by an acceleration
coefficient of the profile, of order $-2$. The thermal pressure
has the factor $R$ of order $-\delta$ and $\delta+\beta=1$.
The cold pressure starts at exponent $\omega_c$ with order
$-\gamma\delta=\omega_c-1$.

In the thermal row, the curvature term from the scalar Laplacian
gives $s^h$ times a differentiated thermal factor after multiplication
by $Bs^2$. The extra divergence has order $hb-1$ when applied to the
base velocity. Thus its product with $mT$ has order $hb-\beta$.
Every term in the viscous heating is a product of two gradient entries,
including the entry $t^b\mathcal V_1/(R_c+t^b Y_1)$. Each has order
at most its exponent minus one. The prefactor $Bs^2$ yields the
order $\zeta+2b-2=\zeta-\beta$. Finally, the heat transport terms
that occur in a source have a factor $m$ and contain at least one correction,
which gives the stated order. Again, the actual orders differ from the stated
ones by nonnegative integers. An amplitude-dependent source or a term of positive degree in
$\tau$ contains a rapid factor.

The source multipliers in system~\eqref{eq:linear-tail} are
$m^{-1-\zeta},m^{-\zeta},m^{\beta-1-\zeta}$ for $F_0$,
$(F_1,F_2/k),F_3/\chi$, respectively. Thus the slow source starts
at $m^{-2}$ and the fast one at $m^{-1}$. The slow and fast
variables are $u_*$ and $v_*$ in~\eqref{eq:linear-tail}, respectively.
Eliminating $Dz$ adds $\varepsilon m^{-\zeta}RTF_0$ of order $-2$
to the fast source. We apply the recursion in
Proposition~\ref{prop:approx}, starting at $m^{-1}$ in both vectors,
and realize the jet of each harmonic at $1/m=0$ by the one-point
case of Whitney's extension theorem \cite[Theorem~I, p.~65]{Whitney}.
After a cutoff and the restoration of the kinematic identities as there,
Lemma~\ref{circ:coupled} solves the rapid remainder with zero
output. In the mechanical case, we use Lemma~\ref{circ:tail} and
Section~\ref{sec:odd}. At a pole of the inverse, the additional terms are
polynomial in $\tau$ with rapid coefficients. Pairing
conjugate indices gives real fields.

We fix an integer $M>2N+3b+6$. We retain the finitely many indices with
$\operatorname{Re}\zeta\le M$, exponentiate the logarithmic
density and use the truncated displacement in the chart.
On bounded sets of $Y$, all terms through order $M$ in
the residuals~\eqref{corr:defects} cancel. The Taylor expansion of the exponential,
the inverse Jacobian and the reciprocal radius leaves a strict gap above
$M$ that absorbs the logarithms. In the chart on $0<s\le1$, the drift vanishes at zero
at every retained index. Its coefficients are $O(s)$ with all
logarithmic radial and angular derivatives. Thus its product with
$\nabla_y(\log R+Z)$ has bounded coefficients with the same
derivatives. Taylor's formula for the residual therefore gives,
for $0\le j\le2$,
$$
 |\nabla_y^j\mathfrak c|\le C t^M s^{-j},\qquad
 |\nabla_y^j(Q\mathfrak c,\gamma\Pi\mathfrak c)|
       \le C t^M s^{L_0-j}.
$$
All fields here are pulled back to the chart. The second bound
uses Corollary~\ref{circ:boot} and extends across $s=0$ by zero.
The Cartesian regularity in that corollary gives
$\|(\mathfrak p,\mathfrak e)\|_{C^1(s\le1)}\le C t^M$ by Taylor's
formula, also after a logarithmic time derivative at fixed $y$.
The scaled material derivative acts on meridional components as
$\mathfrak D$. Indeed, $Y_1=t^{-b}(r_c-R_c)$, and differentiating the term
$-R_ct^{-b}$ in time cancels the constant part of the radial drift, while the
cylindrical frame does not change in meridional directions. Each scaled spatial derivative of the frame contributes
$O(t^b)$. Thus all terms in estimate~\eqref{corr:flat} are
$O(t^M)$ pointwise before taking norms in this region.

To match the inner fields to the outer Taylor polynomial, write
$r'=|\xi'|$ and put
$$
 w=(r')^{1/b},\qquad v=t/w,\qquad
 \widehat g=(w^\delta\rho,\ w^{1-b}u,\ w^\beta e)
$$
in physical variables. In this matching argument $v$ is the scalar
ratio $t/w$, and $\vartheta$ is the polar angle of $\xi'$.
We use the superscripts $\mathrm{in}$ and $\mathrm{out}$ for the
inner expansion and the outer Taylor polynomial, respectively.
Let $w,v$ be positive and small. Then
$|Y|=v^{-b}$ and the chart is the identity. As in the proof
of Proposition~\ref{prop:approx}, $v=m^{-1}(s/m^b)^{-1/b}$ is
a smooth coordinate at $1/m=0$. The leading weighted fields
are smooth in $v$, with traces given by the weighted data
in formulas~\eqref{eq:initial-data}.
By bounds~\eqref{eq:ring-tail}, each common correction to the logarithmic
density, weighted velocity or weighted thermal energy that is constant in
$\tau$ equals $w^\zeta v$ times a smooth function of $v,\vartheta$.
Indeed, $t^\zeta m^{\zeta-1}=w^\zeta(vm)^{\zeta-1}v$, and the
extra powers of $1/m$ in the other rows are compensated by $v^{b-1}s$
and $v^{-\beta}$, respectively. Rapid terms remain flat after
multiplication by powers and logarithms of $v$. Since
$\operatorname{Re}\zeta>0$, the corrections and their derivatives
by $w\partial_w,\partial_\vartheta,\partial_v$ are uniformly
bounded down to $v=0$, including after exponentiation.

We use the physical mass equation and the material forms of the
momentum and heat equations. We multiply their residuals by
$w^{1+\delta},w^{1+b},w^2$, respectively, and denote the resulting
vector by $\mathcal J(\widehat g)$. In this vector we take each
time derivative with a positive sign. Thus the last two residuals
have the opposite signs to the corresponding residuals in
\eqref{eq:heat-tube}. The identities
$$
 \partial_t=w^{-1}\partial_v,\qquad
 r'\partial_{r'}=b^{-1}(w\partial_w-v\partial_v)
$$
show that the normalized equations have smooth coefficients in
$w^b,w^{\omega_c},v,\vartheta$, using $w\partial_w$ for the radial
variable. The extra geometric factors use
$w^b/(R_c+w^b\cos\vartheta)$, the pressure power has coefficient
$a_*w^{\omega_c}$ and the thermal pressure has no extra power.
For the inner fields, we have
\begin{equation}\label{eq:inner-jets}
 \mathcal J(\widehat g^{\,\mathrm{in}})=O(w^M)
\end{equation}
together with all the preceding derivatives. Indeed, by the bounds just proved,
we can expand through real order $M$ in $w$ with smooth coefficients in $v$.
To see the uniformity of the remainder, fix
$0<\mu_0<\min(b,\omega_c,\lambda_*)$. Every correction is
$O(w^{\mu_0})$ with any fixed number of the indicated derivatives,
since the powers of $\log w$ are absorbed by the strict inequality.
For the exponential and the reciprocal radius, Taylor expansion to
degree $j$ with $(j+1)\mu_0>M$ leaves a remainder of order
$O(w^{(j+1)\mu_0})$ with the same derivatives. Indeed, the integral
remainder contains $j+1$ small factors and the radius stays above
$R_c/2$. This also applies to the exponential in the cold pressure.
For fixed $v>0$, the change $t=wv$ keeps
$Y$ fixed, so each coefficient through that order vanishes by the
formal equations. The vanishing extends to $v=0$ by smoothness.
All remaining powers have strictly larger real exponents, also after
differentiation in the indicated variables. This proves the uniform
estimate~\eqref{eq:inner-jets}.

Away from $\mathcal C$, where $\rho_0>0$, we recursively form the
Taylor polynomial in $t$ of degree $M$ of the physical fields as in
Proposition~\ref{prop:approx}. Locality preserves the cylindrical
symmetry in the tube. The weighted form $\widehat g^{\,\mathrm{out}}$ of this
polynomial is a polynomial in $v$. In the tube where~\eqref{eq:initial-data} hold, the weighted data do
not depend on $w$, so,
by the form of the normalized equations, each coefficient of
$\widehat g^{\,\mathrm{out}}$ is a smooth function of
$w^b,w^{\omega_c},\vartheta$. In particular, the coefficients are bounded
together with their
derivatives under $\partial_\vartheta$ and $w\partial_w$. Moreover,
\begin{equation}\label{eq:ring-jets}
 \partial_v^j(\widehat g^{\,\mathrm{in}}-
 \widehat g^{\,\mathrm{out}})(w,0,\vartheta)=O(w^M)
 \qquad(0\le j\le M)
\end{equation}
together with these derivatives. Indeed, the only derivative in $v$ in the
spatial operators is $v\partial_v$, which preserves the Taylor order. Thus, in each
recursion, the multipliers of the next derivative are $1,\widehat\rho_0,
\widehat\rho_0$, where $\widehat\rho_0=b^{-1}S_\infty^{-1/b}$ is a positive constant.
We argue by induction, starting from the common data and using
estimate~\eqref{eq:inner-jets} and the fact that the jets of the outer residual
of orders $0,\ldots,M-1$ vanish.

We join the inner and the outer physical fields by a smooth cutoff in the
variable $r'/t^{b/2}$, equal to one where this variable is at most one and to
zero where it is at least two.
We recover $\Pi$ from the joined density. On the joining annulus, we have
$w\asymp v\asymp t^{1/2}$. Taylor's formula and
estimate~\eqref{eq:ring-jets} give
$$
 \widehat g^{\,\mathrm{in}}-\widehat g^{\,\mathrm{out}}
     =O(w^M+v^{M+1})=O(t^{M/2})
$$
with any fixed number of derivatives by $w\partial_w,v\partial_v$
and $\partial_\vartheta$. The cutoff has bounded derivatives under
these operators. Thus, in the joining region, the scaled residuals
and their required derivatives are $O(t^{M/2})$. More explicitly,
the conversion from $\mathcal J$ to the scaled mass, momentum and
heat residuals $(r_0,r_1,r_2)$ of~\eqref{corr:defects} uses factors
$v^{1+\delta},-v^{1+b},-v^2$, respectively.
These absorb an unweighted $\partial_v$ from a time derivative
in $\mathcal J$. Scaled spatial derivatives introduce a factor
$v^b$ times bounded combinations of logarithmic and angular
derivatives. Let $\widehat u_{r'},\widehat u_\vartheta$ be the components
of $w^{1-b}u$ in the polar frame of the normal plane. On scalar
functions of $w,v,\vartheta$ we have
$$
 D_{V_{\mathbf c}}=v\partial_v+
 v\left[\frac{\widehat u_{r'}}b(w\partial_w-v\partial_v)
                  +\widehat u_\vartheta\partial_\vartheta\right],
$$
since $tu/r'=v w^{1-b}u$. The cylindrical frame is constant
along these meridional directions. Finally, with
$\widehat\rho=w^\delta\rho$ bounded away from zero, we have
$$
 r_\pi=\gamma(\Pi/Q)r_0,\qquad
 \Pi/Q=a_*t^{\omega_c}v^{(\gamma-1)\delta}\widehat\rho^{\,\gamma-1}.
$$
The quotient and its required derivatives are therefore bounded.

In the inner part with $|Y|$ sufficiently large, $v=|Y|^{-1/b}$
is small and $w\le Ct^{1/2}$, so estimate~\eqref{eq:inner-jets}
applies. The region of bounded $Y$ was estimated directly after
truncation. In the outer part of each tube, we have $v\le Ct^{1/2}$
and, by the Taylor recursion, $\mathcal J(\widehat g^{\,\mathrm{out}})=O(v^M)$
together with logarithmic
and angular derivatives. Outside all fixed
tubes, the ordinary Taylor construction gives errors of order $O(t^M)$, with
at most one factor $t^{-1}$ for each physical time derivative.
The prescribed constant exterior state, if present, is unchanged.
All required derivatives are therefore $O(t^{M/2})$ on a set
of scaled volume $O(t^{-3b})$ in each cell. This gives
$\eta(t)\le C t^{(M-3b)/2}$ in estimate~\eqref{corr:flat}.

Where $v$ is small, we have $L\asymp v^{-b}$, and the conversion factors
to $(Q,V_{\mathbf c},F)$ are $v^\delta,v^{1-b},v^\beta$,
with $a_*t^{\omega_c}v^{\gamma\delta}$ for $\Pi$.
The derivative rules above give bounds~\eqref{corr:background}.
The leading weighted scalars are bounded away from zero.
Their corrections tend uniformly to zero since $w\le Ct^{1/2}$
for the inner expansion and $v\le Ct^{1/2}$ for the outer one.
Away from the tubes, we use $L\asymp t^{-b}$ and the positive smooth
exterior data. For bounded $Y$, the fields converge in $C^1$ to
the profiles by Corollary~\ref{circ:boot}. The regularity stated there also
bounds the derivatives in \eqref{corr:background}, and the extra divergence
is $O(t^b)$. Thus $H(0)=2b-2d$ and the positivity of $R$ away from zero
give the divergence bound and inequalities~\eqref{corr:lower} for small fixed
$r_*$. As in Proposition~\ref{prop:approx}, shortening the interval
makes the constants independent of the truncation and the amplitudes.
Away from the circles, the outer polynomial gives the prescribed traces.

Finally, on a fixed transverse annulus, the common coefficients
cancel when two series are subtracted in the same chart variables.
After the prescribed pair, every amplitude-dependent exponent has
real part at least $\lambda_*+\min(b,\omega_c,\lambda_*)$.
Since the prescribed pair has zero displacement, the difference
of the two displacements is $o(t^{\lambda_*})$. This is also true
of the inverse charts by their uniform Lipschitz bounds.
Thus evaluating the two series at the same unshifted $Y$ changes
their difference by $o(t^{\lambda_*})$, and the common shift tends
to zero in the leading coefficient. This proves
expansion~\eqref{eq:ring-difference}. The finitely many joining regions are
disjoint for small time and use a single outer polynomial, so the
amplitudes on the different circles can be prescribed independently.
\end{proof}

\subsection{Finite mass and exterior vacuum}\label{sec:vac-corr}
For exterior vacuum, we use the collar of Lemma~\ref{edge}, with
$(\rho,u,e)=(0,0,e_b)$ outside the ball. Since
Proposition~\ref{prop:ring-thermal} requires positive density, we first change
the data outside a sphere strictly inside the collar, so that the density is
positive and the state is constant outside a ball, and apply the proposition to
the changed data. The Taylor recursion away from $\mathcal C$ is local, so inside
this sphere the resulting fields depend only on the original data. We join them
to the fields of Lemma~\ref{edge} on an annulus inside this sphere and in the
collar. There the density is positive, so the equations determine the time
derivatives at $t=0$, and the two fields have the same jets through the degree
of the outer polynomial.
Increasing the degree gives estimate~\eqref{corr:flat}. For the pressure, we use
$r_\pi=\gamma\Pi r_0/Q$. By Lemma~\ref{edge}, the logarithmic mass residual
$r_0/Q$ and its derivatives are controlled up to the sphere bounding the
density, and the factor $\Pi$ is flat there. Away from the tubes, the first
two physical material derivatives of $u,e$ remain bounded up to
$t=0$, uniformly in the truncation after shortening the interval,
since their initial jets are fixed.

In the normalized system~\eqref{eq:physical}, we retain the heat
equation on the vacuum set and allow the temperature at infinity to vary
in time. In this subsection the balances of
Section~\ref{intro:laws} are read in the units of
Section~\ref{sec:heat}. Thus the stress and heating in these balances
are $\mathbb S(u)$ and $\Phi(u)$, the conductivity is $\chi c_v$,
and the cold energy density is $a_*\rho^\gamma/(\gamma-1)$.
The same balances in the original units follow by the change of
density in the proof of Theorem~\ref{thm:main}.

\begin{proposition}\label{prop:vac-correct}
Let $1/2<b<11/20$, $\delta=2b-1$, $\beta=1-\delta$ and
$\gamma>1$ with $\omega_c=1-\gamma\delta>0$. Take $a_*\ge0$,
$\varepsilon\ge0$, $\chi>0$ and $0<k\le3/4$ in the thermal case.
For the barotropic system, take $a_*>0$, $k>0$, set
$\varepsilon=0$ and omit all thermal variables and assertions.

Let $\mathcal C$ be a nonempty finite union of disjoint circles in
$\mathbb R^3$ as in Proposition~\ref{prop:ring-thermal}, with
$s_{\mathcal C}$ and $L$ as there. We use $a_Q=\delta/b$,
$a_V=(1-b)/b$, $a_F=\beta/b$ and $a_\Pi=\gamma\delta/b$ from
Section~\ref{sec:correction}.
Assume that $Q,V,F$, with $\Pi=a_*t^{\omega_c}Q^\gamma$, have the
regularity of Proposition~\ref{prop:correction} on bounded physical
sets at positive times and have almost everywhere initial traces in
physical variables. Suppose that for some $c_0,C_0,r_*>0$ and
$0<t\le T_*\le1$ the following conditions hold.
\begin{itemize}
\item outside a fixed physical ball $\mathcal B_0$, $Q=0$, $V=0$ and
$F=t^\beta e_\infty^0$ for a constant exterior specific thermal
energy $e_\infty^0>0$ (equal to $e_b$ in the collar construction),
\item $Q\ge0$ and $F\ge c_0 L^{-a_F}$ everywhere, while
$Q\ge c_0 L^{-a_Q}$ is required only in fixed disjoint physical
tubes about the circles where $s_{\mathcal C}\ge r_*$,
\item the bounds \eqref{corr:background} and \eqref{corr:flat}
hold on $\mathbb R^3$. Away from the tubes, we also assume that the
physical comparison velocity and specific thermal energy have
bounded first and second physical material derivatives up to $t=0$.
\end{itemize}
Then, for $K$ sufficiently large in terms of the coefficients, the geometry
and the background constants, and for $N$ sufficiently large in terms of
these quantities and $K$, there is a solution on $(0,T]$ with the
prescribed traces. In the scaled variables of
\eqref{eq:scaled}, with spatial norms in $y\in\mathbb R^3$,
we have $q\ge0$, $E\ge F/2$ and
\begin{equation}\label{vac:bound}
 \|(q-Q,a_*t^{\omega_c}q^\gamma-\Pi)\|_{H^2}
 +\|(v-V,E-F)\|_\infty
 +\|\nabla(v-V,E-F)\|_{H^1}\le C t^K .
\end{equation}
In physical coordinates the density stays supported in a fixed ball. Mass is conserved,
the continuity equation is renormalized, and the mass, momentum
and energy densities have strong $L^1$ initial traces.
We have $u\in L^2(0,T;\mathcal D^{1,2}(\mathbb R^3))$.

In the thermal case, the temperature has a positive lower bound,
$\nabla\theta\in L^1(0,T;L^2)$, and there is a positive
$\theta_\infty\in C([0,T])$ with
$c_v\theta_\infty(0)=e_\infty^0$ and
$\theta(t)-\theta_\infty(t)\in L^6$ for $t>0$.
The entropy density has a strong $L^1$ trace, and both local
identities in \eqref{eq:thermid} hold with the initial terms.
The total energy is constant, and
\begin{equation}\label{vac:entropy}
 \int \mathcal S(t)\,dx-\int\mathcal S(0)\,dx
 =\int_0^t\!\!\int
 \left(\frac{\Phi_{\rm ph}}{\theta}
              +\kappa|\nabla\log\theta|^2\right)dx\,ds .
\end{equation}
In the barotropic case, the mechanical energy identity
\eqref{eq:bequality} holds with integrals over $\mathbb R^3$.
\end{proposition}

\begin{proof}
For $t_0>0$, we take a physical periodic cube of side $l=t_0^{-A_0}$
centered at the origin, with $A_0>K+4$, and periodize the comparison
fields. We add $-\alpha_0 u$ to the right-hand side of the physical
momentum equation, where
$$
 \alpha_0=t_0^{3A_0-1},\qquad
 \alpha_0 l^2\longrightarrow0,\qquad
 \alpha_0 l^3\longrightarrow\infty .
$$
We keep the thermal equation unchanged, use the pressure transport
equation~\eqref{corr:cold} and start with
$$
 (q,\pi,v,E)(t_0)=(Q+t_0^{4A_0},\Pi,V,F)(t_0).
$$
Lemma~\ref{lem:restart}, whose proof is valid on a torus of any side, applies
for each fixed cube and $t_0$. Indeed, the additional term $-\alpha_0 u/\rho$ in the velocity
equation satisfies the same $H^1$ and differentiated bounds as
the lower-order terms there. The local existence time may depend
on both the side length and the minimum of the density.

We use the notation of Proposition~\ref{prop:correction} on the
scaled periodic cube $\mathcal T_t$ of side $lt^{-b}$. All spatial
norms in the estimates on this cube use $dy$. In particular,
$h=q-Q$, $g=\pi-\Pi$ with $\pi=tp_c$, $f=(w,z)=(v-V,E-F)$,
$D=D_v$ and $W_j=\|\nabla^j f\|_2$. A prime denotes $d/d\tau$
with $\tau=\log t$. We set $H_0=\alpha_0t^{2b}$ and
add $H_0\|w\|_2^2$ to $X^2$ and $H_0\|Dw\|_2^2$ to $J^2$.
Explicitly, the modified quantities are
$$
\begin{aligned}
 X^2&=\|(h,g)\|_{H^2}^2+\|\sqrt q f\|_2^2+\|\nabla f\|_2^2
      +\|\sqrt q Df\|_2^2+H_0\|w\|_2^2,\\
 J^2&=\|\nabla Df\|_2^2+H_0\|Dw\|_2^2 .
\end{aligned}
$$
The momentum row in system~\eqref{corr:equations} has $\mathcal L-H_0$
on the left-hand side and $r_1-H_0V$ in place of $r_1$. The new residual
satisfies the estimates there with
$$
 \eta_1=\eta+C\alpha_0 t^{b/2}
$$
in place of $\eta$, by the support of $V$ in $t^{-b}\mathcal B_0$ and
the bounds on $V,\nabla V,D_VV$. Set $Y=X+\eta_1$. We work initially
under the bounds $X\le t^K$, $W_2\le\eta_0$ as in that proof, with $K\ge4$.
We may take $Y\le2t^K$ on a short interval since
$\alpha_0\le t^{3A_0-1}$ for $t\ge t_0$.

Let $U$ be the dilate by $t^{-b}$ of a fixed region
$\{\varrho_1<\operatorname{dist}(x,\mathcal C)<\varrho_2\}$ in one
tube, where $0<\varrho_1<\varrho_2$. Then $|U|\asymp t^{-3b}$ and
$q\ge c t^\delta$ there by the $H^2$ bound on $h$. For $\psi\in H^1$
on the scaled cube $\mathcal T_t$, write
$\langle\psi\rangle=|\mathcal T_t|^{-1}\int_{\mathcal T_t}\psi\,dy$.
Averaging over $U$ and applying H\"older's inequality gives
$$
 |\langle\psi\rangle|\le
 |U|^{-1/2}\|\psi\|_{L^2(U)}+
 |U|^{-1/6}\|\psi-\langle\psi\rangle\|_6 .
$$
Thus, by the scale-invariant Poincar\'e--Sobolev inequality,
\begin{equation}\label{vac:mean}
 \begin{aligned}
 \|\psi-\langle\psi\rangle\|_6&\le C\|\nabla\psi\|_2,\\
 |\langle\psi\rangle|
 &\le C t^{(3b-\delta)/2}\|\sqrt q\psi\|_2+
                  C t^{b/2}\|\nabla\psi\|_2 .
 \end{aligned}
\end{equation}
By H\"older's inequality, on each fixed physical ball $B$,
$$
 \|\psi\|_{L^2(t^{-b}B)}
 \le C_B t^{-b}\big(\|\sqrt q\psi\|_2+\|\nabla\psi\|_2\big).
$$
We enlarge $\mathcal B_0$ so that it contains the tubes. Define $M(t,y)$ by
the location of $x=t^b y$. Take $M=L^{-a_Q/2}$ in the tubes,
$M=t^b$ elsewhere in $\mathcal B_0$, and $M=0$ outside $\mathcal B_0$. Then
\begin{equation}\label{vac:weighted}
 \|M\psi\|_2\le C\big(\|\sqrt q\psi\|_2+\|\nabla\psi\|_2\big).
\end{equation}
Indeed, in the tubes where $s_{\mathcal C}\ge r_*$, we have
$q\ge cM^2$ since $t^K=o(t^\delta)$. For small $t$, each normal
disk $|Y|\le r_*+1$ lies in its tube. We apply the Poincar\'e
estimate used in~\eqref{corr:weighted} with the average over
$r_*<|Y|<r_*+1$. The volume factor relative to scaled arclength
and normal area is $1+t^bY_1/R_c$, where $Y_1=t^{-b}(r_c-R_c)$
as in Section~\ref{gen:circles}. On these disks it lies between
$1/2$ and $3/2$ for small $t$. Outside the tubes, we use the
local $L^2$ bound above.

The background gradients and higher spatial derivatives used
in Proposition~\ref{prop:correction} remain bounded by $CM$,
since each spatial derivative gains a factor $t^b$ away from the tubes.
For the terms $A,B$ in formulas~\eqref{corr:defects},
we also have
$$
 |A|+|D_VA|+|B|+|D_VB|\le CM.
$$
Away from the tubes, $A,B$ are $t^{2-b},t^{1+\beta}$ times the
physical material derivatives of the comparison velocity and
thermal energy, respectively. We use the assumed bounds through
order two and the fact that the physical fields are constant outside $\mathcal B_0$.

We adapt the proof of inequality~\eqref{corr:gronwall}.
On every unit ball in the periodic lift,
$\|f\|_{L^2(B_1(y))}\le C(\|f-\langle f\rangle\|_6+
|\langle f\rangle|)\le CX$ by estimates~\eqref{vac:mean}.
Local $H^2$ embedding for $f$ and the same mean estimates for $Df$ give
$$
 \|f\|_\infty\le C(X+W_2),\qquad
 \|Df-\langle Df\rangle\|_6+|\langle Df\rangle|
 \le C(X+J).
$$
Splitting off the mean and using H\"older's inequality
with exponents $3,6$, we obtain, for $G\in L^2\cap L^3$,
\begin{equation}\label{vac:prod}
 \|G Df\|_2\le C(\|G\|_3+\|G\|_2)(X+J).
\end{equation}
For $|G|\le CM$, we use inequality~\eqref{vac:weighted} directly.
The Fourier bounds for second and third derivatives also hold
for $\mathcal L-H_0$, since at spatial frequency $\lambda$ the
transverse and longitudinal eigenvalues of its symbol are
$-k|\lambda|^2-H_0$ and $-|\lambda|^2-H_0$, respectively.
Their absolute values are at least $k_0|\lambda|^2$, where
$k_0=\min(k,1)$.

In the estimate of $W_2$, the terms $qf$, $\nabla Q\,z$ and
$\nabla h\,z$ have $L^2$ norms bounded by $CX$, $CX$ and
$CX\|z\|_\infty$, respectively. In particular, the estimate there
becomes
$$
 W_2\le C Y+CX(X+W_2)+C(X+W_2)^2 .
$$
After absorption, we obtain $W_2\le CY$ and $\|f\|_\infty\le CY$. For $W_3$,
we apply estimate~\eqref{vac:prod} with $G=\nabla h$ and obtain
$\|(\nabla h)Df\|_2\le CX(X+J)$. By inequality~\eqref{vac:weighted},
$\|(\nabla Q)Df\|_2\le C(X+J)$. All other terms in
the differentiated spatial equations use only the weighted norms,
the supremum of $f$ and inhomogeneous norms of its gradients.
Thus estimate~\eqref{corr:elliptic} holds with the modified $J$.
For the transported quantities, the same bounds give
$\|w\cdot\nabla(Q,\Pi)\|_{H^2}\le CY$, and the estimates for
the differentiated transport equations are unchanged.
In inequality~\eqref{corr:first}, the derivative of the added term
$H_0\|w\|_2^2$ satisfies, for every $\zeta>0$,
$$
 (H_0\|w\|_2^2)'\le\zeta H_0\|Dw\|_2^2+
                 C_\zeta(1+Y+J)X^2 .
$$
This follows from identity~\eqref{corr:reynolds} and $H_0'=2bH_0$.

In the commutator bound~\eqref{corr:comm}, we apply
estimate~\eqref{vac:prod} with $G=\nabla^2w$ and
inequality~\eqref{vac:weighted} for $\nabla^2 V$. Then
$$
 \|\,|\nabla^2 v|\,|Df|\,\|_2
 \le C(X+J)+C(Y+J)(X+J).
$$
For the pressure term in~\eqref{corr:comm} we still have
$\|Dp_*\|_2\le CY$. Indeed, $p_*=g+\varepsilon(hF+qz)$,
$F,DF$ are bounded, $\|(Dh,Dg)\|_2\le CY$ and
$\|qDz\|_2\le CX$. The remaining product satisfies
$$
 \|(Dq)z\|_2\le C\|qz\|_2+
       C\|q\|_\infty\|z\|_\infty\|\nabla w\|_2\le CY .
$$
Estimate~\eqref{vac:prod} with $G=\nabla w$ controls the
quadratic heating term by
$$
 C\|D\nabla w\|_2\|\,|\nabla w|\,|Dz|\,\|_2
 \le C Y(Y+J)^2 .
$$
For the mixed heating term, we apply inequality~\eqref{vac:weighted} to $Dz$
and choose the same small positive weight $\omega$ as in
Proposition~\ref{prop:correction}. For $G=A,B$, the identity
$DG=D_VG+w\cdot\nabla G$ and $|\nabla G|\le CM$ give $|DG|\le CM$
since $\|w\|_\infty\le CY$.
In particular,
$$
 \int |D(hG)|\,|Df|
 \le C(\|Dh\|_2+\|h\|_2)\|MDf\|_2\le CY(X+J).
$$
For $p=hF+qz$, the part $D(hF\operatorname{div}V)$ has the same
bound in the pairing, since $F,DF$ are bounded and
$|\operatorname{div}V|+|D\operatorname{div}V|\le CM$.
For the other part, the continuity equation gives
$$
 D(qz\operatorname{div}V)=q\big[(Dz+(\delta-\operatorname{div}v)z)
           \operatorname{div}V+zD\operatorname{div}V\big].
$$
Hence the absolute value of its pairing with $Dz$ is bounded by
$C(1+Y+J)X^2$ using the two weighted norms in $X$ and
$\|\nabla w\|_\infty\le C(Y+J)$.
For the remaining compression term we have
\begin{align*}
 D\big(q(F+z)\operatorname{div}w\big)
 &=q\big[(\delta-\operatorname{div}v)(F+z)+DF+Dz\big]
                              \operatorname{div}w\\
 &\quad+q(F+z)D\operatorname{div}w,\\
 \|D\operatorname{div}w\|_2
 &\le C J+C(1+\|\nabla v\|_\infty)\|\nabla w\|_2 .
\end{align*}
In the pairing with $Dz$, the term containing $(Dz)^2$ costs at
most $\|\nabla w\|_\infty\|\sqrt q Dz\|_2^2$ up to a constant.
For the other terms we use $\|q Dz\|_2\le CX$. The resulting
bound is $C XJ+C(1+Y+J)X^2$, uniformly in the volume of the cube.
By the local $L^2$ bound following inequalities~\eqref{vac:mean},
the differentiated residuals, supported in $t^{-b}\mathcal B_0$, contribute
at most $Ct^{-b}\eta_1(X+J)$.
Finally, $D(H_0w)$ contributes $H_0\|Dw\|_2^2$, up to a mixed
term bounded by $\tfrac14 H_0\|Dw\|_2^2+C H_0\|w\|_2^2$.
Since $t^{-2b}\eta_1^2\le C(t^{-2b}\eta^2+\alpha_0^2t^{-b})$,
we obtain, with $\mathcal H$ formed from the modified $X^2$
by weighting $\|\sqrt q Dz\|_2^2$ by $\omega$,
\begin{equation}\label{vac:energy}
 \mathcal H'+c J^2\le C\mathcal H+
                 C t^{-2b}\eta^2+C\alpha_0^2 t^{-b}.
\end{equation}
The constant on the left-hand side and the coefficient of $\mathcal H$ are
independent of $K,A_0,N,l,t_0$ and the constant in estimate~\eqref{corr:flat}.

At $t_0$ the differences vanish except for $h=t_0^{4A_0}$.
The last two equations of system~\eqref{corr:equations}, with the
damping included, give
$$
 \|qDf\|_2\le C(t_0^{4A_0-3b/2}+\eta_1(t_0)).
$$
Here the right-hand sides of the equations for $qDf$ are supported in
$t_0^{-b}\mathcal B_0$.
Since $q\ge t_0^{4A_0}$ and
$\|h\|_2^2=t_0^{5A_0-3b}$, we have
$$
 X(t_0)^2\le C\big(t_0^{5A_0-3b}+t_0^{4A_0-3b}
       +C_N^2 t_0^{2N-4A_0}+t_0^{2A_0-2+b}\big).
$$
Let $C$ be the coefficient of $\mathcal H$ in~\eqref{vac:energy}.
Choose $K\ge4$ with $2K>C$, then $A_0>K+4$ with
$4A_0+\omega_c>1+\gamma\sup|\operatorname{div}V|$, and finally
$N>2A_0+K+4$. Each exponent of $t_0$ in the bound for $X(t_0)^2$
exceeds $2K+2$. For $t_0\le t\le T_*\le1$ we have
$$
 t^{-2b}\eta^2+\alpha_0^2t^{-b}
 \le C_N^2t^{2N-2b}+t^{6A_0-2-b}
 \le (1+C_N^2)t^{2K+2}.
$$
Gronwall's inequality in logarithmic time, followed by integration
of~\eqref{vac:energy}, gives
$$
 X^2+\int_{\log t_0}^{\log t}J^2\,d\tau
 \le C(1+C_N^2)t^{2K+2}.
$$
This improves the temporary bounds on a common short interval.
By estimate~\eqref{corr:elliptic} and summation over unit intervals in
$\tau$, we have $\int_{\log t_0}^{\log T}\|\nabla w\|_\infty
\,d\tau\le CT^K$. Thus the minimum of $q$ stays positive
for each fixed approximation, and $E\ge F/2$ since $F\ge ct^\beta$.
The continuation argument of Proposition~\ref{prop:correction}
applies on each fixed cube, since the supremum and gradient
bounds give finite $H^2$ norms there. The discrepancy
$\pi-a_*t^{\omega_c}q^\gamma$ is initially bounded by
$Ct_0^{4A_0+\omega_c}$ and tends uniformly to zero along the
approximations by the same transport argument.

On every interval $[t_1,T]$ with $t_1>0$ and in physical coordinates,
the approximations are locally bounded in $L^\infty H^2$,
and $u,e$ are locally bounded in $L^2 H^3$. By estimates~\eqref{vac:mean}, $Df$ is
locally bounded in $L^2 H^1$. Since $D=t(\partial_t+u\cdot\nabla_x)$,
the time derivatives of $u,e$ are locally bounded in $L^2 H^1$
and those of the transported fields in $L^\infty H^1$.
The compactness argument of Proposition~\ref{prop:correction}
on successive balls gives convergence in $C_t H^s_x$ locally
for $3/2<s<2$. The equations and local identities pass to the
limit as there, since $-\alpha_0|u|^2\to0$ locally in the energy
equation. Lower semicontinuity and exhaustion give bound~\eqref{vac:bound}.

Since $\|u(t)\|_\infty\le Ct^{b-1}$, the displacements are uniformly
bounded. For fixed $t_0$, each approximate flow is well defined since
$\|\nabla u\|_\infty$ is integrable in time. Thus particles outside a sufficiently
large fixed ball $\mathcal B_1$ at time $t$ started outside $\mathcal B_0$.
Hence, on $\mathcal B_1^c$, the transported cold pressure vanishes and
the mass of the approximations is at most
$l^3t_0^{4A_0-\delta}=t_0^{A_0-\delta}$.
The limit density is supported in $\mathcal B_1$. By
bound~\eqref{vac:bound} and Sobolev embedding, the differences
between $(\rho,u,e)$ and the physical comparison fields are uniformly
$O(t^{K-\delta}+t^{K+b-1}+t^{K-\beta})=o(1)$.
Thus $(\rho,u,e)$ converge almost everywhere to the prescribed data.
As in the proof of Proposition~\ref{prop:correction}, the transverse
bounds on $\mathcal B_1$ give
$$
 \rho+\rho|u|+\rho^\gamma+\rho|u|^2+\rho e+|\mathcal S|
 \le C\big(1+\operatorname{dist}(x,\mathcal C)^{-1/b}\big).
$$
Here $\gamma\delta<1$, $\delta+\beta=1$,
$\rho|\log\rho|\le C(1+\rho^\gamma)$ and
$|\log\theta|\le C(1+e)$ since $e\ge c>0$. The majorant is
integrable in the two normal variables since $1/b<2$.
Dominated convergence therefore gives the strong $L^1$ initial traces.

At each fixed $t>0$, the approximate masses and energies on
$\mathcal B_1$ converge by local uniform convergence, with
$p_c/(\gamma-1)$ as the approximate cold energy density.
Outside $\mathcal B_1$ this density vanishes, and the bounds on
$u,e$ give at most $C_t t_0^{A_0-\delta}$ for the kinetic and
thermal energies there. Thus the masses and energies converge
on the full cubes. Conservation of mass passes to the limit
at positive times and extends to zero by the strong trace.

The transverse integration in Proposition~\ref{prop:correction},
with $W_1\le t^K$, $E\ge F/2$ and comparison gradients supported
in $\mathcal B_0$, gives, uniformly on the cubes,
$$
 \|\nabla u(t)\|_2^2+\|\nabla e(t)\|_2\le Ct^{-\beta},\qquad
 \|\nabla\log\theta(t)\|_2^2\le C(1+|\log t|).
$$
The same local flux bounds as there extend the identities up to time zero.

Let $\bar u_l=l^{-3}\int u\,dx$ denote the spatial mean velocity
in the physical cube. We use the same averaging convention for
the temperature.
Integrating the momentum equation, we obtain
$$
 \alpha_0 l^3 |\bar u_l|
 \le \left(\int\rho\,dx\right)^{1/2}
       \|\sqrt\rho(\partial_t u+u\cdot\nabla u)\|_2 .
$$
Moreover,
$$
 (\partial_t+u\cdot\nabla_x)u
 =t^{b-2}\big(A+w\cdot\nabla V+Dw+(b-1)w\big).
$$
Here $A$ and the mass are bounded. The $L^2(\rho\,dx)$ norms of the last three
terms in parentheses are at most $Ct^{(3b-\delta)/2}X$.
Thus $\alpha_0 l^3|\bar u_l|\le C_{t_1}$ on $[t_1,T]$,
so $\bar u_l\to0$ uniformly there. On the same interval, the
mean temperatures converge uniformly to a limit $\theta_\infty$.
Indeed, their difference from the average over $B_R$, $R<l/2$,
is at most $CR^{-1/2}\|\nabla\theta(t)\|_2$ by the physical
version of the first inequality in~\eqref{vac:mean}. This bound tends to
zero uniformly as $R\to\infty$, while the averages over each fixed ball
converge uniformly. The exterior constant and
$\|z\|_\infty\le Ct^K$ give
$|c_v\theta_\infty(t)-e_\infty^0|\le Ct^{K-\beta}$, which proves
continuity at zero and positivity for small times.
Applying the same inequality to both fields and exhausting
space gives $u,\theta-\theta_\infty\in L^6$
at each positive time. The whole-space Sobolev inequality bounds
their norms by $C\|\nabla u\|_2,C\|\nabla\theta\|_2$, respectively.

It remains to justify the balances at spatial infinity.
In the thermal case, the total energy of each approximation
has derivative $-\alpha_0\int |u|^2$. On $[t_1,T]$, we have
$$
 \alpha_0\int |u|^2\le C\alpha_0 l^2 \|\nabla u\|_2^2+
                   \frac{C_{t_1}}{\alpha_0 l^3}\longrightarrow0 .
$$
This convergence is uniform on $[t_1,T]$. For $t_1<t\le T$,
we integrate the approximate balance from $t_1$ to $t$ and let
$t_0\downarrow0$. Convergence of the energies at both endpoints gives
$$
 \int\mathcal E_{\rm th}(t)\,dx=\int\mathcal E_{\rm th}(t_1)\,dx .
$$
Letting $t_1\downarrow0$ and using the strong $L^1$ trace proves
conservation of the total energy.

To verify the entropy balance at infinity, choose
$\psi_R(x)=\psi(x/R)$ for a smooth compactly supported cutoff
equal to one on the unit ball. Let $R$ be so large that
$\psi_R=1$ near $\mathcal B_1$. The conservation of the total energy and the
local energy equation give, for almost every positive time,
$$
 \kappa\int\nabla\theta\cdot\nabla\psi_R
   =-\int (\mathbb S_{\rm ph}u)\cdot\nabla\psi_R .
$$
The right-hand side tends to zero in $L^1(0,T)$ by
$\|\nabla\psi_R\|_3\le C$, $u\in L^2_tL^6_x$ and
$\nabla u\in L^2_{t,x}$. To estimate the entropy flux, we split
$$
 \nabla\log\theta=\theta_\infty^{-1}\nabla\theta+
          (\theta^{-1}-\theta_\infty^{-1})\nabla\theta .
$$
The first term has vanishing flux by the preceding identity
and the lower bound on $\theta_\infty$. For the second, we use
$|\theta^{-1}-\theta_\infty^{-1}|\le C|\theta-\theta_\infty|$
and H\"older's inequality with exponents $6,2,3$. The flux is
bounded by
$$
 C\|\theta-\theta_\infty\|_{L^\infty(t_1,T;L^6)}
   \int_{t_1}^T\|\nabla\theta\|_{L^2(\{|x|\ge R\})}\,dt=o(1)
$$
for fixed $t_1>0$.
The entropy density and its transport flux vanish outside $\mathcal B_1$.
We may therefore first let $R\to\infty$ on $[t_1,T]$ and then
$t_1\downarrow0$, using the strong trace and the nonnegativity of the
production. This gives equality~\eqref{vac:entropy}.
In the barotropic case, we integrate the limiting local mechanical
energy equation against the same cutoffs. Only the viscous flux
remains at infinity, and it tends to zero as above. The integral
of the viscous heating equals $\mathcal D(u)$ by density in
$\mathcal D^{1,2}$, which proves the mechanical energy identity.
\end{proof}

\subsection{Finite sums of powers and the local nonuniqueness theorem}\label{gen:proof}

We return to the finite sum~\eqref{gen:law}. For each
$1\le j\le J$, after division of the physical density by $\nu$, set
$$
 A_j=a_j\nu^{\gamma_j-1},\qquad
 \omega_j=1-\gamma_j\delta,\qquad
 \Pi_j=A_j t^{\omega_j}Q^{\gamma_j}.
$$
Here $Q$ is the scaled comparison density, and $\Pi_j$ is $t$ times
the $j$th normalized cold pressure evaluated at $t^{-\delta}Q$.
We choose $\delta$ such that $\gamma_*\delta<1$, with $\gamma_*>1$
an upper bound for all the $\gamma_j$ as in Section~\ref{intro:common}. All $\omega_j$ are positive and
$\omega_j+\gamma_j\delta=1$. Put $\omega=(\omega_1,\ldots,\omega_J)$.
In these variables the cold pressure and cold energy density are
$\sum_{j=1}^J A_j\rho^{\gamma_j}$ and
$\sum_{j=1}^J A_j\rho^{\gamma_j}/(\gamma_j-1)$, respectively.
If $J=0$, both sums are zero, the cold index is empty and its
scalar product with $\omega$ is zero.

In the planar and circular expansions, we replace the single cold
index by a vector $\mathbf r=(r_1,\ldots,r_J)$ of nonnegative integers.
The exponents in the curved case are
$$
 \zeta=hb+\mathbf r\cdot\omega+
       p_+\sigma+p_-\bar\sigma,\qquad h,p_+,p_-\in\mathbb Z_{\ge0}.
$$
Here $h$ is the curvature index denoted by $j$ in
Section~\ref{curved:expansion}. It counts powers of $t^b$ from
curvature, $r_j$ counts occurrences of the $j$th cold pressure, and $p_+,p_-$ count
occurrences of the prescribed mode and its conjugate. We take positive total degree
$h+\sum_j r_j+p_++p_->0$ and put $h=0$ in the plane.
In the chart, the $j$th scaled cold pressure is
$A_j t^{\omega_j}R^{\gamma_j}e^{\gamma_j Z}$. To extract its coefficient
at cold index $\mathbf r$, we take the exponential at
$\mathbf r-\mathbf e_j$, leaving the other indices unchanged.
Here $\mathbf e_j$ is the $j$th unit vector, and the term is absent
when $r_j=0$. For the pressure gradient in a curved tube we use
$$
 \big[\nabla_Y(\mathcal R^{\gamma_j})\big]\circ\Phi_t
 = (\partial_y\Phi_t)^{-\mathsf T}
       \nabla_y\big(R^{\gamma_j}e^{\gamma_j Z}\big).
$$
After removing $t^{\omega_j}$, we distribute the remaining indices
between the two factors on the right. Indeed,
$\Phi_t(y)=y+\psi(s)D(t)$ gives
$\partial_y\Phi_t={\rm Id}+D(t)\otimes\nabla_y\psi(s)$.
Thus every positive-degree coefficient of the inverse transpose
is supported in $1\le s\le2$.
The prefactor $t^{\omega_j}$ ensures that only lower degrees enter,
so the operator at each step is unchanged, including at a pole.
There are only finitely many indices below any given real order.
The $j$th pressure starts with $R^{\gamma_j}$, of order
$\omega_j-1$ at infinity, and vanishes to order
$\gamma_j(1/d-2)$ at the center. This order exceeds $30$ for
$d<1/32$, uniformly for $\gamma_j>1$. The pressure residual is
$\gamma_j\Pi_j$ times the logarithmic mass residual away from the center.
Its first two derivatives are controlled by this vanishing order,
without differentiating $R^{\gamma_j-1}$. Thus the choice of $d$
need not depend on $\min_j(\gamma_j-1)$ when $J>0$.
In expansion~\eqref{per:tail}, we replace
$\alpha_r$ by
$$
 \alpha_{\mathbf r}=\mathbf r\cdot\omega-|\mathbf r|
       =-\delta\sum_j r_j\gamma_j,\qquad |\mathbf r|=\sum_j r_j .
$$
Indeed, the product of $R^{\gamma_j}$ with any partition of the
remaining cold indices has this order, and the slow and fast
recursions start at $m^{-|\mathbf r|}$. In the proof of
bounds~\eqref{eq:ring-tail}, the factor $R^{\gamma_j}$ has order $\omega_j-1$,
which is one less than the corresponding exponent $\omega_j$.
The common tail recursion and the weighted jet argument therefore
apply with the variables $w^{\omega_j}$ in place of $w^{\omega_c}$.
In the Taylor estimate we take $0<\mu_0<\min(b,\lambda_*)$
with $\mu_0<\omega_j$ for every $1\le j\le J$. This is possible
also for $J=0$, when there is no further restriction.
On the collar, each cold pressure summand contains $E^{\gamma_j}$,
where $E=\exp(-1/(R_o-|x|))$ is the boundary factor in
Lemma~\ref{edge}. This gives the gain in that lemma. We return to
$E=t^\beta e$ for the scaled specific thermal energy in the correction. This proves all the required
comparison bounds, with $a_{\Pi_j}=\gamma_j\delta/b$.

For the correction, we propagate each normalized cold pressure
$p_{c,j}$ in physical coordinates separately by equation~\eqref{corr:cold}
with exponent $\gamma_j$. We denote its scaled variable by
$\pi_j=t p_{c,j}$ and its error by $g_j=\pi_j-\Pi_j$. As in
Section~\ref{sec:correction}, $D=D_v$, $h=q-Q$, $w=v-V$,
$z=E-F$ and $f=(w,z)$. Write $p_*$ for the total scaled pressure
difference and $r_{\pi_j}=D_V\Pi_j+(\gamma_j\operatorname{div}V-1)\Pi_j$
for the $j$th pressure residual. Then
\begin{align*}
 Dg_j&=(1-\gamma_j\operatorname{div}V)g_j
       -\gamma_j\pi_j\operatorname{div}w-w\cdot\nabla\Pi_j-r_{\pi_j},\\
 p_*&=\sum_j g_j+\varepsilon(hF+qz),\qquad
 r_{\pi_j}=\gamma_j\Pi_j r_0/Q\quad(Q>0).
\end{align*}
Here $h=q-Q$ again denotes the density error, and $r_0$ is the
scaled mass residual in~\eqref{corr:defects}. The residual of
each pressure extends by zero to the vacuum set. In $X^2$ and in the
squared residual bounds, we sum the corresponding squares over $j$.
Here $J$ denotes the number of cold powers. By the Cauchy--Schwarz inequality,
$$
 \Big\|\sum_jg_j\Big\|_{H^2}^2+
 \Big\|\sum_jDg_j\Big\|_2^2
 \le J\sum_j\big(\|g_j\|_{H^2}^2+\|Dg_j\|_2^2\big).
$$
Since each transport equation involves only its own pressure,
the restart, elliptic and commutator estimates give
inequalities~\eqref{corr:gronwall} and~\eqref{vac:energy}
with adjusted constants. In those inequalities the quantity denoted by
$J^2$ is still $\|\nabla Df\|_2^2$, with $H_0\|Dw\|_2^2$ added on
the damped cubes. In the energy estimate, $\omega$ denotes the scalar
weight of $\|\sqrt q Dz\|_2^2$. In the expansion, it denotes the vector
of pressure exponents.
We choose the exponent of the constant added to the initial density, which is $N$ on
the torus and $4A_0$ on $\mathbb R^3$, larger than
$1+\gamma_*\sup|\operatorname{div}V|$.
For each $j$, the discrepancy $\pi_j-A_jt^{\omega_j}q^{\gamma_j}$
satisfies the same transport equation as $\pi_j$, so the preceding
recovery argument applies. Summing the work identities for
$\pi_j/(t(\gamma_j-1))$ gives the cold energy balance.
For $J=0$, these variables are omitted. Only the leading equations
enter the threshold in condition~\eqref{gen:coeff}.

\subsubsection*{The construction and the separation rates}

\begin{proof}[Proof of Theorem~\ref{gen:theorem}]
We choose $d,b$ as in the proof of Theorem~\ref{thm:main} with
$\gamma_*$ in place of $\gamma$. In particular,
$p\delta<2b$ and $\gamma_*\delta<1$. For these parameters,
condition~\eqref{gen:coeff} permits us to apply
Proposition~\ref{prop:mode} in the thermal case.
In the barotropic case, we use the sixth mode of Proposition~\ref{ev:mode}.
We write $\lambda_*=\operatorname{Re}\sigma$ for its
growth exponent, or for that of the coupled mode in the thermal case.
We choose the prescribed components in disjoint coordinate balls
whose closures lie in $O$. Write $\mathcal C_i$ for the $i$th point or circle and
$\mathcal C=\bigcup_{i=1}^{n_0}\mathcal C_i$. We use a parameter vector
$\mathbf c=(c_1,\ldots,c_{n_0})\in[0,1]^{n_0}$, with amplitude $c_i$
on $\mathcal C_i$, and the same planar profile on all components.

In dimension two, we use Proposition~\ref{prop:approx} in disjoint
disks about the points and a single exterior Taylor polynomial.
This works on any fixed flat torus, since the cutoff disks can
be chosen arbitrarily small. In dimension three, we use
Proposition~\ref{prop:ring-thermal} and, in the whole space, also the
construction at the beginning of Section~\ref{sec:vac-corr}. All extensions in the positive-density
regions away from the prescribed tubes and the collar are free,
subject only to smoothness and positivity of the scalar data.
Such extensions exist by interpolation with positive constants.
The integrability calculations in the proof of
Theorem~\ref{thm:main} apply in the transverse variables near each component. On the
collar, the entropy density is integrable by flatness and the bounds
on $e$. The multi-index expansion above gives the hypotheses
for each pressure term.

On the tori, we apply the proof of Proposition~\ref{prop:correction} with
$s=t^{-b}\operatorname{dist}(x,\mathcal C)$ for the union of
the components and $L=(1+\min(s,t^{-b})^2)^{1/2}$. Here $L$ in
the estimates is a spatial weight. The subscript $L$ in $\mathbb T_L^\ell$
always denotes the fixed physical period. For the first
inequality in~\eqref{corr:weighted}, we use the argument on normal disks
that proves bound~\eqref{vac:weighted}. For the second, we use
$L^{-a_Q}\ge ct^\delta$. The scaled cores $\{s<r_*\}$ have total volume at most
$Ce^{-(\ell-2)b\tau_1}$ at time $\tau_1$. On them, the divergence
of the drift is at most $-d-(\ell-2)b+C\|\nabla w\|_\infty$,
so the flow estimate there gives a null zero set at each
positive time. For the traces and fluxes, we use the same transverse
integration with bounded volume factors. Thus the conclusions of
Proposition~\ref{prop:correction} hold on $\mathbb T_L^\ell$, with $|y'|$
replaced by $s$ and with the $J$ pressure variables above.

In the whole space, we apply Proposition~\ref{prop:vac-correct}.
In both constructions, we take $K$ sufficiently large, requiring
also $K-\delta/2>\lambda_*+2b$, and then choose $N$ as in the
corresponding correction proof. The background bounds are
independent of $N$ and $\mathbf c$. For fixed $N$, the residual
constant in estimate~\eqref{corr:flat} is uniform in $\mathbf c$ as well.
Indeed, the finite series and displacements are polynomial in
the amplitudes, and the chart Jacobians stay uniformly invertible
on a common short interval. The limits can thus be taken for
each $\mathbf c$ separately on this interval.
Restoring the physical density multiplies each
energy and its balance by $\nu$ because
$a_j\nu^{\gamma_j}=\nu A_j$. The entropy transforms as in the
proof of Theorem~\ref{thm:main}.

For component $\mathcal C_i$, write $c_i,\widetilde c_i$
for the corresponding entries of two amplitude vectors
$\mathbf c,\widetilde{\mathbf c}$.
From here through~\eqref{gen:rates} and its proof, $q$ denotes the
norm exponent. For $1\le q<\infty$, put
$$
 B_q=\left(\sum_i |\mathcal C_i|\,|c_i-\widetilde c_i|^q\right)^{1/q},
$$
where $|\mathcal C_i|$ denotes the weight of component
$\mathcal C_i$, equal to one for a point and to its arclength for
a circle. We write $\Delta$ for the solution at $\mathbf c$ minus
the solution at $\widetilde{\mathbf c}$, with both parameters fixed.
Then, in the original physical variables with $m=\rho u$ and
norms over $\Omega$, as $t\downarrow0$,
\begin{equation}\label{gen:rates}
 \begin{aligned}
 \|\Delta\rho(t)\|_q&=(C_{\rho,q} B_q+o(1))
                                t^{\lambda_*+2b/q-\delta},\\
 \|\Delta m(t)\|_q&=(C_{m,q} B_q+o(1))
                                t^{\lambda_*+2b/q-b}.
 \end{aligned}
\end{equation}
The constants are $\nu$ times the planar $L^q$ norms of the
density and momentum variations of the sixth mode, respectively.
Explicitly,
$$
\begin{aligned}
 C_{\rho,q}&=\nu\|2\operatorname{Re}(Rz_1)\|_{L^q(\mathbb R^2)},\\
 C_{m,q}&=\nu\|2\operatorname{Re}(R(U_1+Vz_1))\|_{L^q(\mathbb R^2)} .
\end{aligned}
$$
Here $(R,V)$ are the planar profiles and $(z_1,U_1)$ are the
logarithmic density and velocity components of the mode, including
the angular factor. The norms are finite by the center estimates
and rapid decay at infinity. Both are positive since the harmonics do not vanish identically.
These harmonics have the factor $e^{6i\vartheta}$ in scalar
and polar components. Translating $\vartheta$ by
$(\operatorname{Im}\sigma)\log t/6$ absorbs the phase of $t^\sigma$.
The corresponding rotation of the vector values preserves their
Euclidean norms.

Indeed, by expansions~\eqref{eq:split} and~\eqref{eq:ring-difference},
on each fixed transverse annulus the scaled comparison differences
$(Q_{\mathbf c}-Q_{\widetilde{\mathbf c}},
Q_{\mathbf c}V_{\mathbf c}-Q_{\widetilde{\mathbf c}}V_{\widetilde{\mathbf c}})$
divided by $t^{\lambda_*}$ equal
$$
 2(c_i-\widetilde c_i)\operatorname{Re}
 \left[t^{i\operatorname{Im}\sigma}
 (Rz_1,R(U_1+Vz_1))\right]+o(1).
$$
For a point $x_i$ we use $Y=t^{-b}(x-x_i)$ in local coordinates,
and for a circle we use $Y=t^{-b}\xi'$ as in Section~\ref{gen:circles}.
We subtract the displayed harmonic before taking limits. To estimate the
remainders on the whole tube, we use the expansions constructed in the proofs of
Propositions~\ref{prop:approx} and~\ref{prop:ring-thermal}. The
remainders are bounded through the center by the Cartesian
derivative estimates and the $o(t^{\lambda_*})$ difference of
inverse charts. For large $|Y|$ they are bounded by
$C_a(1+|Y|)^{-a}$ for every $a>0$. Indeed, the chart is then the
identity, the amplitude terms are rapid with real exponents
at least $\lambda_*$, the logarithmic corrections are bounded,
and the exterior Taylor fields coincide. Dominated convergence
gives $o(1)$ in transverse $L^q$, uniformly along each circle.
For a circle of radius $R_c$ with arclength element $d\ell_c$, we have
$dx=t^{2b}(1+t^bY_1/R_c)\,dY\,d\ell_c$. The relative Jacobian
is uniformly bounded and tends pointwise to one. For a point,
$dx=t^{2b}\,dY$. Summing over the disjoint tubes or disks gives
the factor $t^{2b/q} B_q$, and physical rescaling
contributes $\nu t^{-\delta}$ and $\nu t^{b-1-\delta}=\nu t^{-b}$.
By estimates~\eqref{corr:result} and~\eqref{vac:bound}, the corrections
to the scaled density and momentum are $O(t^{K-\delta/2})$ in the supremum
norm on a set of bounded physical volume. Since
$K-\delta/2>\lambda_*+2b/q$, this proves the asymptotics~\eqref{gen:rates}
and their localized version
in any one fixed tube. Finally, in case (i) with $J=1$,
$\gamma_1>9/8$ and $\ell=3$, we choose $T$ strictly inside the
common interval of construction and apply Lemma~\ref{whole:compact}
at $T$ as in Remark~\ref{rem:continuation}. The same gluing works on
$\mathbb R^3$ by finite mass, the strong time traces on the fixed
support of the density and the mechanical energy equality.
\end{proof}

\begin{remark}\label{gen:momentum}
In the whole space, Corollary~\ref{gen:dense} prescribes the
initial total momentum. Integrating the momentum equation in space would also
require control of the traction, that is, of the surface force, at infinity. Families with
zero total momentum at every time can be obtained by taking disjoint
pairs of circles reflected through a common center, reflecting
the scalar data evenly and the velocity oddly. We use the same
amplitude in each reflected pair, with reflected frames and
comparison fields, and center the outer ball and all periodic cubes
at the point of reflection. The radial collar, the constant added to the density
and the damping respect the symmetry. The Fourier projections
in Lemma~\ref{lem:restart} commute with this reflection, so the
symmetry passes to the limits. Oddness and integrability of
$\rho u$ then give the assertion.
\end{remark}

\subsubsection*{Approximation with three prescribed integrals}
\begin{proof}[Proof of Corollary~\ref{gen:dense}]
We use the normalization of Section~\ref{sec:heat} for each cold
power and write $M_0,P_0,E_0$ for the normalized mass,
momentum and energy. Each is the corresponding integral in
Corollary~\ref{gen:dense} divided by $\nu$. In this proof
$H_c(r)=\sum_{j=1}^J A_j r^{\gamma_j}/(\gamma_j-1)$ is the
normalized cold energy density.
On a torus, we apply the proof of Corollary~\ref{thm:dense} in
the disjoint disks or tubes, replacing the cold energy by
$\int H_c(\widehat\rho_j)$ for the normalized sum.
Each power is convex, and we have strong convergence in each
corresponding space.

On $\mathbb R^3$, we start in case (i) with the lower-energy mixtures
of Section~\ref{global:approx}. The strict gap follows from
$E_0>|P_0|^2/(2M_0)$ since at least one cold power is present.
We use each mixture in turn as a fixed state. In case (ii), we use
the original thermal state.

We keep the primitive fields on
$B_n\cap\{1/n\le\rho,e\le n,\ |u|\le n\}$ and use
$(n^{-6},0,1)$ elsewhere, omitting $e$ in case (i).
We mollify as in Corollary~\ref{thm:dense} with radius less than
one and errors below $1/n$ on $B_{n+2}$. The discarded tails
tend to zero by dominated convergence. The replacement state
contributes $O(n^{-3}(1+\log n))$ to the integrals of the mass, the energy and the
absolute value of the entropy density
over $B_{n+2}$ and is unchanged on $n+1<|x|<n+2$.

We use Lemma~\ref{edge} with $R_o=n+2$, $\eta=n^{-6}$ and $e_b=1$.
On a collar of width less than $1/2$, we take $|u|\le1$,
$1/2\le e\le2$ and $\rho\le n^{-6}$. We join these fields to the constant
state by a smooth cutoff acting on the primitive variables.
This contributes $O(n^{-4}(1+\log n))$ to the same integrals, and
the integral of each density power over this region tends to zero.

We insert the singular profiles as in Corollary~\ref{thm:dense},
choosing the tube radii after fixing the smooth state.
Write $(\rho_n,u_n,e_n)$ for the fields after insertion, omitting
$e_n$ in case (i). We use the mass and momentum corrections of
Section~\ref{global:approx} with a smooth cutoff $0\le\psi_n\le1$
vanishing on the
modified tubes and near the collar, and equal to one inside $B_n$
away from slightly larger tubes. Denote the corrected density
by $\widehat\rho_n=(1+\alpha_n\psi_n)\rho_n$, where
$\alpha_n=(M_0-\int\rho_n)/\int\psi_n\rho_n$.
The denominators tend to $M_0$
by strong $L^1$ convergence and the shrinking radii.
In case (i), for the $j$th mixture of energy $E^{(j)}$, we choose
$n\ge j$ and the tube radii so that the errors in the required
norms are below $1/j$ and the corrected energy differs from
$E^{(j)}$ by less than $(E_0-E^{(j)})/2$. The remaining gap
is positive and tends to zero. We fill it by the orthogonal velocity
correction of Section~\ref{global:approx} away from the tubes and the collar.
In case (ii), we use the thermal
correction of Corollary~\ref{thm:dense}, since
$\int\psi_n\widehat\rho_n e_n\to\int\rho e>0$ and the same
entropy estimate applies. The changes preserve the prescribed traces near the singular
set and the outer sphere. Hence each corrected datum is an
admissible extension in the construction of
Theorem~\ref{gen:theorem}. Undoing the normalization proves the
corollary.
\end{proof}

\subsection{A prescribed positive state at infinity}\label{far:positive}

For a strictly positive far-field density, the total mass on
$\mathbb R^3$ is infinite. In this case, we use the energy relative
to the prescribed constant state. Let $\rho_\infty>0$ and, in
the thermal case, $\Theta>0$ denote the prescribed density and
absolute temperature at infinity, respectively. The reference
velocity is zero. We use the original physical density and the
cold energy density $H_c$ from~\eqref{gen:law}. The relative energy
densities in the barotropic case and in the thermal case are
\begin{align*}
 \mathcal B_B={}&\tfrac12\rho|u|^2+H_c(\rho)-H_c(\rho_\infty)
                -H_c'(\rho_\infty)(\rho-\rho_\infty),\\
 \mathcal B_{\rm th}={}&\mathcal B_B+
 c_v\rho\big(\theta-\Theta-\Theta\log(\theta/\Theta)\big)\\
 &\quad +R_{\rm g}\Theta\big(\rho\log(\rho/\rho_\infty)
                            -\rho+\rho_\infty\big).
\end{align*}
Here $H_c'$ is the derivative with respect to density. We set
$\rho\log(\rho/\rho_\infty)=0$ at $\rho=0$ by continuity.
The complete expression in the last parentheses then equals
$\rho_\infty$.

\begin{proposition}\label{gen:positive}
Under the coefficient hypotheses of Theorem~\ref{gen:theorem}
in dimension three, fix $\gamma_*\le p<\infty$, a nonempty open set
$O\subset\mathbb R^3$ and an integer $n_0\ge1$ as in that theorem.
Fix $\rho_\infty$ and, in case (ii), $\Theta$ as above. Then there exist common initial data on $\mathbb R^3$,
equal to the prescribed state $(\rho_\infty,0)$ or
$(\rho_\infty,0,\Theta)$ outside a ball, with
$\rho_0-\rho_\infty\in L^p$ and finite relative energy.
They admit a family of distributional solutions on a common interval $(0,T)$,
indexed by $[0,1]^{n_0}$, with the
same pointwise limits at spatial infinity for every $0<t<T$.
The localization and separation conclusions of
Theorem~\ref{gen:theorem} hold, with \eqref{gen:rates} on any
fixed bounded neighborhood of the union of the circles. In
particular, for such a neighborhood $U$ we take the norms of the
differences in $L^q(U)$ in~\eqref{gen:rates}, with the same
$B_q,C_{\rho,q}$ and $C_{m,q}$. In case (ii), for $0<t<T$,
\begin{equation}\label{gen:relative}
 \int_{\mathbb R^3}\mathcal B_{\rm th}(t)\,dx+
 \Theta\int_0^t\!\!\int_{\mathbb R^3}
 \left(\frac{\Phi_{\rm ph}}{\theta}+\kappa|\nabla\log\theta|^2\right)dx\,ds
 =\int_{\mathbb R^3}\mathcal B_{\rm th}(0)\,dx .
\end{equation}
In case (i), the analogous equality holds with $\mathcal B_B$ and
$\int_0^t\mathcal D(u(s))\,ds$ as the dissipation term.
\end{proposition}

\begin{proof}
We take the profile and the $n_0$ circles in $O$ as in the proof of
Theorem~\ref{gen:theorem}. We choose the physical exterior state in
Proposition~\ref{prop:ring-thermal} as prescribed, using
$\rho_\infty/\nu$ in the normalization and $e=c_v\Theta$ in
case (ii). We place the comparison fields on periodic cubes of
side $l\to\infty$. We use the pressure variables $\pi_j,\Pi_j$
of Section~\ref{gen:proof}, with no cold variables when $J=0$.
Let $B$ be a fixed ball containing the region of variation of the
comparison fields in physical coordinates. With the background bounds
for this state, choose $K$ and then $N$ as in the torus construction,
including $K-\delta/2>\lambda_*+2b$. The bounds used to choose them
are uniform in $l$ by Proposition~\ref{prop:ring-thermal}.
In the proof of Proposition~\ref{prop:correction}, we start at $t_0\downarrow0$
with the modified density
$$
 q(t_0,y)=Q(t_0,y)+t_0^N\psi(t_0^b y),
$$
where $0\le\psi\le1$ is smooth, compactly supported and equal to
one on $B$. We take the cubes large enough to contain
$\operatorname{supp}\psi$ in their interiors and extend the cutoff
periodically. We leave the other initial fields unchanged. Then
$q(t_0)\ge c t_0^N$ everywhere, since outside $B$ the comparison
density equals $t_0^\delta\rho_\infty/\nu$. We use
$h=q-Q$, $f=(w,z)=(v-V,E-F)$ and $D=D_v$ on the scaled cubes,
with the undamped $X$ of Section~\ref{sec:correction} and the
sum of pressure error squares from Section~\ref{gen:proof}.
We have
$$
 \|h(t_0)\|_{H^2}\le Ct_0^{N-3b/2},\qquad
 \|qDf(t_0)\|_2\le C t_0^{N-3b/2}+C_N t_0^N .
$$
Indeed, at $t_0$ the equations give
$$
 qDw=r_1-h(A+\varepsilon\nabla F)-\varepsilon F\nabla h,\qquad
 qDz=r_2-h(B+\varepsilon F\operatorname{div}V),
$$
where $A=D_VV+(b-1)V$ and $B=D_VF-\beta F$ in this display
are the fields defined before~\eqref{corr:defects}. The symbol
$B$ in spatial restrictions continues to denote the fixed ball. The right-hand sides vanish
outside the scaled support of $\psi$, and each scaled spatial derivative
of the cutoff gains a factor $t_0^b$. Thus
$X(t_0)^2\le C(1+C_N^2)t_0^{N-3b}$, independently of $l$.

For inequalities~\eqref{corr:weighted}, we use annuli as
in the proof of Theorem~\ref{gen:theorem}. Outside the tubes, we have
$q\ge c t^\delta$ under the same temporary bounds, and all
background derivatives satisfy bounds~\eqref{corr:background} with
the truncated $L$ of Proposition~\ref{prop:ring-thermal}.
Hence the proof of inequality~\eqref{corr:gronwall} is uniform
in $l$. Only the restart times for a fixed approximation may
depend on $l$. The initial discrepancy for pressure $j$ is
$O(t_0^{N+\omega_j})$ in the supremum norm since $0\le\psi\le1$.
The transport estimate in Proposition~\ref{prop:correction}
therefore recovers every pressure law.
As in Proposition~\ref{prop:vac-correct}, local compactness
on positive time intervals and a diagonal subsequence give the
equations. Exhaustion by balls gives bound~\eqref{corr:result} on
$\mathbb R^3$. The deviations from the constant state are in
$H^2(\mathbb R^3)$ at each positive time, so they tend to zero
at infinity by Sobolev embedding. We now restore the physical density.
On each fixed ball, the transverse bounds in the proof of
Proposition~\ref{prop:correction} apply with the volume factor
$1+t^bY_1/R_c$ in each tube. They give strong $L^1$ traces of the
mass, momentum and energy densities and, in case (ii), of the entropy
density. The local fluxes and source terms are integrable up to
$t=0$ by the same bounds. Thus the equations hold with their initial
terms for compactly supported tests. In particular, the relative energy
densities converge in $L^1(B)$ by their expressions in terms of energy,
entropy and mass. The proof of~\eqref{gen:rates} applies on any bounded neighborhood
of the circles by taking a larger $B$ if needed.
On $B^c$, estimate~\eqref{corr:result} and the dilation factor
$t^{3b/2}$ give
$$
 \|(\rho-\rho_\infty,u,\theta-\Theta)\|_{L^2(B^c)}
 \le C t^{K-\delta/2+3b/2}
       (t^{-\delta}+t^{b-1}+t^{-\beta}).
$$
The deviations also tend uniformly to zero by Sobolev embedding
in the scaled variables. Since the relative energy vanishes to
second order at the positive state, its integral over $B^c$
tends to zero. We omit the temperature terms in case (i).

In physical variables, by the pressure law~\eqref{gen:law},
$\mathcal B_{\rm th}-\mathcal E_{\rm th}+\Theta\mathcal S$ is
affine in $\rho$, with constant term
$P(\rho_\infty,\Theta)=p_c(\rho_\infty)+R_{\rm g}\rho_\infty\Theta$.
Indeed, the full affine expression is
$$
\begin{aligned}
 \mathcal B_{\rm th}-\mathcal E_{\rm th}+\Theta\mathcal S
  &= P(\rho_\infty,\Theta)+a_\infty\rho,\\
 a_\infty&=-H_c'(\rho_\infty)+c_v\Theta(\log\Theta-1)
                    -R_{\rm g}\Theta(1+\log\rho_\infty).
\end{aligned}
$$
The constant term follows from
$\rho_\infty H_c'(\rho_\infty)-H_c(\rho_\infty)=p_c(\rho_\infty)$.
Adding $a_\infty$ times the mass balance to the energy balance and
subtracting $\Theta$ times the entropy balance before integration gives
\begin{align*}
 &\partial_t\mathcal B_{\rm th}+
 \operatorname{div}\big((\mathcal B_{\rm th}+P-P(\rho_\infty,\Theta))u
       -\mathbb S_{\rm ph}u-\kappa(\theta-\Theta)\nabla\log\theta\big)\\
 &\qquad=-\Theta\big(\Phi_{\rm ph}/\theta+
                        \kappa|\nabla\log\theta|^2\big).
\end{align*}
On $[t_1,t]$ with $t_1>0$, the $H^2$ bounds on the deviations
and the lower bound for $\theta$ give
$$
 \begin{aligned}
 0\le\mathcal B_{\rm th}
 &\le C_{t_1}\big(|\rho-\rho_\infty|^2+|u|^2+|\theta-\Theta|^2\big),\\
 |P-P(\rho_\infty,\Theta)|
 &\le C_{t_1}(|\rho-\rho_\infty|+|\theta-\Theta|).
 \end{aligned}
$$
Indeed, the two relative density terms divided by
$(\rho-\rho_\infty)^2$ extend continuously at $\rho_\infty$
by Taylor's formula and at zero by continuity of $\rho\log\rho$.
The temperature term is quadratic near $\Theta$ and $\theta$ stays
in a compact subinterval of $(0,\infty)$. Consequently,
$\mathcal B_{\rm th}\in L^\infty_tL^1_x$ and
$P-P(\rho_\infty,\Theta),u,\mathbb S_{\rm ph},\theta-\Theta,\nabla\log\theta
\in L^\infty_tL^2_x$. Thus the flux is integrable by the
Cauchy--Schwarz inequality and the boundedness of $u$. The local
$C_t H^s_x$ convergence for $3/2<s<2$ gives the endpoint values of the
integrals against each fixed cutoff, with $\rho\log\rho$ extended
continuously at zero. For cutoffs $\psi_R$ as in the proof of
Proposition~\ref{prop:vac-correct}, the flux error is bounded by
$C/R$ times the space-time $L^1$ norm of the flux on $[t_1,t]$.
We let $R\to\infty$ and then $t_1\downarrow0$, using the relative energy
trace and monotone convergence for the nonnegative production.
This proves equality~\eqref{gen:relative}.
In case (i), the flux is
$(\mathcal B_B+p_c(\rho)-p_c(\rho_\infty))u-\mathbb S_{\rm ph}u$
and the right-hand side is $-\Phi_{\rm ph}$. The same argument applies
since the transverse estimates and bound~\eqref{corr:result}
give $\nabla u\in L^2_{t,x}$ and $\int\Phi_{\rm ph}=\mathcal D(u)$.
\end{proof}

\section*{Acknowledgments}
Thai Duong Do thanks the Department of Mathematics at the National
University of Singapore for its hospitality during his stay as a
Visiting Senior Research Fellow. He acknowledges financial support
from the Singapore National Academy of Science (SNAS) and the
National Research Foundation (NRF), Singapore, through the SG
Academies South-East Asia Fellowship (SASEAF) Programme for the project
\emph{Math, Sobolev Space} (Grant No.~\mbox{E-146-00-0039-01}).

\section*{Declaration of generative AI and AI-assisted technologies}
During the preparation of this work, the author(s) used Claude (Anthropic)
solely to improve academic phrasing, \LaTeX\ formatting, and surface-level
consistency of notation and cross-references, as well as to flag passages that
could benefit from clearer exposition. No AI tools were used to formulate
statements, construct or verify proofs, or certify mathematical validity. All
theorems, arguments, and proofs were independently derived and checked by the
author(s), who take full responsibility for the manuscript.

\section*{Data availability}
Data sharing is not applicable to this article as no datasets were generated
or analysed during the current study.

\end{document}